\documentclass{article}
\usepackage{ulem}
\usepackage{subcaption}
\usepackage{mathtools}
\usepackage[a4paper, portrait, margin=1in]{geometry}
\usepackage[utf8]{inputenc}
\usepackage{mathbbol}
\usepackage{amsmath,amssymb}
\usepackage{amsthm}
\usepackage{booktabs}
\usepackage{graphicx}
\usepackage{longtable}
\usepackage{url}
\usepackage[numbers,square]{natbib}
\usepackage{multirow}
\usepackage{tikz}
\usepackage{tikz-cd}
\usetikzlibrary{arrows,matrix}
\usepackage{bbm}
\usepackage{authblk}

\usepackage{bm}
\usepackage{comment}
\usepackage{enumerate}
\usepackage{stmaryrd}

\input{macros}
\graphicspath{{img/}}

\newcommand{\tV}{\tilde V}
\newcommand{\tcJ}{\tilde{\cJ}}
\newcommand{\tcO}{\tilde{\cO}}
\newcommand{\tcA}{\tilde{\cA}}
\newcommand{\tcU}{\tilde{\cU}}
\newcommand{\sfH}{\textsf{\upshape H}}
\newcommand{\sfJ}{\textsf{\upshape J}}
\newcommand{\sfD}{\textsf{\upshape D}}
\renewcommand{\sfT}{\textsf{\upshape T}}  

\newcommand{\sfG}{\textsf{\upshape G}}
\newcommand{\cc}{\mathrm{c}}
\newcommand{\sfC}{\textsf{\upshape C}}
\newcommand{\dom}{\operatorname{dom}}

\newcommand{\cphs}{\cite{CPHS_preprint}} 

\newtheorem{theorem}{Theorem}[section]

\usepackage{thmtools, thm-restate}
\declaretheorem[sibling=theorem]{lemma}

\usepackage{xr-hyper}
\usepackage[colorlinks=true, linkcolor=blue, citecolor=red, hypertexnames=false]{hyperref}

\theoremstyle{definition}
\newtheorem{definition}[theorem]{Definition}

\theoremstyle{plain}
\newtheorem{assumption}[theorem]{Assumption}

\newtheorem{remark}[theorem]{Remark}

\numberwithin{equation}{section}

\title{A dual correction approach to local $L^2$ bounded commuting projections and its application to multipatch spline finite elements}
\author{Martin Campos Pinto, Alexander Hoffmann, Frederik Schnack}
\date{\today}

\begin{document}

\maketitle

\begin{abstract}
A natural way to build local $L^2$ bounded commuting projections onto discrete Hilbert subcomplexes is to
use dual functions which are biorthogonal to a primal basis and which themselves form a subcomplex of the adjoint complex. 
In this article we propose a general strategy to construct such dual functions, motivated by practical considerations 
from finite element discretizations of de Rham sequences. Our approach starts from initial duals built
from simpler working spaces, in general non-conforming: these are biorthogonal to the conforming basis but do not
form a dual sequence. The defect is measured by jump derivatives, and the initial duals are then corrected by Poincar\'e
operators acting on these dual jumps. Our main abstract result states that the corrected duals form a dual sequence as
soon as the Poincar\'e operators satisfy a chain homotopy identity with respect to the adjoint differentials, and
that they are local and bounded as soon as the initial duals and the Poincar\'e operators are. We then apply this
strategy to two-dimensional multipatch spline spaces, where the working spaces are the broken patchwise spaces.
For matching interfaces, the Poincar\'e operators are built with edge and vertex dipoles, which are local potentials of the jumps, and with vertex monopoles, for an arbitrary number of patches around each vertex.
For non-matching interfaces, our construction only assumes nested and comparable resolutions between adjacent patches: 
no condition is imposed at the vertices, which allows for chessboard refinement patterns. 
In both cases the resulting projections are local and $L^2$ stable, with 
constants independent of both the diameter and inner resolution of the patches.
\end{abstract}

\tableofcontents


\section{Introduction}
\label{sec:intro}

Projections onto finite element de Rham sequences that commute with the differential operators and are
bounded in $L^2$, uniformly in the mesh size, are a key tool in the analysis of structure-preserving discretizations
\cite{Arnold.Falk.Winther.2006.anum,Arnold.Falk.Winther.2010.bams}. It is also desirable that they be local.
We refer to the companion article \cphs{} for a detailed motivation and a review of the existing constructions;
here we shall recall that smoothed projections are bounded but not local
\cite{schoberl_posteriori_2007,christiansen_smoothed_2007,Arnold.Falk.Winther.2010.bams,ern_mollification_2016}, and that local
$L^2$-bounded commuting projections have been obtained on simplicial meshes with local weight functions
\cite{arnold_local_2021,ern_local_2026}, the local $L^2$ stability being fully established in \cite{ern_local_2026}.
For 2D multipatch spaces, made of mapped tensor-product spline patches as in multipatch isogeometric methods
\cite{buffa_isogeometric_2011,Buffa_Doelz_Kurz_Schoeps_Vazquez_Wolf_2019}, commuting projections can be built on each
patch one direction at a time \cite{buffa_isogeometric_2011}, but this only gives broken projections, which do not map
into the conforming spaces. Local $L^2$-bounded commuting projections onto the conforming spaces have been constructed in
\cite{cps_bounded_2025} in the form of patchwise projections plus local corrections at the patch interfaces, built with path
antiderivatives; this approach allows for non-matching interfaces with nested resolutions, but it requires every interior vertex to be shared by
exactly four patches and also imposes nestedness conditions around vertices which excludes for instance chessboard refinement patterns. 
In \cphs{} this valence condition is removed for matching interfaces, by defining the interface corrections through weight functions.

In this article we present a simpler construction, together with a generalization.
Specifically, we look for projections of the form
\begin{equation*}
	\Pi^\ell u = \sum_{i\in\cN^\ell}\sprod{\tilde\Lambda^{\ell,\cc}_i}{u}\,\Lambda^{\ell,\cc}_i,
\end{equation*}
where $\{\Lambda^{\ell,\cc}_i\}_{i\in\cN^\ell}$ is a basis of the conforming space $V^\ell_\cc$ and the $\tilde\Lambda^{\ell,\cc}_i$ are dual
functions. These operators are projections that commute with the differentials as soon as the dual functions are biorthogonal to
the basis functions, conforming in the domain of the adjoint differential, and span spaces which form a dual sequence; 
moreover they are local and $L^2$-stable if the dual functions are local and suitably bounded.
Constructing stable projections using biorthogonal functions is common practice (see for instance \cite{cohen_biorthogonal_1992}). In the design of commuting projections, adjoint sequences of weight functions have been used in the works of Falk and Winther \cite{falk_local_2014,falk_double_2015}, and in the form of biorthogonal bases in \cite{arnold_local_2021,ern_local_2026}. In these terms, the problem is then to construct local and bounded dual functions with the above properties.

Our strategy for this construction, described in Section~\ref{sec:strategy} for an abstract Hilbert complex, uses working spaces
$V^\ell_\pw\supset V^\ell_\cc$ in general non-conforming, whose dual spaces are easy to describe and form a dual sequence; in the
multipatch case these are the broken patchwise spaces, and their dual spaces consist of patchwise dual functions.
Our strategy then starts from initial duals $A^\ell_i$, combinations of working dual functions which are biorthogonal to the conforming basis but do not form a dual sequence. The defect is measured by jump derivatives $J^{\ell-1}_i$, and we correct the initial duals with
Poincar\'e operators $\sfH^{\ell-1}$ acting on these jumps:
\begin{equation*}
	\tilde\Lambda^{\ell,\cc}_i = A^\ell_i - \sfH^{\ell-1}J^{\ell-1}_i.	
\end{equation*}
Our main abstract result (Theorem~\ref{thm:strategy}) 
is that these dual functions, which are conforming and biorthogonal to the conforming basis by construction, form a dual sequence as soon as the Poincar\'e operators satisfy a chain homotopy identity with respect to the adjoint differentials, namely
\begin{equation*}
	d^* \sfH^{\ell-1}+\sfH^{\ell-2} d^* = I
\end{equation*}
on the jumps. Moreover, they are local and bounded as soon as the initial duals and the Poincar\'e operators are.
Discrete homotopy identities, for the primal complex, are also the key tool in the recent construction of polar spline
complexes of \cite{remmerswaal_high-order_2026}, where the commuting $1$-form projection is defined through the homotopy identity.
Interestingly, the construction of \cite{ern_local_2026} proceeds in the reverse order: their weight functions are first designed to form a dual sequence, and they are then corrected to satisfy biorthogonality relations.

We then apply this strategy to 2D multipatch spaces. In Section~\ref{sec:matching} we consider matching interfaces, with any valence
$K(\bfv)\ge3$ at the interior vertices: the Poincar\'e operators are built with interface fields: edge and vertex dipoles, which are local potentials of the jumps, and vertex monopoles; and
Theorem~\ref{thm:matching} gives local, commuting and locally $L^2$-stable projections.
In Section~\ref{sec:nonmatching} we extend the construction to non-matching interfaces, assuming only that across every interior edge
the univariate space of one patch is contained in that of the other, with comparable resolutions: the Poincar\'e operators now
involve defect potentials, and no condition is imposed at the vertices, so that the valence is arbitrary and chessboard
refinement patterns are allowed: this is the statement of Theorem~\ref{thm:nonmatching}.
In both cases the stability constants only depend on constants $\kappa$ which bound the patch mappings, the local quasi-uniformity
of the patch sizes and grids, the valence and, for non-matching interfaces, the resolution ratios across the edges; in particular
they are uniform in the patch sizes and resolutions.
Explicit formulas for the dual functions can also be computed. They are not needed for our results and are not given here,
but they make the projections computable, which is of interest e.g.\ to couple particles and fields in particle-in-cell
schemes \cite{CPKS_variational}.

Our strategy is not restricted to 2D multipatch spaces. Its application to 3D spaces is ongoing work,
and it also applies to the simplicial FEEC spaces, where preliminary studies indicate that it yields an alternative construction of local weight functions with the same properties of those of \cite{ern_local_2026}. 


{\small\renewcommand{\arraystretch}{1.2}
\begin{longtable}{lp{0.58\textwidth}l}
	\caption{Main notations used in the article.}\label{tab:notation}\\
	\toprule
	notation & meaning & see \\
	\midrule
	\endfirsthead
	\toprule
	notation & meaning & see \\
	\midrule
	\endhead
	\bottomrule
	\endfoot
	\multicolumn{3}{l}{\emph{Abstract setting}} \\
	$W^\ell$, $d^\ell$, $d^*_\ell$ & Hilbert spaces of the complex, differentials and their adjoints (the dual complex) & Section~\ref{sec:setting} \\
	$V^\ell$, $\tV^\ell$ & domains $\dom(d^\ell)$, $\dom(d^*_\ell)$ of the primal and dual differentials & Section~\ref{sec:setting} \\
	$u$, $v$ & generic primal, resp.\ dual, fields & \eqref{eq:adjoint} \\
	$V^\ell_\cc$, $\Lambda^{\ell,\cc}_i$, $i\in\cN^\ell$ & conforming spaces and their bases & Section~\ref{sec:setting} \\
	$\sfD^\ell$ & matrices of $d$ in the conforming bases ($\sfG = \sfD^1$, $\sfC = \sfD^2$ in 2D) & \eqref{eq:primal_coeffs} \\
	$\tilde\Lambda^{\ell,\cc}_i$, $\tV^\ell_\cc$ & dual functions and dual spaces & \eqref{eq:dual_spaces_h} \\
	$\Pi^\ell$ & the commuting projections & \eqref{eq:direct_form} \\
	$h$, $N(S)$, $\varrho$ & local mesh size, bounded neighbourhood of $S$, normalization exponent of the conforming bases & \eqref{eq:primal_scaling} \\
	\midrule
	\multicolumn{3}{l}{\emph{Strategy}} \\
	$V^\ell_\pw$, $\Lambda^\ell_\alpha$, $\alpha\in\cN^\ell_\pw$ & working spaces and their bases & Assumption~\ref{ass:patch_duals} \\
	$\tV^\ell_\pw$, $\sfT^\ell$ & dual working spaces and duality operator & Assumption~\ref{ass:patch_duals} \\
	$c^\ell_{i\alpha}$ & coefficients of $\Lambda^{\ell,\cc}_i$ in the working basis; the $\alpha$ with $c^\ell_{i\alpha}\ne0$ are its pieces & \eqref{eq:c_coeffs} \\
	$A^\ell_i$, $\tcA^\ell$ & initial duals and their span & \eqref{eq:A_def}, \eqref{eq:conf_proj} \\
	$P^\ell$, $\tilde P^\ell$ & conforming and dual projections defined by the initial duals & \eqref{eq:conf_proj} \\
	$\tcJ^\ell$ & jump spaces $\tV^\ell_\pw\cap(V^\ell_\cc)^\perp$ & \eqref{eq:jump_spaces} \\
	$J^{\ell-1}_i$, $\sfJ^{\ell-1}$ & jump derivatives of the initial duals, jump derivative operator & \eqref{eq:J_def}, \eqref{eq:jump_op} \\
	$\tcO^\ell$ & dual conforming fields orthogonal to $V^\ell_\cc$ & \eqref{eq:O_spaces} \\
	$\sfH^{\ell-1}$ & Poincar\'e operators $\tcJ^{\ell-1}\to\tcO^\ell$ & Assumption~\ref{ass:homotopy} \\
	$\tilde\Pi^\ell$ & corrected dual projection & \eqref{eq:corr_proj} \\
	\midrule
	\multicolumn{3}{l}{\emph{Multipatch domains, matching interfaces}} \\
	$\Omega_k$, $k\in\cK$ & patches & Appendix~\ref{sec:app_multipatch} \\
	$\cE$, $\cV$ & edges, vertices & Appendix~\ref{sec:app_multipatch} \\
	$\cE_{\rm int}$ & interior edges & Lemma~\ref{lem:jumps} \\
	$\cK(e)$, $k_\pm(e)$ & patches adjacent to an edge $e$ & Appendix~\ref{sec:app_multipatch} \\
	$K(\bfv)$, $k_r$, $e_r$ & valence of a vertex $\bfv$, patches and edges around it ($r\in\ZZ_K$); the cut $e_0 = e_K$ & Section~\ref{sec:frames} \\
	$\VV^0$, $\VV^1$, $\lambda^0_i$, $\lambda^1_j$, $n$ & univariate spaces, their bases, $n = \dim\VV^1$ & Appendix~\ref{sec:app_univariate} \\
	$\theta_m$, $\Delta\bar\theta_m$, $\bar\theta_0$ & level-$0$, level-$1$ and antiderivative factors (univariate duals) & Section~\ref{sec:frames} \\
	$\Lambda^{\ell,k}_\bi$, $V^\ell_k$ & broken basis functions and patch spaces & \eqref{eq:broken_basis} \\
	$\cF^\ell_k$, $\tcF^\ell_k$ & pushforwards of primal, resp.\ dual, fields on $\Omega_k$ & Appendix~\ref{sec:app_logical} \\
	$\sfT^\ell_k\Lambda^{\ell,k}_\bi$ & patch duals & \eqref{eq:patch_duals} \\
	$\omega^e_k$, $\omega^\bfv_r$ & averaging weights of the initial duals & Section~\ref{sec:conf_bases} \\
	$[\,\cdot\,]_e$ & edge, corner and tangential jumps across $e$ & \eqref{eq:jumps_def}, \eqref{eq:corner_jump} \\
	$\sfH_e$, $\sfH_{e,k}$ & local Poincar\'e operator across $e$, and its one-sided version & \eqref{eq:H_edge} \\
	$\bm\Upsilon^{1,e}_m$, $\Upsilon^{2,e}_m$ & vector and scalar edge dipoles & Definition~\ref{def:dipoles} \\
	$\bm\Upsilon^{1,\bfv}_{r+1,0}$, $M^{2,\bfv}$ & vertex dipoles and vertex monopole & Definition~\ref{def:dipoles} \\
	$\tcU^\ell$ & interface spaces & \eqref{eq:U_spaces} \\
	$v^0_{e,m}$, $v^0_{\bfv,r}$, $v^1_{e,m}$, $\mu_\bfv$ & coefficients of the jump expansions, cut coefficient & Lemma~\ref{lem:jumps}, \eqref{eq:H1_def} \\
	\midrule
	\multicolumn{3}{l}{\emph{Non-matching interfaces}} \\
	$q^{0,e}_{mj}$, $q^{1,e}_{mj}$ & refinement coefficients (coarse functions in the fine basis) & \eqref{eq:nm_q}, \eqref{eq:nm_q1} \\
	$\tilde q^{0,e}_{mj}$, $\tilde q^{1,e}_{mj}$ & dual coefficients (coarse duals tested against the fine basis) & \eqref{eq:nm_b} \\
	$\zeta^e_j$, $\bar\zeta^e_j$ & univariate defects and their antiderivatives & \eqref{eq:nm_zeta} \\
	$\psi^e_j$ & defect potentials & Definition~\ref{def:nm_fields} \\
	$\bm\Upsilon^{1,e}_j$, $\Upsilon^{2,e}_j$, $M^{2,\bfv}$ & edge dipoles and vertex monopole, non-matching case & \eqref{eq:nm_dipoles}, \eqref{eq:nm_monopole} \\
\end{longtable}
}


\section{The setting: commuting projections with a duality structure}
\label{sec:setting}

\paragraph{The complex.}

Let $W^\ell$, $\ell = 0,\dots,L$, be real Hilbert spaces with inner product $\sprod{\cdot}{\cdot}$. We are given closed, densely
defined operators
\begin{equation*}
	d^\ell : V^\ell\subset W^\ell\to W^{\ell+1}, \qquad \ell = 0,\dots,L-1,
	\qquad\text{with}\qquad d^{\ell+1}d^\ell = 0,
\end{equation*}
where $V^\ell$ is the domain of $d^\ell$; these operators form the \emph{primal complex}. We write
$d^*_\ell \coloneqq (d^{\ell-1})^* : \tV^\ell\subset W^\ell\to W^{\ell-1}$, $\ell = 1,\dots,L$, for their Hilbert adjoints, where $\tV^\ell$ is the
domain of $d^*_\ell$; these form the \emph{dual complex}, $d^*_\ell d^*_{\ell+1} = 0$, running in the opposite
direction. We also set $d^L\coloneqq0$ on $V^L\coloneqq W^L$ and $d^*_0\coloneqq0$ on $\tV^0\coloneqq W^0$.
The levels are dropped when they are clear, so that
\begin{equation}\label{eq:adjoint}
	\sprod{d^*v}{u} = \sprod{v}{du}
	\qquad\text{for } v\in\tV^\ell,\ u\in V^{\ell-1}.
\end{equation}
Our main case of interest here is the de Rham complex on a bounded domain $\Omega$ with Lipschitz boundary, where $W^\ell$ are spaces of real-valued scalar or vector $L^2$ fields on $\Omega$ with the $L^2$ inner product: in two dimensions $L = 2$, $(d^0, d^1) = (\nabla,\curl)$ on $(H^1(\Omega), H(\curl;\Omega))$, with adjoints $(d^*_1, d^*_2) = (-\Div, \bcurl)$ on $(H_0(\Div;\Omega), H^1_0(\Omega))$; in three dimensions $L = 3$, $(\nabla,\curl,\Div)$ on $(H^1, H(\curl), H(\Div))$, with adjoints $(-\Div,\curl,-\nabla)$ on $(H_0(\Div), H_0(\curl), H^1_0)$, see for instance \cite{Girault.Raviart.1986.sv,Hiptmair.2002.anum,Arnold.Falk.Winther.2006.anum,Arnold.Falk.Winther.2010.bams}.

\paragraph{The discrete subcomplex.}
Let $V^\ell_\cc\subset V^\ell$ be finite-dimensional \emph{conforming spaces} forming a subcomplex,
$dV^{\ell-1}_\cc\subset V^\ell_\cc$, with bases $\{\Lambda^{\ell,\cc}_i : i\in\cN^\ell\}$, the \emph{conforming basis functions}. We write the
discrete derivatives in these bases as
\begin{equation}\label{eq:primal_coeffs}
	d\Lambda^{\ell-1,\cc}_j = \sum_{i\in\cN^\ell}\sfD^\ell_{ij}\,\Lambda^{\ell,\cc}_i, \qquad \ell = 1,\dots,L,
\end{equation}
so that $\sfD^{\ell+1}\sfD^\ell = 0$. For our locality statements we will use more structure: for these, $W^\ell$ are spaces of
real-valued scalar or vector $L^2$ fields on a bounded domain $\Omega$, with the $L^2$ inner product $\sprod{\cdot}{\cdot}$, the norm
$\norm{\cdot}_{L^2}$ and its restrictions $\norm{\cdot}_{L^2(D)}$ to subsets $D\subset\Omega$. Moreover $\overline\Omega$ is the union of a finite set
$\cT$ of closed \emph{cells} with pairwise disjoint interiors and diameters $h_T\coloneqq\diam T$, which are locally quasi-uniform and have
bounded valence:
\begin{equation}\label{eq:cells}
	h_T\le Ch_{T'}\quad\text{for } T,T'\in\cT \text{ with } T\cap T'\neq\emptyset,
	\qquad
	\#\{T'\in\cT : T'\cap T\neq\emptyset\}\le C\quad\text{for } T\in\cT;
\end{equation}
the \emph{local mesh size} is $h\coloneqq h_T$ on $T$. In the multipatch setting of Sections~\ref{sec:matching}
and~\ref{sec:nonmatching}, the cells are the images of the cells of the logical meshes under the patch mappings, see
Appendices~\ref{sec:app_univariate} and~\ref{sec:app_patch_duals}. For a set $D\subset\Omega$ we write
$N_1(D)\coloneqq\bigcup\{T\in\cT : T\cap\overline D\neq\emptyset\}$ for the first layer of cells around $D$, and $N(D)$ for a
\emph{bounded neighbourhood} of $D$: a set contained in the first $m$ layers $N_1^m(D)$ ($m$-fold composition), with $m$ uniformly
bounded; the bound on $m$ may differ between occurrences. 
The differentials are local, $\supp du\subset\supp u$ for $u\in V^\ell$,
and so are the conforming bases: the support of
$\Lambda^{\ell,\cc}_i$ is a connected union of a uniformly bounded number of cells, every cell meets the supports of a uniformly bounded number of basis
functions, and
\begin{equation}\label{eq:primal_scaling}
	\norm{\Lambda^{\ell,\cc}_i}_{L^2}\le Ch^{\varrho-\ell},
\end{equation}
for a fixed exponent $\varrho$ ($\varrho = 1$ for the de Rham complex in two dimensions, $\varrho = 3/2$ in three), where $h$ is the mesh
size near $\supp\Lambda^{\ell,\cc}_i$; by the local quasi-uniformity it may be evaluated anywhere in a bounded neighbourhood of this support.
The exponent $\varrho$ only reflects a normalization of the bases: multiplying every $\Lambda^{\ell,\cc}_i$ by $h^s$, with $s$ independent of $\ell$,
shifts $\varrho$ by $s$, and leaves the projections \eqref{eq:direct_form} below and the bounds (iv) of Theorem~\ref{thm:abstract_direct} unchanged,
as the dual functions are then divided by $h^s$. What matters is the factor $h^{-1}$ between consecutive levels, 
which will be matched by Assumption~\ref{ass:locality} on the derivative coefficients.
Here and below, all constants $C$ depend only on the constants of these locality assumptions and of the assumptions of Section~\ref{sec:strategy}.

\paragraph{Dual functions.}
We look for projections of the form
\begin{equation}\label{eq:direct_form}
	\Pi^\ell u = \sum_{i \in \cN^\ell} \sprod{\tilde\Lambda^{\ell,\cc}_i}{u} \, \Lambda^{\ell,\cc}_{i},
	\qquad \ell = 0, \dots, L,
\end{equation}
with local \emph{dual functions} $\tilde\Lambda^{\ell,\cc}_i\in W^\ell$. The dual functions span the \emph{dual spaces}
\begin{equation}\label{eq:dual_spaces_h}
	\tV^\ell_\cc \coloneqq \Span\{\tilde\Lambda^{\ell,\cc}_i\}_{i\in\cN^\ell},
	\qquad \ell = 0,\dots,L,
\end{equation}
and the construction will make them a \emph{dual sequence},
\begin{equation}\label{eq:dual_sequence_h}
  \begin{tikzcd}[column sep=3.2em]
    V^0_\cc \arrow{r}{d}
    & V^1_\cc \arrow{r}{d}
    & \cdots \arrow{r}{d}
    & V^L_\cc
    \\
    \tV^0_\cc
    & \arrow[swap]{l}{d^*} \tV^1_\cc
    & \arrow[swap]{l}{d^*} \cdots
    & \arrow[swap]{l}{d^*} \tV^L_\cc
  \end{tikzcd}
  \qquad
  \tV^\ell_\cc\subset\tV^\ell,
\end{equation}
in duality with the primal one. With such a structure, the commuting
property of the projections reduces to an integration by parts, and the local stability to bounds on the local dual functions. 

Weight functions satisfying adjoint relations that mirror the incidence structure of the degrees of freedom
were introduced by Falk and Winther \cite{falk_local_2014,falk_double_2015}; the operators they define commute
with the differentials but are not projections, and correction steps based on local projections are needed.
Arnold and Guzm\'an \cite{arnold_local_2021} later constructed weights that are also biorthogonal to the Whitney
forms, so that the lowest-order projection is directly of the form \eqref{eq:direct_form} and commutes by an
integration by parts; its local $L^2$ bounds rely on an assumption on regular potentials on extended stars,
which is removed in \cite{ern_local_2026} by using discrete weights on Alfeld splits. In both works the
higher-order projections are obtained by a further correction.
An algebraic version, for node functionals and bases adapted to the exterior derivative, is also used in
\cite{bonizzoni_h1-conforming_2021}.

In the following theorem 
we gather the conditions on the dual functions that guarantee the desired properties for projections of the form \eqref{eq:direct_form}, for arbitrary bases of a conforming Hilbert subcomplex.

\begin{theorem}\label{thm:abstract_direct}
	For $\ell = 0,\dots,L$ let $\{\Lambda^{\ell,\cc}_{i}\}_{i\in\cN^\ell}$ be a basis of $V^\ell_\cc$ and
	$\{\tilde\Lambda^{\ell,\cc}_i\}_{i\in\cN^\ell} \subset W^\ell$ be such that
	\begin{enumerate}[(i)]
		\item (biorthogonality) $\sprod{\tilde\Lambda^{\ell,\cc}_i}{\Lambda^{\ell,\cc}_{j}} = \delta_{ij}$ for all $i,j\in \cN^\ell$;
		\item (conformity) $\tilde\Lambda^{\ell,\cc}_i \in \tV^\ell$ for all $i$;
		\item (dual sequence) the dual spaces \eqref{eq:dual_spaces_h} form a sequence, i.e., $d^*\tV^\ell_\cc\subset\tV^{\ell-1}_\cc$ for $\ell = 1,\dots,L$.
	\end{enumerate}
	Then the operators $\Pi^\ell$ defined by \eqref{eq:direct_form} are projections $W^\ell \to V^\ell_\cc$ which commute with the differentials:
	\begin{equation}
		\Pi^\ell d\,u = d\,\Pi^{\ell-1}u 
		\qquad \text{ for } \quad u\in V^{\ell-1}, \quad \ell = 1,\dots,L.	
	\end{equation}	
	If moreover the spaces $W^\ell$ are $L^2(\Omega)$ spaces with the locality structure described above, and
	\begin{enumerate}[(i)]
		\setcounter{enumi}{3}
		\item (locality and bounds) $\supp \tilde\Lambda^{\ell,\cc}_i\subset N(\supp\Lambda^{\ell,\cc}_i)$ and
		$\norm{\tilde\Lambda^{\ell,\cc}_i}_{L^2}\norm{\Lambda^{\ell,\cc}_i}_{L^2}\le C$ for all $i$,
	\end{enumerate}
	then the projections are locally $L^2$ stable: for every cell $T$,
	\begin{equation}\label{eq:local_stability}
		\norm{\Pi^\ell u}_{L^2(T)} \le C \norm{u}_{L^2(\tilde N(T))},
		\qquad
		\tilde N(T) \coloneqq \bigcup\big\{\supp \tilde\Lambda^{\ell,\cc}_j : \supp \Lambda^{\ell,\cc}_{j}\cap T \neq\emptyset\big\}.
	\end{equation}
	In particular, $\tilde N(T)\subset N(T)$, a bounded neighbourhood of $T$.
\end{theorem}
\begin{proof}
	The range of $\Pi^\ell$ is $V^\ell_\cc$ by construction, and (i) gives $\Pi^\ell \Lambda^{\ell,\cc}_{j} = \Lambda^{\ell,\cc}_{j}$ so the projection property is clear.
	Let $u\in V^{\ell-1}$. Using (i) again we see that $\sprod{\tilde\Lambda^{\ell-1,\cc}_i}{u - \Pi^{\ell-1}u} = 0$ for all $i$, hence 
	\begin{equation} \label{eq:P_biortho}
		\sprod{v}{u - \Pi^{\ell-1}u} = 0, \qquad  v \in \tV^{\ell-1}_\cc.
	\end{equation}
	Moreover we have $d\,\Pi^{\ell-1}u\in V^\ell_\cc$, and (i) gives its coefficients: we compute then
	\begin{equation*}
		\sprod{\tilde\Lambda^{\ell,\cc}_i}{d\,\Pi^{\ell-1}u}
		= \sprod{d^*\tilde\Lambda^{\ell,\cc}_i}{\Pi^{\ell-1}u}
		= \sprod{d^*\tilde\Lambda^{\ell,\cc}_i}{u}
		= \sprod{\tilde\Lambda^{\ell,\cc}_i}{du}
		= \sprod{\tilde\Lambda^{\ell,\cc}_i}{\Pi^\ell du}
	\end{equation*}
	where the first and third equalities use \eqref{eq:adjoint} with (ii), the second one uses \eqref{eq:P_biortho} with (iii), and the last one is \eqref{eq:P_biortho} again.
	It follows that $\Pi^\ell du = d\,\Pi^{\ell-1}u$ indeed.

	For \eqref{eq:local_stability}, the sum \eqref{eq:direct_form} restricted to $T$ only involves the
	$j$ with $\supp\Lambda^{\ell,\cc}_j\cap T\ne\emptyset$, which are uniformly bounded in number, and for these
	\begin{equation*}
		\big|\sprod{\tilde\Lambda^{\ell,\cc}_j}{u}\big|\,\norm{\Lambda^{\ell,\cc}_j}_{L^2(T)}
		\le \norm{\tilde\Lambda^{\ell,\cc}_j}_{L^2}\norm{\Lambda^{\ell,\cc}_j}_{L^2}\,\norm{u}_{L^2(\supp \tilde\Lambda^{\ell,\cc}_j)}
		\le C\norm{u}_{L^2(\tilde N(T))}
	\end{equation*}
	by (iv). The inclusion $\tilde N(T)\subset N(T)$, namely the bounded nature of $\tilde N(T)$, follows from the fact that $\supp\Lambda^{\ell,\cc}_j$ meets $T$ and $\supp \tilde\Lambda^{\ell,\cc}_j\subset N(\supp\Lambda^{\ell,\cc}_j)$,
	.
\end{proof}

\begin{remark}[dual sequence identities]\label{rem:dual_chain}
	Under (i)--(iii) the coefficients of the dual derivatives are determined by \eqref{eq:adjoint}: with the primal coefficients \eqref{eq:primal_coeffs}, we have
	\begin{equation}\label{eq:chain_transposed}
		d^*\tilde\Lambda^{\ell,\cc}_i = \sum_{j\in\cN^{\ell-1}} \sfD^\ell_{ij}\, \tilde\Lambda^{\ell-1,\cc}_j,
		\qquad \ell = 1,\dots,L,
	\end{equation}
	since $\sprod{d^*\tilde\Lambda^{\ell,\cc}_i}{\Lambda^{\ell-1,\cc}_j} = \sprod{\tilde\Lambda^{\ell,\cc}_i}{d\Lambda^{\ell-1,\cc}_j} = \sfD^\ell_{ij}$ by (i).
\end{remark}

The difficulty is that such local dual sequences are not directly available for conforming spaces,
whereas they often are for \emph{non-conforming} ones: on the broken spaces of a multipatch discretization for instance, local biorthogonal duals are
easy to build patch by patch, and they inherit a dual sequence from the patch duals. The construction of Section~\ref{sec:strategy}
transfers this duality structure from a non-conforming space to its conforming subspace. 



\section{A dual correction strategy}
\label{sec:strategy}


The conforming spaces $V^\ell_\cc$ are typically subspaces of larger, non-conforming spaces $V^\ell_\pw$, in general not contained in $V^\ell$ for $\ell<L$.
In Section~\ref{sec:matching} and \ref{sec:nonmatching} 
these spaces will be broken spaces of a multipatch discretization, 
defined \emph{patchwise}: hence the subscript $\pw$.
In the general setting we shall call them (practical) \emph{working spaces}.

The working spaces carry no primal differential, but they admit biorthogonal dual spaces $\tilde V^\ell_\pw$
which do form a dual sequence. Our strategy transfers this duality structure to the conforming subspaces.
The mechanism is the following:
\begin{itemize}
	\item we start from \emph{initial dual fields} $A^\ell_i \in \tilde V^\ell_\pw$ which are in duality with the conforming basis functions, but fail to form a sequence;
	\item we call \emph{jump derivative} the part of $d^*A^\ell_i$ which cannot be expressed in terms of the $A^{\ell-1}_j$ and is orthogonal to the conforming fields $V^{\ell-1}_\cc$;
	\item we then correct the initial duals by applying a \emph{Poincar\'e operator} to the jump derivatives.
\end{itemize}
The outcome is Theorem~\ref{thm:strategy}: whenever the building blocks have the listed properties, the dual functions satisfy (i)--(iv) of Theorem~\ref{thm:abstract_direct}. 

In the multipatch case the working dual spaces are built patch by patch
and the initial duals are combinations of working dual fields:
the jumps and their corrections are then localized at the patch interfaces.

\subsection{Working spaces and their duals}
\label{sec:patch_dual_spaces}

The main properties of the working spaces are the following.

\begin{assumption}[primal and dual working spaces]\label{ass:patch_duals}
	For $\ell = 0,\dots,L$ we are given a finite-dimensional \emph{working space} $V^\ell_\pw\subset W^\ell$ containing $V^\ell_\cc$,
	with a basis $\{\Lambda^\ell_\alpha\}_{\alpha\in\cN^\ell_\pw}$, a finite-dimensional \emph{dual working space} $\tV^\ell_\pw\subset W^\ell$,
	and a linear \emph{duality operator} 
	\begin{equation*}
	\sfT^\ell : V^\ell_\pw\to\tV^\ell_\pw,
	\end{equation*}
	such that
	\begin{enumerate}[(a)]
		\item (exact duality) $\sfT^\ell$ is onto, and $\sprod{\sfT^\ell\Lambda^\ell_\alpha}{\Lambda^\ell_\beta} = \delta_{\alpha\beta}$ for all $\alpha,\beta\in\cN^\ell_\pw$;
		\item (conformity) $\tV^\ell_\pw\subset\tV^\ell$;
		\item (dual sequence) $d^*\tV^\ell_\pw\subset\tV^{\ell-1}_\pw$ for $\ell = 1,\dots,L$.
	\end{enumerate}
\end{assumption}

We call $\sfT^\ell\Lambda^\ell_\alpha$ the \emph{dual} of the working basis function $\Lambda^\ell_\alpha$. By (a), the family
$\{\sfT^\ell\Lambda^\ell_\alpha\}$ is biorthogonal to the working basis and spans $\tV^\ell_\pw$: writing $v\in\tV^\ell_\pw$ as
$v = \sum_\alpha x_\alpha\sfT^\ell\Lambda^\ell_\alpha$ and pairing with $\Lambda^\ell_\beta$ gives $x_\beta = \sprod{v}{\Lambda^\ell_\beta}$, i.e.\
\begin{equation}\label{eq:exact_duality}
	v = \sum_{\alpha\in\cN^\ell_\pw}\sprod{v}{\Lambda^\ell_\alpha}\,\sfT^\ell\Lambda^\ell_\alpha
	\qquad\text{for } v\in\tV^\ell_\pw .
\end{equation}
Hence the duals form a basis of $\tV^\ell_\pw$, $\sfT^\ell$ is an isomorphism, and a field of $\tV^\ell_\pw$ orthogonal to $V^\ell_\pw$ vanishes.
Note that by conformity (b), the adjoint relation \eqref{eq:adjoint} applies to any pair of a dual working field and a conforming function:
\begin{equation}\label{eq:adjoint_working}
	\sprod{d^*v}{u} = \sprod{v}{du} \qquad \text{ for } v\in\tV^\ell_\pw,\ u\in V^{\ell-1}_\cc.
\end{equation}

\begin{remark}[multipatch case]\label{rem:mp_working}
	In Section~\ref{sec:matching} and \ref{sec:nonmatching}, the working spaces are the broken (patchwise) spaces $V^\ell_\pw = \bigoplus_kV^\ell_k$, the working bases are the
	union (sum) of the patch bases, $\alpha = (k,\bj)$, and $\tV^\ell_\pw$ are the sum of the patch dual spaces also extended by zero;
	Assumption~\ref{ass:patch_duals} is verified in Lemma~\ref{lem:patchwise_dual}.
\end{remark}

\begin{remark}[inexact duality]\label{rem:inexact_duality}
	The surjectivity of $\sfT^\ell$ in (a) can be dropped, keeping $\sfT^\ell V^\ell_\pw\subset\tV^\ell_\pw$ and the biorthogonality:
	the strategy remains valid, up to minor modifications. This would allow initial duals which are not combinations of the duals of the
	working basis (see Remark~\ref{rem:nm_shared} below).
\end{remark}

\subsection{Initial duals}
\label{sec:initial_duals}

\begin{assumption}[initial duals]\label{ass:initial_duals}
	For $\ell = 0,\dots,L$ and $i\in\cN^\ell$, we are given fields $A^\ell_i\in\tV^\ell_\pw$, the
	\emph{initial duals}, such that
	\begin{equation}\label{eq:A_biorth}
		\sprod{A^\ell_i}{\Lambda^{\ell,\cc}_j} = \delta_{ij}\qquad\text{for all } i,j\in\cN^\ell.
	\end{equation}
\end{assumption}

The letter $A$ refers to the multipatch case with matching interfaces, where the initial duals are weighted averages of the duals of the pieces of the conforming functions: see Remark~\ref{rem:weighted_averages} below.

\paragraph{Combinations of working duals.}
It is always possible to build initial duals that satisfy the biorthogonality relations \eqref{eq:A_biorth}, using duals of the working basis. Let
\begin{equation}\label{eq:c_coeffs}
	c^\ell_{i\alpha} \coloneqq \sprod{\sfT^\ell\Lambda^\ell_\alpha}{\Lambda^{\ell,\cc}_{i}}
	\qquad\text{so that}\qquad
	\Lambda^{\ell,\cc}_{i} = \sum_{\alpha\in\cN^\ell_\pw} c^\ell_{i\alpha}\,\Lambda^\ell_\alpha
\end{equation}
by the duality (a) and $V^\ell_\cc\subset V^\ell_\pw$; the $\alpha$ with $c^\ell_{i\alpha}\ne0$ are the \emph{pieces} of $\Lambda^{\ell,\cc}_{i}$.

\begin{lemma}[initial duals]\label{lem:initial_duals}
	Under Assumption~\ref{ass:patch_duals}, there exist coefficients $a^\ell_{i\alpha}$, $i\in\cN^\ell$, $\alpha\in\cN^\ell_\pw$, such that
	\begin{equation}\label{eq:a_biorth}
		\sum_{\alpha\in\cN^\ell_\pw}a^\ell_{i\alpha}\,c^\ell_{l\alpha} = \delta_{il}\qquad\text{for all } i,l\in\cN^\ell.
	\end{equation}
	Then the fields
	\begin{equation}\label{eq:A_def}
		A^\ell_i \coloneqq \sum_{\alpha\in\cN^\ell_\pw}a^\ell_{i\alpha}\,\sfT^\ell\Lambda^\ell_\alpha
	\end{equation}
	satisfy Assumption~\ref{ass:initial_duals}, and every family satisfying Assumption~\ref{ass:initial_duals} is of this form.
\end{lemma}
\begin{proof}
	First we observe that fields of the form \eqref{eq:A_def} lie in $\tV^\ell_\pw$, and by \eqref{eq:c_coeffs} they satisfy
	\begin{equation*}
		\sprod{A^\ell_i}{\Lambda^{\ell,\cc}_l} = \sum_\alpha a^\ell_{i\alpha}\sprod{\sfT^\ell\Lambda^\ell_\alpha}{\Lambda^{\ell,\cc}_l} = \sum_\alpha a^\ell_{i\alpha}c^\ell_{l\alpha},
	\end{equation*}
	so that \eqref{eq:A_biorth} is equivalent to \eqref{eq:a_biorth}.
	By \eqref{eq:exact_duality}, every field of $\tV^\ell_\pw$ is of the form \eqref{eq:A_def}.
	Finally, \eqref{eq:a_biorth} is solvable: the map $(x_\alpha)_{\alpha\in\cN^\ell_\pw}\mapsto\big(\sum_\alpha c^\ell_{l\alpha}x_\alpha\big)_{l\in\cN^\ell}$ is onto,
	since its transpose is injective: if $\sum_l y_lc^\ell_{l\alpha} = 0$ for all $\alpha$, then $\sum_l y_l\Lambda^{\ell,\cc}_l = 0$ by \eqref{eq:c_coeffs},
	hence $y = 0$ by the linear independence of the conforming basis functions.
\end{proof}

The initial duals define two projections on $W^\ell$, the
\emph{conforming projection} $P^\ell$ and the \emph{dual projection} $\tilde P^\ell$, obtained from each other by
reversing the roles of the initial duals and the conforming basis functions:
\begin{equation}\label{eq:conf_proj}
	P^\ell u \coloneqq \sum_{i\in\cN^\ell}\sprod{A^\ell_i}{u}\,\Lambda^{\ell,\cc}_i,
	\qquad
	\tilde P^\ell v \coloneqq \sum_{i\in\cN^\ell}\sprod{v}{\Lambda^{\ell,\cc}_i}\,A^\ell_i .
\end{equation}
By \eqref{eq:A_biorth}, $P^\ell$ is a projection onto $V^\ell_\cc$ and $\tilde P^\ell$ is a projection onto the span of the initial duals,
\begin{equation} \label{eq:A_span}
	\tcA^\ell\coloneqq\Span\{A^\ell_i\}_{i\in\cN^\ell},	
\end{equation}
and they are adjoint to each other:
\begin{equation}\label{eq:dual_proj}
	\sprod{\tilde P^\ell v}{u} = \sprod{v}{P^\ell u}
	\qquad\text{for all } u, v\in W^\ell.
\end{equation}
Restricted to the working space, $P^\ell : V^\ell_\pw\to V^\ell_\cc$ is a conforming projection in the sense of broken FEEC,
hence its name. Since the initial duals lie in $\tV^\ell_\pw$,
$\tilde P^\ell$ maps $\tV^\ell_\pw$ into itself. 
Conversely, any projection $Q : V^\ell_\pw\to V^\ell_\cc$ determines initial duals: writing $(Qu)_i$ for the coefficient of
$\Lambda^{\ell,\cc}_i$ in $Qu$, the fields $A^\ell_i \coloneqq \sum_\alpha(Q\Lambda^\ell_\alpha)_i\,\sfT^\ell\Lambda^\ell_\alpha$ are, by \eqref{eq:exact_duality}, the
unique fields of $\tV^\ell_\pw$ with $\sprod{A^\ell_i}{\Lambda^\ell_\alpha} = (Q\Lambda^\ell_\alpha)_i$. By \eqref{eq:c_coeffs} they satisfy
$\sprod{A^\ell_i}{\Lambda^{\ell,\cc}_l} = \sum_\alpha c^\ell_{l\alpha}(Q\Lambda^\ell_\alpha)_i = (Q\Lambda^{\ell,\cc}_l)_i = \delta_{il}$, and the restriction of \eqref{eq:conf_proj} to $V^\ell_\pw$ is $Q$.
Hence the initial duals are in one-to-one correspondence with the conforming projections $V^\ell_\pw\to V^\ell_\cc$.

\begin{remark}[weighted averages]\label{rem:weighted_averages}
	If distinct conforming basis functions have disjoint sets of pieces, as 
	in the multipatch case with matching patch interfaces,
	one may consider \emph{weights} $\omega^\ell_{i\alpha}$ on the
	pieces of $\Lambda^{\ell,\cc}_i$, satisfying
	\begin{equation}\label{eq:weights}
		\omega^\ell_{i\alpha}\ge0,
		\qquad
		\sum_{\alpha:\,c^\ell_{i\alpha}\ne0}\omega^\ell_{i\alpha} = 1 .
	\end{equation}
	Setting then $a^\ell_{i\alpha}\coloneqq\omega^\ell_{i\alpha}/c^\ell_{i\alpha}$ on the pieces of $\Lambda^{\ell,\cc}_i$, and $0$ elsewhere, yields 
	\eqref{eq:a_biorth}:
	for $l\ne i$ the coefficients $c^\ell_{l\alpha}$ vanish on the pieces of $\Lambda^{\ell,\cc}_i$, and for $l = i$ the sum is that of the weights.
	By Lemma~\ref{lem:initial_duals} the initial duals
	\begin{equation}\label{eq:A_weighted}
		A^\ell_i = \sum_{\alpha:\,c^\ell_{i\alpha}\ne0}\omega^\ell_{i\alpha}\,\big(c^\ell_{i\alpha}\big)^{-1}\,\sfT^\ell\Lambda^\ell_\alpha
	\end{equation}
	satisfy Assumption~\ref{ass:initial_duals}. They are weighted averages of the fields $(c^\ell_{i\alpha})^{-1}\sfT^\ell\Lambda^\ell_\alpha$, the duals of the
	components $c^\ell_{i\alpha}\Lambda^\ell_\alpha$ of $\Lambda^{\ell,\cc}_i$ on its pieces, and on $V^\ell_\pw$ the conforming projection \eqref{eq:conf_proj}
	averages accordingly: for $u = \sum_\alpha u_\alpha\Lambda^\ell_\alpha$, the coefficient of $\Lambda^{\ell,\cc}_i$ in $P^\ell u$ is
	$\sum_\alpha\omega^\ell_{i\alpha}u_\alpha/c^\ell_{i\alpha}$. 	
\end{remark}


\subsection{Dual jump spaces}
\label{sec:jump_spaces}

The initial duals $A^\ell_i$ are good candidates for the dual functions, 
as they satisfy conditions (i) and (ii) of Theorem~\ref{thm:abstract_direct}
by \eqref{eq:A_biorth} and Assumption~\ref{ass:patch_duals}(b).
However, they do not satisfy (iii) in general: $d^*A^\ell_i$ lies in $\tV^{\ell-1}_\pw$ by Assumption~\ref{ass:patch_duals}(c), but not
necessarily in $\tcA^{\ell-1}$, the space spanned by the initial duals $A^{\ell-1}_j$. In terms of the dual projections 
$\tilde P^\ell$ onto the spaces $\tcA^\ell$, one can verify that the diagram
\begin{equation}\label{eq:noncomm_squares}
	\begin{tikzcd}[column sep=3.5em, row sep=2.8em]
		\tV^{\ell-1}_\pw \arrow{d}[swap]{\tilde P^{\ell-1}} & \tV^\ell_\pw \arrow[swap]{l}{d^*} \arrow{d}{\tilde P^\ell}
		\\
		\tV^{\ell-1}_\pw & \tV^\ell_\pw \arrow{l}{d^*}
	\end{tikzcd}
\end{equation}
commutes exactly when the initial duals satisfy (iii), but in general we have $\tilde P^{\ell-1}d^*\neq d^*\tilde P^\ell$ on $\tV^\ell_\pw$. 

Thus, the objects that the construction must correct are the differences 
between the derivatives $d^*A^\ell_i$ and their projections.
We call these differences \emph{jump derivatives} and we denote them
\begin{equation}\label{eq:J_def}
	J^{\ell-1}_i \coloneqq \big(I - \tilde P^{\ell-1}\big)d^*A^\ell_i,
	\qquad \text{ for } \quad 
	\ell = 1,\dots,L, 
	\quad i\in\cN^\ell.
\end{equation}
Since $\sprod{d^*A^\ell_i}{\Lambda^{\ell-1,\cc}_j} = \sprod{A^\ell_i}{d\Lambda^{\ell-1,\cc}_j} = \sfD^\ell_{ij}$ by \eqref{eq:adjoint_working},
\eqref{eq:primal_coeffs} and \eqref{eq:A_biorth}, these fields read explicitly
\begin{equation}\label{eq:J_explicit}
	J^{\ell-1}_i = d^*A^\ell_i - \sum_{j\in\cN^{\ell-1}}\sfD^\ell_{ij}\,A^{\ell-1}_j ,
	\qquad \ell = 1,\dots,L,\ i\in\cN^\ell.
\end{equation}

Jump derivatives belong to the \emph{jump spaces}
\begin{equation}\label{eq:jump_spaces}
	\tcJ^\ell \coloneqq (I-\tilde P^\ell) \tV^\ell_\pw 
	= \{v\in \tV^\ell_\pw : \sprod{v}{u} = 0 \ \ \forall u\in V^\ell_\cc\},
	\qquad \ell = 0, \dots, L,
\end{equation}
which are the dual fields that the discrete (primal) conforming spaces do not see.
Note that these fields are dual conforming in the sense that they belong to $\tilde V^\ell$, but they fail to belong to the smaller spaces $\tcA^\ell$,
hence their name.
Interestingly, the jump spaces always form a complex: for $v\in\tcJ^\ell$, we have $d^*v\in\tV^{\ell-1}_\pw$ by Assumption~\ref{ass:patch_duals}(c), and
$\sprod{d^*v}{u} = \sprod{v}{du} = 0$ for $u\in V^{\ell-1}_\cc$ by \eqref{eq:adjoint_working}, since $du\in V^\ell_\cc$; thus
\begin{equation}\label{eq:jump_complex}
	d^*\tcJ^\ell\subset\tcJ^{\ell-1}, \qquad \ell = 1,\dots,L.
\end{equation}

Since $\tilde P^\ell$ maps $\tV^\ell_\pw$ into itself
and is a projection onto $\tcA^\ell$, we have a decomposition
\begin{equation}\label{eq:dual_split}
	\tV^\ell_\pw = \tilde P^\ell \tV^\ell_\pw \oplus (I-\tilde P^\ell) \tV^\ell_\pw = \tcA^\ell\oplus\tcJ^\ell
\end{equation}
and we may rewrite the dual derivative $d^* :\tV^\ell_\pw\to\tV^{\ell-1}_\pw$ 
in this splitting, with four blocks:
\begin{equation}
	\label{eq:dstar_blocks}
	d^*_{\rm split} = 
	\begin{pmatrix}
		\tilde P^{\ell-1} d^* \tilde P^{\ell} & \tilde P^{\ell-1} d^* (I-\tilde P^{\ell})
		\\
		(I-\tilde P^{\ell-1}) d^* \tilde P^{\ell} & (I-\tilde P^{\ell-1}) d^* (I-\tilde P^{\ell})
	\end{pmatrix}.
\end{equation}
This matrix maps the components $(\tilde P^\ell v, (I-\tilde P^\ell)v)$ of $v\in\tV^\ell_\pw$ to those of $d^*v$.
The upper-right block from $\tcJ^\ell$ to $\tcA^{\ell-1}$ vanishes by \eqref{eq:jump_complex}, which reads
\begin{equation}\label{eq:dual_complex}
	\tilde P^{\ell-1}d^*\tilde P^\ell = \tilde P^{\ell-1}d^* \qquad\text{on } \tV^\ell_\pw,
\end{equation}
the adjoint of the fact that $d$ maps $V^{\ell-1}_\cc$ into $V^\ell_\cc$, on which $P^\ell$ is the identity. The lower-left block from
$\tcA^\ell$ to $\tcJ^{\ell-1}$ is the \emph{jump derivative operator}
\begin{equation}\label{eq:jump_op}
	\sfJ^{\ell-1} \coloneqq (I - \tilde P^{\ell-1})\,d^*\tilde P^\ell \;:\; \tV^\ell_\pw \to \tcJ^{\ell-1},
	\qquad \ell = 1,\dots,L, 
\end{equation}
so that $d^*$ acts as in the diagram
\begin{equation}\label{eq:jump_diagram}
	\begin{tikzcd}[column sep=7.5em, row sep=4.5em]
		\tcA^{\ell-2}
		& \tcA^{\ell-1} \arrow[l, "\tilde P^{\ell-2}d^*"'] \arrow[dl, "{\begin{array}{c}\sfJ^{\ell-2}\\[2pt] A^{\ell-1}_j\,\mapsto\,J^{\ell-2}_j\end{array}}" description]
		& \tcA^\ell \arrow[l, "\tilde P^{\ell-1}d^*"'] \arrow[dl, "{\begin{array}{c}\sfJ^{\ell-1}\\[2pt] A^\ell_i\,\mapsto\,J^{\ell-1}_i\end{array}}" description]
		\\
		\tcJ^{\ell-2}
		& \tcJ^{\ell-1} \arrow[l, "d^*"]
		& \tcJ^\ell \arrow[l, "d^*"]
	\end{tikzcd}
\end{equation}
where the horizontal arrows are the diagonal blocks, namely $\tilde P^{\ell-1}d^*$ on $\tcA^\ell$ and $d^*$ on $\tcJ^\ell$
by \eqref{eq:jump_complex}, and the diagonal arrows are the jump derivative operators.

\begin{lemma}[jump derivative operator]\label{lem:jumps_abstract}
	Under Assumptions~\ref{ass:patch_duals} and \ref{ass:initial_duals}, for $\ell = 1,\dots,L$:
	\begin{enumerate}[(a)]
		\item on $\tV^\ell_\pw$, we have 
		\begin{equation} \label{eq:jump_commutator}
			\sfJ^{\ell-1} = d^*\tilde P^\ell - \tilde P^{\ell-1}d^*
		\end{equation} 
		so that the jump derivative operator is the commutator of the dual
		derivative with the dual projections, i.e.\ the defect of the diagram \eqref{eq:noncomm_squares};
		\item the jump derivative operator is determined by the jump derivatives \eqref{eq:J_def}:
		\begin{equation}\label{eq:dual_comm}
			\sfJ^{\ell-1}v = \sum_{i\in\cN^\ell}\sprod{v}{\Lambda^{\ell,\cc}_i}\,J^{\ell-1}_i \quad (v\in\tV^\ell_\pw),
			\qquad
			\sfJ^{\ell-1}\tV^\ell_\pw = \Span\{J^{\ell-1}_i\}_{i\in\cN^\ell};
		\end{equation}
		\item both rows of \eqref{eq:jump_diagram} are complexes, and for $\ell\ge2$
		\begin{equation}\label{eq:anticomm_Jd}
			\sfJ^{\ell-2}d^* = -d^*\sfJ^{\ell-1} \qquad\text{on } \tV^\ell_\pw .
		\end{equation}
	\end{enumerate}
\end{lemma}
\begin{proof}
	(a) $d^*\tilde P^\ell - \tilde P^{\ell-1}d^* = (I - \tilde P^{\ell-1})d^*\tilde P^\ell - \tilde P^{\ell-1}d^*(I - \tilde P^\ell)$, and the last term
	vanishes on $\tV^\ell_\pw$ by \eqref{eq:dual_complex}.
	(b) Expand $\tilde P^\ell v$ in \eqref{eq:jump_op} and use \eqref{eq:J_def}; $v = A^\ell_i$ gives $J^{\ell-1}_i$.
	(c) The lower row is a complex since $d^*d^* = 0$, the upper one since
	$\tilde P^{\ell-2}d^*\tilde P^{\ell-1}d^* = \tilde P^{\ell-2}d^*d^* = 0$ by \eqref{eq:dual_complex}. By (a) and $d^*d^* = 0$,
	$\sfJ^{\ell-2}d^* = d^*\tilde P^{\ell-1}d^* = -d^*\sfJ^{\ell-1}$.
\end{proof}

By (b) and (c), the spans of the jump derivatives form a subcomplex of the jump complex,
i.e., every $d^* J^{\ell-1}_i$ belongs to $\Span\{J^{\ell-2}_j\}_{j\in\cN^{\ell-1}}$.
This is in general a proper subcomplex, and the only part of $\tcJ^{\ell-1}$ that the 
corrections will see.
Since $\tilde P^{\ell-1}$ is a projection, \eqref{eq:anticomm_Jd} restricted to $\tcA^\ell$ says that the parallelogram formed by
the two diagonal arrows of \eqref{eq:jump_diagram} anticommutes: it is the lower-left block of $d^*d^* = 0$ written with the blocks \eqref{eq:dstar_blocks}. This is the
compatibility which will allow us to correct all levels with one family of operators defined on the lower row.

\subsection{Poincar\'e operators and corrected dual functions}
\label{sec:poincare_abstract}

We have seen above that the initial duals must be corrected because the square \eqref{eq:noncomm_squares} does not commute: by Lemma~\ref{lem:jumps_abstract}(a), its
commutator $d^*\tilde P^\ell - \tilde P^{\ell-1}d^*$ is the jump derivative operator $\sfJ^{\ell-1}$, which maps each initial dual $A^\ell_i$ to its
jump derivative $J^{\ell-1}_i$. It is therefore natural to look for corrections that involve these jump derivatives. Moreover, the corrections
should preserve the properties (i) and (ii) of Theorem~\ref{thm:abstract_direct}, which the initial duals already satisfy. In other terms they should be dual
conforming and orthogonal to the primal conforming spaces, i.e.\ belong to the spaces
\begin{equation}\label{eq:O_spaces}
	\tcO^\ell \coloneqq \{v\in \tV^\ell : \sprod{v}{u} = 0 \ \ \forall u\in V^\ell_\cc\}, \qquad \ell = 0,\dots,L,
\end{equation}
which contain the jump spaces, $\tcJ^\ell\subset\tcO^\ell$ by \eqref{eq:jump_spaces} and Assumption~\ref{ass:patch_duals}(b), and also form a dual complex, as a result of \eqref{eq:adjoint}.
This leads to the Ansatz
\begin{equation}\label{eq:corrected_duals}
	\tilde\Lambda^{0,\cc}_i = A^0_i, \qquad \tilde\Lambda^{\ell,\cc}_i = A^\ell_i - \sfH^{\ell-1}J^{\ell-1}_i , \quad \ell = 1,\dots, L,
\end{equation}
with linear operators $\sfH^{\ell-1} : \tcJ^{\ell-1}\to\tcO^\ell$.
Note that only their restrictions to $\sfJ^{\ell-1}\tV^\ell_\pw = \Span\{J^{\ell-1}_i\}_{i\in\cN^\ell}$ enter \eqref{eq:corrected_duals}; we define them
on the full jump spaces for the sake of convenience, as the latter do not depend on the initial duals and have explicit local bases in the multipatch case
(Sections~\ref{sec:matching} and \ref{sec:nonmatching}).
The notation $\sfH$ is motivated by the key property of these operators, which, as our analysis will show, is a homotopy identity
(Assumption~\ref{ass:homotopy} below).
As for the initial duals, these functions define the
\emph{corrected dual projection}
\begin{equation}\label{eq:corr_proj}
	\tilde\Pi^\ell v \coloneqq \sum_{i\in\cN^\ell}\sprod{v}{\Lambda^{\ell,\cc}_i}\,\tilde\Lambda^{\ell,\cc}_i
	\quad (v\in W^\ell),
	\qquad\text{so that}\qquad
	\tilde\Pi^\ell = \tilde P^\ell - \sfH^{\ell-1}\sfJ^{\ell-1} \quad\text{on } \tV^\ell_\pw
\end{equation}
(with $\sfH^{\ell-1} \coloneqq \sfJ^{\ell-1} \coloneqq 0$ for $\ell = 0$) by \eqref{eq:conf_proj} and \eqref{eq:dual_comm}. 

\begin{lemma}[corrected dual projections]\label{lem:corrected_comm}
	Under Assumptions~\ref{ass:patch_duals} and \ref{ass:initial_duals}, with $\sfH^{\ell-1}$, $\tilde\Lambda^{\ell,\cc}_i$ and $\tilde\Pi^\ell$ as in
	\eqref{eq:corrected_duals}--\eqref{eq:corr_proj}:
	\begin{enumerate}[(a)]
		\item the $\tilde\Lambda^{\ell,\cc}_i$ satisfy (i) and (ii) of Theorem~\ref{thm:abstract_direct}.
		In particular $\tilde\Pi^\ell$ is a projection onto
		$\Span\{\tilde\Lambda^{\ell,\cc}_i\}_{i\in\cN^\ell}$ and the
		operator $\Pi^\ell$ defined in \eqref{eq:direct_form}
		is the adjoint projection onto $V^\ell_\cc$, satisfying
		\begin{equation}\label{eq:dual_corr_proj}
			\sprod{\tilde \Pi^\ell v}{u} = \sprod{v}{\Pi^\ell u}
			\qquad\text{for all } u, v\in W^\ell;
		\end{equation}

		\item the corrected dual projections satisfy
		\begin{equation}\label{eq:dual_complex_Pi}
			\tilde \Pi^{\ell-1}d^*\tilde \Pi^\ell = \tilde \Pi^{\ell-1}d^* \qquad\text{on } \tV^\ell_\pw.
		\end{equation}
	\end{enumerate}
\end{lemma}
\begin{proof}
	(a) Biorthogonality (i) follows from \eqref{eq:A_biorth} and $\sfH^{\ell-1}J^{\ell-1}_i\in\tcO^\ell\perp V^\ell_\cc$, and conformity (ii)
	from Assumption~\ref{ass:patch_duals}(b) and \eqref{eq:O_spaces}. 
	By (i), $\tilde\Pi^\ell \tilde\Lambda^{\ell,\cc}_j = \tilde\Lambda^{\ell,\cc}_j$, so $\tilde\Pi^\ell$ is a projection onto the span of the $\tilde\Lambda^{\ell,\cc}_i$, and
	\eqref{eq:dual_corr_proj} follows from \eqref{eq:direct_form} and \eqref{eq:corr_proj} as \eqref{eq:dual_proj} does.

	(b)
	Arguing as for \eqref{eq:dual_complex}, we observe that \eqref{eq:dual_complex_Pi} 
	amounts to 
	$\sprod{d^*(I - \tilde \Pi^\ell)v}{\Lambda^{\ell-1,\cc}_j} = 0$ for all $v \in \tV^\ell_\pw$ and $j\in\cN^{\ell-1}$,
	and indeed, by \eqref{eq:adjoint} and \eqref{eq:dual_corr_proj}, we have 
	\begin{equation*}
		\sprod{d^*(I - \tilde \Pi^\ell)v}{\Lambda^{\ell-1,\cc}_j} = \sprod{(I - \tilde \Pi^\ell)v}{d\Lambda^{\ell-1,\cc}_j} = \sprod{v}{(I - \Pi^\ell)\,d\Lambda^{\ell-1,\cc}_j} = 0,
	\end{equation*}
	since $d\Lambda^{\ell-1,\cc}_j\in V^\ell_\cc$ and $\Pi^\ell$ is a projection onto $V^\ell_\cc$.
\end{proof}

We are now in a position to show that the spanning condition (iii) of Theorem~\ref{thm:abstract_direct} is a chain homotopy relation for $\sfH$.

\begin{lemma}[chain homotopy]\label{lem:chain_homotopy}
		Under Assumptions~\ref{ass:patch_duals} and \ref{ass:initial_duals}, with $\sfH^{\ell-1}$, $\tilde\Lambda^{\ell,\cc}_i$ and $\tilde\Pi^\ell$ as in
		\eqref{eq:corrected_duals}--\eqref{eq:corr_proj}:
		\begin{enumerate}[(a)]
		\item the commutators of the corrected dual projections are those of the dual projections, 
		namely \eqref{eq:jump_op}, filtered by the homotopy defects:
		\begin{equation}\label{eq:corr_comm}
			d^*\tilde\Pi^\ell - \tilde\Pi^{\ell-1}d^* = \big(I - d^*\sfH^{\ell-1} - \sfH^{\ell-2}d^*\big)\,\sfJ^{\ell-1}
			\qquad\text{on } \tV^\ell_\pw, \quad \ell = 1,\dots,L ;
		\end{equation}

		\item the $\tilde\Lambda^{\ell,\cc}_i$ satisfy (iii) of Theorem~\ref{thm:abstract_direct} if and only if
		\begin{equation}\label{eq:homotopy_on_jumps}
			d^*\sfH^{\ell-1} + \sfH^{\ell-2}d^* = I \qquad\text{on } \Span\{J^{\ell-1}_i\}_{i\in\cN^\ell}, \quad \ell = 1,\dots,L,
		\end{equation}
		in which case they also satisfy the dual sequence identities \eqref{eq:chain_transposed}.
	\end{enumerate}
\end{lemma}
\begin{proof}
	(a) On $\tV^\ell_\pw$, by \eqref{eq:corr_proj} and \eqref{eq:jump_commutator}, we have
	\begin{equation*}
		d^*\tilde\Pi^\ell - \tilde\Pi^{\ell-1}d^*
		= \big(d^*\tilde P^\ell - \tilde P^{\ell-1}d^*\big) - d^*\sfH^{\ell-1}\sfJ^{\ell-1} + \sfH^{\ell-2}\sfJ^{\ell-2}d^*
		= \sfJ^{\ell-1} - d^*\sfH^{\ell-1}\sfJ^{\ell-1} - \sfH^{\ell-2}d^*\sfJ^{\ell-1},
	\end{equation*}
	where we also used the anticommutation \eqref{eq:anticomm_Jd} in the second equality.
	This shows \eqref{eq:corr_comm}; 
	we further note that for $\ell = 1$ the term $\sfH^{-1} = 0$ is absent from this formula.

	(b) Since $\tilde\Pi^\ell A^\ell_i = \tilde\Lambda^{\ell,\cc}_i$, the range of $\tilde\Pi^\ell$ on $\tV^\ell_\pw$ is $\Span\{\tilde\Lambda^{\ell,\cc}_i\}$, and since
	$\tilde\Pi^{\ell-1}$ is a projection onto $\Span\{\tilde\Lambda^{\ell-1,\cc}_j\}$, condition (iii) is equivalent to
	$\tilde\Pi^{\ell-1}d^*\tilde\Pi^\ell = d^*\tilde\Pi^\ell$ on $\tV^\ell_\pw$. By Lemma~\ref{lem:corrected_comm}(b) the left-hand side is $\tilde\Pi^{\ell-1}d^*$, so (iii)
	holds if and only if the corrected dual projections commute with the dual derivatives, $d^*\tilde\Pi^\ell = \tilde\Pi^{\ell-1}d^*$ on
	$\tV^\ell_\pw$, which by (a) means that $I - d^*\sfH^{\ell-1} - \sfH^{\ell-2}d^*$ vanishes on the range of $\sfJ^{\ell-1}$, the span of
	the jump derivatives according to \eqref{eq:dual_comm}. Since (i)-(ii) hold by Lemma~\ref{lem:corrected_comm}(a),
	the dual sequence identities then follow from (i)--(iii) by Remark~\ref{rem:dual_chain}.
\end{proof}


\begin{assumption}[Poincar\'e operators]\label{ass:homotopy}
	We are given linear operators $\sfH^{\ell-1} : \tcJ^{\ell-1}\to\tcO^\ell$, $\ell = 1,\dots,L$, satisfying the
	\emph{homotopy identities}
	\begin{equation}\label{eq:homotopy_identities}
		d^*\sfH^{\ell-1}v + \sfH^{\ell-2}d^*v = v \qquad (v\in\tcJ^{\ell-1},\ \ell = 1,\dots,L),
		\qquad \text{ and } \qquad
		\sfH^{-1}\coloneqq0 .
	\end{equation}
\end{assumption}

We call $\sfH$ a \emph{Poincar\'e operator}, following the terminology of \cite{costabel_bogovskii_2010,guzman_discrete_2026}.
It essentially defines potentials: by \eqref{eq:homotopy_identities}, every $v\in\tcJ^0$, and every $d^*$-closed $v\in\tcJ^{\ell-1}$
with $\ell\ge2$, is $d^*$-exact with the antiderivative $\sfH^{\ell-1}v\in\tcO^\ell$, i.e.\ $d^*\sfH^{\ell-1}v = v$.
On general elements of the jump spaces, \eqref{eq:homotopy_identities} is a \emph{homotopy identity}, the analogue of the identity
$dP + Pd = I - \pi$ satisfied by the classical Poincar\'e operators $P$ of the de Rham complex, where $\pi$ is a projection onto the
constant $0$-forms; there a Poincar\'e operator is a special case of a homotopy operator, see \cite[Section~1]{guzman_discrete_2026}.
Discrete Poincar\'e operators satisfying exact homotopy identities on spline spaces, given by cumulative sums of B-spline
coefficients, are also used in \cite{remmerswaal_high-order_2026} to construct polar spline complexes and commuting
projections near a coordinate singularity; there they act on the primal spaces, whereas here they act on the dual jump spaces.

Note that \eqref{eq:homotopy_identities} makes sense by \eqref{eq:jump_complex}. 
%
The Poincar\'e operators and their identities are summarized in the diagram
\begin{equation}\label{eq:homotopy_diagram}
	\begin{tikzcd}[column sep=6em, row sep=4.5em]
		\tcJ^{\ell-2} \arrow[hook]{d}[swap]{\iota} \arrow{dr}[description]{\sfH^{\ell-2}}
		& \tcJ^{\ell-1} \arrow[l, "d^*"'] \arrow[hook]{d}[swap]{\iota} \arrow{dr}[description]{\sfH^{\ell-1}}
		& \\
		\tcO^{\ell-2}
		& \tcO^{\ell-1} \arrow[l, "d^*"]
		& \tcO^\ell \arrow[l, "d^*"]
	\end{tikzcd}
\end{equation}
where the upper row is the complex of jump spaces \eqref{eq:jump_complex}, the lower row is the complex
\eqref{eq:O_spaces}, and $\iota$ are the inclusions. The diagram does not commute: each homotopy identity involves the two triangles
on either side of a vertical arrow. From $\tcJ^{\ell-1}$ with $\ell\ge2$, the two paths to $\tcO^{\ell-1}$, through
$\tcO^\ell$ and through $\tcJ^{\ell-2}$, add up to the inclusion; for $\ell = 1$, where $\sfH^{-1} = 0$, the diagonal
arrow from $\tcJ^0$ followed by $d^*$ is the inclusion.

\subsection{Main result}
\label{sec:main_result_abstract}

With the Poincar\'e operators of Assumption~\ref{ass:homotopy}, the functions \eqref{eq:corrected_duals} are the dual functions of the
construction: each of them is an initial dual, from which the correction $\sfH^{\ell-1}J^{\ell-1}_i$, the Poincar\'e operator applied to its jump derivative, is removed.

Conditions (i)--(iii) of Theorem~\ref{thm:abstract_direct} follow from the construction above. For condition (iv) we place ourselves,
as in Theorem~\ref{thm:abstract_direct}, in the $L^2(\Omega)$ locality setting of Section~\ref{sec:setting}, with its cells, bounded neighbourhoods
$N(\cdot)$ and scaling \eqref{eq:primal_scaling}; condition (iv) then follows from the following additional hypotheses on the building blocks, which quantify that each of them acts within a bounded number of cells, with the natural
scaling: the initial duals of level $\ell$ scale like $h^{\ell-\varrho}$, the inverse of the scaling \eqref{eq:primal_scaling} of the conforming basis functions, the derivatives lose one
power of $h$, and the Poincar\'e operators, which integrate over one cell width, gain one.

\begin{assumption}[stability and locality]\label{ass:locality}
	The ingredients of our construction satisfy the following bounds.
	
	\begin{enumerate}[(L1)]
		\item (initial duals) the functions from
		Assumption~\ref{ass:initial_duals} satisfy $\supp A^\ell_i \subset N(\supp\Lambda^{\ell,\cc}_i)$ 
		for every $i\in\cN^\ell$, and $\norm{A^\ell_i}_{L^2}\le Ch^{\ell-\varrho}$ with $h$ the mesh size near $\supp\Lambda^{\ell,\cc}_i$. For $1 \le \ell \le L$, their derivatives satisfy 
		$\supp d^*A^\ell_i\subset N(\supp\Lambda^{\ell,\cc}_i)$ and 
		$\norm{d^*A^\ell_i}_{L^2}\le Ch^{\ell-1-\varrho}$.
		\item (primal derivatives) 
		the coefficients \eqref{eq:primal_coeffs} satisfy $|\sfD^\ell_{ij}|\le C$, with at most $C$ nonzero entries per row.
		\item (Poincar\'e operators) for every $v\in\tcJ^{\ell-1}$, $1 \le \ell \le L$, supported in a bounded neighbourhood of a cell,
		with $h$ the mesh size near $\supp v$,
		\begin{equation}\label{eq:H_local}
			\supp\sfH^{\ell-1}v\subset N(\supp v),
			\qquad
			\norm{\sfH^{\ell-1}v}_{L^2}\le Ch\,\norm{v}_{L^2}.
		\end{equation}
	\end{enumerate}
\end{assumption}

\begin{theorem}\label{thm:strategy}
	Given primal and dual working spaces satisfying Assumption~\ref{ass:patch_duals},
	initial duals satisfying Assumption~\ref{ass:initial_duals}, and
	Poincar\'e operators satisfying Assumption~\ref{ass:homotopy},
	the dual functions \eqref{eq:corrected_duals} satisfy conditions (i)--(iii) of Theorem~\ref{thm:abstract_direct}.
	In particular, the operators $\Pi^\ell$ defined by \eqref{eq:direct_form} are commuting projections onto the 
	conforming spaces $V^\ell_\cc$, and the dual sequence identities \eqref{eq:chain_transposed} hold.
	If moreover Assumption~\ref{ass:locality} holds, then the dual functions satisfy
	\begin{equation}\label{eq:W_scaling}
		\supp \tilde\Lambda^{\ell,\cc}_i\subset N(\supp\Lambda^{\ell,\cc}_i), \qquad \norm{\tilde\Lambda^{\ell,\cc}_i}_{L^2}\le Ch^{\ell-\varrho},
	\end{equation}
	with $h$ the mesh size near $\supp\Lambda^{\ell,\cc}_i$, so that condition (iv) holds,
	and the operators $\Pi^\ell$ are local and $L^2$ stable in the sense of \eqref{eq:local_stability}.
\end{theorem}
\begin{proof}
	The homotopy identities \eqref{eq:homotopy_identities}
	hold in particular on the spans of the jump derivatives, which lie in $\tcJ^{\ell-1}$ by \eqref{eq:J_def}. Hence (i)--(iii)
	and the dual sequence identities \eqref{eq:chain_transposed} follow from Lemmas~\ref{lem:corrected_comm} and \ref{lem:chain_homotopy}.

	For (iv), consider the expression \eqref{eq:J_explicit} of the jump derivatives. Since $d$ is local, the coefficient
	$\sfD^\ell_{ij} = \sprod{A^\ell_i}{d\Lambda^{\ell-1,\cc}_j}$ vanishes unless $\supp\Lambda^{\ell-1,\cc}_j$ meets
	$\supp A^\ell_i\subset N(\supp\Lambda^{\ell,\cc}_i)$, which also implies $\supp\Lambda^{\ell-1,\cc}_j\subset N(\supp\Lambda^{\ell,\cc}_i)$ since it is a connected union of a bounded number of cells. Hence by (L1) and (L2) the jump derivatives satisfy
	$\supp J^{\ell-1}_i\subset N(\supp\Lambda^{\ell,\cc}_i)$ and $\norm{J^{\ell-1}_i}\le Ch^{\ell-1-\varrho}$.
	In particular $J^{\ell-1}_i$ is supported in a bounded neighbourhood of a cell, since $\supp\Lambda^{\ell,\cc}_i$ is a union of a bounded number of cells,
	so that (L3) applies:
	it yields $\norm{\sfH^{\ell-1}J^{\ell-1}_i}\le Ch\cdot h^{\ell-1-\varrho} = Ch^{\ell-\varrho}$ with support in $N(\supp\Lambda^{\ell,\cc}_i)$, and using again (L1) this gives \eqref{eq:W_scaling}.
	The first inclusion in \eqref{eq:W_scaling} is the support condition of (iv);
	multiplying its second bound with \eqref{eq:primal_scaling} gives
	$\norm{\tilde\Lambda^{\ell,\cc}_i}_{L^2}\norm{\Lambda^{\ell,\cc}_i}_{L^2}\le C$,
	which is the bound in (iv).
	The result then follows from Theorem~\ref{thm:abstract_direct}.
\end{proof}


\section{Application to multipatch spaces with matching interfaces}
\label{sec:matching}

In this section we apply our general strategy on a two-dimensional multipatch domain where all patches carry the same logical grid and the interfaces are matching. This corresponds to the setting of \cphs{}
which we recall in Section \ref{sec:setting_2d} and in Appendix~\ref{sec:app_geometry}.
In Section~\ref{sec:frames} we describe the patchwise broken spaces which play the role of working spaces, and their duals:
these are the primal and dual working spaces of Section~\ref{sec:patch_dual_spaces}, and Assumption~\ref{ass:patch_duals} is verified in
Lemma~\ref{lem:patchwise_dual}.
In Section~\ref{sec:conf_bases} we describe the averages of patch duals, which depend on free weights: these are the initial duals of Section~\ref{sec:initial_duals},
and Assumption~\ref{ass:initial_duals}, together with (L1), (L2) of Assumption~\ref{ass:locality}, is verified in Lemma~\ref{lem:averages}.
In Section~\ref{sec:jumps} we describe the jump spaces, and in Section~\ref{sec:interface_fields} we introduce interface fields,
obtained from the jumps by integration in the normal variable. With them we build the Poincar\'e operators in Section~\ref{sec:poincare}, see
\eqref{eq:H0_def}--\eqref{eq:H1_def}, and Assumption~\ref{ass:homotopy}, together with (L3) of Assumption~\ref{ass:locality}, is
verified in Lemma~\ref{lem:homotopy}. The main result, Theorem~\ref{thm:matching}, then follows from Theorem~\ref{thm:strategy}.
In Section~\ref{sec:summary_diagrams} we summarize the construction in diagrams, and illustrate it with figures on a $3$-patch domain.

\subsection{The two-dimensional multipatch setting}
\label{sec:setting_2d}

Throughout this section, $\Omega$ is a multipatch domain with patches $\Omega_k$, $k\in\cK$, as in
Appendix~\ref{sec:app_multipatch}, and the complex of Section~\ref{sec:setting} is the two-dimensional
de Rham complex: $L = 2$, $(d^0, d^1) = (\nabla, \curl)$ on $(H^1(\Omega), H(\curl;\Omega))$ and $(d^*_1, d^*_2) = (-\Div, \bcurl)$ on
$(H_0(\Div;\Omega), H^1_0(\Omega))$. The spaces $V^\ell_k$, $\ell = 0,1,2$, are the pushforward tensor-product spaces on the patches,
with broken (patch-local) basis functions defined by pushing forward the tensor products of the univariate bases of
Appendix~\ref{sec:app_univariate} (B-splines in the case of interest), see Appendix~\ref{sec:app_logical}:
\begin{equation}\label{eq:broken_basis}
	\Lambda^{0,k}_\bi = \cF^0_k\big(\lambda^0_{i_1}\otimes\lambda^0_{i_2}\big)~,
	\qquad
	\begin{cases}
		\bLambda^{1,k}_{1,\bi} = \cF^1_k\big(\be_1\,\lambda^1_{i_1}\otimes\lambda^0_{i_2}\big)
		\\	
		\bLambda^{1,k}_{2,\bi} = \cF^1_k\big(\be_2\,\lambda^0_{i_1}\otimes\lambda^1_{i_2}\big)
	\end{cases}
	\!\!,
	\qquad
	\Lambda^{2,k}_\bi = \cF^2_k\big(\lambda^1_{i_1}\otimes\lambda^1_{i_2}\big)~.
\end{equation}
The working spaces then correspond to the broken \emph{patchwise} space $V^\ell_\pw = \bigoplus_kV^\ell_k$ with the broken bases $\{\Lambda^{\ell,k}_\bj : \bj\in\bcI^\ell\}$ of \eqref{eq:broken_basis}, where for $\ell = 1$ the index $\bj = (d,\bi)$
includes the direction, i.e.\ $\Lambda^{1,k}_{(d,\bi)} \coloneqq \bLambda^{1,k}_{d,\bi}$ (Appendix~\ref{sec:app_logical}),
and $V^\ell_\cc\subset V^\ell_\pw$ are the conforming spaces of Appendix~\ref{sec:app_conforming}, which form the sequence
\begin{equation*}
	V^0_\cc\xrightarrow{\nabla}V^1_\cc\xrightarrow{\curl}V^2_\cc	
\end{equation*}
with $V^2_\cc = V^2_\pw$.
We write $\iota: V^\ell_\cc\to V^\ell_\pw$ for the
inclusion and $d_\pw$ ($\nabla_\pw$ or $\curl_\pw$) for the patchwise derivatives, so that $d_\pw\iota = \iota d$. The primal
coefficients \eqref{eq:primal_coeffs} are denoted
\begin{equation}\label{eq:primal_coeffs_2d}
	\nabla\Lambda^{0,\cc}_j = \sum_{i\in\cN^1} \sfG_{ij}\,\bLambda^{1,\cc}_i,
	\qquad
	\curl\bLambda^{1,\cc}_j = \sum_{i\in\cN^2} \sfC_{ij}\,\Lambda^{2,\cc}_i ,
	\qquad\text{i.e.}\quad \sfG = \sfD^1,\ \ \sfC = \sfD^2 .
\end{equation}
For $\ell = 0$ the conforming basis is \eqref{eq:app_cont_basis}:
patch-interior functions $\Lambda^{0,\cc}_{k,\bi}$, edge functions $\Lambda^{0,\cc}_{e,m}$ and vertex functions
$\Lambda^{0,\cc}_\bfv$. The bases of $V^1_\cc$ and $V^2_\cc$ are recalled in Section~\ref{sec:conf_bases}.
Conforming basis functions are marked with the superscript $\cc$, and broken ones with their patch index $k$ in the superscript.
A patch-interior function is both: we write $\Lambda^{\ell,\cc}_{k,\bi} = \Lambda^{\ell,k}_\bi$ (or $\bLambda^{1,\cc}_{k,d,\bi} = \bLambda^{1,k}_{d,\bi}$)
with the first notation when it is seen as a conforming function, and with the second when it is seen as a broken piece.
The cells of Section~\ref{sec:setting} are those of the patch meshes, with the local mesh size $h$ of
\eqref{eq:app_quasi_uniform} and the bounded valence \eqref{eq:app_valence}; the conforming bases are local in the sense of
Section~\ref{sec:setting}, with the scaling \eqref{eq:primal_scaling} for $\varrho = 1$,
\begin{equation}\label{eq:primal_scaling_2d}
	\norm{\Lambda^{0,\cc}_i}_{L^2}\le Ch,
	\qquad
	\norm{\bLambda^{1,\cc}_i}_{L^2}\le C,
	\qquad
	\norm{\Lambda^{2,\cc}_i}_{L^2}\le Ch^{-1},
\end{equation}
see the paragraph on broken spaces in Appendix~\ref{sec:app_patch_duals}: the supports of the broken functions are unions of a number of cells bounded in terms of $\kappa$, and
every conforming function is the sum of at most $K(\bfv)$ broken functions.
All constants $C$ depend only on the constants $\kappa$ of Appendix~\ref{sec:app_multipatch}.
We assume $n \ge 2$, so that an edge function of $V^1_\cc$ is attached to at most one vertex, and that every inner
vertex has valence $K(\bfv) \ge 3$, which holds as soon as the interior angles of the patches are smaller than $\pi$.

\paragraph{Illustrations.}
The figures of this section show the construction for B-splines $\lambda^0_i$ on uniform open knot vectors, with the $L^2$-minimal
local duals $\theta_i\in\Span\{\lambda^0_j|_{s_i}\}$ (Figure~\ref{fig:splines_1d}), at the lowest degree, $p = 1$ for $V^0_\cc$, so that $V^1_\cc$ has the mixed degrees $(0,1)$ and $(1,0)$ and $V^2_\cc$ is piecewise constant (up to the pushforward), with $n = 4$ (four cells per patch), on the \emph{$3$-patch star} domain: three rhombi $\Omega_{k_r}$, $r = 0,1,2$,
around an inner vertex $\bfv$ of valence $3$ at the origin, numbered counterclockwise from the positive $x$-axis, which is the
cut $e_0$ of Lemma~\ref{lem:jumps}; the outer ends of the three interior edges are boundary vertices of valence $2$. For each conforming
function $\Lambda^{\ell,\cc}_i$ they show the average $A^\ell_i$, the jump derivative $J^{\ell-1}_i$, the correction $\sfH^{\ell-1}J^{\ell-1}_i$ and the dual
function $\tilde\Lambda^{\ell,\cc}_i = A^\ell_i - \sfH^{\ell-1}J^{\ell-1}_i$, for two choices of the weights of Section~\ref{sec:conf_bases}:
\emph{Dirac weights}, $\omega^e_k = \delta_{k,k_-(e)}$ on the interior edges, with $k_-(e_0) = k_-(e_1) = k_0$ and $k_-(e_2) = k_1$, and $\omega^\bfv_r = \delta_{r,2}$ at the inner vertex, and
\emph{uniform weights}, $\omega^e_k = \frac12$ on the interior edges and $\omega^\bfv_r = \frac13$ at the inner vertex.
In both cases a boundary vertex of valence $2$ takes the weights of its interior edge, $\omega^\bfv_r = \omega^e_{k_r}$ (so $\omega^\bfv_r = \frac12$
for uniform weights), and the boundary edges and the boundary vertices of valence $1$ have the single weight $1$.
These are all the choices involved: the univariate spaces and duals, the weights and the cut determine the final dual functions
\eqref{eq:corrected_duals} through the construction of this section. The figures have been computed with explicit formulas for these
dual functions, which we have derived and verified numerically (duality, commutation and locality properties, on several multipatch
domains with matching and non-matching grids), but which are not given in this article.
The figures of this section and their content are listed in Table~\ref{tab:matching_figures}.

\begin{table}[ht]
	\centering
	\small
	\begin{tabular}{llp{0.66\textwidth}}
		\toprule
		Figure & Section & content \\
		\midrule
		\ref{fig:splines_1d} & \ref{sec:frames} & univariate B-splines $\lambda^0_i$, local duals $\theta_i$ and antiderivatives $\bar\theta_i$ ($p = 2$, $n = 5$) \\
		\ref{fig:factors_1d} & \ref{sec:frames} & the univariate duals: level-$0$, level-$1$ and antiderivative factors ($p = 1, 2$), and the
		action of the local Poincar\'e operator $\sfH_e$ on the normal factors \\
		\ref{fig:W0} & \ref{sec:conf_bases} & $V^0_\cc$: dual functions $\tilde\Lambda^{0,\cc}_i = A^0_i$ at the middle node of $e_1$ and at the inner vertex,
		Dirac and uniform weights \\
		\ref{fig:poincare_vertex} & \ref{sec:poincare} & $\sfH^0$ at the inner vertex: the corner jumps across $e_1$, $e_2$ and their images (vertex dipoles);
		the corner jump across the cut, its image (a chain of vertex dipoles avoiding the cut), the other preimage across the cut, and the monopole \\
		\ref{fig:star_V1_dirac} & \ref{sec:summary_diagrams} & $V^1_\cc$, Dirac weights: $\Lambda^{1,\cc}_i$, $A^1_i$, $J^0_i$, $\sfH^0J^0_i$ and $\tilde\Lambda^{1,\cc}_i$
		for a normal function at the middle node of $e_1$, an edge function, and the vertex-adjacent functions of $e_1$ and of the cut \\
		\ref{fig:star_V1_uniform} & \ref{sec:summary_diagrams} & the same as Figure~\ref{fig:star_V1_dirac}, with uniform weights \\
		\ref{fig:star_V2} & \ref{sec:summary_diagrams} & $V^2_\cc$, uniform weights: $\Lambda^{2,\cc}_i$, $A^2_i$, $J^1_i$, $\sfH^1J^1_i$ and $\tilde\Lambda^{2,\cc}_i$
		for a cell along $e_1$, the corner cell at $\bfv$, and the corner cell next to the cut (with the monopole) \\
		\bottomrule
	\end{tabular}
	\caption{The figures of the matching construction. Figures~\ref{fig:splines_1d} and \ref{fig:factors_1d} are univariate; the others are on
	the $3$-patch star, with $p = 1$ and $n = 4$.}
	\label{tab:matching_figures}
\end{table}
\subsection{Frames, univariate factors and patch duals}
\label{sec:frames}

\paragraph{Frames.}
We use the edge- and vertex-based parametrizations of Appendix~\ref{sec:app_frames}.
For an edge $e$, the patch $\Omega_-$ has $e$ at $\{\hx_2 = 0\}$ and $\Omega_+$ has $e$ at $\{\hx_1 = 0\}$,
with the same parametrization of $e$; $k'$ denotes the patch of $\cK(e)$ other than $k$, and
\begin{equation}\label{eq:epsilon}
	\epsilon^e_{k_+(e)} \coloneqq 1, \qquad \epsilon^e_{k_-(e)} \coloneqq -1
\end{equation}
is the orientation sign of $e$ seen from $\Omega_k$.
For a vertex $\bfv$ with $K$ patches $k_r$, $r\in\ZZ_K$, numbered counterclockwise, we write
\begin{equation*}
	e_{r+1} \coloneqq \text{the edge } \{\hx_1 = 0\} \text{ of } \Omega_{k_r}
	= \text{the edge } \{\hx_2 = 0\} \text{ of } \Omega_{k_{r+1}},
\end{equation*}
so that $e_{r+1}$ separates $\Omega_{k_r}$ and $\Omega_{k_{r+1}}$, see Figure~\ref{fig:app_omega_v}.
For an inner vertex the indices are cyclic and $e_0 = e_K$ is the edge between $\Omega_{k_{K-1}}$ and $\Omega_{k_0}$.
For a boundary vertex, $e_0$ (the edge $\{\hx_2=0\}$ of $\Omega_{k_0}$) and $e_K$ (the edge $\{\hx_1=0\}$ of $\Omega_{k_{K-1}}$)
are boundary edges. The vertex-based parametrizations of $\Omega_{k_r}$ and $\Omega_{k_{r+1}}$ form an edge-based
parametrization of $e_{r+1}$ in which $\Omega_{k_r}$ plays the role of $\Omega_+$, $\Omega_{k_{r+1}}$ that of
$\Omega_-$, and $e_{r+1}$ is parametrized from $\bfv$.
Objects on $\Omega_{k_r}$ in the vertex-based parametrization are written with the local index $r$, as in
Appendix~\ref{sec:app_frames}; e.g.\ 
\begin{equation*}
	\Lambda^{0,r}_\bfv \coloneqq \Lambda^{0,k_r}_{\bm 0}
	,\qquad 
	\sfT^\ell_r \coloneqq \sfT^\ell_{k_r}
	,\qquad 
	\bTheta^{1,r}_{d,\bfv} \coloneqq \bTheta^{1,k_r}_{d,\bm 0}
	\qquad \text{ and }\qquad 
	\Theta^{2,r}_\bfv \coloneqq \Theta^{2,k_r}_{\bm 0}
\end{equation*}
and $\omega^e_r\coloneqq\omega^e_{k_r}$ for the weights introduced below.
For an edge $e$ and $k\in\cK(e)$ we write $\Lambda^{0,k}_{e,m}$, resp.
$\bLambda^{1,k}_{e,m}$ for the broken functions of $\Omega_k$ attached
to a level-$0$, resp. level-$1$ index $m$ of $e$, in its edge-based parametrization. 
Specifically, we set
\begin{equation} \label{eq:L0pw_em}
	\Lambda^{0,-}_{e,m} \coloneqq \Lambda^{0,-}_{(m,0)}
	, \qquad 
	\Lambda^{0,+}_{e,m} \coloneqq \Lambda^{0,+}_{(0,m)}
	, \qquad 0\le m\le n
\end{equation}	
which both have a (one-sided) trace $\lambda^0_m$ on $e$,
resp.
\begin{equation} \label{eq:L1pw_em}
	\bLambda^{1,-}_{e,m} \coloneqq \bLambda^{1,-}_{1,(m,0)}
	, \qquad 
	\bLambda^{1,+}_{e,m} \coloneqq \bLambda^{1,+}_{2,(0,m)}
	, \qquad 1\le m\le n
\end{equation}
which both have a (one-sided) tangential trace $\lambda^1_m$ on $e$.

\begin{figure}[ht]
	\centering
	\includegraphics[width=\textwidth]{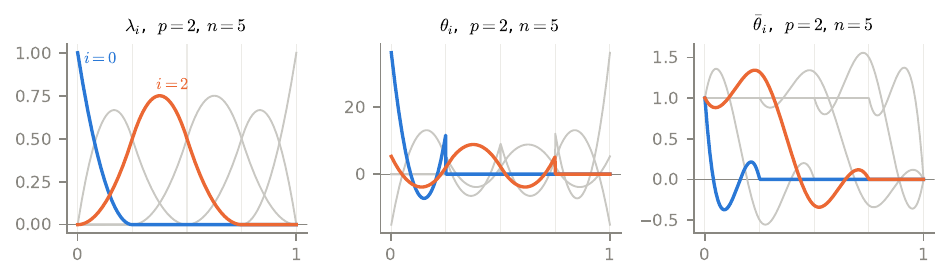}
	\caption{Univariate B-splines $\lambda^0_i$, local duals $\theta_i$ and $\bar\theta_i = \int_\cdot^1\theta_i$ for $p=2$, $n=5$.
	The functions $i=0$ and $i=2$ are highlighted. All dual fields of this section are combinations of tensor products of these,
	through the level-$0$ factors $\theta_m$, the level-$1$ factors $\Delta\bar\theta_m = \bar\theta_m - \bar\theta_{m-1}$ and the antiderivative factor $\bar\theta_0$.}
	\label{fig:splines_1d}
\end{figure}

\begin{figure}[ht]
	\centering
	\includegraphics[width=\textwidth]{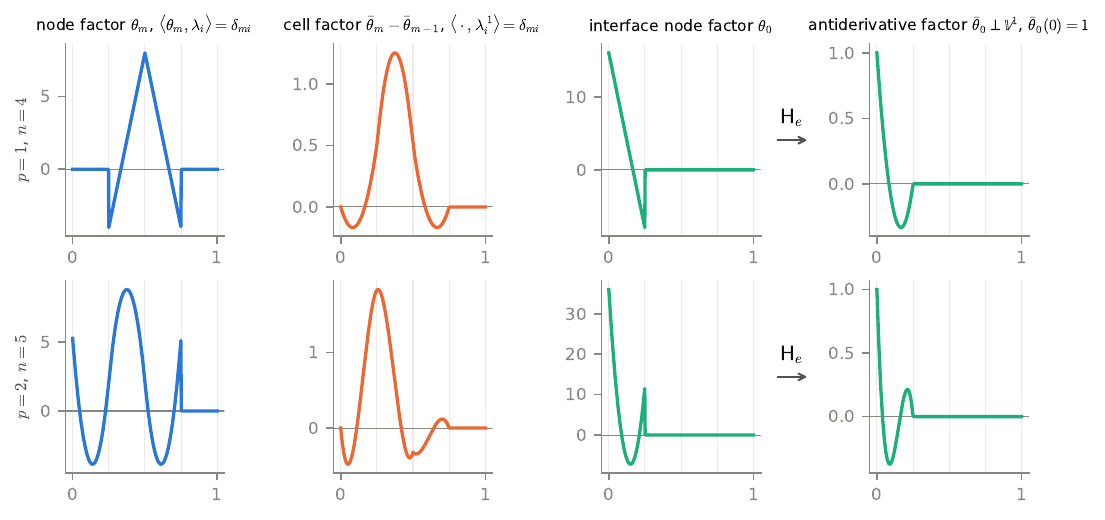}
	\caption{The univariate duals: the first two columns show a level-$0$ factor $\theta_m$ and a level-$1$ factor $\Delta\bar\theta_m$ ($m=2$),
	respectively dual to $\lambda^0_i$ and $\lambda^1_i$, 
	while the last two show the action of the local Poincar\'e operators $\sfH_e$ of Section~\ref{sec:interface_fields} below,
	which substitute the interface factor $\theta_0$ by the antiderivative factor
	$\bar\theta_0$; the latter is orthogonal to $\VV^1$ and equals $1$ on the interface.
	The top row uses $p=1$ and $n=4$ (the setting of the figures of this section) while the bottom row uses $p=2$ and $n=5$.
	}
	\label{fig:factors_1d}
\end{figure}

\paragraph{The univariate factors.}
The patch duals and the interface fields (see \eqref{eq:patch_duals} and Section~\ref{sec:interface_fields} below) are pushforwards of products
of three kinds of univariate factors, so all the dual fields of the construction (averages, jump derivatives, corrections) are linear
combinations of such products. The factors 
are shown in Figures~\ref{fig:splines_1d} and \ref{fig:factors_1d}:
\begin{itemize}
	\item level-$0$ factors $\theta_m$, $0\le m\le n$, which satisfy $\sprod{\theta_m}{\lambda^0_i} = \delta_{mi}$ ;
	\item level-$1$ factors $\Delta\bar\theta_m \coloneqq \bar\theta_m - \bar\theta_{m-1}$, with $1\le m\le n$, $\bar\theta_j := \int_\cdot^1\theta_j$,
	which satisfy $\sprod{\Delta\bar\theta_m}{\lambda^1_i} = \delta_{mi}$ ;
	\item the \emph{antiderivative factor} $\bar\theta_0 = \int_\cdot^1\theta_0$, 
	which satisfies $\bar\theta_0\perp\VV^1$, $\bar\theta_0(0) = 1$ and $\bar\theta_0(1) = 0$.
\end{itemize}
We call the indices $0\le i\le n$ of the basis of $\VV^0$ the \emph{level-$0$ indices} and the indices $1\le m\le n$ of the basis of $\VV^1$ the
\emph{level-$1$ indices}, the level-$1$ index $m$ lying between the level-$0$ indices $m-1$ and $m$ (as $(\lambda^0_m)' = \lambda^1_m - \lambda^1_{m+1}$).
For $p = 1$ they correspond to the nodes and cells of the mesh, but not for $p\ge2$. 
We refer to Section \ref{sec:app_univariate} for more details.
They are linked by $-\bar\theta_0' = \theta_0$ and $-\Delta\bar\theta_m' = \theta_m - \theta_{m-1}$, which is the transpose of
$(\lambda^0_m)' = \lambda^1_m - \lambda^1_{m+1}$, and the level-$1$ factors vanish at both endpoints.
The antiderivative factor is always written in a frame where the interface is at $\hx = 0$.

\paragraph{Patch duals.}
By Lemma~\ref{lem:app_patch_projections}, the patchwise projections 
$\Pi^\ell_k u = \sum_\bi \sprod{\sfT^\ell_k\Lambda^{\ell,k}_\bi}{u} \Lambda^{\ell,k}_\bi$
of Appendix~\ref{sec:app_frames}
do not depend on the parametrization $F_k\circ R^m$, and a rotation only permutes the
basis functions $\Lambda^{\ell,k}_\bi$ up to signs. Hence the patch duals
\begin{equation}\label{eq:patch_duals}
\begin{aligned}
	\sfT^0_k\Lambda^{0,k}_\bi &= \Theta^{0,k}_\bi,
	\\
	\sfT^1_k \bLambda^{1,k}_{d,\bi} &= \bTheta^{1,k}_{d,\bi} - \bTheta^{1,k}_{d,\bi - \be_d},
	\\
	\sfT^2_k \Lambda^{2,k}_\bi &= \Theta^{2,k}_{\bi} - \Theta^{2,k}_{\bi-\be_1} - \Theta^{2,k}_{\bi-\be_2} + \Theta^{2,k}_{\bi-\be_1-\be_2},
\end{aligned}
\end{equation}
are attached to the basis functions themselves, independently of the frame in which they are written.
(This can also be checked directly from $\theta_i(1-\hx) = \theta_{n-i}(\hx)$ and
$\Delta\bar\theta_m(1-\hx) = \Delta\bar\theta_{n+1-m}(\hx)$.)
Note that the individual fields $\bTheta^{1,k}_{d,\bi}$ and $\Theta^{2,k}_\bi$ do depend on the frame,
which is why we always say in which frame a field is written.
In the logical tensor-products, $\sfT^\ell_k$ replaces every primal factor of \eqref{eq:broken_basis} by its dual factor, $\lambda^0_m\mapsto\theta_m$ and
$\lambda^1_m\mapsto\Delta\bar\theta_m$, and keeps the vector direction:
\begin{equation}\label{eq:patch_duals_products}
	\sfT^0_k\Lambda^{0,k}_\bi = \tcF^0_k\big(\theta_{i_1}\otimes\theta_{i_2}\big),
	\quad
	\sfT^1_k\bLambda^{1,k}_{1,\bi} = \tcF^1_k\big(\be_1\,\Delta\bar\theta_{i_1}\otimes\theta_{i_2}\big),
	\quad
	\sfT^2_k\Lambda^{2,k}_\bi = \tcF^2_k\big(\Delta\bar\theta_{i_1}\otimes\Delta\bar\theta_{i_2}\big),
\end{equation}
and similarly for $\sfT^1_k\bLambda^{1,k}_{d,\bi}$ with $d = 2$.

\paragraph{Patch dual spaces.}
We let $\tV^\ell_k\coloneqq \sfT^\ell_kV^\ell_k$, the span of the patch duals, which are biorthogonal to the broken basis of $V^\ell_k$
by \eqref{eq:app_duality_Tk}.

\begin{lemma}[patch duals]\label{lem:patch_duals}
	The fields of $\tV^\ell_k$ are conforming on the patch, namely 
	$\sfT^0_k \Lambda^{0,k}_{\bi} \in L^2(\Omega_k)$,
	$\sfT^1_k \bLambda^{1,k}_{d,\bi} \in H_0(\Div;\Omega_k)$,
	$\sfT^2_k \Lambda^{2,k}_\bi \in H^1_0(\Omega_k)$, and they form a sequence:
	\begin{equation}\label{eq:patch_dual_chain}
	\begin{aligned}
		-\Div \sfT^1_k \bLambda^{1,k}_{d,\bi} &= \sfT^0_k\Lambda^{0,k}_\bi - \sfT^0_k\Lambda^{0,k}_{\bi-\be_d},
		\\
		\bcurl \sfT^2_k\Lambda^{2,k}_\bi
		&= \sfT^1_k\bLambda^{1,k}_{1,\bi-\be_2} - \sfT^1_k\bLambda^{1,k}_{1,\bi}
		+ \sfT^1_k\bLambda^{1,k}_{2,\bi} - \sfT^1_k\bLambda^{1,k}_{2,\bi-\be_1},
	\end{aligned}
	\end{equation}
	where 
	the basis functions of $V^\ell_k$ are those of \eqref{eq:broken_basis}:
	these dual sequence identities are the transposes of \eqref{eq:app_nabla_kd} and 
	\eqref{eq:app_curl_kd}.
	Moreover, $\supp \sfT^\ell_k\Lambda^{\ell,k}_\bj$ is contained in a bounded neighbourhood of $\supp\Lambda^{\ell,k}_\bj$ and
	\begin{equation}\label{eq:patch_dual_bounds}
		\norm{\sfT^0_k\Lambda^{0,k}_\bj}_{L^2} \le C h_k^{-1}, \qquad \norm{\sfT^1_k\bLambda^{1,k}_{d,\bj}}_{L^2} \le C, \qquad \norm{\sfT^2_k\Lambda^{2,k}_\bj}_{L^2} \le C h_k.
	\end{equation}
\end{lemma}
\begin{proof}
	We work on the logical patch with \eqref{eq:patch_duals_products}, for $d = 1$ (the case $d = 2$ is symmetric); the pushforwards commute
	with the operators by \eqref{eq:app_comm_pushforward}, and $\tcF^1_k$, $\tcF^2_k$ preserve a zero normal flux, resp.\ a zero trace.
	The level-$1$ factors vanish at both endpoints, since $\bar\theta_m(0) = 1$ and $\bar\theta_m(1) = 0$ for all $m$ by \eqref{eq:app_theta_bounds}.
	Hence the normal component $\Delta\bar\theta_{i_1}(\hx_1)\theta_{i_2}(\hx_2)$ of $\be_1\,\Delta\bar\theta_{i_1}\otimes\theta_{i_2}$ vanishes on
	$\{\hx_1\in\{0,1\}\}$, its normal component on $\{\hx_2\in\{0,1\}\}$ is zero, and $\Delta\bar\theta_{i_1}\otimes\Delta\bar\theta_{i_2}$ vanishes on $\partial\hat\Omega$.
	With $-\Delta\bar\theta_m' = \theta_m - \theta_{m-1}$ we find
	\begin{equation*}
		-\hDiv\big(\be_1\,\Delta\bar\theta_{i_1}\otimes\theta_{i_2}\big) = (\theta_{i_1} - \theta_{i_1-1})\otimes\theta_{i_2},
		\qquad
		\widehat\bcurl\big(\Delta\bar\theta_{i_1}\otimes\Delta\bar\theta_{i_2}\big)
		= \be_1\,\Delta\bar\theta_{i_1}\otimes(\theta_{i_2-1} - \theta_{i_2}) + \be_2\,(\theta_{i_1} - \theta_{i_1-1})\otimes\Delta\bar\theta_{i_2},
	\end{equation*}
	which are \eqref{eq:patch_dual_chain} by \eqref{eq:patch_duals_products}.
	For the supports we use the ordering of the supports (Appendix~\ref{sec:app_univariate}): $\sum_{i<m}\lambda^0_i$ vanishes on
	$\openint{b_{m-1}}{1}$ and, by the partition of unity, equals $1$ on $[0,a_m)$, so that $\supp\lambda^1_m\subset[a_m,b_{m-1}]$; since
	$\lambda^1_m\ne0$, this interval is nonempty, i.e.\ $s_{m-1}$ and $s_m$ intersect, and $s_{m-1}\cup s_m = [a_{m-1},b_m]$ by the ordering.
	Since $\supp\theta_i\subset s_i$ (Appendix~\ref{sec:app_univariate}), $\theta_m - \theta_{m-1}$ is supported in $[a_{m-1},b_m]$, and it has
	zero integral since $\int_0^1\theta_i = 1$ by \eqref{eq:app_theta_bounds}; so $\supp\Delta\bar\theta_m\subset[a_{m-1},b_m]$, an interval of
	length $\le 2\kappa\hat h$ which contains $\supp\lambda^1_m$ and is a union of at most $2\kappa^2$ cells.
	For the bounds, \eqref{eq:app_theta_bounds} and $\diam s_m\le\kappa\hat h$ give $\norm{\theta_m}_{L^2}\le C\hat h^{-1/2}$, and
	$\norm{\Delta\bar\theta_m}_{L^\infty}\le C$ gives $\norm{\Delta\bar\theta_m}_{L^2}\le C\hat h^{1/2}$. The three tensor products in
	\eqref{eq:patch_duals_products} thus have logical norms $\le C\hat h^{-1}$, $C$ and $C\hat h$, and \eqref{eq:app_L2_pushforward} gives the
	factors $H_k^{-1}$, $1$ and $H_k$, with $h_k = H_k\hat h$.
\end{proof}

\paragraph{Patchwise dual spaces.}
Let $\tV^\ell_\pw \coloneqq \bigoplus_k\tV^\ell_k$ be the \emph{patchwise dual space}, its elements being extended by zero outside their
patch, and $\sfT^\ell \coloneqq \sum_k\sfT^\ell_k : V^\ell_\pw\to\tV^\ell_\pw$. On each patch, Lemma~\ref{lem:patch_duals} is summarized by the diagram
\begin{equation}\label{eq:patch_diagram}
	\begin{tikzcd}[column sep=5em, row sep=3em, every label/.append style={font=\normalsize}]
		V^0_k \arrow{r}{\nabla} \arrow{d}[swap]{\sfT^0_k}
		& V^1_k \arrow{r}{\curl} \arrow{d}[swap]{\sfT^1_k}
		& V^2_k \arrow{d}[swap]{\sfT^2_k}
		\\
		\tV^0_k
		& \arrow[swap]{l}{-\Div} \tV^1_k
		& \arrow[swap]{l}{\bcurl} \tV^2_k
	\end{tikzcd}
	\qquad
	\begin{aligned}
		&\sprod{\sfT^\ell_k\Lambda^{\ell,k}_\bi}{\Lambda^{\ell,k}_\bj} = \delta_{\bi\bj},
		\\[2pt]
		&\tV^1_k \subset H_0(\Div;\Omega_k), \quad \tV^2_k \subset H^1_0(\Omega_k),
	\end{aligned}
\end{equation}
which is the single-patch version of the dual sequence \eqref{eq:dual_sequence_h}. The vertical arrows map the broken basis of $V^\ell_k$
to a biorthogonal family, and the lower row is a sequence of conforming spaces running in the opposite direction. Of course the diagram does not
commute: the two rows are related by integration by parts on the patch, $\sprod{d^*v}{u} = \sprod{v}{du}$ for $v\in\tV^\ell_k$ and
$u\in V^{\ell-1}_k$, where the boundary terms vanish by the conformity, which says that the matrix of $d^*$ in the patch duals is the
transpose of the matrix of $d$ in the broken bases, namely \eqref{eq:patch_dual_chain}.

\begin{lemma}[patchwise dual spaces]\label{lem:patchwise_dual}
	The broken spaces $V^\ell_\pw$ with their broken bases, the patchwise dual spaces $\tV^\ell_\pw$ and the operators $\sfT^\ell$ satisfy
	Assumption~\ref{ass:patch_duals}, with the working index $\alpha = (k,\bj)$ and $\Lambda^\ell_{(k,\bj)} = \Lambda^{\ell,k}_\bj$. Moreover
	the dual derivatives see the patchwise derivatives:
	\begin{equation}\label{eq:ibp_pw}
		\sprod{d^*v}{u} = \sprod{v}{d_\pw u}
		\qquad\text{for } v\in\tV^\ell_\pw,\ u\in V^{\ell-1}_\pw,
	\end{equation}
	with $(d_\pw, d^*) = (\nabla_\pw, -\Div)$ for $\ell = 1$ and $(\curl_\pw, \bcurl)$ for $\ell = 2$.
\end{lemma}
\begin{proof}
	Let us first verify Assumption~\ref{ass:patch_duals}: the duality (a) is \eqref{eq:app_duality_Tk} patch by patch, since patch duals and broken functions of different patches have disjoint supports and $\sfT^\ell$ is onto by definition of the spaces $\tV^\ell_k$. A field of $H_0(\Div;\Omega_k)$, resp.\ $H^1_0(\Omega_k)$, extended by zero belongs
	to $H_0(\Div;\Omega)$, resp.\ $H^1_0(\Omega)$, since it has zero normal flux, resp.\ zero trace, on $\partial\Omega_k$; this gives the
	conformity (b), and the dual sequence property (c) follows from \eqref{eq:patch_dual_chain}, the derivatives being computed patch by patch.
	Integration by parts on each patch gives \eqref{eq:ibp_pw}, the boundary terms vanishing for the same reason.
\end{proof}

\subsection{Conforming bases, weights and averages}
\label{sec:conf_bases}

\paragraph{The continuous space $V^0_\cc$.} We use the basis \eqref{eq:app_cont_basis}: 
\begin{itemize}
	\item patch-interior functions $\Lambda^{0,\cc}_{k,\bi} = \Lambda^{0,k}_\bi$, $\bi\in\bcI^0_0$,
	\item edge functions $\Lambda^{0,\cc}_{e,m} = \sum_{k\in\cK(e)}\Lambda^{0,k}_{e,m}$, $0<m<n$, 
	\item vertex functions
	$\Lambda^{0,\cc}_\bfv = \sum_{r\in\ZZ_K}\Lambda^{0,k_r}_{\bm 0}$ (vertex-based parametrization).
\end{itemize}
Given an index $\bj\in\bcI^0$ and a patch $k$, we call $\bj$ a \emph{level-$0$ index} of $\Omega_k$; it is a \emph{vertex index} if $\bj\in\{0,n\}^2$, i.e.\ $\Lambda^{0,k}_\bj = \Lambda^{0,k}_{\bm 0}$
in the vertex-based parametrization of a vertex $\bfv$ of $\Omega_k$, and an \emph{edge index} if exactly one of $j_1, j_2$ lies in $\{0,n\}$, i.e.\
$\Lambda^{0,k}_\bj = \Lambda^{0,k}_{e,m}$ with $0<m<n$ in the edge-based parametrization of an edge $e$ of $\Omega_k$.

\paragraph{The curl-conforming space $V^1_\cc$.} The basis (see \eqref{eq:basis_V1h} below) consists of
\begin{itemize}
	\item patch-interior functions $\bLambda^{1,\cc}_{k,d,\bi} = \bLambda^{1,k}_{d,\bi}$, with vanishing tangential traces on $\partial\Omega_k$, see \eqref{eq:interior_fun_V1},
	\item edge functions $\bLambda^{1,\cc}_{e,m}$, $2\le m\le n-1$, see \eqref{eq:edge_fun_V1},
	\item vertex-adjacent edge functions $\bLambda^{1,\cc}_{e,\bfv}$, one for each vertex $\bfv$ and edge $e\in\cE(\bfv)$, see \eqref{eq:vertex_edge_fun_V1}.
\end{itemize}
The patch-interior functions are the broken functions with vanishing tangential traces,
\begin{equation}\label{eq:interior_fun_V1}
	\bLambda^{1,k}_{d,\bi}, \qquad (d,\bi) \in \bcI^1_0 \coloneqq \{(d,\bi)\in\bcI^1 : 1 \le i_{d'} \le n-1\},
	\quad d' = 3-d.
\end{equation}
We call \emph{normal functions} of an interior edge $e$ the patch-interior functions normal to $e$ next to it, i.e.\ $\bLambda^{1,-}_{2,(m,1)}$
and $\bLambda^{1,+}_{1,(1,m)}$, $1\le m\le n-1$, in the edge-based parametrization: their tangential factor is $\lambda^0_m$, of the level-$0$ index $m$
of $e$, their normal factor is $\lambda^1_1$, and they have a vanishing tangential trace on $e$.
For an edge $e$ and $1 \le m \le n$ we define, in the edge-based parametrization,
\begin{equation}\label{eq:edge_fun_V1}
	\bLambda^{1,\cc}_{e,m} \coloneqq \bLambda^{1,-}_{e,m} + \bLambda^{1,+}_{e,m}
	\qquad (\bLambda^{1,\cc}_{e,m} \coloneqq \bLambda^{1,-}_{e,m} \text{ if } e\subset\partial\Omega).
\end{equation}
Both terms have the tangential trace $\lambda^1_m(t)$ on $e$, so $\bLambda^{1,\cc}_{e,m} \in H(\curl;\Omega)$.
For $m\in\{1,n\}$ the function is attached to a vertex $\bfv$ of $e$. In this case we write it in the vertex-based
parametrization: if $e = e_{q}$ in the numbering around $\bfv$,
\begin{equation}\label{eq:vertex_edge_fun_V1}
	\bLambda^{1,\cc}_{e,\bfv} \coloneqq \bLambda^{1,q-1}_{2,(0,1)} + \bLambda^{1,q}_{1,(1,0)},
\end{equation}
where a term is omitted if the corresponding patch does not exist (boundary edges $e_0$, $e_K$ at a boundary vertex).
It coincides with $\pm\bLambda^{1,\cc}_{e,1}$ or $\pm\bLambda^{1,\cc}_{e,n}$. We keep these \emph{vertex-adjacent} functions
separate from the other edge functions for two reasons. First, the vertex-based parametrization fixes their sign: their tangential trace
on $e$ is $\lambda^1_1$ with $e$ parametrized from $\bfv$, whatever the orientation of $e$, so that the formulas around a vertex, such as
the gradient of the vertex function in \eqref{eq:primal_relations}, carry no orientation signs. Second, they play a different role in the
construction: the edge functions with $2\le m\le n-1$ need no correction, while the vertex-adjacent ones are corrected by chains of
vertex dipoles (see Figures~\ref{fig:star_V1_dirac} and \ref{fig:star_V1_uniform}). The functions
\begin{equation}\label{eq:basis_V1h}
	\{\bLambda^{1,\cc}_{k,d,\bi} : k\in\cK,\, (d,\bi)\in\bcI^1_0\}
	\cup \{\bLambda^{1,\cc}_{e,m} : e \in \cE,\, 2 \le m \le n-1\}
	\cup \{\bLambda^{1,\cc}_{e,\bfv} : \bfv\in\cV,\, e \in \cE(\bfv)\}
\end{equation}
form a basis of $V^1_\cc$. Indeed, every broken function $\bLambda^{1,k}_{d,\bj}$ either has a vanishing
tangential trace on $\partial\Omega_k$, or its tangential trace is $\pm\lambda^1_m$ on exactly one edge of $\Omega_k$;
by Lemma~\ref{lem:app_Hcurl_coeffs} the coefficients of the latter functions in $\bu\in V^1_\cc$ agree on the two sides of every interior edge.

\paragraph{The $L^2$ space $V^2_\cc$.} Since this space has no constraints, we use the broken basis, $\Lambda^{2,\cc}_{k,\bi} = \Lambda^{2,k}_\bi$, $\bi\in\bcI^2$, $k\in\cK$.

\medskip
Every broken basis function is thus a piece of exactly one conforming basis function, with coefficient
$c^\ell_{i,(k,\bj)} = \pm1$ in \eqref{eq:c_coeffs} (always $+1$ for $\ell = 0, 2$). The discrete derivatives
of the conforming functions read
\begin{equation}\label{eq:primal_relations}
	\nabla\Lambda^{0,\cc}_{e,m} = \bLambda^{1,\cc}_{e,m} - \bLambda^{1,\cc}_{e,m+1} - \bLambda^{1,-}_{2,(m,1)} - \bLambda^{1,+}_{1,(1,m)},
	\qquad
	\nabla\Lambda^{0,\cc}_\bfv = -\sum_{e\in\cE(\bfv)}\bLambda^{1,\cc}_{e,\bfv},
	\qquad
	\curl\bLambda^{1,\cc}_{e,m} = \Lambda^{2,-}_{(m,1)} - \Lambda^{2,+}_{(1,m)},
\end{equation}
the first by summing \eqref{eq:app_nabla_kd} over the two patches, and the derivatives of the
patch-interior functions are those of the broken functions. On a boundary edge the terms of the missing patch $k_+$ are absent, and
in the first relation $\bLambda^{1,\cc}_{e,1}$, $\bLambda^{1,\cc}_{e,n}$ stand for $\pm$ the vertex-adjacent functions of the endpoints
\eqref{eq:vertex_edge_fun_V1}. In particular the primal coefficients
\eqref{eq:primal_coeffs} lie in $\{0,\pm1\}$, with a bounded number of nonzero entries per row.

\paragraph{Weights and averages.}

The construction has free weights, like that of \cphs{} (Appendix~\ref{sec:app_main_projections}):
\begin{itemize}
	\item for every edge $e$, weights $\omega^e_k \ge 0$, $k\in\cK(e)$, with $\sum_k \omega^e_k = 1$
	(so $\omega^e_{k_-} = 1$ on a boundary edge);
	\item for every vertex $\bfv$, weights $\omega^\bfv_r \ge 0$, $r\in\ZZ_{K(\bfv)}$, with $\sum_r \omega^\bfv_r = 1$.
\end{itemize}
As noted above, distinct conforming functions have disjoint sets of pieces, and the
coefficients $c^\ell_{i,(k,\bj)} = \sprod{\sfT^\ell_k\Lambda^{\ell,k}_\bj}{\Lambda^{\ell,\cc}_i}$ of \eqref{eq:c_coeffs} lie in $\{0,\pm1\}$ by the exact duality
\eqref{eq:app_duality_Tk}, so that Remark~\ref{rem:weighted_averages} applies. In \eqref{eq:A_weighted} we take $\omega^\ell_{i,(k,\bj)} = 1$ if $\Lambda^{\ell,\cc}_{i}$ is a patch-interior
function (in particular for all of $\ell = 2$), $\omega^\ell_{i,(k,\bj)} = \omega^e_k$ if it is an edge function of $V^0_\cc$ or $V^1_\cc$ attached to $e$
(including the vertex-adjacent ones), and $\omega^0_{i,(k,\bj)} = \omega^\bfv_r$ with $k = k_r$ if it is the vertex function of $\bfv$.
Then \eqref{eq:weights} holds, and the averages \eqref{eq:A_weighted} are the following.

\begin{lemma}[averages]\label{lem:averages}
	The fields
	\begin{align}
		A^0_{k,\bi} &\coloneqq \sfT^0_k\Lambda^{0,k}_\bi,
		\qquad
		A^0_{e,m} \coloneqq \sum_{k\in\cK(e)} \omega^e_k\, \sfT^0_k\Lambda^{0,k}_{e,m},
		\qquad
		A^0_\bfv \coloneqq \sum_{r\in\ZZ_K} \omega^\bfv_r\, \sfT^0_r\Lambda^{0,r}_\bfv,
		\label{eq:A0}
		\\
		A^1_{k,d,\bi} &\coloneqq \sfT^1_k\bLambda^{1,k}_{d,\bi},
		\qquad
		A^{1,e}_m \coloneqq \sum_{k\in\cK(e)} \omega^e_k\, \sfT^1_k\bLambda^{1,k}_{e,m},
		\qquad
		A^{1,e}_\bfv \coloneqq \omega^e_{q-1}\, \sfT^1_{q-1}\bLambda^{1,q-1}_{2,(0,1)} + \omega^e_{q}\, \sfT^1_{q}\bLambda^{1,q}_{1,(1,0)},
		\label{eq:A1}
		\\
		A^2_{k,\bi} &\coloneqq \sfT^2_k\Lambda^{2,k}_\bi,
		\label{eq:A2}
	\end{align}
	(with $e = e_q$ around $\bfv$ in \eqref{eq:A1}, 
	$\omega^e_{q-1} = \omega^e_{k_{q-1}}$ and $\omega^e_q = \omega^e_{k_q}$ 
	being its two edge weights in the vertex-based indexing,
	with the same convention as in \eqref{eq:vertex_edge_fun_V1} for 
	boundary edges $e_0$, $e_K$)
	satisfy Assumption~\ref{ass:initial_duals} and (L1), (L2) of Assumption~\ref{ass:locality}.
\end{lemma}
\begin{proof}
	The biorthogonality \eqref{eq:A_biorth} follows from Remark~\ref{rem:weighted_averages}: the signs in \eqref{eq:edge_fun_V1},
	\eqref{eq:vertex_edge_fun_V1} are those of \eqref{eq:A1}, and the weights of the pieces sum to $1$.
	Each average has at most $\max(2, K(\bfv))$ pieces, with coefficients in $[0,1]$, and
	by \eqref{eq:patch_dual_chain} its derivative is a combination of at most $4\max(2,K(\bfv))$ patch duals of the lower level,
	with coefficients in $[-1,1]$, all attached to the indices linked by \eqref{eq:patch_dual_chain} to those of the pieces of $\Lambda^{\ell,\cc}_i$. With the supports and bounds
	\eqref{eq:patch_dual_bounds} and the bounded valence \eqref{eq:app_valence}, this is (L1); (L2) holds by \eqref{eq:primal_relations}.
\end{proof}

\begin{figure}[ht]
	\centering
	\includegraphics[width=0.66\textwidth]{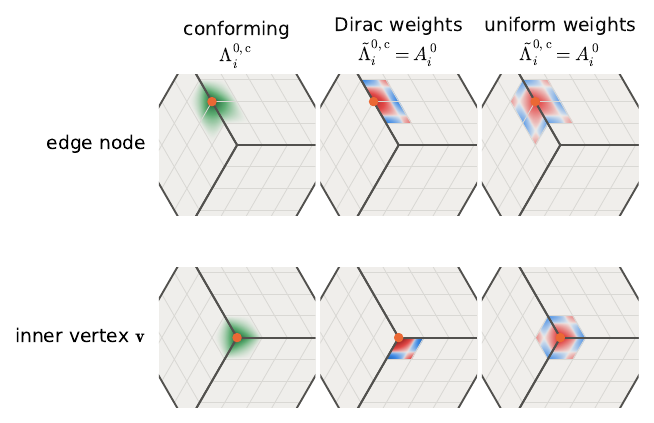}
	\caption{Conforming functions $\Lambda^{0,\cc}_i$ (in green) and dual functions (in red-blue) $\tilde\Lambda^{0,\cc}_i = A^0_i$ on the $3$-patch star, with Dirac (centre) and uniform
	(right) weights: the middle node of the interior edge $e_1$, between $\Omega_{k_0}$ and $\Omega_{k_1}$, and the inner vertex
	$\bfv$. The dual functions are averages of the patch duals $\sfT^0_k\Lambda^{0,k}_\bj$ of the broken functions that form $\Lambda^{0,\cc}_{i}$; with Dirac
	weights, they are the patch dual of the piece on $\Omega_{k_-(e_1)} = \Omega_{k_0}$, resp.\ the corner dual of $\Omega_{k_2}$.}
	\label{fig:W0}
\end{figure}

Each $A^\ell_i$ is thus a weighted average of the patch duals of the broken pieces of $\Lambda^{\ell,\cc}_{i}$. At the level $0$ the rule
\eqref{eq:corrected_duals} involves no correction, so that the dual functions of $V^0_\cc$ are the averages themselves,
\begin{equation}\label{eq:W0}
	\tilde\Lambda^{0,\cc}_i = A^0_i, \qquad i\in\cN^0,
\end{equation}
see Figure~\ref{fig:W0}. At the levels $1$ and $2$ the averages are corrected by the jump derivative and Poincar\'e operators constructed in the next sections.

\subsection{Jump spaces}
\label{sec:jumps}

By \eqref{eq:J_explicit}, the jump derivatives of the averages are $J^{\ell-1}_i = d^*A^\ell_i - \sum_j\sfD^\ell_{ij}A^{\ell-1}_j$, and they
belong to the jump spaces $\tcJ^{\ell-1} = \tV^{\ell-1}_\pw \cap (V^{\ell-1}_\cc)^\perp$ 
by \eqref{eq:J_def}. 
We note that neither the explicit form of the $J^{\ell-1}_i$ nor the jump derivative operator $\sfJ^{\ell-1}$ is needed for Theorem~\ref{thm:matching}.
The jump \emph{spaces}, on the other hand, are the domains of the Poincar\'e operators and their structural properties are what our construction is built on:
we describe them now.

These (dual) jump spaces 
are spanned by differences of patch duals across the interfaces.
For an interior edge $e$, we define the \emph{scalar edge jumps} (in $\tV^0_\pw$) and the \emph{edge tangential jumps} (in $\tV^1_\pw$)
\begin{equation}\label{eq:jumps_def}
	[\sfT^0\Lambda^{0,\bullet}_{e,m}]_e \coloneqq 
	\sfT^0_+\Lambda^{0,+}_{e,m} - \sfT^0_-\Lambda^{0,-}_{e,m} \quad (0\le m\le n),
	\qquad
	[\sfT^1\bLambda^{1,\bullet}_{e,m}]_e \coloneqq \sfT^1_+\bLambda^{1,+}_{e,m} - \sfT^1_-\bLambda^{1,-}_{e,m} \quad (1\le m\le n),
\end{equation}
where the bullet represents the two patches around $e$ (using an edge-based parametrization): the bracket is the difference across $e$ of the patch duals of the broken
functions $\Lambda^{0,k}_{e,m}$, resp.\ $\bLambda^{1,k}_{e,m}$, $k\in\cK(e)$.
These broken functions are the pieces of the conforming functions attached to $e$: in the first case the edge function
$\Lambda^{0,\cc}_{e,m}$ for $0<m<n$, and for $m\in\{0,n\}$ the vertex function of the corresponding endpoint, in which case we also call
the scalar edge jump $[\sfT^0\Lambda^{0,\bullet}_{e,m}]_e$ a \emph{corner jump}; in the second case the edge functions \eqref{eq:edge_fun_V1}, including the
vertex-adjacent ones. Exchanging the roles of the two
patches changes the sign of a scalar jump; it leaves a tangential jump unchanged, since it also reverses the tangent of $e$, hence the
signs of the broken pieces $\bLambda^{1,\pm}_{e,m}$ (the indices being reversed in both cases). 

Around a vertex $\bfv$ we may use the
same bracket in the vertex-based parametrization, which is an edge-based parametrization of each $e_{r+1}$ where $\Omega_{k_r}$ plays the
role of $\Omega_+$ (see Section~\ref{sec:frames}): this leads to rewriting 
a \emph{corner jump} across $e_{r+1}$ as 
\begin{equation}\label{eq:corner_jump}
	[\sfT^0\Lambda^{0,\bullet}_\bfv]_{e_{r+1}} \coloneqq \sfT^0_r\Lambda^{0,r}_\bfv - \sfT^0_{r+1}\Lambda^{0,r+1}_\bfv
	= \epsilon^{e}_{k_r}\,[\sfT^0\Lambda^{0,\bullet}_{e,i^{e}(\bfv)}]_{e}
	, \qquad e = e_{r+1} 
\end{equation}
where $i^e(\bfv)\in\{0,n\}$ is the index of $\bfv$ on $e$, in its own parametrization. Note that the two brackets in \eqref{eq:corner_jump} are taken with different
orientations of $e_{r+1}$, which are not indicated by the subscript $e$ or $e_{r+1}$ but by the broken functions inside: a bracket of the
pieces $\Lambda^{0,\bullet}_\bfv$ of a vertex function is taken in the vertex-based parametrization, with $\Omega_{k_r}$ counted positively,
and a bracket of the pieces $\Lambda^{0,\bullet}_{e,m}$ of an edge index in the edge-based parametrization of $e$, with $\Omega_{k_+(e)}$
counted positively. The sign $\epsilon^{e_{r+1}}_{k_r}$ converts the former into the latter, see \eqref{eq:epsilon}.

\begin{lemma}[expansion of the jumps]\label{lem:jumps}
	A field $v\in\tV^\ell_\pw$ belongs to $\tcJ^\ell$ if and only if, in its expansion in the patch duals,
	\begin{equation}\label{eq:jump_expansion_pw}
		v = \sum_{(k,\bj)}\sprod{v}{\Lambda^{\ell,k}_\bj}\,\sfT^\ell_k\Lambda^{\ell,k}_\bj
	\end{equation}
	(which follows from the exact duality \eqref{eq:app_duality_Tk}),
	the coefficients of the pieces of each conforming basis function
	$\Lambda^{\ell,\cc}_i$, weighted by the coefficients $c^\ell_{i,(k,\bj)}$ of \eqref{eq:c_coeffs}, sum to zero, i.e.
	\begin{equation} \label{eq:sum_0}
		v \in \tcJ^\ell
		\quad \iff \quad 
		\sum_{(k,\bj) \in \cN^\ell_\pw} c^\ell_{i,(k,\bj)}\sprod{v}{\Lambda^{\ell,k}_\bj}
		= 0 \quad (\forall \ i) .
	\end{equation}
	Consequently:
	\begin{enumerate}[(a)]
		\item every $v\in\tcJ^0$ has a unique expansion in scalar jumps
		\begin{equation}\label{eq:jump_expansion_0}
			v = \sum_{e\in\cE_{\rm int}}\sum_{0<m<n} v^0_{e,m}\,[\sfT^0\Lambda^{0,\bullet}_{e,m}]_e
			+ \sum_{\bfv\in\cV}\sum_{r=0}^{K-2} v^0_{\bfv,r}\,[\sfT^0\Lambda^{0,\bullet}_\bfv]_{e_{r+1}},
		\end{equation}
		with $v^0_{e,m} = \sprod{v}{\Lambda^{0,+}_{e,m}} = -\sprod{v}{\Lambda^{0,-}_{e,m}}$ ($\pm$ referring to $k_\pm(e)$) and
		$v^0_{\bfv,r} = \sum_{t=0}^{r}\sprod{v}{\Lambda^{0,k_t}_{\bm 0}}$, where $\cE_{\rm int}$ is the set of interior edges and $K = K(\bfv)$.
		At a boundary vertex, $e_1,\dots,e_{K-1}$ are the interior edges; at an inner vertex, they are all the edges except
		$e_0 = e_K$, which we call the \emph{cut};
		\item every $v\in\tcJ^1$ has a unique expansion in tangential jumps
		\begin{equation}\label{eq:jump_expansion_1}
			v = \sum_{e\in\cE_{\rm int}}\sum_{1\le m\le n} v^1_{e,m}\,[\sfT^1\bLambda^{1,\bullet}_{e,m}]_e,
			\qquad v^1_{e,m} = \sprod{v}{\bLambda^{1,+}_{e,m}} = -\sprod{v}{\bLambda^{1,-}_{e,m}} .
		\end{equation}
	\end{enumerate}
	Conversely, every combination of the form \eqref{eq:jump_expansion_0}, resp.\ \eqref{eq:jump_expansion_1}, with arbitrary
	coefficients, belongs to $\tcJ^0$, resp.\ $\tcJ^1$: the jumps in these expansions form bases of the jump spaces.
\end{lemma}
\begin{proof}
	Using \eqref{eq:c_coeffs}, we see that the sum in \eqref{eq:sum_0}
	corresponds to $\sprod{v}{\Lambda^{\ell,\cc}_i}$.
	The equivalence thus follows from the characterization 
	$\tcJ^\ell = \tV^\ell_\pw \cap (V^\ell_\cc)^\perp$ of the 
	jump spaces \eqref{eq:jump_spaces}.
	As a result, we can argue as follows:
	(a) A conforming function of $V^0_\cc$ has one piece (patch-interior indices and indices of boundary edges), two (edge indices of an
	interior edge) or $K(\bfv)$ (vertex functions), all with the sign $+1$. The coefficients of the first kind vanish, those
	of the second kind are opposite, which gives the edge jumps with $0<m<n$, and those of the third kind sum to zero:
	$\sum_{t\in\ZZ_K}\sprod{v}{\Lambda^{0,k_t}_{\bm0}} = \sprod{v}{\Lambda^{0,\cc}_\bfv} = 0$, i.e.\ $v^0_{\bfv,K-1} = 0$.
	Summing by parts with $v^0_{\bfv,-1}\coloneqq 0$, the vertex part is
	$\sum_{t=0}^{K-1}\big(v^0_{\bfv,t} - v^0_{\bfv,t-1}\big)\sfT^0_t\Lambda^{0,t}_\bfv = \sum_{r=0}^{K-2}v^0_{\bfv,r}\big(\sfT^0_r\Lambda^{0,r}_\bfv - \sfT^0_{r+1}\Lambda^{0,r+1}_\bfv\big)$,
	and $\sfT^0_r\Lambda^{0,r}_\bfv - \sfT^0_{r+1}\Lambda^{0,r+1}_\bfv = [\sfT^0\Lambda^{0,\bullet}_\bfv]_{e_{r+1}}$ by \eqref{eq:corner_jump}.
	The expansion is unique: the patch duals are linearly independent by \eqref{eq:app_duality_Tk}, each edge jump and the corner jumps
	at each vertex involve pairwise disjoint sets of them, and at each vertex $\sfT^0_0\Lambda^{0,0}_\bfv$ appears only in the corner
	jump across $e_1$, so that by induction the $K-1$ corner jumps across $e_1,\dots,e_{K-1}$ are linearly independent.
	(b) Only the edge functions \eqref{eq:edge_fun_V1}, \eqref{eq:vertex_edge_fun_V1} of interior edges have two pieces, with equal signs,
	so the coefficients of $v$ on the two pieces are opposite, which gives the tangential jumps. The terms
	$v^1_{e,m}[\sfT^1\bLambda^{1,\bullet}_{e,m}]_e$ do not depend on the orientation of $e$: reversing it leaves the jump unchanged and maps
	$v^1_{e,m}$ to $v^1_{e,n+1-m}$. The expansion is unique, since the tangential jumps involve pairwise disjoint pairs of patch duals.

	Conversely, each jump in \eqref{eq:jump_expansion_0} and \eqref{eq:jump_expansion_1} is the difference of the patch duals of two
	pieces of the same conforming function (an edge or vertex function of $V^0_\cc$, resp.\ an edge function of $V^1_\cc$), which have equal
	coefficients $c^\ell = \pm1$ in \eqref{eq:c_coeffs}. The weighted sum \eqref{eq:sum_0} is thus $c^\ell - c^\ell = 0$ for this function,
	and $0$ for the other conforming functions, whose pieces are different; hence the jump belongs to $\tcJ^\ell$, and so does every
	linear combination of jumps.
\end{proof}

Note that at an inner vertex, the corner jump across the cut 
$e_0 = e_K$ is not independent of the others, 
indeed the corner jumps form a full turn:
\begin{equation}\label{eq:full_turn}
	\sum_{r\in\ZZ_K}[\sfT^0\Lambda^{0,\bullet}_\bfv]_{e_{r+1}} = \sum_{r\in\ZZ_K}\big(\sfT^0_r\Lambda^{0,r}_\bfv - \sfT^0_{r+1}\Lambda^{0,r+1}_\bfv\big) = 0.
\end{equation}
In particular a corner jump combination has several expressions in the $K$ corner jumps around $\bfv$; the expansion \eqref{eq:jump_expansion_0} is unique because it leaves out the jump across the cut. See also Remark~\ref{rem:cut}.

\subsection{Interface fields and local Poincar\'e operators}
\label{sec:interface_fields}

In this section we build the \emph{interface fields}, from which the Poincar\'e operators of Section~\ref{sec:poincare} will be
assembled: conforming fields, orthogonal to the primal broken spaces, which are local \emph{potentials} of the jumps of
Section~\ref{sec:jumps} (the dipoles), or, up to sign, of a full turn of vertex dipoles (the monopoles), see Lemma~\ref{lem:dipoles} below. They are obtained by integration across the interfaces, in the normal variable, which amounts to
replacing the interface factor $\theta_0$ of the patch duals by the antiderivative factor $\bar\theta_0$ introduced in
Section~\ref{sec:frames}.

Let $e$ be an interior edge with patches $k_-(e)$ and $k_+(e)$, in the edge-based parametrization. On each of the two patches we write $s$ for the
logical coordinate normal to $e$ ($s = 0$ on $e$) and $t$ for the tangential one, i.e.\ $(s,t) = (\hx_2,\hx_1)$ on $\Omega_-$ and
$(s,t) = (\hx_1,\hx_2)$ on $\Omega_+$, so that $t$ is the common parametrization of $e$; $\be_s$, $\be_t$ are the corresponding logical
unit vectors, and $\pm$ refers to $k_\pm(e)$. The patch duals attached to the level-$0$ and level-$1$ indices of $e$ have the interface factor
$\theta_0(s)$ as normal factor: by \eqref{eq:patch_duals_products},
\begin{equation}\label{eq:duals_on_e}
	\sfT^0_{\pm}\Lambda^{0,\pm}_{e,m} = \tcF^0_\pm\big(\theta_0(s)\,\theta_m(t)\big),
	\qquad
	\sfT^1_\pm\bLambda^{1,\pm}_{e,m} = \tcF^1_\pm\big(\be_t\,\theta_0(s)\,\Delta\bar\theta_m(t)\big).
\end{equation}
\paragraph{The local Poincar\'e operator across an edge.}
We consider the dual fields on $\Omega_k$, $k\in\cK(e)$, of one of the two forms
\begin{equation} \label{eq:Yk_touching_e}
	Y^k = \tcF^0_k\big(\theta_0(s)\,X(t)\big) \quad\text{(scalar case)},
	\qquad
	\bs Y^k = \tcF^1_k\big(\be_t\,\theta_0(s)\,X(t)\big) \quad\text{(tangential case)},
\end{equation}
with a univariate function $X\in L^2(0,1)$ in the scalar case, resp.\ $X\in H^1(0,1)$ in the tangential case: by \eqref{eq:duals_on_e}, the patch duals of the level-$0$ and level-$1$ indices of $e$ are of this
form, with $X = \theta_m$, resp.\ $X = \Delta\bar\theta_m$. The \emph{one-sided Poincar\'e operator} $\sfH_{e,k}$ of $\Omega_k$ across $e$ replaces the normal
factor $\theta_0(s)$ by the antiderivative factor $\bar\theta_0(s)$,
\begin{equation}\label{eq:H_edge_onesided}
	\sfH_{e,k}\,\tcF^0_k\big(\theta_0(s)\,X(t)\big) \coloneqq \tcF^1_k\big(\be_s\,\bar\theta_0(s)\,X(t)\big),
	\qquad
	\sfH_{e,k}\,\tcF^1_k\big(\be_t\,\theta_0(s)\,X(t)\big) \coloneqq \epsilon^e_k\,\tcF^2_k\big(\bar\theta_0(s)\,X(t)\big),
\end{equation}
with the orientation sign \eqref{eq:epsilon} of the frame $(s,t)$, and the \emph{local Poincar\'e operator} across $e$ acts on the
\emph{jumps} $[Y]_e \coloneqq Y^+ - Y^-$ of two scalar fields of the form \eqref{eq:Yk_touching_e} on the two sides by
\begin{equation}\label{eq:H_edge}
	\sfH_e[Y]_e \coloneqq \sfH_{e,+}Y^+ - \sfH_{e,-}Y^-,
\end{equation}
and likewise on the jumps $[\bs Y]_e \coloneqq \bs Y^+ - \bs Y^-$ of two tangential fields.
A scalar jump is thus mapped to a vector field, and a tangential jump to a scalar field. 
We call $\sfH_e[Y]_e$ the \emph{local potential} of the jump $[Y]_e$, and $\sfH_{e,k}Y^k$ the \emph{one-sided potential} of $Y^k$
(and likewise for tangential fields $\bs Y^k$). 
The one-sided operators do not depend on the orientation of $e$: reversing $t$ changes the signs of $\be_t$, 
of the associated tangential factor $X$, and of $\epsilon^e_k$, so that $\epsilon^e_k X$ is unchanged. 
In particular, exchanging the roles of the two patches changes the sign of both the 
jumps and their local potentials. 

The local potentials are explicit in a single parametrization of the edge domain. Since $F_+(0,t) = F_-(t,0)$, the map $F$ defined
piecewise by $F(\sigma,t) \coloneqq F_+(\sigma,t)$ for $\sigma\ge0$ and $F(\sigma,t) \coloneqq F_-(t,-\sigma)$ for $\sigma\le0$ parametrizes
$\Omega(e)$ by $[-1,1]\times[0,1]$: the extended normal variable $\sigma$ equals $s$ on $\Omega_+$ and $-s$ on $\Omega_-$. On $\Omega_-$
the change of variables $(\sigma,t)\mapsto(\hx_1,\hx_2) = (t,-\sigma)$ is a rotation, which maps $\be_\sigma$, $\be_t$ to $-\be_s$, $\be_t$.
Hence the pushforwards $\tcF^\ell_F$, defined on each half, preserve the orientation on both halves, and no orientation sign appears:
the minus sign of the $\Omega_-$ term in \eqref{eq:H_edge} cancels that of $\be_s$ in the scalar case, and $\epsilon^e_-$ in the
tangential case. For jumps with the same tangential factor $X$ on both sides, the logical jumps and local potentials
(the pullbacks by $\tcF^\ell_F$) are then, with $\theta_0$ extended by $0$ outside $[0,1]$,
\begin{equation}\label{eq:H_edge_single}
	\begin{aligned}
		[\hat Y]_e &= \big(\theta_0(\sigma) - \theta_0(-\sigma)\big)X(t),
		&\qquad
		\widehat{\sfH_e[Y]_e} &= \be_\sigma\int_\sigma^1[\hat Y]_e(\sigma',t)\,\mathrm d\sigma' = \be_\sigma\,\bar\theta_0(|\sigma|)\,X(t),
		\\
		[\hat{\bs Y}]_e &= \be_t\big(\theta_0(\sigma) - \theta_0(-\sigma)\big)X(t),
		&\qquad
		\widehat{\sfH_e[\bs Y]_e} &= \int_\sigma^1\be_t\cdot[\hat{\bs Y}]_e(\sigma',t)\,\mathrm d\sigma' = \bar\theta_0(|\sigma|)\,X(t),
	\end{aligned}
\end{equation}
for $(\sigma,t) \in [-1,1] \times [0,1]$, by $\bar\theta_0 = \int_\cdot^1\theta_0$ and $\int_0^1\theta_0 = 1$. The local potential thus integrates the jump in the normal direction,
across the interface, from the far side $\sigma = 1$ of $\Omega_+$; since the logical jumps are odd in $\sigma$, this is also minus the
integral from the far side $\sigma = -1$ of $\Omega_-$.

The jumps \eqref{eq:jumps_def}--\eqref{eq:corner_jump} have the \emph{same} tangential factor on both sides; in Section~\ref{sec:nonmatching} the
two sides will have different ones, which is why the lemma below is stated side by side.

\begin{lemma}[local Poincar\'e operator]\label{lem:H_edge}
	Let $Y^k$, resp.\ $\bs Y^k$, be of the form \eqref{eq:Yk_touching_e} on $\Omega_k$, $k\in\cK(e)$, with the tangential factor $X$.
	\begin{enumerate}[(a)]
		\item In the scalar case, the normal flux of $\sfH_{e,k}Y^k$ vanishes on $\partial\Omega_k\setminus e$, and on $e$ its normal component
		pointing into $\Omega_k$ is $X$, in the logical variables (i.e.\ per unit of the parameter $t$ of $e$). In the tangential case, the trace of $\sfH_{e,k}\bs Y^k$ is $\epsilon^e_kX$ on $e$, and it vanishes on
		$\partial\Omega_k\setminus e$ if $X(0) = X(1) = 0$. Consequently, if $[Y]_e$, resp.\ $[\bs Y]_e$, is a jump whose two sides have the same tangential
		factor, then 
		\begin{equation} \label{eq:conf_H_edge}
			\sfH_e[Y]_e\in H_0(\Div;\Omega(e)), 
			\qquad \text{resp.} \qquad
			\sfH_e[\bs Y]_e \in \begin{cases}				
				H^1_0(\Omega(e)) & \text{ if } X(0) = X(1) = 0,
				\\
				H^1(\Omega(e)) & \text{ otherwise}.
			\end{cases}
		\end{equation}
		\item $\sfH_{e,k}Y^k\perp V^1_k$ in the scalar case, and $\sfH_{e,k}\bs Y^k\perp V^2_k$ in the tangential case.
		\item In the scalar, resp. tangential case, we have 
		\begin{equation} \label{eq:div_curl_Hk}
			-\Div\sfH_{e,k}Y^k = Y^k,
			\qquad \text{resp.} \qquad 
			\bcurl\sfH_{e,k}\bs Y^k = \bs Y^k - \sfH_{e,k}(-\Div \bs Y^k)
		\qquad \text{on} \quad \Omega_k,
		\end{equation} 
		where $-\Div \bs Y^k = \tcF^0_k\big(\theta_0(s)\,(-X'(t))\big)$ is of the form \eqref{eq:Yk_touching_e} (scalar case) with the tangential factor $-X'$.
		Hence, if $[Y]_e$, resp. $[\bs Y]_e$, is a jump whose two sides have the same tangential factor, 
		then \eqref{eq:conf_H_edge} holds 
		and the one-sided identities \eqref{eq:div_curl_Hk} give 
		\begin{equation} \label{eq:div_curl_He_jump}
		-\Div\sfH_e[Y]_e = [Y]_e
		\qquad \text{and} \qquad 
		\bcurl\sfH_e[\bs Y]_e = [\bs Y]_e - \sfH_e(-\Div [\bs Y]_e)
		\qquad \text{on} \quad \Omega(e),
		\end{equation} 
		where $-\Div[\bs Y]_e = [-\Div\bs Y]_e$ is a scalar jump with the same tangential factor $-X'$ on both sides.
		In short, $d^*\sfH_e + \sfH_e d^* = I$ holds on such jumps, with $d^* = -\Div$, $\bcurl$.
		\item $\sfH_{e,k}Y^k$, resp.\ $\sfH_{e,k}\bs Y^k$, is supported in the cells of $\Omega_k$ adjacent to $e$ along $\supp X$ (one layer), and
		$\norm{\sfH_{e,k}Y^k}_{L^2}\le Ch\norm{Y^k}_{L^2}$, resp.\ $\norm{\sfH_{e,k}\bs Y^k}_{L^2}\le Ch\norm{\bs Y^k}_{L^2}$.
	\end{enumerate}
\end{lemma}
\begin{proof}
	We work in the logical variables of $\Omega_k$, and use the fact that the pushforwards commute with the operators by \eqref{eq:app_comm_pushforward}, $\tcF^1_k$ preserves the normal fluxes, $\tcF^2_k$ the traces, and the pairings are also preserved,
	i.e., $\sprod{\tcF^\ell_k\hat v}{\cF^\ell_k\hat u} = \sprod{\hat v}{\hat u}$.

	(a) Since $\bar\theta_0(0) = 1$ and $\bar\theta_0(1) = 0$, the normal flux of $\be_s\,\bar\theta_0\otimes X$ on $e = \{s = 0\}$ is $X$,
	and it vanishes on $\{s = 1\}$ and on $\{t\in\{0,1\}\}$, where $\be_s$ is tangential; likewise $\bar\theta_0\otimes X$ has the trace $X$ on
	$e$ and vanishes on the three other edges if $X(0) = X(1) = 0$. For a jump with the same factor on both sides, the normal components
	in the direction from $\Omega_-$ to $\Omega_+$ are $X$ from both sides, and the traces are $\epsilon^e_+X = X$ and $-\epsilon^e_-X = X$.

	(b) The normal component of a field of $V^1_k$, resp.\ a field of $V^2_k$, has a factor $\lambda^1_j(s)$, and $\bar\theta_0\perp\VV^1$
	(Lemma~\ref{lem:app_theta_bar}).

	(c) Using the commutation properties \eqref{eq:app_comm_pushforward} and $\bar\theta_0' = -\theta_0$, we compute
	for the scalar case of \eqref{eq:H_edge_onesided}
	\begin{equation*}
		-\Div\sfH_{e,k}Y^k
		= -\Div\tcF^1_k\big(\be_s\,\bar\theta_0\otimes X\big)
		= \tcF^0_k\big(-\partial_s(\bar\theta_0\otimes X)\big)
		= \tcF^0_k\big(\theta_0\otimes X\big)
		= Y^k,
	\end{equation*}
	and for the tangential case, using $\widehat\bcurl = \epsilon^e_k(- \be_t\partial_s + \be_s\partial_t)$ in the
	frame $(s,t)$, we obtain
	\begin{equation*}		
		\begin{aligned}	
		\bcurl\sfH_{e,k}\bs Y^k
		&= \epsilon^e_k\,\bcurl\tcF^2_k\big(\bar\theta_0\otimes X\big)
		= \epsilon^e_k\,\tcF^1_k\widehat\bcurl\big(\bar\theta_0\otimes X\big)
		= \tcF^1_k\big(\be_t\,\theta_0\otimes X + \be_s\,\bar\theta_0\otimes X'\big)
		\\
		&= \bs Y^k - \tcF^1_k\big(\be_s\,\bar\theta_0\otimes(-X')\big)
		= \bs Y^k - \sfH_{e,k}\tcF^0_k\big(\theta_0\otimes(-X')\big)
		= \bs Y^k - \sfH_{e,k}(-\Div\bs Y^k),
		\end{aligned}
	\end{equation*}
	where the last equality uses $-\Div\bs Y^k = \tcF^0_k\big(-\hDiv(\be_t\,\theta_0\otimes X)\big) = \tcF^0_k\big(\theta_0\otimes(-X')\big)$. This shows \eqref{eq:div_curl_Hk}, and \eqref{eq:div_curl_He_jump} follows
	from the conformity \eqref{eq:conf_H_edge}.

	(d) The support of $\bar\theta_0$ is the first cell in the normal direction. In logical variables
	$\norm{\bar\theta_0\otimes X} = \norm{\bar\theta_0}\norm{X}$ and $\norm{\theta_0\otimes X} = \norm{\theta_0}\norm{X}$, with
	$\norm{\bar\theta_0}\le C\hat h^{1/2}$ and $\norm{\theta_0}\ge c\hat h^{-1/2}$ by \eqref{eq:app_theta_bounds} and $\int_0^1\theta_0 = 1$; the
	pushforwards change the $L^2$ norms by the factors of \eqref{eq:app_L2_pushforward}, which produce the physical $h$.
\end{proof}

With the notation \eqref{eq:app_Theta_perp} and $\Theta^{2,k}_\bi = \tcF^2_k(\bar\theta_{i_1}\otimes\bar\theta_{i_2})$ of the
appendix, the one-sided Poincar\'e operators map the patch duals \eqref{eq:duals_on_e} to
\begin{equation}\label{eq:normal_integration}
	\sfH_{e,\pm}\sfT^0_\pm\Lambda^{0,\pm}_{e,m} = \bTheta^{1,\pm}_{\perp,m},
	\qquad
	\begin{cases}
		\sfH_{e,-}\sfT^1_-\bLambda^{1,-}_{e,m}
			= -\big(\Theta^{2,-}_{(m,0)} - \Theta^{2,-}_{(m-1,0)}\big),
		\\[5pt]
		\sfH_{e,+}\sfT^1_+\bLambda^{1,+}_{e,m}
			= \Theta^{2,+}_{(0,m)} - \Theta^{2,+}_{(0,m-1)} .
	\end{cases}
\end{equation}
The interface fields are the following.

\begin{definition}[interface fields: dipoles and monopoles]\label{def:dipoles}
	$~$
	\begin{enumerate}[(a)]
		\item For an interior edge $e$, the \emph{vector edge dipole} is the local potential of the scalar edge jump,
		\begin{equation}\label{eq:dipoles_explicit}
			\bm\Upsilon^{1,e}_m \coloneqq \sfH_e[\sfT^0\Lambda^{0,\bullet}_{e,m}]_e = \bTheta^{1,+}_{\perp,m} - \bTheta^{1,-}_{\perp,m} , \qquad 0\le m\le n,
		\end{equation}
		and the \emph{scalar edge dipole} is the local potential of the tangential jump,
		\begin{equation}\label{eq:scalar_dipole}
			\Upsilon^{2,e}_m \coloneqq \sfH_e[\sfT^1\bLambda^{1,\bullet}_{e,m}]_e
			= \big(\Theta^{2,+}_{(0,m)} - \Theta^{2,+}_{(0,m-1)}\big) + \big(\Theta^{2,-}_{(m,0)} - \Theta^{2,-}_{(m-1,0)}\big),
			\qquad 1\le m\le n,
		\end{equation}
		where the explicit forms follow from \eqref{eq:normal_integration}; in the second one the two sides are added and not
		subtracted, because the orientation of the frame $(s,t)$ is $\epsilon^e_\pm = \pm1$,
		see \eqref{eq:curl_scalar_dipole} below.
		\item For a vertex $\bfv$ and an interior edge $e_{r+1}$ around $\bfv$, the \emph{vertex dipole} is the local potential of the corner
		jump \eqref{eq:corner_jump} across $e_{r+1}$, in the vertex-based parametrization:
		\begin{equation}\label{eq:vertex_dipole}
			\bm\Upsilon^{1,\bfv}_{r+1,0} \coloneqq \sfH_{e_{r+1}}[\sfT^0\Lambda^{0,\bullet}_\bfv]_{e_{r+1}}
			= \bTheta^{1,r}_{1,\bfv} - \bTheta^{1,r+1}_{2,\bfv}
			= \epsilon^{e}_{k_r}\,\bm\Upsilon^{1,e}_{i^e(\bfv)}, \qquad e = e_{r+1} .
		\end{equation}
		\item For an inner vertex $\bfv$, the \emph{vertex monopole} is obtained from the corner duals
		$\sfT^0_r\Lambda^{0,r}_\bfv = \tcF^0_{k_r}(\theta_0\otimes\theta_0)$ by integrating across both edges of each patch:
		\begin{equation}\label{eq:monopole_def}
			M^{2,\bfv} \coloneqq \sum_{r\in\ZZ_K}\Theta^{2,r}_\bfv,
			\qquad \Theta^{2,r}_\bfv = \tcF^2_{k_r}\big(\bar\theta_0\otimes\bar\theta_0\big)
		\end{equation}
		(in the vertex-based parametrization), i.e.\ $M^{2,\bfv} = \sum_{r\in\ZZ_K}\sfH_{e_{r+1},k_r}\sfH_{e_r,k_r}\sfT^0_r\Lambda^{0,r}_\bfv$, where
		$\Omega_{k_r}$ is $\Omega_-$ for $e_r$ and $\Omega_+$ for $e_{r+1}$; it is related to the function $\Xi^{e,\bfv,+}$ of \eqref{eq:app_Xi_ev} by $\Xi^{e,\bfv,+} = \sigma^{e,\bfv}M^{2,\bfv}$.
		Unlike the dipoles, the monopole is not the local potential of a jump: 
		it will provide the potential of a full turn
		of vertex dipoles needed in the
		homotopy identities at the cut (Remark~\ref{rem:cut}).
	\end{enumerate}
\end{definition}

Since $\sfH_{e,k}$ only acts on the normal factor, $\sfH_e[Y]_e$ changes sign with $[Y]_e$ when the roles of the two patches are
exchanged. Applying $\sfH_{e_{r+1}}$ to \eqref{eq:corner_jump} thus gives the second equality in \eqref{eq:vertex_dipole}.

\begin{lemma}[properties of the interface fields]\label{lem:dipoles}
	$~$ 
	\begin{enumerate}[(a)]
		\item $\bm\Upsilon^{1,e}_m \in H_0(\Div;\Omega(e))$, $\bm\Upsilon^{1,e}_m \perp V^1_\pw$ and
		\begin{equation}\label{eq:div_dipole}
			-\Div \bm\Upsilon^{1,e}_m = [\sfT^0\Lambda^{0,\bullet}_{e,m}]_e,
			\quad \text{in particular} \quad  
		-\Div\bm\Upsilon^{1,\bfv}_{r+1,0} = [\sfT^0\Lambda^{0,\bullet}_\bfv]_{e_{r+1}} = \sfT^0_r\Lambda^{0,r}_\bfv - \sfT^0_{r+1}\Lambda^{0,r+1}_\bfv.			
		\end{equation}

		\item $\Upsilon^{2,e}_m \in H^1_0(\Omega(e))$, $\Upsilon^{2,e}_m \perp V^2_\pw$ and
		\begin{equation}\label{eq:curl_scalar_dipole}
			\bcurl \Upsilon^{2,e}_m = [\sfT^1\bLambda^{1,\bullet}_{e,m}]_e - \big(\bm\Upsilon^{1,e}_m - \bm\Upsilon^{1,e}_{m-1}\big).
		\end{equation}

		\item $M^{2,\bfv} \in H^1_0(\Omega(\bfv))$, $M^{2,\bfv} \perp V^2_\pw$ and
		\begin{equation}\label{eq:curl_monopole}
		\bcurl M^{2,\bfv} = -\sum_{r\in\ZZ_K} \bm\Upsilon^{1,\bfv}_{r+1,0}	
		\end{equation}
		i.e., the curl of a monopole is a full turn of vertex dipoles.

		\item The vector dipole $\bm\Upsilon^{1,e}_m$ is supported in $\supp\Lambda^{0,+}_{e,m}\cup\supp\Lambda^{0,-}_{e,m}$, the scalar dipole
		$\Upsilon^{2,e}_m$ in a bounded neighbourhood of $\supp\bLambda^{1,+}_{e,m}\cup\supp\bLambda^{1,-}_{e,m}$, and the monopole
		$M^{2,\bfv}$ in the $K(\bfv)$ \emph{corner cells} at $\bfv$, the cells of the patches $\Omega_{k_r}$ that contain $\bfv$; moreover $\norm{\bm\Upsilon^{1,e}_m}\le C$, $\norm{\Upsilon^{2,e}_m} + \norm{M^{2,\bfv}}\le Ch$.
	\end{enumerate}
\end{lemma}
\begin{proof}
	\emph{Dipoles.} By Definition~\ref{def:dipoles}, the dipoles are the local potentials of the jumps \eqref{eq:jumps_def}--\eqref{eq:corner_jump},
	which have the same tangential factor on both sides: $X = \theta_m$, resp.\ $X = \Delta\bar\theta_m$, which vanishes at $t\in\{0,1\}$ since
	$\bar\theta_i(0) = 1$ and $\bar\theta_i(1) = 0$ for all $i$. Hence (a) and (b) follow from Lemma~\ref{lem:H_edge}: for the orthogonality to 
	$V^\ell_\pw$ we note that fields of different patches have disjoint supports, and for the derivative relations we first use
	\eqref{eq:dipoles_explicit} and \eqref{eq:div_curl_He_jump} to write
	\begin{equation*}
		-\Div \bm\Upsilon^{1,e}_m = -\Div \sfH_e[\sfT^0\Lambda^{0,\bullet}_{e,m}]_e 
			= [\sfT^0\Lambda^{0,\bullet}_{e,m}]_e
	\end{equation*}
	which is \eqref{eq:div_dipole} (the relation for the vertex dipoles follow from \eqref{eq:vertex_dipole}).
	Next, applying the patchwise relations \eqref{eq:patch_dual_chain} for the edge tangent fields $\sfT^1_\pm\bLambda^{1,\pm}_{e,m}$ gives
	$
	-\Div[\sfT^1\bLambda^{1,\bullet}_{e,m}]_e = [\sfT^0\Lambda^{0,\bullet}_{e,m}]_e - [\sfT^0\Lambda^{0,\bullet}_{e,m-1}]_e,
	$
	so that using \eqref{eq:scalar_dipole} and \eqref{eq:div_curl_He_jump} we have
	\begin{equation*}
		\begin{aligned}
		\bcurl \Upsilon^{2,e}_m &= \bcurl \sfH_e[\sfT^1\bLambda^{1,\bullet}_{e,m}]_e
		= [\sfT^1\bLambda^{1,\bullet}_{e,m}]_e - \sfH_e(-\Div [\sfT^1\bLambda^{1,\bullet}_{e,m}]_e)
		\\
		&= [\sfT^1\bLambda^{1,\bullet}_{e,m}]_e - (\sfH_e[\sfT^0\Lambda^{0,\bullet}_{e,m}]_e - \sfH_e[\sfT^0\Lambda^{0,\bullet}_{e,m-1}]_e)
		= [\sfT^1\bLambda^{1,\bullet}_{e,m}]_e - (\bm\Upsilon^{1,e}_m - \bm\Upsilon^{1,e}_{m-1})
		\end{aligned}
	\end{equation*}
	which is \eqref{eq:curl_scalar_dipole}. 
	For (d), Lemma~\ref{lem:H_edge}(d) applies with
	$\supp\theta_m\subset s_m = \supp\lambda^0_m$ and $\supp\Delta\bar\theta_m\subset[a_{m-1},b_m]$, a union of at most $2\kappa^2$ cells containing
	$\supp\lambda^1_m$, as in the proof of Lemma~\ref{lem:patch_duals}, and with $\norm{\sfT^0_\pm\Lambda^{0,\pm}_{e,m}}\le Ch^{-1}$,
	$\norm{\sfT^1_\pm\bLambda^{1,\pm}_{e,m}}\le C$ by \eqref{eq:patch_dual_bounds}.

	\emph{Monopole.} 
	The continuity on $\Omega(\bfv)$ follows from the fact that on every (inner) edge $e \in \cE(\bfv)$ the monopole $M^{2,\bfv}$ has the same trace on both sides, namely $\bar\theta_0(s=0)\bar\theta_0(t)$, and the homogeneous boundary condition follows from the fact that $\bar\theta_0$ vanishes at $t=1$, which corresponds to the edge endpoint opposite to $\bfv$. (Note that Lemma~\ref{lem:H_edge}(a) does not apply here, as $\bar\theta_0$ does not vanish at $t=0$).
	The orthogonality $M^{2,\bfv} \perp V^2_\pw$ follows from $\bar\theta_0\perp\VV^1$ applied patchwise, and for the derivative relation we use 
	\eqref{eq:app_bcurl_Theta2}, namely $\bcurl\Theta^{2,r}_\bfv = \bTheta^{1,r}_{2,\bfv} - \bTheta^{1,r}_{1,\bfv}$, and we sum over $r$: this yields
	\begin{equation*}
		\bcurl M^{2,\bfv} = -\sum_{r\in\ZZ_K}\big(\bTheta^{1,r}_{1,\bfv} - \bTheta^{1,r}_{2,\bfv}\big)
		= - \sum_{r\in\ZZ_K}\big(\bTheta^{1,r}_{1,\bfv} - \bTheta^{1,r+1}_{2,\bfv}\big) = -\sum_{r\in\ZZ_K}\bm\Upsilon^{1,\bfv}_{r+1,0}
	\end{equation*}
	which is \eqref{eq:curl_monopole}.
	Finally
	$\bar\theta_0\otimes\bar\theta_0$ is supported in $[0,b_0]^2$, the logical corner cell, and its logical norm is $\le C\hat h$, which gives
	$\norm{\Theta^{2,r}_\bfv}\le Ch$ by \eqref{eq:app_L2_pushforward}, hence $\norm{M^{2,\bfv}}\le Ch$ by summing over the $K(\bfv)$ patches,
	bounded by \eqref{eq:app_valence}.
\end{proof}

The target spaces of the Poincar\'e operators in Assumption~\ref{ass:homotopy}
are the spaces \eqref{eq:O_spaces} of
dual conforming fields orthogonal to the primal conforming space, namely
\begin{equation*}
	\tcO^1 = \{v\in H_0(\Div;\Omega) : v\perp V^1_\cc\}
	\qquad \text{ and } \qquad
	\tcO^2 = \{v\in H^1_0(\Omega) : v\perp V^2_\cc\}.
\end{equation*}
By Lemma~\ref{lem:dipoles}, the dipoles and monopoles are conforming and orthogonal to $V^\ell_\pw\supset V^\ell_\cc$, so that the \emph{interface spaces} satisfy
\begin{equation}\label{eq:U_spaces}
\begin{aligned}
	\tcU^1 &\coloneqq \Span\{\bm\Upsilon^{1,e}_m : e \text{ interior},\ 0\le m\le n\} \subset \tcO^1,
	\\
	\tcU^2 &\coloneqq \Span\{\Upsilon^{2,e}_m : e \text{ interior},\ 1\le m\le n\} + \Span\{M^{2,\bfv} : \bfv \text{ inner}\} \subset \tcO^2,
\end{aligned}
\end{equation}
the first span containing the vertex dipoles by \eqref{eq:vertex_dipole}.

\subsection{Poincar\'e operators and main result}
\label{sec:poincare}
The Poincar\'e operators $\sfH^\ell : \tcJ^\ell\to\tcO^{\ell+1}$ are defined on the expansions of Lemma~\ref{lem:jumps}, in two steps. First, every jump is sent to its local potential, by the local Poincar\'e operator $\sfH_e$. 
A second step is then performed at level $1$, where monopole terms are added at
inner vertices to account for the choice of the cut (Remark~\ref{rem:cut}). We recall that by Lemma~\ref{lem:jumps}, every $v\in\tcJ^0$ and every
$v\in\tcJ^1$ have the unique expansions \eqref{eq:jump_expansion_0} and \eqref{eq:jump_expansion_1},
\begin{align*}
	v &= \sum_{e\in\cE_{\rm int}}\sum_{0<m<n} v^0_{e,m}\,[\sfT^0\Lambda^{0,\bullet}_{e,m}]_e
	+ \sum_{\bfv\in\cV}\sum_{r=0}^{K-2} v^0_{\bfv,r}\,[\sfT^0\Lambda^{0,\bullet}_\bfv]_{e_{r+1}}
	&& (v\in\tcJ^0),
	\\
	v &= \sum_{e\in\cE_{\rm int}}\sum_{1\le m\le n} v^1_{e,m}\,[\sfT^1\bLambda^{1,\bullet}_{e,m}]_e
	&& (v\in\tcJ^1),
\end{align*}
with $v^0_{e,m} = \sprod{v}{\Lambda^{0,+}_{e,m}}$, resp.\ $v^1_{e,m} = \sprod{v}{\bLambda^{1,+}_{e,m}}$, and $v^0_{\bfv,r} = \sum_{t=0}^{r}\sprod{v}{\Lambda^{0,k_t}_{\bm 0}}$. For such $v$, we set
\begin{align}
	\sfH^0 v &\coloneqq \sum_{e\in\cE_{\rm int}}\sum_{0<m<n} v^0_{e,m}\,\bm\Upsilon^{1,e}_m
	+ \sum_{\bfv\in\cV}\sum_{r=0}^{K-2} v^0_{\bfv,r}\,\bm\Upsilon^{1,\bfv}_{r+1,0},
	\label{eq:H0_def}
	\\
	\sfH^1 v &\coloneqq \sum_{e\in\cE_{\rm int}}\sum_{1\le m\le n} v^1_{e,m}\,\Upsilon^{2,e}_m
	- \sum_{\bfv \text{ inner}}\mu_\bfv(v)\,M^{2,\bfv},
	\qquad \mu_\bfv(v) \coloneqq -\sprod{v}{\bLambda^{1,K-1}_{2,(0,1)}} ,
	\label{eq:H1_def}
\end{align}
using the dipoles and monopoles of Definition~\ref{def:dipoles}.
We remind that $K = K(\bfv)$ is the valence of a vertex, and that on a boundary vertex, the edges $e_1,\dots,e_{K-1}$ are the interior ones (the chain in $\sfH^0$ is empty if $K = 1$).
For a general vertex, the coefficients $v^0_{\bfv,r}$ represent the discrete antiderivatives, in the angular direction, of the coefficients $\sprod{v}{\Lambda^{0,k_t}_{\bm0}}$ of $v$ on the corner duals, starting from the first patch $k_0(\bfv)$, i.e.\ just after the cut.
In \eqref{eq:H1_def}, observe that $\mu_\bfv(v)$ is minus the coefficient of $v$ on the tangential jump of the level-$1$ index of the cut edge $e_0 = e_K$ next to $\bfv$, that is,
\begin{equation} \label{eq:mu_v}
	\mu_\bfv(v) = -v^1_{e_K,1}
\end{equation}
in the vertex-based parametrization, where $\Omega_{k_{K-1}}$ plays the role of $\Omega_+$;
it is the coefficient of the cut corner jump $[\sfT^0\Lambda^{0,\bullet}_\bfv]_{e_K}$ in the expression of $-\Div v$ given by
\eqref{eq:div_v_J1} in the proof below, see \eqref{eq:g_v_cut}.

\begin{figure}[ht]
	\centering
	\includegraphics[width=\textwidth]{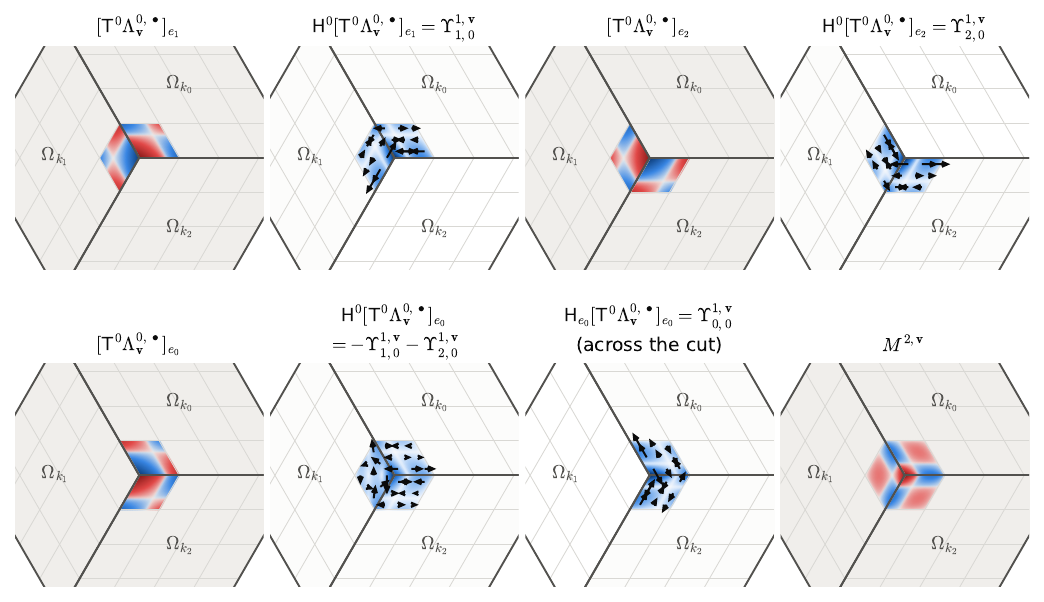}
	\caption{The Poincar\'e operator at the inner vertex of the $3$-patch star. First row: the corner jumps across the edges $e_1$ and $e_2$, 
	$[\sfT^0\Lambda^{0,\bullet}_\bfv]_{e_{r+1}} = \sfT^0_r\Lambda^{0,r}_\bfv - \sfT^0_{r+1}\Lambda^{0,r+1}_\bfv$ ($r = 0, 1$), and their images
	$\sfH^0[\sfT^0\Lambda^{0,\bullet}_\bfv]_{e_{r+1}} = \sfH_{e_{r+1}}[\sfT^0\Lambda^{0,\bullet}_\bfv]_{e_{r+1}} = \bm\Upsilon^{1,\bfv}_{r+1,0}$,
	the vertex dipoles across these edges. Second row, from left to right: the corner jump across the cut $e_0$,
	$[\sfT^0\Lambda^{0,\bullet}_\bfv]_{e_0} = \sfT^0_2\Lambda^{0,2}_\bfv - \sfT^0_0\Lambda^{0,0}_\bfv$; its image
	$\sfH^0[\sfT^0\Lambda^{0,\bullet}_\bfv]_{e_0} = -\bm\Upsilon^{1,\bfv}_{1,0} - \bm\Upsilon^{1,\bfv}_{2,0}$ ($v^0_{\bfv,0} = v^0_{\bfv,1} = -1$), which goes around $\bfv$ through $\Omega_{k_1}$ and avoids the cut; the other
	preimage $\bm\Upsilon^{1,\bfv}_{0,0} = \sfH_{e_0}[\sfT^0\Lambda^{0,\bullet}_\bfv]_{e_0}$ of the jump under $-\Div$, across the cut; and the monopole $M^{2,\bfv}$, whose $\bcurl$ is the difference of the two
	preimages (the image under $\sfH^0$ minus the other one), a full turn, see \eqref{eq:H0_cut}.}
	\label{fig:poincare_vertex}
\end{figure}

\begin{remark}[influence of the cut]\label{rem:cut}
	By \eqref{eq:H0_def}--\eqref{eq:H1_def}, the Poincar\'e operators coincide with the local Poincar\'e operators $\sfH_e$ on all edge, corner and tangential
jumps, except, at each inner vertex $\bfv$, on the corner jump at $\bfv$ across its cut $e_0 = e_0(\bfv)$ ($\sfH^0$) and on the
tangential jump of the level-$1$ index of $e_0(\bfv)$ next to $\bfv$ ($\sfH^1$). 
	Thus, besides the averaging weights, the construction depends on a discrete choice: the first patch $k_0(\bfv)$ of every inner vertex, as described in
	Appendix~\ref{sec:app_frames}, or equivalently the cut $e_0 = e_K$. 
	This choice does not enter the averages, but it affects the 
	Poincar\'e operators in \eqref{eq:H0_def} and \eqref{eq:H1_def}. 
	Like the orientation $k_-(e)$ of an edge it is a choice of parametrization, but unlike the latter it changes the dual functions, by fixing the preimages under $-\Div$ of the corner jump combinations at $\bfv$, which are only determined up to a full turn. 
	Indeed, by Lemma~\ref{lem:dipoles}(a) the local potential $\sfH_e[Y]_e$ of an edge jump is a preimage of it, but
	the local operators cannot be applied termwise to all the $K$ corner jumps at an inner vertex, since these are not independent: the full turn of corner jumps \eqref{eq:full_turn}
	vanishes, while the full turn of vertex dipoles $\sum_r\bm\Upsilon^{1,\bfv}_{r+1,0} = -\bcurl M^{2,\bfv}$ does not. The operator $\sfH^0$ applies the $\sfH_e$ termwise to the expansion \eqref{eq:jump_expansion_0}, which avoids the cut; on the cut jump itself, we have 
	\begin{equation}\label{eq:H0_cut}
		\sfH^0[\sfT^0\Lambda^{0,\bullet}_\bfv]_{e_0} = -\sum_{r=0}^{K-2}\bm\Upsilon^{1,\bfv}_{r+1,0} = \bm\Upsilon^{1,\bfv}_{0,0} + \bcurl M^{2,\bfv}
		= \sfH_{e_0}[\sfT^0\Lambda^{0,\bullet}_\bfv]_{e_0} + \bcurl M^{2,\bfv},
	\end{equation}
	so that on the cut jumps $\sfH^0$ differs from $\sfH_{e_0}$ by curls of monopoles
	(which the monopole terms of $\sfH^1$ compensate in the
	second identity \eqref{eq:homotopy_2d}). 
	Without inner vertices there are no full turns and no monopoles.
	Figure~\ref{fig:poincare_vertex} shows these fields at the inner vertex of the $3$-patch star.
\end{remark}

\begin{lemma}[homotopy identities and locality]\label{lem:homotopy}
	The operators \eqref{eq:H0_def}--\eqref{eq:H1_def} satisfy Assumption~\ref{ass:homotopy}:
	they map into the interface spaces $\tcU^1$, $\tcU^2$ of \eqref{eq:U_spaces}, hence into $\tcO^1$ and $\tcO^2$,
	and they satisfy
	\begin{equation}\label{eq:homotopy_2d}
		-\Div\sfH^0 v = v \quad (v\in\tcJ^0),
		\qquad
		\bcurl\sfH^1 v + \sfH^0(-\Div v) = v \quad (v\in\tcJ^1).
	\end{equation}
	Moreover, they also satisfy (L3) of Assumption~\ref{ass:locality}: for $v\in\tcJ^{\ell-1}$, $\supp\sfH^{\ell-1}v$ is contained in the cells within a bounded number of layers of $\supp v$, together with the
	$K(\bfv)$ corner cells at each vertex $\bfv$ at which $v$ has a corner component ($v^0_{\bfv,r}\ne0$ for some $r$ if $\ell = 1$,
	$\mu_\bfv(v)\ne0$ for $\ell = 2$), and, if $v$ is supported in a bounded neighbourhood of a cell,
	$\norm{\sfH^{\ell-1}v}_{L^2}\le Ch\norm{v}_{L^2}$ with $h$ the mesh size near $\supp v$.
\end{lemma}
\begin{proof}
	The range property follows from the definition and the inclusions \eqref{eq:U_spaces}. 

	\emph{Homotopy relation, level $0$.} Let $v\in\tcJ^0$. By Lemma~\ref{lem:dipoles}(a), $-\Div$ maps each term of $\sfH^0v$ in the expansion \eqref{eq:H0_def} to the corresponding term in 
	\eqref{eq:jump_expansion_0}: this readily yields $-\Div\sfH^0v = v$.

	\emph{Homotopy relation, level $1$.} 
	Let now $v\in\tcJ^1$ be written 
	as $v = \sum_{e,m} v^1_{e,m}\,[\sfT^1\bLambda^{1,\bullet}_{e,m}]_e$ as in \eqref{eq:jump_expansion_1}. 
	By Lemma~\ref{lem:dipoles}(b),(c), we may compute the curl of each term in \eqref{eq:H1_def} and write 
	\begin{equation}\label{eq:curl_H1}
		\bcurl\sfH^1 v = v - \sum_{e,m}v^1_{e,m}\big(\bm\Upsilon^{1,e}_m - \bm\Upsilon^{1,e}_{m-1}\big)
		+ \sum_{\bfv\text{ inner}}\mu_\bfv(v)\sum_{r\in\ZZ_K}\bm\Upsilon^{1,\bfv}_{r+1,0},
	\end{equation}
	so that the second identity of \eqref{eq:homotopy_2d} amounts to
	\begin{equation}\label{eq:H0_div_v}
		\sfH^0(-\Div v)
		= \sum_{e,m} v^1_{e,m}\big(\bm\Upsilon^{1,e}_m - \bm\Upsilon^{1,e}_{m-1}\big)
		- \sum_{\bfv\text{ inner}}\mu_\bfv(v)\sum_{r\in\ZZ_K}\bm\Upsilon^{1,\bfv}_{r+1,0} .
	\end{equation}
	To show it, we first compute $-\Div v$. 
	By using \eqref{eq:L1pw_em}, the dual sequence identities \eqref{eq:patch_dual_chain} and then \eqref{eq:L0pw_em}, we write
	\begin{equation}\label{eq:div_tangential_jump}
		\begin{aligned}
		-\Div[\sfT^1\bLambda^{1,\bullet}_{e,m}]_e 
		&= (- \Div \sfT^1_+\bLambda^{1,+}_{2,(0,m)}) - (- \Div \sfT^1_-\bLambda^{1,-}_{1,(m,0)})
		\\
		&= (\sfT^0_+\Lambda^{0,+}_{(0,m)} - \sfT^0_+\Lambda^{0,+}_{(0,m-1)}) 
			- (\sfT^0_-\Lambda^{0,-}_{(m,0)} - \sfT^0_-\Lambda^{0,-}_{(m-1,0)})
		\\
		&= [\sfT^0\Lambda^{0,\bullet}_{e,m}]_e - [\sfT^0\Lambda^{0,\bullet}_{e,m-1}]_e 			
		\end{aligned}
		, \qquad 1 \le m \le n,
	\end{equation}
	where the scalar edge jumps at the vertex indices ($m - 1 = 0$ or $m = n$) are corner jumps: by \eqref{eq:corner_jump}
	we may write them as $[\sfT^0\Lambda^{0,\bullet}_{e,i^e(\bfv)}]_e = \epsilon^e_{k_r}[\sfT^0\Lambda^{0,\bullet}_\bfv]_e$
	for $e = e_{r+1}$ around $\bfv$; with $i^e(\bfv) = 0$ when the edge- and vertex-based frames coincide for  
	$\Omega_{\pm}$ (so that $k_r = k_+(e)$ and $\epsilon^e_{k_r} = 1$), and $i^e(\bfv) = n$ when they don't (so that $k_r = k_-(e)$ and $\epsilon^e_{k_r} = -1$).
	Each interior edge $e$ has two distinct endpoints, with $i^e(\bfv) = 0$ at one and
	$i^e(\bfv) = n$ at the other, and around each endpoint $\bfv$ we have $e = e_{r+1}$ for exactly one $r$.
	Hence, using a summation by parts in $m$ to gather the corner jumps in a separate sum, we can write
	\begin{equation} \label{eq:div_v_J1}
		\begin{aligned}
		-\Div v &= \sum_{e,m} v^1_{e,m}\big([\sfT^0\Lambda^{0,\bullet}_{e,m}]_e - [\sfT^0\Lambda^{0,\bullet}_{e,m-1}]_e\big)
		\\
		&= \sum_{e\in\cE_{\rm int}}\sum_{0<m<n}\big(v^1_{e,m} - v^1_{e,m+1}\big)[\sfT^0\Lambda^{0,\bullet}_{e,m}]_e
		+ \sum_{e\in\cE_{\rm int}}\big(v^1_{e,n}[\sfT^0\Lambda^{0,\bullet}_{e,n}]_e - v^1_{e,1}[\sfT^0\Lambda^{0,\bullet}_{e,0}]_e\big)
		\\
		&= \sum_{e\in\cE_{\rm int}}\sum_{0<m<n}\big(v^1_{e,m} - v^1_{e,m+1}\big)[\sfT^0\Lambda^{0,\bullet}_{e,m}]_e
		+ \sum_{\bfv\in\cV}\ \sum_{r : e_{r+1}\in\cE_{\rm int}} g^\bfv_r\,[\sfT^0\Lambda^{0,\bullet}_\bfv]_{e_{r+1}},
	\end{aligned}
	\end{equation}
	where we have set (again with $e = e_{r+1}$)
	\begin{equation}\label{eq:g_v_r}
		g^\bfv_r \coloneqq \begin{cases}
			-\epsilon^e_{k_r}v^1_{e,1} = - v^1_{e,1} & \text{if } i^e(\bfv) = 0,
			\\
			\epsilon^e_{k_r}v^1_{e,n} = - v^1_{e,n} & \text{if } i^e(\bfv) = n,
		\end{cases}
		\qquad\text{i.e.}\qquad
		g^\bfv_r = -\sprod{v}{\bLambda^{1,r}_{2,(0,1)}} .
	\end{equation}
	Here, the second form follows from the first one: if $i^e(\bfv) = 0$, then $k_r = k_+(e)$ and the two parametrizations of $\Omega_{k_r}$ coincide, so that
	$\bLambda^{1,r}_{2,(0,1)} = \bLambda^{1,+}_{e,1}$; if $i^e(\bfv) = n$, then $k_r = k_-(e)$ and the vertex-based parametrization of $\Omega_{k_r}$
	is the edge-based one composed with the rotation $R$ of Appendix~\ref{sec:app_frames}, so that by the symmetry of the univariate basis,
	$\bLambda^{1,r}_{2,(0,1)} = -\bLambda^{1,-}_{e,n}$ and $\sprod{v}{\bLambda^{1,r}_{2,(0,1)}} = v^1_{e,n}$ by \eqref{eq:jump_expansion_1}.
	At an inner vertex all the edges are interior, i.e.,  $\{r : e_{r+1}\in\cE_{\rm int}\} = \{0, \dots, K-1\}$,
	moreover for $r = K-1$ we find the monopole coefficients of \eqref{eq:H1_def}:
	\begin{equation}\label{eq:g_v_cut}
		g^\bfv_{K-1} = -\sprod{v}{\bLambda^{1,K-1}_{2,(0,1)}} = \mu_\bfv(v).
	\end{equation}
	The corresponding cut jump $[\sfT^0\Lambda^{0,\bullet}_\bfv]_{e_K}$ is not in the expansion
	\eqref{eq:jump_expansion_0}, 
	but it can be removed using the full turn \eqref{eq:full_turn}.
	At a boundary vertex, we have $\{r : e_{r+1}\in\cE_{\rm int}\} = \{0, \dots, K-2\}$
	and for convenience we write $\mu_\bfv(v)\coloneqq0$.
	This allows us to write
	\begin{equation} \label{eq:g_v_full_turn}
		\begin{aligned}
		\sum_{\bfv\in\cV}\ \sum_{r : e_{r+1}\in\cE_{\rm int}} g^\bfv_r\,[\sfT^0\Lambda^{0,\bullet}_\bfv]_{e_{r+1}}
		&= \sum_{\bfv\in\cV}\ \sum_{r : e_{r+1}\in\cE_{\rm int}} g^\bfv_r\,[\sfT^0\Lambda^{0,\bullet}_\bfv]_{e_{r+1}}
		- \sum_{\bfv\text{ inner}}\mu_\bfv(v)\sum_{r\in\ZZ_K}[\sfT^0\Lambda^{0,\bullet}_\bfv]_{e_{r+1}}
		\\
		&= \sum_{\bfv\in\cV}\sum_{r=0}^{K-2}\big(g^\bfv_r - \mu_\bfv(v)\big)[\sfT^0\Lambda^{0,\bullet}_\bfv]_{e_{r+1}} 
		\end{aligned}
	\end{equation}
	where first equality is the full turn \eqref{eq:full_turn}, 
	and the second one is \eqref{eq:g_v_cut}, namely $g^\bfv_{K-1} - \mu_\bfv(v) = 0$ at inner vertices:
	in particular, this second equality holds with any fields in place of the corner jumps (we will use this just below).
	Together with \eqref{eq:div_v_J1} this yields 
	\begin{equation}\label{eq:div_v_expansion}
		-\Div v = \sum_{e\in\cE_{\rm int}}\sum_{0<m<n}\big(v^1_{e,m} - v^1_{e,m+1}\big)[\sfT^0\Lambda^{0,\bullet}_{e,m}]_e
		+ \sum_{\bfv\in\cV}\sum_{r=0}^{K-2}\big(g^\bfv_r - \mu_\bfv(v)\big)[\sfT^0\Lambda^{0,\bullet}_\bfv]_{e_{r+1}} .
	\end{equation}
	This is an expansion of the form \eqref{eq:jump_expansion_0}, so that $w\coloneqq-\Div v$ belongs to $\tcJ^0$ 
	by Lemma~\ref{lem:jumps}(a), with coefficients $w^0_{e,m} = v^1_{e,m} - v^1_{e,m+1}$ and $w^0_{\bfv,r} = g^\bfv_r - \mu_\bfv(v)$.
	By definition of $\sfH^0$, \eqref{eq:H0_def}, we thus have
	\begin{equation}\label{eq:H0_div_v_proof}
		\begin{aligned}
		\sfH^0(-\Div v)
		&= \sum_{e\in\cE_{\rm int}}\sum_{0<m<n}\big(v^1_{e,m} - v^1_{e,m+1}\big)\bm\Upsilon^{1,e}_m
		+ \sum_{\bfv\in\cV}\sum_{r=0}^{K-2}\big(g^\bfv_r - \mu_\bfv(v)\big)\bm\Upsilon^{1,\bfv}_{r+1,0}
		\\
		&= \sum_{e\in\cE_{\rm int}}\sum_{0<m<n}\big(v^1_{e,m} - v^1_{e,m+1}\big)\bm\Upsilon^{1,e}_m
		+ \sum_{\bfv\in\cV}\sum_{r : e_{r+1}\in\cE_{\rm int}} g^\bfv_r\,\bm\Upsilon^{1,\bfv}_{r+1,0}
		- \sum_{\bfv\text{ inner}}\mu_\bfv(v)\sum_{r\in\ZZ_K}\bm\Upsilon^{1,\bfv}_{r+1,0}
		\\
		&= \sum_{e\in\cE_{\rm int}}\sum_{0<m<n}\big(v^1_{e,m} - v^1_{e,m+1}\big)\bm\Upsilon^{1,e}_m
		+ \sum_{e\in\cE_{\rm int}}\big(v^1_{e,n}\bm\Upsilon^{1,e}_n - v^1_{e,1}\bm\Upsilon^{1,e}_0\big)
		- \sum_{\bfv\text{ inner}}\mu_\bfv(v)\sum_{r\in\ZZ_K}\bm\Upsilon^{1,\bfv}_{r+1,0}
		\\
		&= \sum_{e,m} v^1_{e,m}\big(\bm\Upsilon^{1,e}_m - \bm\Upsilon^{1,e}_{m-1}\big)
		- \sum_{\bfv\text{ inner}}\mu_\bfv(v)\sum_{r\in\ZZ_K}\bm\Upsilon^{1,\bfv}_{r+1,0},
		\end{aligned}
	\end{equation}
	which is \eqref{eq:H0_div_v}. In the second equality we have used the second equality of \eqref{eq:g_v_full_turn}, read backwards, with the vertex dipoles in place
	of the corner jumps (valid as already observed); in the third one we have used \eqref{eq:vertex_dipole}, which relates the vertex dipoles to the edge dipoles
	$\bm\Upsilon^{1,e}_{i^e(\bfv)}$ exactly as \eqref{eq:corner_jump} relates the corner jumps to the scalar edge jumps, so that the last equality of
	\eqref{eq:div_v_J1} holds with the dipoles in place of the jumps; and the last one is the summation by parts of \eqref{eq:div_v_J1}, read backwards.
	This ends the proof of \eqref{eq:homotopy_2d}.

	\emph{Locality.} Let $v\in\tcJ^0$. In \eqref{eq:jump_expansion_0} only the broken functions whose support meets $\supp v$ have a
	nonzero coefficient, and $|v^0_{\bfv,r}|\le\sum_t|\sprod{v}{\Lambda^{0,k_t}_{\bm0}}|$, so the support claim follows from Lemma~\ref{lem:dipoles}(d).
	The dipoles have bounded overlap (each cell meets a bounded number of them, by the bounded valence) and norms $\le C$, so with
	$|v^0_{\bfv,r}|^2\le K\sum_t|\sprod{v}{\Lambda^{0,k_t}_{\bm0}}|^2$ and \eqref{eq:jump_expansion_pw},
	\begin{equation*}
		\norm{\sfH^0v}^2 \le C\sum_{(k,\bj)}|\sprod{v}{\Lambda^{0,k}_\bj}|^2
		\le C\sum_{(k,\bj)}\norm{v}^2_{L^2(\supp\Lambda^{0,k}_\bj)}\,\norm{\Lambda^{0,k}_\bj}^2
		\le Ch^2\norm{v}^2,
	\end{equation*}
	by the Cauchy--Schwarz inequality, \eqref{eq:primal_scaling_2d}, which holds for the broken functions as well, and the bounded
	overlap of the broken basis functions; here the sum only involves the broken functions whose support meets $\supp v$, whose
	mesh size is bounded by $Ch$ by the local quasi-uniformity, since $v$ is supported in a bounded neighbourhood of a cell. For $v\in\tcJ^1$ the same argument applies to \eqref{eq:H1_def}: the scalar dipoles and the
	monopoles have bounded overlap and norms $\le Ch$, $|\mu_\bfv(v)| = |\sprod{v}{\bLambda^{1,K-1}_{2,(0,1)}}|$, and $\norm{\bLambda^{1,k}_{e,m}}\le C$.
\end{proof}

We are now in a position to state our main result for matching multipatch spaces.

\begin{theorem}\label{thm:matching}
	For any choice of the weights in \eqref{eq:A0}--\eqref{eq:A2} and of the first patches $k_0(\bfv)$ at inner vertices, the bases of Section~\ref{sec:conf_bases} and the dual functions \eqref{eq:corrected_duals} built from the averages of Lemma~\ref{lem:averages}
	and the Poincar\'e operators \eqref{eq:H0_def}--\eqref{eq:H1_def} satisfy conditions
	(i)--(iv) of Theorem~\ref{thm:abstract_direct},
	with the dual sequence identities \eqref{eq:chain_transposed} and the bounds \eqref{eq:W_scaling}.
	Consequently, the operators \eqref{eq:direct_form} are projections onto $V^\ell_\cc$, commute with $\nabla$ and $\curl$, and are locally
	$L^2$ stable, with constants depending only on the constants $\kappa$ of Appendix~\ref{sec:app_multipatch}.
\end{theorem}
\begin{proof}
	The result follows by applying Theorem~\ref{thm:strategy}, 
	after checking that its hypotheses hold:
	\begin{itemize}
		\item The setting of Section~\ref{sec:setting}: the conforming spaces form a complex (Appendix~\ref{sec:app_conforming}),
		and the cells, the local mesh size, the bounded valence and the locality and scaling \eqref{eq:primal_scaling_2d} of the conforming
		bases are those of Section~\ref{sec:setting_2d}.
		\item Assumption~\ref{ass:patch_duals} (duality, conformity and dual sequence property of the working spaces and their duals):
		by Lemma~\ref{lem:patchwise_dual}.
		\item Assumption~\ref{ass:initial_duals} (biorthogonality of the averages) and (L1), (L2) of Assumption~\ref{ass:locality}:
		by Lemma~\ref{lem:averages}.
		\item Assumption~\ref{ass:homotopy} (Poincar\'e operators $\tcJ^{\ell-1}\to\tcO^\ell$ with the identities
		\eqref{eq:homotopy_identities}) and (L3): by Lemma~\ref{lem:homotopy}, which relies on the structure of the jump spaces
		(Lemma~\ref{lem:jumps}) and on the properties of the interface fields (Lemma~\ref{lem:dipoles}).
	\end{itemize}
\end{proof}

\begin{remark}[relation with the projections of \cphs{}]\label{rem:dirac_cphs}
	We believe that the projections of Theorem~\ref{thm:matching} coincide with those of \cphs{}, recalled in
	Appendix~\ref{sec:app_main_projections}, for \emph{Dirac weights}, i.e.\ $\omega^e_k = \delta_{k,k_-(e)}$ on every interior edge
	and, at every vertex, $\omega^\bfv_r = 1$ for the local index $r$ of the patch $k_*(\bfv)$ and $0$ otherwise, with the same first
	patches $k_0(\bfv)$ in both constructions.
\end{remark}

\subsection{A summary} 
\label{sec:summary_diagrams}

In this section we summarize the main steps of our construction and illustrate them using B-splines and local, $L^2$-minimal duals on the $3$-patch star (see the paragraph \emph{Illustrations} of Section~\ref{sec:setting_2d}).
We begin by reminding in Table~\ref{tab:dual_spaces} the dual spaces used in the construction.

\begin{table}[ht]  
	\centering
	\begin{tabular}{lll}
		\toprule
		space & definition, role & depends on \\
		\midrule
		$\tV^\ell_\pw$ & patchwise dual space $\sfT^\ell V^\ell_\pw$ (Lemma~\ref{lem:patchwise_dual}) & $\theta_j$ \\
		$\tcA^\ell$ & span of the initial duals $A^\ell_i$ (Lemma~\ref{lem:averages}) & $\theta_j$, weights \\
		$\tcJ^\ell$ & jump spaces $\tV^\ell_\pw\cap(V^\ell_\cc)^\perp$ \eqref{eq:jump_spaces}, domains of the Poincar\'e operators & $\theta_j$ \\
		$\tcO^\ell$ & $\tV^\ell\cap(V^\ell_\cc)^\perp$ \eqref{eq:O_spaces}, their targets in Section~\ref{sec:strategy} & --- \\
		$\tcU^\ell$ & interface spaces \eqref{eq:U_spaces}, their ranges in this section & $\theta_j$ \\
		$\tV^\ell_\cc$ & dual spaces \eqref{eq:dual_spaces_h}, spanned by the dual functions & $\theta_j$, weights, cuts \\
		\bottomrule
	\end{tabular}
	\caption{The discrete dual spaces of the construction, all subspaces of $\tV^\ell = \dom(d^*_\ell)$, and the choices they depend on: the univariate local duals $\theta_j$
	(Section~\ref{sec:frames}), the weights of the averages and the cuts.}
	\label{tab:dual_spaces}
\end{table}

\begin{figure}[htbp]
	\centering
	\includegraphics[width=\textwidth]{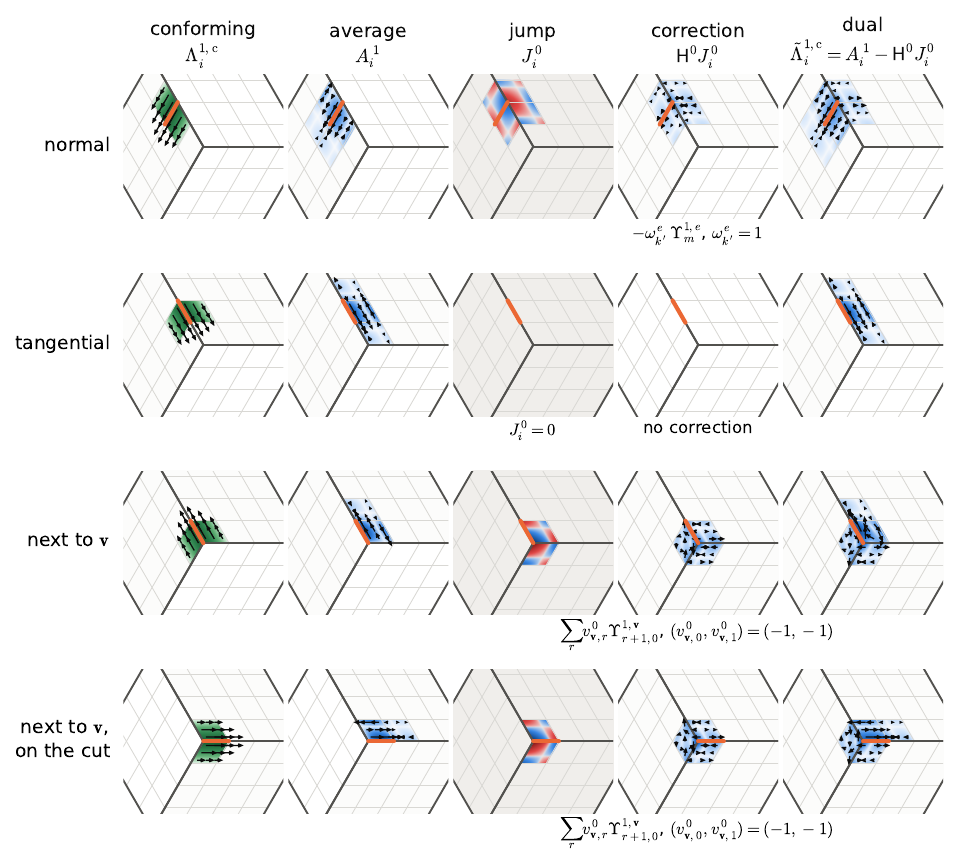}
	\caption{The construction for $V^1_\cc$ on the $3$-patch star, Dirac weights. Rows: the normal function of $\Omega_{k_1}$ at the middle node of
	the interior edge $e_1$ (between $\Omega_{k_0} = \Omega_{k_-(e_1)}$ and $\Omega_{k_1}$), corrected by the edge dipole with the weight $\omega^{e_1}_{k_0} = 1$;
	an edge function of $e_1$, which needs no correction; the vertex-adjacent function of
	$e_1$, corrected by a chain of vertex dipoles; and the vertex-adjacent function of the cut $e_0$. Columns: $\Lambda^{1,\cc}_i$, the
	average $A^1_i$, the jump derivative $J^0_i$ \eqref{eq:J_def}, the correction $\sfH^0J^0_i$ and the dual function $\tilde\Lambda^{1,\cc}_i$. The jump derivatives of the
	vertex-adjacent functions are zero-sum combinations of the three corner duals, and their antiderivatives \eqref{eq:H0_def}, with $(v^0_{\bfv,0},v^0_{\bfv,1}) = (-1,-1)$ ($v = J^0_i$) for
	both functions, run around $\bfv$ from the cut.
	}
	\label{fig:star_V1_dirac}
\end{figure}

\begin{figure}[htbp]
	\centering
	\includegraphics[width=\textwidth]{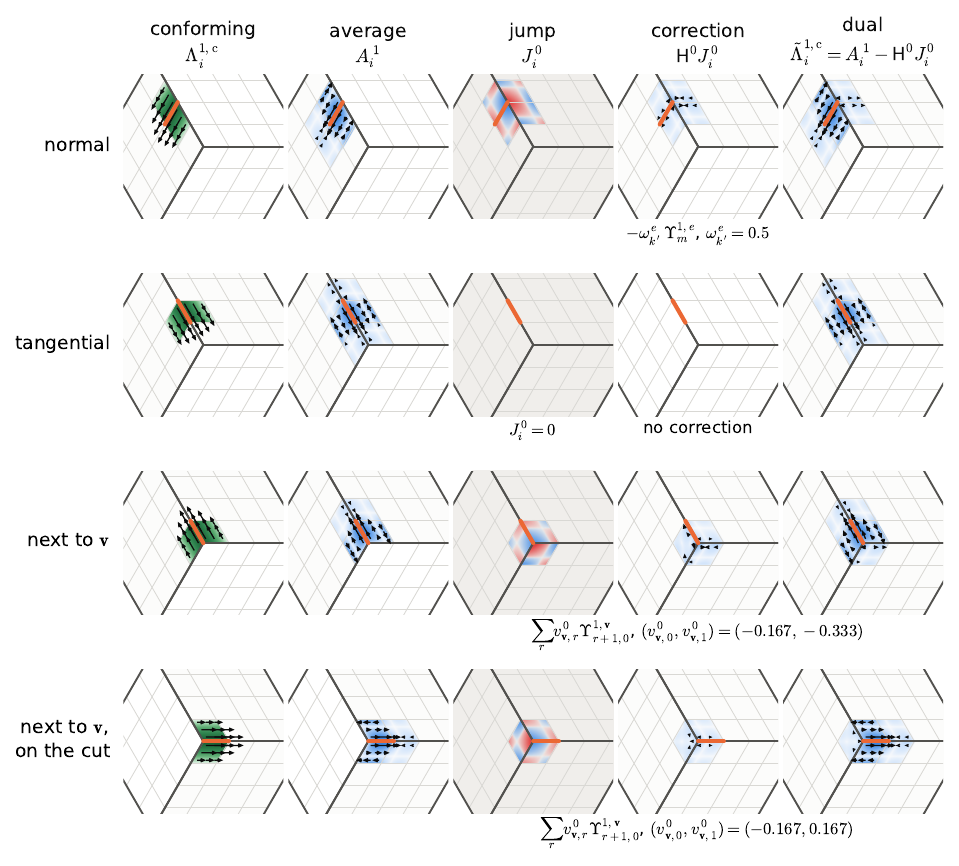}
	\caption{As Figure~\ref{fig:star_V1_dirac}, with uniform weights: the edge dipole has the weight $\frac12$, and the chains of vertex dipoles
	have the coefficients $(v^0_{\bfv,0},v^0_{\bfv,1}) = (-\frac16,-\frac13)$ ($v = J^0_i$) for the vertex-adjacent function of $e_1$ and $(-\frac16,\frac16)$ for that of the cut.}
	\label{fig:star_V1_uniform}
\end{figure}

\begin{figure}[htbp]
	\centering
	\includegraphics[width=\textwidth]{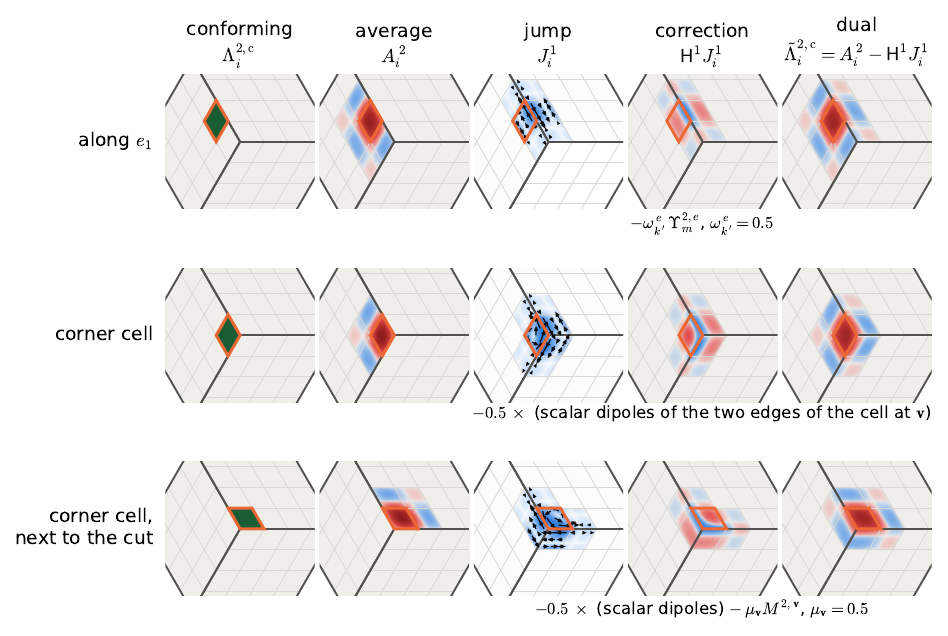}
	\caption{The construction for $V^2_\cc$ on the $3$-patch star, uniform weights. Rows: a cell of $\Omega_{k_1}$ along $e_1$, corrected by the
	scalar dipole of $e_1$ with the weight $\frac12$; the corner cell of $\Omega_{k_1}$ at $\bfv$, corrected by the scalar dipoles of its two edges
	$e_1$ and $e_2$; and the corner cell of $\Omega_{k_0}$ next to the cut, which also carries the monopole $\frac12M^{2,\bfv}$. Columns:
	$\Lambda^{2,\cc}_i$, the average $A^2_i$ (a patch dual), the jump derivative $J^1_i$, a vector field tangential to the
	interfaces, the correction $\sfH^1J^1_i$, continuous across the interfaces, and the dual function $\tilde\Lambda^{2,\cc}_i$.}
	\label{fig:star_V2}
\end{figure}

These dual spaces are involved in two decompositions: a first one corresponding to the patchwise dual spaces
\begin{equation}\label{eq:pw_dual_spaces_decomposition}
	\tV^\ell_\pw 
	= \Span\{\sfT^\ell_k\Lambda^{\ell,k}_\bj : {(k, \bj)\in\cN^\ell_\pw} \} 
	= \tcA^\ell\oplus\tcJ^\ell
	\quad \text{ with } \quad \tcJ^\ell = \tV^\ell_\pw\cap\tcO^\ell, 
	\quad \tcO^\ell = \tV^\ell\cap(V^\ell_\cc)^\perp,
\end{equation}
and a second one corresponding to the \emph{corrected} dual spaces
\begin{equation}\label{eq:corr_dual_spaces_decomposition}
	\tV^\ell_\cc = \Span\{\tilde\Lambda^{\ell,\cc}_i : {i\in\cN^\ell} \}
	\subset\tcA^\ell\oplus\tcU^\ell
	\quad \text{ with } \quad 
	\sfH^{\ell-1} : \tcJ^{\ell-1} \to \tcU^\ell \subset \tcO^\ell,
	\quad \tcU^\ell\perp V^\ell_\pw
\end{equation}
with $\tcU^0\coloneqq\{0\}$.
Specifically, our construction can be summarized by the following pipeline,
where we start from an arbitrary conforming basis function $\Lambda^{\ell,\cc}_i$:
\begin{equation}\label{eq:pipeline_diagram}
	\begin{tikzcd}[column sep=3.4em, row sep=1.6em, every label/.append style={font=\normalsize}]
		\Lambda^{\ell,\cc}_i \arrow[r, mapsto, "\text{pieces}"] \arrow[d, phantom, sloped, "\in"]
		& \{\Lambda^{\ell,k}_\bj\} \arrow[r, mapsto, "\sfT^\ell_k"] \arrow[d, phantom, sloped, "\in"]
		& \{\sfT^\ell_k\Lambda^{\ell,k}_\bj\} \arrow[r, "\text{average}"] \arrow[d, phantom, sloped, "\in"]
		& A^\ell_i \arrow[r, mapsto, "\sfJ^{\ell-1}"] \arrow[d, phantom, sloped, "\in"]
		& J^{\ell-1}_i \arrow[r, mapsto, "\sfH^{\ell-1}"] \arrow[d, phantom, sloped, "\in"]
		& \sfH^{\ell-1}J^{\ell-1}_i \arrow[r, mapsto, "A^\ell_i - \cdot"] \arrow[d, phantom, sloped, "\in"]
		& \tilde \Lambda^{\ell,\cc}_i \arrow[d, phantom, sloped, "\in"]
		\\
		V^\ell_\cc & V^\ell_\pw & \tV^\ell_\pw & \tcA^\ell & \tcJ^{\ell-1} & \tcU^\ell & \tV^\ell_\cc
	\end{tikzcd}
\end{equation}
where
\begin{itemize}
	\item the patchwise pieces are the $(k,\bj)$ such that $c^\ell_{i, (k,\bj)} \neq 0$, see \eqref{eq:c_coeffs};
	\item the patchwise duality operators $\sfT^\ell_k$ involve tensor-products of univariate dual factors, see \eqref{eq:patch_duals_products};
	\item the averages involve weighting coefficients $\omega^e_k$ and $\omega^\bfv_r$, see Lemma~\ref{lem:averages};
	\item the jump derivatives are given by the general formula $\sfJ^{\ell-1} \coloneqq \big(I - \tilde P^{\ell-1}\big)d^*$, 
	($\sfJ^{-1} \coloneqq 0$), see~\eqref{eq:J_def};
	\item the Poincaré operators satisfy the homotopy relation 
	$\sfH^{\ell-1} d^* + d^* \sfH^{\ell} = I$, see Lemma~\ref{lem:homotopy};
	\item the resulting dual functions are given by the correction formula~\eqref{eq:corrected_duals}.
\end{itemize}
Figures~\ref{fig:star_V1_dirac}, \ref{fig:star_V1_uniform} and \ref{fig:star_V2} illustrate the pipeline \eqref{eq:pipeline_diagram}
on the $3$-patch star: each row starts from a conforming basis function $\Lambda^{\ell,\cc}_i$ and shows the fields $A^\ell_i$,
$J^{\ell-1}_i$, $\sfH^{\ell-1}J^{\ell-1}_i$ and $\tilde\Lambda^{\ell,\cc}_i$ of the last four entries (the pieces and their patch duals are
not shown separately).

Finally let us gather the diagrams \eqref{eq:jump_diagram} and \eqref{eq:homotopy_diagram}
to summarize the relations between the different dual spaces appearing in \eqref{eq:pipeline_diagram}:  
\begin{equation}\label{eq:dual_diagram}
	\begin{tikzcd}[column sep=6em, row sep=4.5em, every label/.append style={font=\normalsize}]
		\tcA^0
		& \tcA^1 \arrow[l, "\tilde P^0(-\Div)"'] \arrow[dl, "\sfJ^0" description]
		& \tcA^2 \arrow[l, "\tilde P^1\bcurl"'] \arrow[dl, "\sfJ^1" description]
		& \mspace{-60mu} \text{averages (initial fields)}
		\\
		\tcJ^0 \arrow[dr, dashed, shift left=0.9ex, "\sfH^0"]
		& \tcJ^1 \arrow[l, "-\Div"'] \arrow[dr, dashed, shift left=0.9ex, "\sfH^1"]
		& \tcJ^2 = \{0\}
		& \mspace{-60mu} \text{jumps (commutation defects)}
		\\
		\tcU^0 = \{0\}
		& \tcU^1 \arrow[ul, shift left=0.9ex, "-\Div"]
		& \tcU^2 \arrow[l, "\bcurl"] \arrow[ul, shift left=0.9ex, "\bcurl"]
		& \mspace{-60mu} \text{interface fields (corrections)}
	\end{tikzcd}
\end{equation}
where the first two rows correspond to the decomposition 
\eqref{eq:pw_dual_spaces_decomposition}, and the third row contains 
the correction potentials constructed by the Poincaré operators.
Observe that these three sequences are in direct sum,
\begin{equation*}
	\tV^\ell_\pw\oplus\tcU^\ell = \tcA^\ell\oplus\tcJ^\ell\oplus\tcU^\ell 
\end{equation*}
since we have $\tcU^\ell\perp V^\ell_\pw$, while $\tV^\ell_\pw = \tcA^\ell\oplus\tcJ^\ell$ is in exact duality with $V^\ell_\pw$. 

\begin{remark}[the dual complex]\label{rem:dual_complex}
	The complex $\tV^\bullet_\pw\oplus\tcU^\bullet$ of \eqref{eq:dual_diagram} 
	does not depend on the weights, nor on the cuts.
	The dual functions however, and hence the dual spaces
	$\tV^\ell_\cc \subset 
	\tV^\ell_\pw\oplus\tcU^\ell$, depend on them. 
\end{remark}


\section{Application to multipatch spaces with non-matching interfaces}
\label{sec:nonmatching}

In this section we consider again multipatch spaces but different patches may now carry different logical grids, as in \cite{cps_bounded_2025}, with a nestedness condition: across every interior edge, the univariate space of one patch, the \emph{coarse} one, is a subspace of that of the other, the \emph{fine} one (in the case where both spaces are equal the choice is arbitrary). 
With the present approach however, we do not impose additional conditions around the vertices as was done in \cite{cps_bounded_2025}: only edge nestedness is assumed.

The strategy of Section~\ref{sec:strategy} then applies as in Section~\ref{sec:matching}, and this section follows the same plan; we
indicate at each step what is new or what changes.
\begin{itemize}
	\item In Section~\ref{sec:nm_setting} we describe the patch spaces and specify the edge nestedness, Assumption~\ref{ass:nm_edges}.
	\emph{What changes}: to describe the nested pair of univariate spaces across each interior edge, we introduce new primal and dual coefficients $q$, $\tilde q$.
	\item In Section~\ref{sec:nm_working_spaces} we recall the working spaces and their duals: the broken spaces and the patch duals of
	Section~\ref{sec:frames}, built patch by patch with the grid of each patch. Nothing changes here, as Assumption~\ref{ass:patch_duals} holds by applying Lemma~\ref{lem:patchwise_dual} patch by patch.
	\item In Section~\ref{sec:nm_initial_duals} we describe the conforming bases and the initial duals, with the same free weights as in
	Section~\ref{sec:conf_bases}. These conforming spaces satisfy the setting of Section~\ref{sec:setting}: they
	form a subcomplex, with local bases satisfying the scaling \eqref{eq:primal_scaling}. \emph{What changes}: a broken function of the fine patch attached to an interface may be a piece of
	\emph{several} conforming basis functions, so that Remark~\ref{rem:weighted_averages} does not apply. The initial duals are still
	combinations of the patch duals of the pieces, as in Lemma~\ref{lem:initial_duals}, but on the fine side the coefficients
	$a^\ell_{i\alpha}$ of \eqref{eq:A_def} are, up to the weights, those of the coarse univariate duals tested against the fine basis.
	%
	\item In Section~\ref{sec:nm_jumps} we describe the jump spaces.
	\emph{What changes}: they are characterized as in Lemma~\ref{lem:jumps}, but their bases consist of fine-to-coarse jumps, which involve the edge nestedness coefficients $q$: the corner jumps are unchanged, but the edge jumps of the fine level-$0$ indices next to a vertex also involve the corner dual of the coarse patch at this vertex.
	\item In Section~\ref{sec:nm_interface_fields} we describe the interface fields. \emph{What changes}: the two sides of a jump have different
	tangential factors, and the local potential $\sfH_e[Y]_e$ of a jump (Section~\ref{sec:interface_fields}) is no longer conforming: its
	normal flux, resp.\ trace, is discontinuous across the interface. The defect is removed by adding the $\bcurl$ of, resp.\ subtracting,
	a scalar \emph{defect potential} $\psi$ built from the antiderivative of the univariate defect, which changes neither the divergence
	of the local potential nor the curl identity.
	\item In Section~\ref{sec:nm_poincare} we build the Poincar\'e operators \eqref{eq:nm_H0_def}--\eqref{eq:nm_H1_def}. 
	The	formulas are the same as in Section~\ref{sec:poincare}, with the new jumps and interface fields, and the proof that Assumption~\ref{ass:homotopy}, together with (L3) of Assumption~\ref{ass:locality}, holds (Lemma~\ref{lem:nm_homotopy}) is that of Lemma~\ref{lem:homotopy}.
	The main result, Theorem~\ref{thm:nonmatching}, then follows from Theorem~\ref{thm:strategy}.
\end{itemize}

\subsection{Setting: patch spaces and edge nestedness}
\label{sec:nm_setting}

Every patch $\Omega_k$ carries univariate spaces $\VV^0_k$, $\VV^1_k$ with bases $\lambda^{0,k}_i$, $\lambda^{1,k}_j$ and duals
$\theta^k_i$, $\bar\theta^k_i$, $i = 0,\dots,n_k$, satisfying the assumptions of Appendix~\ref{sec:app_univariate} with the
constant $\kappa$ (in the examples, spline spaces of a common degree on nested knot vectors); we write $\hat h_k = (n_k+1)^{-1}$
and $h_k = H_k\hat h_k$. The patch spaces $V^\ell_k$, their broken bases, the patch duals $\sfT^\ell_k\Lambda^{\ell,k}_\bi$ and the
frames of Sections~\ref{sec:setting_2d}--\ref{sec:frames} are defined patch by patch with these spaces, and
Lemma~\ref{lem:patch_duals} holds on each patch with $n = n_k$.

\begin{assumption}[edge nestedness]\label{ass:nm_edges}
	For every interior edge $e$, the two patches of $\cK(e)$ are a coarse patch $k_-(e)$ and a fine patch $k_+(e)$ with
	$\VV^0_{k_-(e)}\subset\VV^0_{k_+(e)}$; equality is allowed, in which case $k_-(e)$ and $k_+(e)$ are an
	arbitrary labelling of the two patches of $\cK(e)$, and the edge is \emph{locally matching} if moreover the two bases are the same (below, $\pm$ refers to $k_\pm(e)$, and we write $n_e\coloneqq n_{k_-(e)}$, $n_+\coloneqq n_{k_+(e)}$). Moreover the refinement is graded: the coarse functions expand in a bounded number of fine ones,
	\begin{equation}\label{eq:nm_q}
		\lambda^{0,-}_m = \sum_{j=0}^{n_+}q^{0,e}_{mj}\,\lambda^{0,+}_j,
		\quad 0\le m\le n_e,
		\qquad q^{0,e}_{mj} = \sprod{\theta^+_j}{\lambda^{0,-}_m},
		\qquad \#\{j : q^{0,e}_{mj}\ne0\}\le\kappa,
	\end{equation}
	and the resolutions are comparable, $1\le n_+/n_e\le\kappa$. Boundary edges have $\cK(e) = \{k_-(e)\}$, and every edge has at
	least two coarse cells (hence $n_e\ge2$). Finally we assume that the supports $s^k_i\coloneqq\supp\lambda^{0,k}_i$ of the univariate basis functions 
	satisfy, as for B-splines on nested knot vectors:
	\begin{equation}\label{eq:nm_bspline_supports}
		\text{for every } j \text{ there is } m \text{ with } q^{0,e}_{mj}\ne0 \text{ and } s^+_j\subset s^-_m,
		\qquad 
		s^-_0\cap s^+_{n_+} \text{ and } s^-_{n_e}\cap s^+_0 \text{ have measure zero}.
	\end{equation}
\end{assumption}

In the sequel the indices $m$ will always refer to the coarse level-$0$ or level-$1$ indices of $e$, and the indices $j$ to the fine ones, in the parametrization of $e$.
Let us now verify that the support conditions \eqref{eq:nm_bspline_supports} hold as announced for B-splines on nested open knot vectors, using the local linear independence \cite{Schumaker_2007} (on a nonempty knot interval, the B-splines that do not vanish there are linearly independent).
First, using the partition of unity of both bases we see that 
$\sum_m q^{0,e}_{mj} = \sum_m \sprod{\theta^+_j}{\lambda^{0,-}_m} = 
\sprod{\theta^+_j}{1} = 1$, so that for every $j$ there exists 
$m$ such that $q^{0,e}_{mj}\ne0$. Then, every nonempty fine knot interval $I\subset s^+_j$ lies in $s^-_m$: indeed, the endpoints of $s^-_m$ are coarse (hence fine) knots, so that $I$ is either contained in $s^-_m$ or outside it; in the latter case $\lambda^{0,-}_m = \sum_{j'}q^{0,e}_{mj'}\lambda^{0,+}_{j'}$ vanishes on $I$,
and since $\lambda^{0,+}_j$ does not vanish on $I$, local linear independence gives $q^{0,e}_{mj} = 0$. Hence $s^+_j\subset s^-_m$ holds.
Finally, $s^-_0$, resp.\ $s^+_{n_+}$, ends at the first interior coarse knot, resp.\ starts at the last interior fine knot,
while $s^+_0$, resp.\ $s^-_{n_e}$, ends at the first interior fine knot, resp.\ starts at the last interior coarse knot; since $e$ has at least one
interior coarse knot, which is also a fine knot, both intersections are at most a point.
Note that $n_e = \dim\VV^1_-$ (the number of coarse cells of $e$ for splines with $p = 1$), and that the labelling $k_\pm(e)$ of the two patches of an interior edge fixes its edge-based parametrization (Appendix~\ref{sec:app_frames}):
$e$ is the edge $\{\hx_2 = 0\}$ of the coarse patch and $\{\hx_1 = 0\}$ of the fine one, with the common parameter $t$.

Nestedness of $\VV^0$ implies that of $\VV^1$: since $\lambda^1_m = -\big(\sum_{i<m}\lambda^0_i\big)'$, we have
\begin{equation}\label{eq:nm_q1}
	\lambda^{1,-}_m = \sum_{j=1}^{n_+}q^{1,e}_{mj}\,\lambda^{1,+}_j,
	\quad 1\le m\le n_e,
	\qquad
	q^{1,e}_{mj} \coloneqq Q^e_{m,j-1} - Q^e_{mj},
	\qquad Q^e_{mj}\coloneqq\sum_{i<m}q^{0,e}_{ij}\quad (0\le j\le n_+).
\end{equation}
Besides these \emph{primal} coefficients, which expand the coarse functions in the fine ones, the construction uses the
\emph{dual} coefficients
\begin{equation}\label{eq:nm_b}
	\tilde q^{0,e}_{mj} \coloneqq \sprod{\theta^-_m}{\lambda^{0,+}_j},
	\qquad
	\tilde q^{1,e}_{mj} \coloneqq \sprod{\Delta\bar\theta^-_m}{\lambda^{1,+}_j},
\end{equation}
which test the coarse duals against the fine basis. They satisfy
\begin{equation}\label{eq:nm_cb_identities}
	\sum_m q^{0,e}_{mj} = 1,
	\quad q^{0,e}_{m0} = \delta_{m0},\ \ q^{0,e}_{mn_+} = \delta_{mn_e},
	\qquad
	\sum_j \tilde q^{0,e}_{mj}q^{0,e}_{m'j} = \delta_{mm'},
	\qquad
	\sum_j \tilde q^{1,e}_{mj}q^{1,e}_{m'j} = \delta_{mm'},
\end{equation}
the first three following from the partition of unity and the endpoint interpolation, and the last two from
$\sum_j\tilde q^{0,e}_{mj}q^{0,e}_{m'j} = \sprod{\theta^-_m}{\lambda^{0,-}_{m'}}$ by \eqref{eq:nm_q}, and likewise for level $1$. All these coefficients
are bounded by a constant depending on $\kappa$, with a bounded number of nonzero entries per row and per column.
Indeed, since $\norm{\lambda^{0,\pm}_i}_{L^\infty}\le1$ and $\norm{\theta^\pm_i}_{L^1}\le\norm{\theta^\pm_i}_{L^\infty}\diam s^\pm_i\le\kappa^2$ by
\eqref{eq:app_theta_bounds}, we have $|q^{0,e}_{mj}|\le\kappa^2$ and $|\tilde q^{0,e}_{mj}|\le\kappa^2$; these entries vanish unless $s^-_m$ meets $s^+_j$, so that
by \eqref{eq:nm_bspline_supports} and the grading there is a bounded number of them per row and column, and
$|q^{1,e}_{mj}|\le2\max_{j'}\sum_i|q^{0,e}_{ij'}|\le C$ by \eqref{eq:nm_q1}. Finally
$|\tilde q^{1,e}_{mj}|\le\norm{\Delta\bar\theta^-_m}_{L^\infty}\norm{\lambda^{1,+}_j}_{L^1}\le C$ by \eqref{eq:app_theta_bounds}, since $\lambda^{1,+}_j$ is
supported in $s^+_{j-1}\cap s^+_j$ (by the ordered supports), where $\norm{\lambda^{1,+}_j}_{L^2}\le C\hat h_+^{-1/2}$ (Appendix~\ref{sec:app_patch_duals}).
The numbers of nonzero entries of $q^{1,e}$ and $\tilde q^{1,e}$ are bounded likewise, by the supports and the grading. In the
matching case $q^{0,e}_{mj} = \tilde q^{0,e}_{mj} = \delta_{mj}$ and $q^{1,e}_{mj} = \tilde q^{1,e}_{mj} = \delta_{mj}$, and for the sake of conciseness we will drop the superscript $e$ when the edge is clear from the context.

\paragraph{Locality.}
The cells are those of the patch meshes; by Assumption~\ref{ass:nm_edges} and \eqref{eq:app_quasi_uniform} the mesh sizes of
adjacent patches are comparable, and the conforming bases of Section~\ref{sec:nm_initial_duals} are local with the scaling \eqref{eq:primal_scaling_2d}: each conforming
function is a sum of a bounded number of broken functions with bounded coefficients. All constants below depend only on $\kappa$,
including the grading constants of Assumption~\ref{ass:nm_edges}. Every statement of Section~\ref{sec:matching} which is used below
is applied patch by patch, where only the grid of that patch is involved.

\paragraph{Illustrations.}
The figures of this section show the construction on the $3$-patch star of
Section~\ref{sec:setting_2d}, with the patch $\Omega_{k_1}$ refined once ($n = 4$ coarse cells, $p = 1$), so that the two
interior edges $e_1$ and $e_2$ are non-matching with $k_+ = k_1$ (for both edges), while the cut $e_0$ between $\Omega_{k_2}$ and $\Omega_{k_0}$ is matching.
On each patch the univariate functions are the same B-splines and $L^2$-minimal local duals as in the figures of Section~\ref{sec:matching},
built with the grid of the patch, and the weights are the uniform weights of Section~\ref{sec:setting_2d}. As in the matching case,
these choices and the cut $e_0$ determine the final dual functions \eqref{eq:corrected_duals}; the fields shown were computed by following the construction of this section step by
step (initial duals, jump derivatives, Poincar\'e operators).

\subsection{Working spaces and patch duals}
\label{sec:nm_working_spaces}

The broken spaces $V^\ell_\pw = \bigoplus_kV^\ell_k$ with their broken bases, the patchwise dual spaces
$\tV^\ell_\pw = \bigoplus_k\sfT^\ell_kV^\ell_k$ and $\sfT^\ell = \sum_k\sfT^\ell_k$ are those of Section~\ref{sec:frames}, each
patch with its own grid, and Lemma~\ref{lem:patchwise_dual} holds verbatim: Assumption~\ref{ass:patch_duals} is satisfied with exact
duality and \eqref{eq:ibp_pw}, since its proof only involves one patch at a time.

\subsection{Conforming bases, weights and initial duals}
\label{sec:nm_initial_duals}

\paragraph{Conforming bases.}
We use the bases of \cite[Section~4.2]{cps_bounded_2025}. For an edge $e$ and $k\in\cK(e)$, $\Lambda^{0,k}_{e,i}$ denotes the broken
function of $\Omega_k$ at the level-$0$ index $i$ of $e$ in the grid of $\Omega_k$, as in \eqref{eq:app_Lambda_ke}, and
$\bLambda^{1,k}_{e,i}$ the one with tangential trace $\lambda^{1,k}_i$ on $e$, as in Section~\ref{sec:frames}.
\begin{itemize}
	\item $V^0_\cc$: the patch-interior functions $\Lambda^{0,\cc}_{k,\bi} = \Lambda^{0,k}_\bi$, $\bi\in\bcI^0_0(k)$; the edge functions
	\begin{equation}\label{eq:nm_Lambda_e}
		\Lambda^{0,\cc}_{e,m} \coloneqq \Lambda^{0,-}_{e,m} + \sum_{j}q^{0,e}_{mj}\,\Lambda^{0,+}_{e,j},
		\qquad 0<m<n_e,
	\end{equation}
	whose trace on $e$ is the coarse function $\lambda^{0,-}_m$ from both sides (the second sum is absent on a boundary edge); and the vertex functions,
	which vanish outside $\Omega(\bfv)$ and are defined by their pieces on the patches around $\bfv$,
	\begin{equation}\label{eq:nm_Lambda_v}
		\Lambda^{0,\cc}_\bfv \coloneqq \sum_{r\in\ZZ_K}\Lambda^{0,\cc}_\bfv\one_{\Omega_{k_r}},
		\qquad 
		\Lambda^{0,\cc}_\bfv\one_{\Omega_{k_r}} \coloneqq \cF^0_{k_r}\big(\lambda^{0,e_r}_\bfv\otimes\lambda^{0,r}_0 + \lambda^{0,r}_0\otimes\lambda^{0,e_{r+1}}_\bfv - \lambda^{0,r}_0\otimes\lambda^{0,r}_0\big),
	\end{equation}
	in the vertex-based parametrization, where $\one_D$ is the indicator function of $D$ and
	\begin{equation}
		\label{eq:nm_lambda_ev}
		\lambda^{0,e}_\bfv\coloneqq\lambda^{0,-}_{i^e_-(\bfv)},
		\qquad e \in \cE(\bfv),
	\end{equation}
	is the coarse univariate function of $e$ at $\bfv$; here
	$i^e_\pm(\bfv)\in\{0,n_\pm\}$ is the index of $\bfv$ among the level-$0$ indices of $e$ in the two grids (with $n_\pm = n_{k_\pm(e)}$, and
	$i^e_-(\bfv) = 0$ if and only if $i^e_+(\bfv) = 0$). By the symmetry $\lambda^0_i(1-\hx) = \lambda^0_{n-i}(\hx)$ of the univariate bases
	(Appendix~\ref{sec:app_univariate}), $\lambda^{0,e}_\bfv$ is the first function $\lambda^{0,k_-(e)}_0$ along $e$ in the vertex-based
	parametrization of $\Omega_{k_-(e)}$, whether or not it is aligned with the edge-based one. The traces of the pieces on $\Omega_{k_r}$ and
	$\Omega_{k_{r+1}}$ on $e_{r+1}$ are both $\lambda^{0,e_{r+1}}_\bfv$. In the broken basis, the pieces read
	\begin{equation}\label{eq:nm_Lambda_vr}
		\Lambda^{0,\cc}_\bfv\one_{\Omega_{k_r}} = \Lambda^{0,r}_\bfv
		+ \sum_{e\in\{e_r,e_{r+1}\} : k_+(e) = k_r}\ \sum_{0<j<n_+}q^{0,e}_{i^e_-(\bfv),j}\,\Lambda^{0,+}_{e,j},
	\end{equation}
	so that $\Lambda^{0,\cc}_\bfv\one_{\Omega_{k_r}} = \Lambda^{0,r}_\bfv$ if $k_r$ is coarse for both edges. Indeed, let
	$e\in\{e_r,e_{r+1}\}$. If $k_r = k_-(e)$ (in particular if $e$ is a boundary edge), then $\lambda^{0,e}_\bfv = \lambda^{0,r}_0$ along $e$,
	as just seen. If $k_r = k_+(e)$, then $\lambda^{0,e}_\bfv = \sum_{j=0}^{n_+}q^{0,e}_{i^e_-(\bfv),j}\lambda^{0,+}_j$ by \eqref{eq:nm_q}, in
	the edge-based parametrization, where the term $j = i^e_+(\bfv)$ (the corner at $\bfv$) has the coefficient $1$ and the term
	$j = n_+-i^e_+(\bfv)$ (the corner at the other endpoint of $e$) vanishes, since $q^0_{00} = q^0_{n_en_+} = 1$ and
	$q^0_{0n_+} = q^0_{n_e0} = 0$ by \eqref{eq:nm_cb_identities}; the corresponding broken functions of $\Omega_{k_r}$ are the
	$\Lambda^{0,+}_{e,j}$, since the vertex-based parametrization of $\Omega_{k_r}$ is its edge-based one for $e_{r+1}$ if
	$k_r = k_+(e_{r+1})$ (and then $i^{e_{r+1}}_\pm(\bfv) = 0$), while if $k_r = k_+(e_r)$, the vertex-based parametrization of $\Omega_{k_r}$
	and its edge-based one for $e_r$ differ by $(\hx_1,\hx_2)\mapsto(\hx_2,1-\hx_1)$ (and then $i^{e_r}_\pm(\bfv) = n_\pm$). Hence each of
	the two first tensor products in \eqref{eq:nm_Lambda_v} contains the corner function $\lambda^{0,r}_0\otimes\lambda^{0,r}_0$ with the
	coefficient $1$, and the third term subtracts it once: the corner function $\Lambda^{0,r}_\bfv$ has the coefficient $1 + 1 - 1 = 1$ in
	\eqref{eq:nm_Lambda_vr}, and the double sum collects the fine terms $j\ne i^e_+(\bfv)$ of the two expansions.
	\item $V^1_\cc$: the patch-interior functions \eqref{eq:interior_fun_V1} of each patch; the edge functions
	\begin{equation}\label{eq:nm_Lambda1_e}
		\bLambda^{1,\cc}_{e,m} \coloneqq \bLambda^{1,-}_{e,m} + \sum_jq^{1,e}_{mj}\,\bLambda^{1,+}_{e,j},
		\qquad 1\le m\le n_e,
	\end{equation}
	whose tangential trace on $e$ is $\lambda^{1,-}_m$ from both sides (again, the second sum is absent on a boundary edge); 
	those with $m\in\{1,n_e\}$ are the \emph{vertex-adjacent} functions, and as in
	\eqref{eq:vertex_edge_fun_V1} we write $\bLambda^{1,\cc}_{e,\bfv}$ for the one among $\pm\bLambda^{1,\cc}_{e,1}$, $\pm\bLambda^{1,\cc}_{e,n_e}$
	whose tangential trace is the coarse function $\lambda^{1,e}_1$ of the level-$1$ index of $e$ next to $\bfv$, parametrized from $\bfv$.
	\item $V^2_\cc = V^2_\pw$ with the broken basis.
\end{itemize}
These families are bases: for $\ell = 0$ this is \cite[Lemma~4.2]{cps_bounded_2025},
and for $\ell = 1$ it follows from the fact that the tangential traces of $\bu\in V^1_\cc$ on $e$ agree from both sides, so that they
lie in $\VV^1_-$: the coefficients of $\bu$ on $\bLambda^{1,-}_{e,m}$ and $\bLambda^{1,+}_{e,j}$ are $u_{e,m}$ and
$\sum_mu_{e,m}q^{1,e}_{mj}$, where $\sum_mu_{e,m}\lambda^{1,-}_m$ is the trace. In the matching case all these functions
reduce to those of Section~\ref{sec:conf_bases}.
The discrete derivatives of these bases are given by the following lemma.

\begin{lemma}[discrete derivatives]\label{lem:nm_derivatives}
	For an edge $e$, in its edge-based parametrization, and a vertex $\bfv$,
	\begin{align}
		\nabla\Lambda^{0,\cc}_{e,m} &= \bLambda^{1,\cc}_{e,m} - \bLambda^{1,\cc}_{e,m+1} - \bLambda^{1,-}_{2,(m,1)} - \sum_jq^{0,e}_{mj}\,\bLambda^{1,+}_{1,(1,j)},
		\qquad 0<m<n_e,
		\label{eq:nm_grad_edge}
		\\
		\nabla\Lambda^{0,\cc}_\bfv &= -\sum_{e\in\cE(\bfv)}\bLambda^{1,\cc}_{e,\bfv}
		- \sum_{e\in\cE_{\rm int}(\bfv)}\sum_{0<j<n_+}q^{0,e}_{i^e_-(\bfv),j}\,\bLambda^{1,+}_{1,(1,j)},
		\label{eq:nm_grad_vertex}
		\\
		\curl\bLambda^{1,\cc}_{e,m} &= \Lambda^{2,-}_{(m,1)} - \sum_jq^{1,e}_{mj}\,\Lambda^{2,+}_{(1,j)},
		\qquad 1\le m\le n_e,
		\label{eq:nm_curl_edge}
	\end{align}
	where in \eqref{eq:nm_grad_edge} the terms $\bLambda^{1,\cc}_{e,1}$ and $\bLambda^{1,\cc}_{e,n_e}$ stand for $\pm$ the vertex-adjacent
	functions, and in \eqref{eq:nm_grad_vertex} the fine normal functions $\bLambda^{1,+}_{1,(1,j)}$ are those of $\Omega_{k_+(e)}$ in the
	edge-based parametrization of $e$. On a boundary edge, the fine sums in \eqref{eq:nm_grad_edge} and \eqref{eq:nm_curl_edge} are absent.
\end{lemma}

\begin{proof}
	The derivatives of conforming functions are conforming, and we expand them in the bases above. For $\bu\in V^1_\cc$, the coefficient
	on an edge function $\bLambda^{1,\cc}_{e,m}$ is the coefficient of $\lambda^{1,-}_m$ in the tangential trace of $\bu$ on $e$ (see after the
	bases), and the coefficient on a patch-interior function \eqref{eq:interior_fun_V1} is the coefficient of $\bu$ on this broken function,
	which is a piece of no other conforming function. For $\bu = \nabla\phi$, the tangential trace on $e$ is the derivative $\partial_t(\phi|_e)$,
	and the broken coefficients are obtained by applying \eqref{eq:app_nabla_kd} to the pieces of $\phi$. For the level-$0$ indices of an edge, in the
	edge-based parametrization, this gives
	\begin{equation*}
		\nabla\Lambda^{0,-}_{(i,0)} = \bLambda^{1,-}_{1,(i,0)} - \bLambda^{1,-}_{1,(i+1,0)} - \bLambda^{1,-}_{2,(i,1)},
		\qquad
		\nabla\Lambda^{0,+}_{(0,i)} = -\bLambda^{1,+}_{1,(1,i)} + \bLambda^{1,+}_{2,(0,i)} - \bLambda^{1,+}_{2,(0,i+1)},
	\end{equation*}
	with the convention that the functions with an index outside their index set vanish: the first two, resp.\ the last two, terms are
	tangential to $e$, and the normal fields $\bLambda^{1,-}_{2,(i,1)}$, resp.\ $\bLambda^{1,+}_{1,(1,i)}$, are patch-interior functions for
	$0<i<n_e$, resp.\ $0<i<n_+$, by \eqref{eq:interior_fun_V1}.

	\emph{Edge functions.} The trace of $\Lambda^{0,\cc}_{e,m}$ on $e$ is $\lambda^{0,-}_m$, with the derivative
	$\lambda^{1,-}_m - \lambda^{1,-}_{m+1}$ by \eqref{eq:app_dlambda}, and it vanishes on the other edges: this gives the first two terms of
	\eqref{eq:nm_grad_edge}. The patch-interior terms are the normal fields of the pieces $\Lambda^{0,-}_{e,m} = \Lambda^{0,-}_{(m,0)}$ and
	$\Lambda^{0,+}_{e,j} = \Lambda^{0,+}_{(0,j)}$, $0<j<n_+$, in \eqref{eq:nm_Lambda_e} (recall that $q^0_{m0} = q^0_{mn_+} = 0$).

	\emph{Vertex functions.} The trace of $\Lambda^{0,\cc}_\bfv$ on an edge $e\in\cE(\bfv)$ is $\lambda^{0,e}_\bfv = \lambda^{0,-}_{i^e_-(\bfv)}$
	by \eqref{eq:nm_lambda_ev}, and it vanishes on the other edges. By \eqref{eq:app_dlambda}, its derivative is $-\lambda^{1,-}_1$ if
	$i^e_-(\bfv) = 0$ and $\lambda^{1,-}_{n_e}$ if $i^e_-(\bfv) = n_e$, i.e.\ the tangential trace of $-\bLambda^{1,\cc}_{e,\bfv}$ in both cases,
	since $\bLambda^{1,\cc}_{e,\bfv} = \bLambda^{1,\cc}_{e,1}$, resp.\ $-\bLambda^{1,\cc}_{e,n_e}$: its tangential trace is $\lambda^{1,-}_1$ with
	$e$ parametrized from $\bfv$, and $\lambda^1_{n+1-i}(1-\hx) = \lambda^1_i(\hx)$ by the symmetry of the $\lambda^0_i$. The patch-interior terms
	are those of the pieces \eqref{eq:nm_Lambda_vr}: a corner function has none, and each fine piece $q^{0,e}_{i^e_-(\bfv),j}\Lambda^{0,+}_{e,j}$, $0<j<n_+$,
	contributes $-q^{0,e}_{i^e_-(\bfv),j}\bLambda^{1,+}_{1,(1,j)}$.

	\emph{Curl.} Since $V^2_\cc = V^2_\pw$ with the broken basis, \eqref{eq:nm_curl_edge} follows from \eqref{eq:app_curl_kd} applied to the
	pieces $\bLambda^{1,-}_{e,m} = \bLambda^{1,-}_{1,(m,0)}$ and $\bLambda^{1,+}_{e,j} = \bLambda^{1,+}_{2,(0,j)}$ in \eqref{eq:nm_Lambda1_e}:
	$\curl\bLambda^{1,-}_{1,(m,0)} = \Lambda^{2,-}_{(m,1)}$ and $\curl\bLambda^{1,+}_{2,(0,j)} = -\Lambda^{2,+}_{(1,j)}$, with the same convention.
\end{proof}

By \eqref{eq:nm_grad_edge} and \eqref{eq:nm_grad_vertex}, the fine terms of $\nabla\Lambda^{0,\cc}_\bfv$ along $e$ are given by the
expression $-\sum_jq^{0,e}_{mj}\bLambda^{1,+}_{1,(1,j)}$ of \eqref{eq:nm_grad_edge} at $m = i^e_-(\bfv)$, restricted to $0<j<n_+$ (for B-splines, $q^{0,e}_{i^e_-(\bfv),j}\ne0$ only for fine
functions supported in the coarse cell of $e$ at $\bfv$, by the support argument after Assumption~\ref{ass:nm_edges}). Thus a fine broken function
attached to an interface is a piece of several conforming functions, the coefficients $c^\ell_{i\alpha}$ of \eqref{eq:c_coeffs} of the fine pieces being the refinement coefficients $q^{0,e}_{mj}$, $q^{1,e}_{mj}$:
$\bLambda^{1,+}_{e,j}$ is a piece of every $\bLambda^{1,\cc}_{e,m}$ with $q^{1}_{mj}\ne0$, and the fine normal functions
$\bLambda^{1,+}_{1,(1,j)}$ with $q^{0,e}_{i^e_-(\bfv),j}\ne0$, $0<j<n_+$, occur in the gradient of the vertex function. In particular the primal coefficients
\eqref{eq:primal_coeffs} are bounded, with a bounded number of nonzero entries per row.

\paragraph{Initial duals.}
The weights $\omega^e_k$, $k\in\cK(e)$, and $\omega^\bfv_r$, $r\in\ZZ_K$, are as in Section~\ref{sec:conf_bases}, and we write
$\omega^e_\pm\coloneqq\omega^e_{k_\pm(e)}$. The initial duals of the conforming functions attached to an interface combine the patch duals of
their pieces, with the dual coefficients \eqref{eq:nm_b} on the fine side.

\begin{lemma}[initial duals]\label{lem:nm_initial_duals}
	The fields
	\begin{equation}
		A^0_{k,\bi} \coloneqq \sfT^0_k\Lambda^{0,k}_\bi,
		\qquad
		A^0_{e,m} \coloneqq \omega^e_-\,\sfT^0_-\Lambda^{0,-}_{e,m} + \omega^e_+\sum_j\tilde q^{0,e}_{mj}\,\sfT^0_+\Lambda^{0,+}_{e,j},
		\qquad
		A^0_\bfv \coloneqq \sum_{r\in\ZZ_K}\omega^\bfv_r\,\sfT^0_r\Lambda^{0,r}_\bfv
		\label{eq:nm_A0}
	\end{equation}
	defined for $\bi\in\bcI^0_0(k)$ and $0<m<n_e$, 
	\begin{equation}
		A^1_{k,d,\bi} \coloneqq \sfT^1_k\bLambda^{1,k}_{d,\bi},
		\qquad
		A^{1,e}_m \coloneqq \omega^e_-\,\sfT^1_-\bLambda^{1,-}_{e,m} + \omega^e_+\sum_j\tilde q^{1,e}_{mj}\,\sfT^1_+\bLambda^{1,+}_{e,j}
		\label{eq:nm_A1}
	\end{equation}
	for $(d,\bi) \in \bcI^1_0(k)$ and $1\le m\le n_e$, and
	\begin{equation}
		A^2_{k,\bi} \coloneqq \sfT^2_k\Lambda^{2,k}_\bi
		\label{eq:nm_A2}		
	\end{equation}
	for $\bi\in\bcI^2(k)$
	(where the fine-side terms are absent on a boundary edge, and $\sfT^0_r\Lambda^{0,r}_\bfv = \sfT^0_{k_r}\Lambda^{0,k_r}_{\bm0}$ are the corner duals),
	satisfy Assumption~\ref{ass:initial_duals} (i.e. the 
	biorthogonality relations) and (L1), (L2) of Assumption~\ref{ass:locality}.
\end{lemma}

\begin{proof}
	\emph{Biorthogonality.} By Lemma~\ref{lem:initial_duals}, it suffices to check \eqref{eq:a_biorth}, with the coefficients $a^\ell_{i\alpha}$
	read off \eqref{eq:nm_A0}--\eqref{eq:nm_A2} and the coefficients $c^\ell_{l\alpha}$ of the pieces read off
	\eqref{eq:nm_Lambda_e}--\eqref{eq:nm_Lambda1_e}. These coefficients are listed in the two tables below, where $\bfv_0$, $\bfv_1$ are the endpoints of an interior edge $e$ at
	$t = 0$ and $t = 1$.
	\begin{center}
		\small
		\renewcommand{\arraystretch}{1.25}
		\begin{tabular}{llll}
			\toprule
			level & initial dual $A^\ell_i$ & patch duals $\sfT^\ell\Lambda^\ell_\alpha$ in $A^\ell_i$ & coefficients $a^\ell_{i\alpha}$ \\
			\midrule
			$0$ & $A^0_{k,\bi}$, $\bi\in\bcI^0_0(k)$ & $\sfT^0_k\Lambda^{0,k}_\bi$ & $1$ \\
			& $A^0_{e,m}$, $0<m<n_e$ & $\sfT^0_-\Lambda^{0,-}_{e,m}$, $\sfT^0_+\Lambda^{0,+}_{e,j}$ ($0\le j\le n_+$) & $\omega^e_-$, $\omega^e_+\tilde q^0_{mj}$ \\
			& $A^0_\bfv$ & $\sfT^0_r\Lambda^{0,r}_\bfv$ ($r\in\ZZ_K$) & $\omega^\bfv_r$ \\
			\midrule
			$1$ & $A^1_{k,d,\bi}$, $(d,\bi)\in\bcI^1_0(k)$ & $\sfT^1_k\bLambda^{1,k}_{d,\bi}$ & $1$ \\
			& $A^{1,e}_m$, $1\le m\le n_e$ & $\sfT^1_-\bLambda^{1,-}_{e,m}$, $\sfT^1_+\bLambda^{1,+}_{e,j}$ ($1\le j\le n_+$) & $\omega^e_-$, $\omega^e_+\tilde q^1_{mj}$ \\
			\midrule
			$2$ & $A^2_{k,\bi}$, $\bi\in\bcI^2(k)$ & $\sfT^2_k\Lambda^{2,k}_\bi$ & $1$ \\
			\bottomrule
		\end{tabular}

		\bigskip
		\begin{tabular}{llll}
			\toprule
			level & broken piece $\Lambda^\ell_\alpha$ & conforming functions $\Lambda^{\ell,\cc}_l$ containing it & coefficients $c^\ell_{l\alpha}$ \\
			\midrule
			$0$ & $\Lambda^{0,k}_\bi$, $\bi\in\bcI^0_0(k)$ & $\Lambda^{0,\cc}_{k,\bi}$ & $1$ \\
			& $\Lambda^{0,-}_{e,m}$, $0<m<n_e$ & $\Lambda^{0,\cc}_{e,m}$ & $1$ \\
			& $\Lambda^{0,+}_{e,j}$, $0<j<n_+$ & $\Lambda^{0,\cc}_{e,m}$ ($0<m<n_e$), $\Lambda^{0,\cc}_{\bfv_0}$, $\Lambda^{0,\cc}_{\bfv_1}$
				& $q^0_{mj}$, $q^0_{0j}$, $q^0_{n_ej}$ \\
			& $\Lambda^{0,r}_\bfv$ (corner) & $\Lambda^{0,\cc}_\bfv$ & $1$ \\
			\midrule
			$1$ & $\bLambda^{1,k}_{d,\bi}$, $(d,\bi)\in\bcI^1_0(k)$ & $\bLambda^{1,\cc}_{k,d,\bi}$ & $1$ \\
			& $\bLambda^{1,-}_{e,m}$, $1\le m\le n_e$ & $\bLambda^{1,\cc}_{e,m}$ & $1$ \\
			& $\bLambda^{1,+}_{e,j}$, $1\le j\le n_+$ & $\bLambda^{1,\cc}_{e,m}$ ($1\le m\le n_e$) & $q^1_{mj}$ \\
			\midrule
			$2$ & $\Lambda^{2,k}_\bi$, $\bi\in\bcI^2(k)$ & $\Lambda^{2,\cc}_{k,\bi}$ & $1$ \\
			\bottomrule
		\end{tabular}
	\end{center}
	In the first table, the fine patch duals with $j\in\{0,n_+\}$ in $A^0_{e,m}$ are corner duals, and on a boundary edge there are no
	fine terms and $\omega^e_- = 1$.
	Two entries of the second table need a justification. A corner function $\Lambda^{0,r}_\bfv$ has the coefficient $1$ in
	$\Lambda^{0,\cc}_\bfv$ by \eqref{eq:nm_Lambda_vr}, and it is a piece of no other conforming function, since $q^0_{m0} = 0$ for $0<m\le n_e$ and
	$q^0_{mn_+} = 0$ for $0\le m<n_e$. The coefficients $q^0_{0j}$, $q^0_{n_ej}$ of a fine piece $\Lambda^{0,+}_{e,j}$ in the vertex functions are
	the coefficients $q^{0,e}_{i^e_-(\bfv),j}$ of \eqref{eq:nm_Lambda_vr}, with $\bfv = \bfv_0$, resp.\ $\bfv = \bfv_1$; for
	$j\in\{0,n_+\}$ the fine pieces are corner functions.

	Hence \eqref{eq:a_biorth} is immediate for $A^0_{k,\bi}$, $A^1_{k,d,\bi}$ and $A^2_{k,\bi}$, and for $A^0_\bfv$ the sum is
	$\sum_{\alpha} a^0_{\bfv, \alpha}\,c^0_{\bfv, \alpha} = \sum_r\omega^\bfv_r = 1$ for $\Lambda^{0,\cc}_\bfv$ and $0$ for the other conforming functions. For $A^0_{e,m}$, $0<m<n_e$, the sum is
	$$
	\sum_{\alpha} a^0_{(e,m), \alpha}\,c^0_{(e,m'), \alpha} 
	= \omega^e_-\delta_{mm'} + \omega^e_+\sum_j\tilde q^0_{mj}q^0_{m'j} = (\omega^e_- + \omega^e_+) \delta_{mm'} = \delta_{mm'}
	$$ 
	for $\Lambda^{0,\cc}_{e,m'}$, by \eqref{eq:nm_cb_identities} and $\omega^e_-+\omega^e_+ = 1$, and
	$\omega^e_+\sum_j\tilde q^0_{mj}q^0_{0j} = \omega^e_+\delta_{m0} = 0$, resp.\ $\omega^e_+\sum_j\tilde q^0_{mj}q^0_{n_ej} = 0$, for the
	vertex functions of $\bfv_0$, resp.\ $\bfv_1$; it vanishes for all other
	conforming functions, which have no piece in common with $A^0_{e,m}$. Likewise, for $A^{1,e}_m$ the sum is
	$\omega^e_-\delta_{mm'} + \omega^e_+\sum_j\tilde q^1_{mj}q^1_{m'j} = \delta_{mm'}$ for $\bLambda^{1,\cc}_{e,m'}$ and $0$ for the other conforming
	functions.

	\emph{(L1), (L2).} Each initial dual is a combination of at most $C$ patch duals of broken functions whose supports meet $\supp\Lambda^{\ell,\cc}_i$,
	with coefficients bounded by $\max(|\omega|,|\omega\tilde q|)\le C$ (Section~\ref{sec:nm_setting}), and its dual derivative is given by
	\eqref{eq:patch_dual_chain} on each patch; the supports and bounds \eqref{eq:patch_dual_bounds} with $h_-\sim h_+$ give (L1).
	(L2) is the boundedness of the coefficients in \eqref{eq:nm_grad_edge}--\eqref{eq:nm_curl_edge}, with a bounded number of nonzero
	entries per row by the grading.
\end{proof}

\begin{lemma}[trace pairings]\label{lem:nm_trace_pairing}
	Let $\Omega_k$ be a patch with an edge $e$ at $\{s = 0\}$ in a frame $(s,t)$ with the grid of $\Omega_k$, and $g\in L^2(0,1)$. Then
	\begin{equation}\label{eq:nm_trace_pairing}
		\sprod{\tcF^0_k\big(\theta^k_0(s)\,g(t)\big)}{\phi} = \sprod{g}{\hat\phi(0,\cdot)} \quad(\phi\in V^0_k),
		\qquad
		\sprod{\tcF^1_k\big(\be_t\,\theta^k_0(s)\,g(t)\big)}{\bu} = \sprod{g}{\hat u_t(0,\cdot)} \quad(\bu\in V^1_k),
	\end{equation}
	where $\hat\phi$ and $\hat u_t$ are the pullback of $\phi$ and the tangential component of the pullback of $\bu$: the fields pair with a
	function, resp.\ a field, through its trace, resp.\ its tangential trace, on $e$ in the logical variables.
\end{lemma}
\begin{proof}
	The pushforwards preserve the pairings (Appendix~\ref{sec:app_patch_duals}), so we work on the logical patch, where
	$\hat\phi = \sum_{i,j}\phi_{ij}\lambda^0_i(s)\lambda^0_j(t)$ and $\hat u_t = \sum_{i,j}u_{ij}\lambda^0_i(s)\lambda^1_j(t)$, the normal component
	of $\hat\bu$ pairing to zero with a field along $\be_t$. Since $\sprod{\theta_0}{\lambda^0_i} = \delta_{0i}$, the pairings are
	$\sum_j\phi_{0j}\sprod{g}{\lambda^0_j}$ and $\sum_ju_{0j}\sprod{g}{\lambda^1_j}$, and $\lambda^0_i(0) = \delta_{i0}$ gives
	$\hat\phi(0,\cdot) = \sum_j\phi_{0j}\lambda^0_j$, $\hat u_t(0,\cdot) = \sum_ju_{0j}\lambda^1_j$.
\end{proof}

\begin{remark}[averages of shared pieces]\label{rem:nm_shared}
	As a result of Lemma~\ref{lem:nm_trace_pairing}, the initial duals can be interpreted through the trace pairings: a dual field with the interface factor
	$\theta^k_0(s)$ in the normal direction and a tangential factor $g(t)$ along $e$ pairs with a function of $V^0_k$, resp.\ a field of
	$V^1_k$, through the edge integrals $\sprod{g}{\phi|_e}$, resp.\ $\sprod{g}{\btau_e\cdot\bu|_e}$. The fine-side
	sums in \eqref{eq:nm_A0}--\eqref{eq:nm_A1} have the tangential factors $\sum_j\tilde q^0_{mj}\theta^+_j$ and $\sum_j\tilde q^1_{mj}\Delta\bar\theta^+_j$,
	which pair with the fine traces exactly as $\theta^-_m$ and $\Delta\bar\theta^-_m$ do: for a fine trace
	$\phi|_e = \sum_j\phi_j\lambda^{0,+}_j\in\VV^0_+$, \eqref{eq:nm_b} gives
	\begin{equation*}
	\sprod{\sum_j\tilde q^0_{mj}\theta^+_j}{\phi|_e} = \sum_j\tilde q^0_{mj}\phi_j = \sum_j \sprod{\theta^-_m}{\lambda^{0,+}_j}\phi_j
	= \sprod{\theta^-_m}{\phi|_e},
	\end{equation*}
	and likewise, for a fine tangential trace $\btau_e\cdot\bu|_e = \sum_ju_j\lambda^{1,+}_j\in\VV^1_+$,
	\begin{equation*}
	\sprod{\sum_j\tilde q^1_{mj}\Delta\bar\theta^+_j}{\btau_e\cdot\bu|_e} = \sum_j\tilde q^1_{mj}u_j = \sum_j \sprod{\Delta\bar\theta^-_m}{\lambda^{1,+}_j}u_j
	= \sprod{\Delta\bar\theta^-_m}{\btau_e\cdot\bu|_e}.
	\end{equation*}
	Hence, on $V^0_\cc$, $A^0_{e,m}$ extracts from
	both sides the coefficient of $\lambda^{0,-}_m$ in the common trace on $e$. On $V^0_\pw$, where the two traces differ, the conforming
	projection $P^0$ in \eqref{eq:conf_proj} sets the coefficient of $\Lambda^{0,\cc}_{e,m}$ as
	the $\omega^e$-average of the coefficient of $\lambda^{0,-}_m$ in the coarse trace and in the coarse projection
	$\sum_m\sprod{\theta^-_m}{\cdot}\lambda^{0,-}_m$ of the fine trace; with Dirac weights $\omega^e = \delta_{k_-(e)}$ it reads the coarse side only,
	as the conforming projection of \cite{cps_bounded_2025}. Likewise, on $V^1_\pw$ the conforming projection $P^1$ keeps the coefficients of the patch-interior functions, and sets the
	coefficient of $\bLambda^{1,\cc}_{e,m}$ as the $\omega^e$-average of the coefficient of $\lambda^{1,-}_m$ in the coarse tangential trace and
	in the coarse projection $\sum_m\sprod{\Delta\bar\theta^-_m}{\cdot}\lambda^{1,-}_m$ of the fine tangential trace (see \eqref{eq:duals_on_e}
	and Lemma~\ref{lem:app_theta_bar}); we note that a conforming projection onto $V^1_\cc$ is not used in \cite{cps_bounded_2025}.
	The fine-side term of $A^0_{e,m}$ could also be replaced by the
	field $\tcF^0_+(\theta^+_0\otimes\theta^-_m)$ with the coarse factor along $e$, which extracts the same functional but is not a combination
	of patch duals, so that $\tV^0_\pw$ would have to be enlarged, beyond the exact duality of Assumption~\ref{ass:patch_duals} (see Remark~\ref{rem:inexact_duality}). The two choices differ by a field orthogonal to $V^0_\pw$, and coincide for Dirac weights on the coarse
	side; we keep the patch duals, which preserve the exact duality and with it the description of the jump spaces below.
\end{remark}

\subsection{Jump spaces on non-matching interfaces}
\label{sec:nm_jumps}

The characterization \eqref{eq:sum_0} of the jump spaces in Lemma~\ref{lem:jumps} still holds, since its proof only uses the exact
duality and the definition \eqref{eq:c_coeffs} of the coefficients $c^\ell_{i\alpha}$, not the structure of the conforming spaces. This
structure however has changed: a fine piece now belongs to several conforming functions, with the refinement coefficients $q$ as coefficients
$c^\ell_{i\alpha}$ (the second table in the proof of Lemma~\ref{lem:nm_initial_duals}). The bases of the jump spaces given in
Lemma~\ref{lem:jumps}(a), (b) are therefore replaced by bases built from \emph{fine-to-coarse} versions of the jumps \eqref{eq:jumps_def}: for an interior
edge $e$ in its edge-based parametrization, we define the \emph{scalar edge jumps} (in $\tV^0_\pw$) and the \emph{edge tangential jumps} (in $\tV^1_\pw$)
\begin{equation}\label{eq:nm_jumps_def}
\begin{aligned}
	[\sfT^0\Lambda^{0,\bullet}_{e,j}]_e &\coloneqq \sfT^0_+\Lambda^{0,+}_{e,j} - \sum_{m=0}^{n_e}q^{0,e}_{mj}\,\sfT^0_-\Lambda^{0,-}_{e,m} \qquad (0\le j\le n_+),
	\\
	[\sfT^1\bLambda^{1,\bullet}_{e,j}]_e &\coloneqq \sfT^1_+\bLambda^{1,+}_{e,j} - \sum_{m=1}^{n_e}q^{1,e}_{mj}\,\sfT^1_-\bLambda^{1,-}_{e,m} \qquad (1\le j\le n_+),
\end{aligned}
\end{equation}
as the difference between the patch dual of a fine piece and the $q$-weighted patch duals of the coarse pieces of the conforming
functions containing it. For $j\in\{0,n_+\}$ the first one is a \emph{corner jump}: we have $j = i^e_+(\bfv)$ for the corresponding
endpoint $\bfv$ of $e$, where we recall that $i^e_\pm(\bfv)\in\{0,n_\pm\}$ is the index of $\bfv$ among the level-$0$ indices of $e$ in the two
grids. Numbering the patches around $\bfv$ so that $e = e_{r+1}$, we define, as in \eqref{eq:corner_jump}, the corner jump at $\bfv$
across $e$ as the difference of the corner duals of the two patches at $\bfv$, and $q^{0,e}_{m0} = \delta_{m0}$ in \eqref{eq:nm_cb_identities} gives
\begin{equation}\label{eq:nm_corner_jump}
	[\sfT^0\Lambda^{0,\bullet}_\bfv]_e
	\coloneqq \sfT^0_r\Lambda^{0,r}_\bfv - \sfT^0_{r+1}\Lambda^{0,r+1}_\bfv
	= \epsilon^e_{k_r}\big(\sfT^0_+\Lambda^{0,+}_{e,i^e_+(\bfv)} - \sfT^0_-\Lambda^{0,-}_{e,i^e_-(\bfv)}\big)
	= \epsilon^e_{k_r}[\sfT^0\Lambda^{0,\bullet}_{e,i^e_+(\bfv)}]_e,
	\qquad e = e_{r+1}.
\end{equation}
Here $r$, $r+1$ refer to the patches $k_r$, $k_{r+1}$ around $\bfv$ (vertex-based parametrization), while, as in
\eqref{eq:nm_jumps_def}, $\pm$ refers to the fine and coarse patches $k_\pm(e)$ of $e$ (edge-based parametrization), so that the
second equality holds with $\epsilon^e_{k_r} = 1$ if $k_r = k_+(e)$ and $\epsilon^e_{k_r} = -1$ if $k_r = k_-(e)$, see \eqref{eq:epsilon}.
The corner jumps involve no refinement coefficient and have the same form as in
the matching case (each corner dual being built with the grid of its own patch). When the grids coincide,
\eqref{eq:nm_jumps_def} are the jumps \eqref{eq:jumps_def}. Around a vertex $\bfv$ we use the vertex-based parametrization
as in Section~\ref{sec:jumps}: it is aligned with the edge-based one of $e_{r+1}$ exactly when $k_r = k_+(e_{r+1})$, since both have
$e_{r+1}$ as the edge $\{\hx_1 = 0\}$ of the same patch, i.e.\ $\epsilon^{e_{r+1}}_{k_r} = 1$ if and only if $\bfv$ is the starting point of
$e_{r+1}$. Otherwise, the vertex-based parametrization reverses the parameter $t$ and the tangent of $e_{r+1}$, and the indices of
both grids. The jumps \eqref{eq:nm_jumps_def} and their indices are always taken in the edge-based parametrization.

\begin{lemma}[expansion of the jumps]\label{lem:nm_jumps}
	A field $v\in\tV^\ell_\pw$ belongs to $\tcJ^\ell$ if and only if, in its expansion \eqref{eq:jump_expansion_pw} in the patch duals, namely
	\begin{equation}\label{eq:jump_expansion_pw_bis}
		v = \sum_{(k,\bj)}\sprod{v}{\Lambda^{\ell,k}_\bj}\,\sfT^\ell_k\Lambda^{\ell,k}_\bj,
	\end{equation}
	the coefficients of the pieces of each conforming basis function 
	$\Lambda^{\ell,\cc}_{i}$, weighted by the coefficients 
	$c^\ell_{i\alpha} = \sprod{\sfT^\ell\Lambda^\ell_\alpha}{\Lambda^{\ell,\cc}_{i}}$ 
	of \eqref{eq:c_coeffs}, sum to zero:
	\begin{equation} \label{eq:sum_0_bis}
		v \in \tcJ^\ell
		\quad \iff \quad 
		\sum_{(k,\bj) \in \cN^\ell_\pw} 
		\sprod{\sfT^\ell_k\Lambda^{\ell,k}_\bj}{\Lambda^{\ell,\cc}_{i}}
		\sprod{v}{\Lambda^{\ell,k}_\bj}
		= 0 \qquad (\forall \ i) .
	\end{equation}
	Consequently:
	\begin{enumerate}[(a)]
		\item every $v\in\tcJ^0$ admits an expansion of the form
		\begin{equation}\label{eq:nm_jump_expansion_0}
			v = \sum_{e\in\cE_{\rm int}}\sum_{0<j<n_+}v^0_{e,j}\,[\sfT^0\Lambda^{0,\bullet}_{e,j}]_e
			+ \sum_{\bfv\in\cV}\sum_{r=0}^{K-2} v^0_{\bfv,r}\,[\sfT^0\Lambda^{0,\bullet}_\bfv]_{e_{r+1}},
		\end{equation}
		with coefficients given by
		\begin{equation*}
			v^0_{e,j} = \sprod{v}{\Lambda^{0,+}_{e,j}}
			\quad \text{ and } \quad
			v^0_{\bfv,r} = \sum_{t=0}^{r}\rho^\bfv_t, \quad
			\rho^\bfv_r = \sprod{v}{\Lambda^{0,k_r}_{\bm0}} 
				+ \sum_{\substack{e\in\cE_{\rm int}(\bfv) \\ k_-(e) = k_r}}\sum_{0<j<n_+}q^{0,e}_{i^e_-(\bfv),j}\,v^0_{e,j},
		\end{equation*}
		the last sum
		running over the interior edges at $\bfv$ for which $k_r$ is the coarse patch;
		\item every $v\in\tcJ^1$ admits an expansion of the form
		\begin{equation}\label{eq:nm_jump_expansion_1}
			v = \sum_{e\in\cE_{\rm int}}\sum_{1\le j\le n_+}v^1_{e,j}\,[\sfT^1\bLambda^{1,\bullet}_{e,j}]_e,
		\end{equation}
		with coefficients $v^1_{e,j} = \sprod{v}{\bLambda^{1,+}_{e,j}}$.
	\end{enumerate}
	Conversely, every combination of the form \eqref{eq:nm_jump_expansion_0}, resp.\ \eqref{eq:nm_jump_expansion_1}, with arbitrary
	coefficients belongs to $\tcJ^0$, resp.\ $\tcJ^1$: the jumps in these expansions form bases of the jump spaces.
	Moreover, for $1\le j\le n_+$,
	\begin{equation}\label{eq:nm_div_tangential_jump}
		-\Div[\sfT^1\bLambda^{1,\bullet}_{e,j}]_e = [\sfT^0\Lambda^{0,\bullet}_{e,j}]_e - [\sfT^0\Lambda^{0,\bullet}_{e,j-1}]_e ,
	\end{equation}
	where the terms with $j\in\{0,n_+\}$ on the right are corner jumps.
\end{lemma}

\begin{proof}
	By \eqref{eq:c_coeffs}, the sum in \eqref{eq:sum_0_bis} is $\sprod{v}{\Lambda^{\ell,\cc}_i}$, hence the characterization by
	\eqref{eq:jump_spaces}; and by the exact
	duality, $\sprod{v}{\Lambda^{\ell,k}_\bj}$ is the coefficient of $v$ on $\sfT^\ell_k\Lambda^{\ell,k}_\bj$ in \eqref{eq:jump_expansion_pw_bis}.

	\emph{Proof of (a).} 
	Each condition in \eqref{eq:sum_0_bis} is thus a linear relation between the coefficients of $v$ on the patch duals of the pieces of $\Lambda^{\ell,\cc}_i$. We write these relations for $\ell = 0$.

	\emph{(a): Edge functions $\Lambda^{0,\cc}_{e,m}$, $0<m<n_e$.} Let $v\in\tV^0_\pw$ and let $e$ be an interior edge, in its edge-based parametrization. We write the coefficients of $v$ on the patch duals
	of the level-$0$ indices of $e$ in the two grids as
	\begin{equation} \label{eq:nm_v_e}
		v = \sum_{j=0}^{n_+}v^+_{e,j}\,\sfT^0_+\Lambda^{0,+}_{e,j} + \sum_{m=0}^{n_e}v^-_{e,m}\,\sfT^0_-\Lambda^{0,-}_{e,m} + \cdots,
		\qquad
		v^\pm_{e,i}\coloneqq\sprod{v}{\Lambda^{0,\pm}_{e,i}},
	\end{equation}
	where the dots stand for the terms on the patch duals of all the other level-$0$ indices; the coefficients $v^\pm_{e,i}$ with $i\in\{0,n_\pm\}$ are
	those of the corner duals at the endpoints of $e$, whose indices are also indices of the other edges at these endpoints. 
	By integrating \eqref{eq:nm_v_e} against 
	$\Lambda^{0,\cc}_{e,m} = 
	\Lambda^{0,-}_{e,m} + \sum_{0<j<n_+} q^{0,e}_{mj} \Lambda^{0,+}_{e,j}$,
	$0<m<n_e$ (where $q^{0,e}_{m0} = q^{0,e}_{mn_+} = 0$ follows from 
	\eqref{eq:nm_cb_identities}), we find
	\begin{equation}\label{eq:nm_rel_edge}
		v^-_{e,m} = -\sum_{0<j<n_+} q^{0,e}_{mj}\,v^+_{e,j}, \qquad 0<m<n_e
	\end{equation}
	which is equivalent to the condition \eqref{eq:sum_0_bis} for $\Lambda^{0,\cc}_{e,m}$.
	This motivates the form of the jumps in \eqref{eq:nm_jumps_def}: by \eqref{eq:nm_rel_edge} for $0<m<n_e$, the terms of $v$ on the non-corner indices of $e$ are
	\begin{equation}\label{eq:nm_proof_edge_jumps}
		\begin{aligned}
		\sum_{0<j<n_+}v^+_{e,j}\,\sfT^0_+\Lambda^{0,+}_{e,j} + \sum_{0<m<n_e}v^-_{e,m}\,\sfT^0_-\Lambda^{0,-}_{e,m}
		&= \sum_{0<j<n_+}v^+_{e,j}\Big(\sfT^0_+\Lambda^{0,+}_{e,j} - \sum_{0<m<n_e}q^{0,e}_{mj}\,\sfT^0_-\Lambda^{0,-}_{e,m}\Big)
		\\
		&= \sum_{0<j<n_+}v^+_{e,j}\,[\sfT^0\Lambda^{0,\bullet}_{e,j}]_e
		+ \sum_{0<j<n_+}v^+_{e,j}\big(q^{0,e}_{0j}\,\sfT^0_-\Lambda^{0,-}_{e,0} + q^{0,e}_{n_ej}\,\sfT^0_-\Lambda^{0,-}_{e,n_e}\big),
		\end{aligned}
	\end{equation}
	by \eqref{eq:nm_jumps_def}. Hence the fine coefficient $v^+_{e,j}$, $0<j<n_+$, multiplies the jump $[\sfT^0\Lambda^{0,\bullet}_{e,j}]_e$, as in
	\eqref{eq:nm_jump_expansion_0}, and the coarse edge coefficients are absorbed in these jumps, up to a remainder on the two coarse corner duals
	of $e$, which will be collected with the corner duals at its endpoints.
	On a boundary edge, the condition for $\Lambda^{0,\cc}_{e,m} = \Lambda^{0,-}_{e,m}$, $0<m<n_e$, is $v^-_{e,m} = 0$.

	\emph{(a): Vertex functions $\Lambda^{0,\cc}_\bfv$.} Let $\bfv$ be a vertex. Using \eqref{eq:nm_Lambda_vr} summed over $r\in\ZZ_K$, and the fact that every interior edge at
	$\bfv$ has exactly one fine patch, the pieces of
	$\Lambda^{0,\cc}_\bfv$ are the $K$ corner functions $\Lambda^{0,r}_\bfv$, with coefficient $c^0 = 1$, and the fine edge functions
	$\Lambda^{0,+}_{e,j}$, $e\in\cE_{\rm int}(\bfv)$, $0<j<n_+$, with coefficient $c^0 = q^{0,e}_{i^e_-(\bfv),j}$. 
	
	We write the coefficients of $v$ on the patch duals of these pieces as
	\begin{equation}\label{eq:nm_v_v}
		v = \sum_{r\in\ZZ_K}v^r_\bfv\,\sfT^0_r\Lambda^{0,r}_\bfv
		+ \sum_{e\in\cE_{\rm int}(\bfv)}\sum_{0<j<n_+}v^+_{e,j}\,\sfT^0_+\Lambda^{0,+}_{e,j} + \cdots,
		\qquad
		v^r_\bfv\coloneqq\sprod{v}{\Lambda^{0,r}_\bfv},
	\end{equation}
	with the fine coefficients $v^+_{e,j}$ of \eqref{eq:nm_v_e} ($n_+ = n_{k_+(e)}$), the dots standing for the terms on the patch duals of
	all the other level-$0$ indices. By integrating \eqref{eq:nm_v_v} against $\Lambda^{0,\cc}_\bfv$, we find that the condition \eqref{eq:sum_0_bis} for
	$\Lambda^{0,\cc}_\bfv$ is equivalent to
	\begin{equation}\label{eq:nm_rel_vertex}
		\sum_{r\in\ZZ_K}v^r_\bfv = -\sum_{e\in\cE_{\rm int}(\bfv)}\sum_{0<j<n_+}q^{0,e}_{i^e_-(\bfv),j}\,v^+_{e,j}.
	\end{equation}
	
	Unlike \eqref{eq:nm_rel_edge}, this is a single relation at $\bfv$, which couples the edges at $\bfv$ through the corner
	coefficients $v^r_\bfv$.

	\emph{(a): Proof of \eqref{eq:nm_jump_expansion_0}.} Let now $v\in\tcJ^0$. In \eqref{eq:jump_expansion_pw_bis}, the coefficients of $v$
	on the patch-interior indices and on the non-corner indices of the boundary edges vanish, since the conforming function of each of these indices
	has a single piece, with $c^0 = 1$. Every non-corner index of an interior edge $e$ is an index of $e$ only, and the terms of $v$ on these indices are given
	by \eqref{eq:nm_proof_edge_jumps}. The remaining terms of $v$ are those on the corner duals, each of which is the corner dual
	$\sfT^0_r\Lambda^{0,r}_\bfv$ of one patch $k_r$ at one vertex $\bfv$. 
	Here, equation \eqref{eq:nm_rel_vertex} sets one of these coefficients, for instance $v^{K-1}_\bfv$, on the last patch before the cut
	(at a boundary vertex, the patch next to the boundary edge $e_K$), in terms of the other corner coefficients at $\bfv$ and of the fine
	coefficients next to $\bfv$. 
	
	To use it, we correct the corner coefficients by the remainders of \eqref{eq:nm_proof_edge_jumps} on the coarse corner duals: for
	$r\in\ZZ_K$ we set
	\begin{equation*}
		\rho^\bfv_r \coloneqq v^r_\bfv + \sum_{e\in\cE_{\rm int}(\bfv) : k_-(e) = k_r}\ \sum_{0<j<n_+}q^{0,e}_{i^e_-(\bfv),j}\,v^+_{e,j},
	\end{equation*}
	which are the coefficients $\rho^\bfv_r$ of (a), with $v^0_{e,j} = v^+_{e,j}$. Since every interior edge at $\bfv$ has exactly one
	coarse patch among the $k_r$, \eqref{eq:nm_rel_vertex} reads $\sum_{r\in\ZZ_K}\rho^\bfv_r = 0$, i.e.\
	$\rho^\bfv_{K-1} = -\sum_{r=0}^{K-2}\rho^\bfv_r$. With the telescoping sums
	$\sfT^0_r\Lambda^{0,r}_\bfv - \sfT^0_{K-1}\Lambda^{0,K-1}_\bfv = \sum_{s=r}^{K-2}[\sfT^0\Lambda^{0,\bullet}_\bfv]_{e_{s+1}}$ given by
	\eqref{eq:corner_jump}, this yields
	\begin{equation*}
		\sum_{r=0}^{K-1}\rho^\bfv_r\,\sfT^0_r\Lambda^{0,r}_\bfv
		= \sum_{r=0}^{K-2}\rho^\bfv_r\big(\sfT^0_r\Lambda^{0,r}_\bfv - \sfT^0_{K-1}\Lambda^{0,K-1}_\bfv\big)
		= \sum_{r=0}^{K-2}\rho^\bfv_r\sum_{s=r}^{K-2}[\sfT^0\Lambda^{0,\bullet}_\bfv]_{e_{s+1}}
		= \sum_{s=0}^{K-2}v^0_{\bfv,s}\,[\sfT^0\Lambda^{0,\bullet}_\bfv]_{e_{s+1}},
	\end{equation*}
	with $v^0_{\bfv,s} = \sum_{r=0}^{s}\rho^\bfv_r$ as in (a). Since the coarse corner dual of an interior edge $e$ at its endpoint $\bfv$ is
	$\sfT^0_-\Lambda^{0,-}_{e,i^e_-(\bfv)} = \sfT^0_r\Lambda^{0,r}_\bfv$ with $k_r = k_-(e)$, and $i^e_-(\bfv)\in\{0,n_e\}$ at the two endpoints,
	summing over the vertices allows us to compute
	\begin{equation}\label{eq:nm_proof_corner_terms}
		\sum_{\bfv\in\cV} \sum_{r\in\ZZ_K}v^r_\bfv\,\sfT^0_r\Lambda^{0,r}_\bfv
		= \sum_{\bfv\in\cV}\sum_{s=0}^{K-2}v^0_{\bfv,s}\,[\sfT^0\Lambda^{0,\bullet}_\bfv]_{e_{s+1}}
		- \sum_{e\in\cE_{\rm int}}\sum_{0<j<n_+}v^+_{e,j}\big(q^{0,e}_{0j}\,\sfT^0_-\Lambda^{0,-}_{e,0} + q^{0,e}_{n_ej}\,\sfT^0_-\Lambda^{0,-}_{e,n_e}\big).
	\end{equation}
	By gathering the above steps we finally compute
	\begin{equation} \label{eq:nm_summary_expansion_0}
		\begin{aligned}
		v &= \sum_{e\in\cE_{\rm int}} \Big(\sum_{0<j<n_+} v^+_{e,j}\,\sfT^0_+\Lambda^{0,+}_{e,j} 
				+ \sum_{0<m<n_e} v^-_{e,m}\,\sfT^0_-\Lambda^{0,-}_{e,m}\Big)
			+ \sum_{\bfv\in\cV} \sum_{r\in\ZZ_K}v^r_\bfv\,\sfT^0_r\Lambda^{0,r}_\bfv
			\\
		&= \sum_{e\in\cE_{\rm int}}	
		\Big(\sum_{0<j<n_+}v^+_{e,j}\,[\sfT^0\Lambda^{0,\bullet}_{e,j}]_e
			+ \sum_{0<j<n_+}v^+_{e,j}\big(q^{0,e}_{0j}\,\sfT^0_-\Lambda^{0,-}_{e,0} + q^{0,e}_{n_ej}\,\sfT^0_-\Lambda^{0,-}_{e,n_e}\big)
		\Big)
			+ \sum_{\bfv\in\cV} \sum_{r\in\ZZ_K}v^r_\bfv\,\sfT^0_r\Lambda^{0,r}_\bfv
			\\
		&= \sum_{e\in\cE_{\rm int}}	\sum_{0<j<n_+}v^+_{e,j}\,[\sfT^0\Lambda^{0,\bullet}_{e,j}]_e
		+ \sum_{\bfv\in\cV}\sum_{s=0}^{K-2}v^0_{\bfv,s}\,[\sfT^0\Lambda^{0,\bullet}_\bfv]_{e_{s+1}},
		\end{aligned}
	\end{equation}
	which is the expansion \eqref{eq:nm_jump_expansion_0}. Here the first equality holds since the other coefficients of $v$ vanish, the
	second one is \eqref{eq:nm_proof_edge_jumps}, and the last one follows from \eqref{eq:nm_proof_corner_terms}, whose second sum cancels
	the remainders on the coarse corner duals.

	\emph{(a): Form of the coefficients.} Let $v$ be given by \eqref{eq:nm_jump_expansion_0} with arbitrary coefficients $a_{e,j}$ and
	$b_{\bfv,s}$ in place of $v^0_{e,j}$ and $v^0_{\bfv,s}$. Pairing with $\Lambda^{0,+}_{e,j}$, $0<j<n_+$, gives $a_{e,j} = v^+_{e,j}$ by the
	exact duality, since $\sfT^0_+\Lambda^{0,+}_{e,j}$ appears only in $[\sfT^0\Lambda^{0,\bullet}_{e,j}]_e$, with the coefficient $1$. Pairing
	with $\Lambda^{0,r}_\bfv$ gives
	\begin{equation*}
		v^r_\bfv = b_{\bfv,r} - b_{\bfv,r-1}
		- \sum_{e\in\cE_{\rm int}(\bfv) : k_-(e) = k_r}\ \sum_{0<j<n_+}q^{0,e}_{i^e_-(\bfv),j}\,a_{e,j},
		\qquad b_{\bfv,-1} = b_{\bfv,K-1} \coloneqq 0,
	\end{equation*}
	where the last sum comes from the coarse corner terms of the edge jumps, by \eqref{eq:nm_jumps_def}. Since $a_{e,j} = v^+_{e,j}$, this
	reads $b_{\bfv,r} - b_{\bfv,r-1} = \rho^\bfv_r$, hence $b_{\bfv,s} = \sum_{r=0}^{s}\rho^\bfv_r = v^0_{\bfv,s}$. Here and below, we use that
	the decomposition is geometrically conforming (Appendix~\ref{sec:app_multipatch}): two distinct edges share at most a corner index, and
	the two endpoints of an edge are distinct.

	\emph{(a): Converse.} It suffices to check that each jump of \eqref{eq:nm_jump_expansion_0} satisfies the conditions \eqref{eq:sum_0_bis},
	i.e.\ \eqref{eq:nm_rel_edge}, \eqref{eq:nm_rel_vertex}, and the vanishing of the coefficients on the patch-interior indices and on
	the non-corner indices of the boundary edges (which holds since the jumps have no such terms).
	\begin{itemize}
		\item For $v = [\sfT^0\Lambda^{0,\bullet}_{e,j}]_e$, $0<j<n_+$, the coefficients \eqref{eq:nm_v_e} are $v^+_{e,j'} = \delta_{jj'}$ and
		$v^-_{e,m} = -q^{0,e}_{mj}$, and $v$ has no other nonzero coefficients. Hence \eqref{eq:nm_rel_edge} holds for $e$, and trivially for
		the other edges. At an endpoint $\bfv$ of $e$, the only possibly nonzero corner coefficient of $v$ is $v^-_{e,i^e_-(\bfv)} = -q^{0,e}_{i^e_-(\bfv),j}$
		and its only nonzero fine coefficient is $v^+_{e,j} = 1$, so that both sides of \eqref{eq:nm_rel_vertex} equal
		$-q^{0,e}_{i^e_-(\bfv),j}$; at the other vertices, both sides vanish.
		\item For a corner jump $v = \sfT^0_r\Lambda^{0,r}_\bfv - \sfT^0_{r+1}\Lambda^{0,r+1}_\bfv$, $v$ has no fine coefficients and
		$\sum_{r'\in\ZZ_K}v^{r'}_\bfv = 1 - 1 = 0$, so that \eqref{eq:nm_rel_vertex} holds at $\bfv$, and trivially at the other vertices;
		\eqref{eq:nm_rel_edge} holds since it involves no corner coefficient.
	\end{itemize}
	Hence every combination of these jumps belongs to $\tcJ^0$.

	\emph{Proof of (b).} 
	We now write the relations \eqref{eq:sum_0_bis} for $\ell = 1$. Every broken function $\bLambda^{1,k}_{d,\bi}$ is either a patch-interior
	function \eqref{eq:interior_fun_V1} (with $n = n_k$), or has a nonzero tangential trace on exactly one edge $e$ of $\Omega_k$, i.e.\ it is the piece
	$\bLambda^{1,k}_{e,i}$ of an edge function of $e$: unlike the level-$0$ indices, the level-$1$ indices of $e$ belong to $e$ only. The conditions
	\eqref{eq:sum_0_bis} for the patch-interior functions and for the edge functions of the boundary edges, which have one piece with
	$c^1 = \pm1$, state that the coefficients of $v$ on these pieces vanish. The sign of the vertex-adjacent functions plays no role here, since
	each condition is $\sprod{v}{\bLambda^{1,\cc}_{e,m}} = 0$.

	\emph{(b): Edge functions $\bLambda^{1,\cc}_{e,m}$, $1\le m\le n_e$.} Let $v\in\tV^1_\pw$ and let $e$ be an interior edge, in its edge-based
	parametrization. We write the coefficients of $v$ on the patch duals of the level-$1$ indices of $e$ in the two grids as
	\begin{equation} \label{eq:nm_v_e_1}
		v = \sum_{j=1}^{n_+}v^+_{e,j}\,\sfT^1_+\bLambda^{1,+}_{e,j} + \sum_{m=1}^{n_e}v^-_{e,m}\,\sfT^1_-\bLambda^{1,-}_{e,m} + \cdots,
		\qquad
		v^\pm_{e,i}\coloneqq\sprod{v}{\bLambda^{1,\pm}_{e,i}},
	\end{equation}
	with the same notation as for $\ell = 0$ (there is no risk of confusion, $v$ being now in $\tV^1_\pw$), the dots standing for the terms
	on the patch duals of all the other broken functions. By integrating \eqref{eq:nm_v_e_1} against
	$\bLambda^{1,\cc}_{e,m} = \bLambda^{1,-}_{e,m} + \sum_{j=1}^{n_+}q^{1,e}_{mj}\bLambda^{1,+}_{e,j}$, see \eqref{eq:nm_Lambda1_e}, we find
	\begin{equation}\label{eq:nm_rel_edge_1}
		v^-_{e,m} = -\sum_{j=1}^{n_+} q^{1,e}_{mj}\,v^+_{e,j}, \qquad 1\le m\le n_e,
	\end{equation}
	which is equivalent to the condition \eqref{eq:sum_0_bis} for $\bLambda^{1,\cc}_{e,m}$. Unlike \eqref{eq:nm_rel_edge}, this relation
	involves all the level-$1$ indices of $e$, including those next to its endpoints, and there are no vertex conditions.

	\emph{(b): Proof of \eqref{eq:nm_jump_expansion_1}.} Let now $v\in\tcJ^1$. By \eqref{eq:nm_rel_edge_1} and \eqref{eq:nm_jumps_def}, the terms of
	$v$ on the level-$1$ indices of an interior edge $e$ are
	\begin{equation*}
		\sum_{j=1}^{n_+}v^+_{e,j}\,\sfT^1_+\bLambda^{1,+}_{e,j} + \sum_{m=1}^{n_e}v^-_{e,m}\,\sfT^1_-\bLambda^{1,-}_{e,m}
		= \sum_{j=1}^{n_+}v^+_{e,j}\Big(\sfT^1_+\bLambda^{1,+}_{e,j} - \sum_{m=1}^{n_e}q^{1,e}_{mj}\,\sfT^1_-\bLambda^{1,-}_{e,m}\Big)
		= \sum_{j=1}^{n_+}v^+_{e,j}\,[\sfT^1\bLambda^{1,\bullet}_{e,j}]_e,
	\end{equation*}
	with no remainder, since the sum over $m$ in \eqref{eq:nm_jumps_def} runs over all the coarse level-$1$ indices of $e$. The other coefficients of $v$
	vanish, hence
	\begin{equation} \label{eq:nm_summary_expansion_1}
		v = \sum_{e\in\cE_{\rm int}} \Big(\sum_{j=1}^{n_+} v^+_{e,j}\,\sfT^1_+\bLambda^{1,+}_{e,j}
				+ \sum_{m=1}^{n_e} v^-_{e,m}\,\sfT^1_-\bLambda^{1,-}_{e,m}\Big)
		= \sum_{e\in\cE_{\rm int}}\sum_{j=1}^{n_+}v^+_{e,j}\,[\sfT^1\bLambda^{1,\bullet}_{e,j}]_e,
	\end{equation}
	which is the expansion \eqref{eq:nm_jump_expansion_1}, with $v^1_{e,j} = v^+_{e,j}$.

	\emph{(b): Form of the coefficients.} Let $v$ be given by \eqref{eq:nm_jump_expansion_1} with arbitrary coefficients $a_{e,j}$ in place
	of $v^1_{e,j}$. Pairing with $\bLambda^{1,+}_{e,j}$, $1\le j\le n_+$, gives $a_{e,j} = v^+_{e,j}$ by the exact duality, since
	$\sfT^1_+\bLambda^{1,+}_{e,j}$ appears only in $[\sfT^1\bLambda^{1,\bullet}_{e,j}]_e$, with the coefficient $1$.

	\emph{(b): Converse.} It suffices to check that each jump of \eqref{eq:nm_jump_expansion_1} satisfies the conditions \eqref{eq:sum_0_bis}, i.e.\
	\eqref{eq:nm_rel_edge_1} and the vanishing of the coefficients on the patch-interior functions and on the pieces of the boundary edges
	(which holds since the jumps have no such terms). For $v = [\sfT^1\bLambda^{1,\bullet}_{e,j}]_e$, $1\le j\le n_+$, the coefficients
	\eqref{eq:nm_v_e_1} are $v^+_{e,j'} = \delta_{jj'}$ and $v^-_{e,m} = -q^{1,e}_{mj}$, and $v$ has no other nonzero coefficients. Hence
	\eqref{eq:nm_rel_edge_1} holds for $e$, and trivially for the other edges. Hence every combination of these jumps belongs to $\tcJ^1$.

	\emph{Proof of \eqref{eq:nm_div_tangential_jump}.} In the edge-based parametrization, the pieces of $e$ are
	$\bLambda^{1,-}_{e,m} = \bLambda^{1,-}_{1,(m,0)}$ and $\bLambda^{1,+}_{e,j} = \bLambda^{1,+}_{2,(0,j)}$, so that \eqref{eq:patch_dual_chain}
	on each patch gives $-\Div\sfT^1_-\bLambda^{1,-}_{e,m} = \sfT^0_-\Lambda^{0,-}_{e,m} - \sfT^0_-\Lambda^{0,-}_{e,m-1}$ and
	$-\Div\sfT^1_+\bLambda^{1,+}_{e,j} = \sfT^0_+\Lambda^{0,+}_{e,j} - \sfT^0_+\Lambda^{0,+}_{e,j-1}$. Hence, by \eqref{eq:nm_jumps_def} and a
	summation by parts with $q^{1,e}_{0j} = q^{1,e}_{n_e+1,j} = 0$ (by \eqref{eq:nm_q1}, since $\sum_{i\le n_e}q^{0,e}_{ij} = 1$),
	\begin{equation*}
		-\Div[\sfT^1\bLambda^{1,\bullet}_{e,j}]_e
		= \sfT^0_+\Lambda^{0,+}_{e,j} - \sfT^0_+\Lambda^{0,+}_{e,j-1} - \sum_{m=0}^{n_e}\big(q^{1,e}_{mj} - q^{1,e}_{m+1,j}\big)\sfT^0_-\Lambda^{0,-}_{e,m}
		= [\sfT^0\Lambda^{0,\bullet}_{e,j}]_e - [\sfT^0\Lambda^{0,\bullet}_{e,j-1}]_e,
	\end{equation*}
	since $q^{1,e}_{mj} - q^{1,e}_{m+1,j} = q^{0,e}_{mj} - q^{0,e}_{m,j-1}$ by \eqref{eq:nm_q1}.
\end{proof}

Compared with Lemma~\ref{lem:jumps}, the coefficients of the coarse level-$0$ indices of an edge
are determined by those of the fine ones through the edge functions, and the fine level-$0$ indices next to a vertex contribute to the coefficients
of the corner jumps through the vertex function, which is what the formula for $\rho^\bfv_r$ expresses. The corner jumps are not independent:
the full turn \eqref{eq:full_turn} is unchanged, the expansion leaves out the jump across the cut as in Lemma~\ref{lem:jumps}, and the
role of the cut is the same (Remark~\ref{rem:cut}).

\subsection{Interface fields and defect potentials}
\label{sec:nm_interface_fields}

Let $e$ be an interior edge, in its edge-based parametrization, with the normal and tangential coordinates $(s,t)$ of
Section~\ref{sec:interface_fields} on both sides. The \emph{univariate defects} of the nested pair $\VV^0_-\subset\VV^0_+$ are
\begin{equation}\label{eq:nm_zeta}
	\zeta^e_j \coloneqq \theta^+_j - \sum_{m=0}^{n_e}q^{0,e}_{mj}\,\theta^-_m,
	\qquad
	\bar\zeta^e_j \coloneqq \int_\cdot^1\zeta^e_j = \bar\theta^+_j - \sum_mq^{0,e}_{mj}\,\bar\theta^-_m,
	\qquad j = 0,\dots,n_+
\end{equation}
using again the coefficients from \eqref{eq:nm_q}. 
In other terms $\zeta_j$ is the difference between the fine dual $\theta^+_j$ and its coarse dual projection $\sum_m\sprod{\theta^+_j}{\lambda^{0,-}_m}\theta^-_m$. In particular it is orthogonal to $\VV^0_-$, 
and its potential satisfies $\bar\zeta^e_j(1) = 0$ (by definition) and $\bar\zeta^e_j(0) = \int_0^1\zeta^e_j = \sprod{\zeta^e_j}{1} = 0$ since $1\in\VV^0_-$. 
Consider next an arbitrary $\lambda^{1,-}_m \in \VV^1_-$, with some antiderivative $L_m \in \VV^0_-$: 
an integration by parts gives 
$\sprod{\bar\zeta^e_j}{\lambda^{1,-}_m} 
= \sprod{\zeta^e_j}{L_m} = 0$,
so that the univariate defects satisfy
\begin{equation} \label{eq:nm_zeta_props}
	\zeta^e_j\perp\VV^0_- 
	\qquad \text{ and } \qquad 
	\bar\zeta^e_j \perp\VV^1_- \quad \text{ with } \quad \bar\zeta^e_j(0) = \bar\zeta^e_j(1) = 0.
\end{equation}
Moreover, consecutive defects are related through the level-$1$ coefficients \eqref{eq:nm_q1}:
\begin{equation}\label{eq:nm_zeta_diff}
	\bar\zeta^e_j - \bar\zeta^e_{j-1} = \Delta\bar\theta^+_j - \sum_{m=1}^{n_e}q^{1,e}_{mj}\,\Delta\bar\theta^-_m \quad (1\le j\le n_+),
	\qquad
	\bar\zeta^e_0 = \bar\theta^+_0 - \bar\theta^-_0,
	\qquad
	\bar\zeta^e_{n_+} = \bar\theta^+_{n_+} - \bar\theta^-_{n_e}.
\end{equation}
Indeed, \eqref{eq:nm_zeta} gives $\bar\zeta^e_j - \bar\zeta^e_{j-1} = \Delta\bar\theta^+_j - \sum_{m=0}^{n_e}(q^{0,e}_{mj} - q^{0,e}_{m,j-1})\bar\theta^-_m$,
where $q^{0,e}_{mj} - q^{0,e}_{m,j-1} = q^{1,e}_{mj} - q^{1,e}_{m+1,j}$ with $q^{1,e}_{0j} = q^{1,e}_{n_e+1,j} = 0$, as in the proof of
Lemma~\ref{lem:nm_jumps}, and a summation by parts gives the first relation; the other two follow from $q^{0,e}_{m0} = \delta_{m0}$ and
$q^{0,e}_{mn_+} = \delta_{mn_e}$ in \eqref{eq:nm_cb_identities}.
For the jumps \eqref{eq:nm_jumps_def} we still write
\begin{equation*}
	\sfH_e[Y]_e \coloneqq \sfH_{e,+}Y^+ - \sfH_{e,-}Y^-	
\end{equation*}
with the one-sided Poincar\'e operators \eqref{eq:H_edge_onesided} applied to the fine part
$Y^+$ and to the coarse part $Y^-$ of the jump, e.g.\ 
$Y^+ = \sfT^0_+\Lambda^{0,+}_{e,j}$ and $Y^- = \sum_mq^{0,e}_{mj}\sfT^0_-\Lambda^{0,-}_{e,m}$.
Since the two parts now have different tangential factors, 
$\theta^+_j$ and $\sum_mq^{0,e}_{mj}\theta^-_m$, the consequence for jumps in
Lemma~\ref{lem:H_edge}(a) does not apply, but the one-sided statements of Lemma~\ref{lem:H_edge} do.

The interface fields of the construction are now defined as local potentials of the jumps \eqref{eq:nm_jumps_def}, as in Section~\ref{sec:interface_fields}, corrected by \emph{defect potentials} so as to be conforming.

\begin{definition}[interface fields, non-matching case]\label{def:nm_fields}
	Let $e$ be an interior edge; tensor products are written in the order (normal factor)~$\otimes$~(tangential factor), i.e.\ $(s,t)$.
	\begin{enumerate}[(a)]
		\item For $0\le j\le n_+$, the \emph{defect potential} on the fine patch is
		\begin{equation} \label{eq:nm_defect}
			\psi^e_j \coloneqq \tcF^2_+\big(\bar\theta^+_0\otimes\bar\zeta^e_j\big),
		\end{equation}
		with $\bar\zeta^e_j$ as in \eqref{eq:nm_zeta}, extended by zero to $\Omega_-$. It belongs to $H^1(\Omega_+)$ and vanishes on
		$\partial\Omega_+\setminus e$, but its trace $\bar\zeta^e_j$ on $e$ is in general nonzero, so that $\psi^e_j\notin H^1(\Omega(e))$.
		\item The \emph{vector} and \emph{scalar edge dipoles} are the local potentials of the jumps, corrected by the defect potentials:
		\begin{equation}\label{eq:nm_dipoles}
			\bm\Upsilon^{1,e}_j \coloneqq \sfH_e[\sfT^0\Lambda^{0,\bullet}_{e,j}]_e + \bcurl_\pw\psi^e_j \quad (0\le j\le n_+),
			\qquad
			\Upsilon^{2,e}_j \coloneqq \sfH_e[\sfT^1\bLambda^{1,\bullet}_{e,j}]_e - \big(\psi^e_j - \psi^e_{j-1}\big) \quad (1\le j\le n_+),
		\end{equation}
		where $\bcurl_\pw$ is the patchwise curl operator (see Appendix~\ref{sec:app_patch_duals}),
		and for a vertex $\bfv$ and an interior edge $e = e_{r+1}$ around $\bfv$, the \emph{vertex dipole} is
		\begin{equation}\label{eq:nm_vertex_dipoles}
				\bm\Upsilon^{1,\bfv}_{r+1,0} \coloneqq \epsilon^e_{k_r}\,\bm\Upsilon^{1,e}_{i^e_+(\bfv)}.
		\end{equation}
		\item For an inner vertex $\bfv$, the \emph{vertex monopole} is, in the vertex-based parametrization,
		\begin{equation}\label{eq:nm_monopole}
			M^{2,\bfv} \coloneqq \sum_{r\in\ZZ_K}\tcF^2_{k_r}\big(\bar\theta^{e_r}_0\otimes\bar\theta^r_0 + \bar\theta^r_0\otimes\bar\theta^{e_{r+1}}_0 - \bar\theta^r_0\otimes\bar\theta^r_0\big),
		\end{equation}
		where $\bar\theta^r_0$ is the first antiderivative of the grid of $\Omega_{k_r}$ from $\bfv$ and $\bar\theta^e_0$ is the first
		antiderivative of the coarse patch of $e$ from $\bfv$, namely, in the parameter $t$ of the edge-based parametrization of $e$,
		\begin{equation}\label{eq:nm_theta_bar_ev}
			\bar\theta^e_0(t) \coloneqq
			\begin{cases}
				\bar\theta^-_0(t) = \int_t^1\theta^-_0 & \text{if } i^e_-(\bfv) = 0,
				\\
				\bar\theta^-_0(1-t) = \int_0^t\theta^-_{n_e} & \text{if } i^e_-(\bfv) = n_e,
			\end{cases}
		\end{equation}
		by the symmetry $\theta_i(1-\hx) = \theta_{n-i}(\hx)$ of the univariate duals (Appendix~\ref{sec:app_univariate}): in both cases it is
		the antiderivative of the coarse dual $\theta^-_{i^e_-(\bfv)}$ of the level-$0$ index at $\bfv$ which equals $1$ at $\bfv$ and $0$ at the other
		endpoint of $e$. The monopole is built from the antiderivatives exactly as the vertex function \eqref{eq:nm_Lambda_v} is built from the
		basis functions.
	\end{enumerate}
\end{definition}

The edge dipoles are the local potentials of the fine-to-coarse jumps, corrected so as to be conforming: the local potential
$\sfH_e[\sfT^0\Lambda^{0,\bullet}_{e,j}]_e$, defined with the one-sided Poincar\'e operators \eqref{eq:H_edge_onesided}, has the normal flux $\theta^+_j$ on $e$ from the
fine side and $\sum_mq^0_{mj}\theta^-_m$ from the coarse one, a mismatch $\zeta_j$; the field $\bcurl_\pw\psi^e_j$ has the opposite mismatch and no
divergence on each patch. Likewise $\sfH_e[\sfT^1\bLambda^{1,\bullet}_{e,j}]_e$ has the traces $\Delta\bar\theta^+_j$ and $\sum_mq^1_{mj}\Delta\bar\theta^-_m$, whose difference
$\bar\zeta_j - \bar\zeta_{j-1}$ is the trace of $\psi^e_j - \psi^e_{j-1}$. In the matching case, the two patches of $e$ carry the same
univariate bases and duals, so that $q^{0,e}$ is the identity, hence $\zeta_j = 0$ by \eqref{eq:nm_zeta} and $\psi^e_j = 0$; moreover
$\bar\theta^e_0 = \bar\theta^r_0$ for every patch at $\bfv$. The fields of Definition~\ref{def:nm_fields} then reduce to the local potentials
$\sfH_e[\cdot]_e$, i.e.\ to the dipoles of Definition~\ref{def:dipoles}, and the monopole to $\sum_r\Theta^{2,r}_\bfv$.

\begin{lemma}[properties of the interface fields]\label{lem:nm_fields}
	Let $e$ be an interior edge and $\bfv$ a vertex.
	\begin{enumerate}[(a)]
		\item For $0\le j\le n_+$: $\bm\Upsilon^{1,e}_j\in H_0(\Div;\Omega(e))$, $\bm\Upsilon^{1,e}_j\perp V^1_\cc$ and
		$-\Div\bm\Upsilon^{1,e}_j = [\sfT^0\Lambda^{0,\bullet}_{e,j}]_e$; in particular
		$-\Div\bm\Upsilon^{1,\bfv}_{r+1,0} = [\sfT^0\Lambda^{0,\bullet}_\bfv]_{e_{r+1}}$.
		\item For $1\le j\le n_+$: $\Upsilon^{2,e}_j\in H^1_0(\Omega(e))$, $\Upsilon^{2,e}_j\perp V^2_\pw$ and
		$\bcurl\Upsilon^{2,e}_j = [\sfT^1\bLambda^{1,\bullet}_{e,j}]_e - \big(\bm\Upsilon^{1,e}_j - \bm\Upsilon^{1,e}_{j-1}\big)$.
		\item For an inner vertex: $M^{2,\bfv}\in H^1_0(\Omega(\bfv))$, $M^{2,\bfv}\perp V^2_\pw$ and
		$\bcurl M^{2,\bfv} = -\sum_{r\in\ZZ_K}\bm\Upsilon^{1,\bfv}_{r+1,0}$.
		\item The fields of $e$ are supported in the cells within a bounded number of layers of the fine level-$0$ or level-$1$ index $j$ of $e$ that they
		are attached to, the monopole in the cells of the patches at $\bfv$ which meet the first coarse cell of an edge at $\bfv$ (a bounded
		number of cells), and $\norm{\bm\Upsilon^{1,e}_j}\le C$, $\norm{\Upsilon^{2,e}_j} + \norm{M^{2,\bfv}}\le Ch$.
	\end{enumerate}
\end{lemma}

\begin{proof} 
	Let us introduce the \emph{defect fields} on the fine patch 
	\begin{equation} \label{eq:nm_defect_fields}
		Z_j \coloneqq \tcF^0_+\big(\theta^+_0\otimes\zeta_j\big),
		\qquad
		\bs Z_j \coloneqq \tcF^1_+\big(\be_t\,\theta^+_0\otimes\bar\zeta_j\big),
		\qquad 0\le j\le n_+,
	\end{equation}
	which are of the form \eqref{eq:Yk_touching_e} on $\Omega_+$, with tangential factors $X = \zeta_j$, resp.\ $X = \bar\zeta_j$. 	
	Since $\be_t$ is tangential on $\{s\in\{0,1\}\}$ and $\bar\zeta_j = 0$ on $\{t\in\{0,1\}\}$ by \eqref{eq:nm_zeta_props},
	the field $\bs Z_j$ has a vanishing normal flux on $\partial\Omega_+$.
	Hence, extended by zero on $\Omega_-$ it satisfies 
	\begin{equation} \label{eq:nm_bY_H0div}
		\bs Z_j \in H_0(\Div;\Omega(e)).
	\end{equation}
	Using next $\epsilon^e_+ = 1$ and $\bar\zeta_j' = -\zeta_j$, the definition \eqref{eq:H_edge_onesided} 
	and the commutation properties \eqref{eq:app_comm_pushforward}, we find
	\begin{equation} \label{eq:nm_props_Y_zeta}
		\sfH_e \bs Z_j = \sfH_{e,+}\bs Z_j = \tcF^2_+\big(\bar\theta^+_0\otimes\bar\zeta^e_j\big) = \psi^e_j
		\qquad \text{ and } \qquad 
		-\Div\bs Z_j = \tcF^0_+\big(\theta^+_0\otimes\zeta_j\big) = Z_j,
	\end{equation}
	so that applying \eqref{eq:div_curl_Hk} (and using the fact that $\psi^e_j$ and $Z_j$ are supported on $\Omega_+$ only) gives
	\begin{equation} \label{eq:nm_curl_psi}
		\bcurl_\pw\psi^e_j = \bs Z_j - \sfH_{e}Z_j
		= \tcF^1_+\big(\be_t\,\theta^+_0\otimes\bar\zeta_j -\be_s\,\bar\theta^+_0\otimes\zeta_j \big).
	\end{equation}
	For $\bu\in V^1_\cc$, we next denote $\hat \bu^+$ its pullback on the fine patch and 
	using Lemma~\ref{lem:nm_trace_pairing} we compute 
	\begin{equation} \label{eq:nm_bY_ortho}
		\sprod{\bs Z_j}{\bu} = \sprod{\bs Z_j}{\bu}_{\Omega_+} 
		= \sprod{\bar\zeta_j}{\hat u^+_t(0,\cdot)} = 0
	\end{equation}
	where the last equality follows from the observation that the tangential trace of $\bu$
	on the fine side must coincide with the coarse one, in particular
	$\hat u^+_t(0,\cdot)$ must belong to $\VV^1_-$, and $\bar\zeta_j\perp\VV^1_-$ according to \eqref{eq:nm_zeta_props}. 
	Let us now show the different statements.

	\emph{(a).} From \eqref{eq:nm_dipoles}, \eqref{eq:nm_curl_psi} the vector dipole reads
	\begin{equation} \label{eq:nm_Upsilon_1_alt}
		\bm\Upsilon^{1,e}_j = \sfH_e[\sfT^0\Lambda^{0,\bullet}_{e,j}]_e + \bcurl_\pw\psi^e_j 
		= \sfH_e S^e_j
		+ \bs Z_j
		\qquad \text{ with } \qquad 
		S^e_j \coloneqq [\sfT^0\Lambda^{0,\bullet}_{e,j}]_e - Z_j
	\end{equation}
	where the second term in the right-hand side belongs to $H_0(\Div;\Omega(e))$ and is orthogonal to $V^1_\cc$ as 
	seen in \eqref{eq:nm_bY_H0div} and \eqref{eq:nm_bY_ortho}.
	To study the first term we use \eqref{eq:duals_on_e}, \eqref{eq:nm_defect_fields} and \eqref{eq:nm_zeta}
	and write the fine and coarse parts of the jump
	$[\sfT^0\Lambda^{0,\bullet}_{e,j}]_e$ as 
	\begin{equation*}
		\sfT^0_+\Lambda^{0,+}_{e,j} = \tcF^0_+(\theta^+_0\otimes\theta^+_j) = Z_j + \tcF^0_+\big(\theta^+_0\otimes\sum_mq^0_{mj}\theta^-_m\big)
		\quad \text{ and } \quad 
		\sum_mq^0_{mj}\sfT^0_-\Lambda^{0,-}_{e,m} = \tcF^0_-\big(\theta^-_0\otimes\sum_mq^0_{mj}\theta^-_m\big).
	\end{equation*}
	Hence,
	\begin{equation*}
		S^e_j = [\sfT^0\Lambda^{0,\bullet}_{e,j}]_e - Z_j
		= \tcF^0_+\Big(\theta^+_0\otimes\sum_mq^0_{mj}\theta^-_m\Big) - \tcF^0_-\Big(\theta^-_0\otimes\sum_mq^0_{mj}\theta^-_m\Big)
		\eqqcolon \Big[\tcF^0_\bullet\Big(\theta^\bullet_0\otimes\sum_mq^0_{mj}\theta^-_m\Big)\Big]_e
	\end{equation*}
	is a jump $[Y]_e$ in the sense of \eqref{eq:H_edge}, whose two sides are of the form \eqref{eq:Yk_touching_e} with the same tangential
	factor $X = \sum_mq^0_{mj}\theta^-_m$.
	In particular from Lemma~\ref{lem:H_edge} (a) and (b) we infer that 
	$\sfH_e S^e_j$
	is orthogonal to $V^1_\pw$, hence to $V^1_\cc$, and belongs to $H_0(\Div;\Omega(e))$: hence 
	$\bm\Upsilon^{1,e}_j$ enjoys the same properties.
	Moreover, using Lemma~\ref{lem:H_edge}(c) and \eqref{eq:nm_props_Y_zeta} we compute
	\begin{equation*}
		- \Div \bm\Upsilon^{1,e}_j = S^e_j - \Div \bs Z_j = \big([\sfT^0\Lambda^{0,\bullet}_{e,j}]_e - Z_j\big) + Z_j = [\sfT^0\Lambda^{0,\bullet}_{e,j}]_e .
	\end{equation*}
	The relation for the vertex dipole follows from \eqref{eq:nm_vertex_dipoles} and the relation \eqref{eq:nm_corner_jump} for corner jumps.

	\emph{(b).} 
	Using \eqref{eq:nm_dipoles} and \eqref{eq:nm_props_Y_zeta} we write
	\begin{equation} \label{eq:nm_Up_as_HS}
		\Upsilon^{2,e}_j = \sfH_e[\sfT^1\bLambda^{1,\bullet}_{e,j}]_e - \big(\psi^e_j - \psi^e_{j-1}\big)
		= \sfH_e {\bs S}^e_j 
		\qquad \text{ with } \qquad 
		{\bs S}^e_j \coloneqq [\sfT^1\bLambda^{1,\bullet}_{e,j}]_e - (\bs Z_j - \bs Z_{j-1})
	\end{equation}
	and we claim that ${\bs S}^e_j$ is a tangential jump of the form \eqref{eq:H_edge}.
	Indeed, using \eqref{eq:duals_on_e}, we write the fine and coarse parts of $[\sfT^1\bLambda^{1,\bullet}_{e,j}]_e$ as
	\begin{equation*}
		\sfT^1_+\bLambda^{1,+}_{e,j} = \tcF^1_+\big(\be_t\,\theta^+_0\otimes\Delta\bar\theta^+_j\big)
		\qquad \text{ and } \qquad 
		\sum_mq^1_{mj}\sfT^1_-\bLambda^{1,-}_{e,m} = \tcF^1_-\Big(\be_t\,\theta^-_0\otimes\sum_mq^1_{mj}\Delta\bar\theta^-_m\Big).
	\end{equation*}
	By \eqref{eq:nm_zeta_diff}, the two tangential factors differ by
	$\Delta\bar\theta^+_j - \sum_mq^1_{mj}\Delta\bar\theta^-_m = \bar\zeta_j - \bar\zeta_{j-1}$, which is the tangential factor of
	$\bs Z_j - \bs Z_{j-1}$. More precisely, we have
	\begin{equation*}
		{\bs S}^e_j = [\sfT^1\bLambda^{1,\bullet}_{e,j}]_e - (\bs Z_j - \bs Z_{j-1})
		= \tcF^1_+\Big(\be_t\,\theta^+_0\otimes\sum_mq^1_{mj}\Delta\bar\theta^-_m\Big) - \tcF^1_-\Big(\be_t\,\theta^-_0\otimes\sum_mq^1_{mj}\Delta\bar\theta^-_m\Big)
	\end{equation*}
	which is indeed a tangential jump $[\bs Y]_e$ in the sense of 
	\eqref{eq:H_edge} with two sides of the form \eqref{eq:Yk_touching_e}, with the
	same tangential factor $X = \sum_mq^1_{mj}\Delta\bar\theta^-_m$; 
	moreover $X(0) = X(1) = 0$, since $\bar\theta^-_i(0) = 1$ and $\bar\theta^-_i(1) = 0$ for all $i$.
	As a result we can use \eqref{eq:div_curl_He_jump} from Lemma~\ref{lem:H_edge} to compute the curl. Since this will involve
	the local potential of the div of ${\bs S}^e_j$,
	we first write by \eqref{eq:nm_div_tangential_jump} and \eqref{eq:nm_props_Y_zeta}, 
	\begin{equation*}
		-\Div {\bs S}^e_j = -\Div\big([\sfT^1\bLambda^{1,\bullet}_{e,j}]_e - (\bs Z_j - \bs Z_{j-1})\big)
		= \big([\sfT^0\Lambda^{0,\bullet}_{e,j}]_e - Z_j\big) - \big([\sfT^0\Lambda^{0,\bullet}_{e,j-1}]_e - Z_{j-1}\big)
		= S^e_j - S^e_{j-1},
	\end{equation*}
	i.e.\ the corrected jumps satisfy the same relation as the jumps in \eqref{eq:nm_div_tangential_jump}, and, using \eqref{eq:nm_Upsilon_1_alt},
	\begin{equation*}
		\sfH_e(-\Div {\bs S}^e_j) = \sfH_e S^e_j - \sfH_e S^e_{j-1} = (\bm\Upsilon^{1,e}_{j} - \bs Z_{j}) - (\bm\Upsilon^{1,e}_{j-1} - \bs Z_{j-1}).
	\end{equation*}
	We then apply \eqref{eq:div_curl_He_jump} as announced: this gives 
	\begin{equation*}
		\begin{aligned}
			\bcurl\Upsilon^{2,e}_j = \bcurl\sfH_e {\bs S}^e_j 
			&= {\bs S}^e_j - \sfH_e (-\Div {\bs S}^e_j)
			\\
			&= [\sfT^1\bLambda^{1,\bullet}_{e,j}]_e - (\bs Z_j - \bs Z_{j-1})
				- \Big((\bm\Upsilon^{1,e}_{j} - \bs Z_{j}) - (\bm\Upsilon^{1,e}_{j-1} - \bs Z_{j-1})\Big)
			\\
			&= [\sfT^1\bLambda^{1,\bullet}_{e,j}]_e - \big(\bm\Upsilon^{1,e}_j - \bm\Upsilon^{1,e}_{j-1}\big).
		\end{aligned}
	\end{equation*}

	

	\emph{(c).} We work in the vertex-based parametrization, where $e_r = \{\hx_2 = 0\}$ and $e_{r+1} = \{\hx_1 = 0\}$ on $\Omega_{k_r}$, and
	all the first antiderivatives $\bar\theta^r_0$, $\bar\theta^e_0$ equal $1$ at $\bfv$ and $0$ at the other endpoint of their edge.
	Since $\tcF^2_{k_r}$ preserves the traces, the trace of the $r$-th term of \eqref{eq:nm_monopole} on $e_{r+1}$ is
	\begin{equation*}
		\bar\theta^{e_r}_0(0)\,\bar\theta^r_0 + \bar\theta^r_0(0)\,\bar\theta^{e_{r+1}}_0 - \bar\theta^r_0(0)\,\bar\theta^r_0 = \bar\theta^{e_{r+1}}_0,
	\end{equation*}
	and likewise the trace of the $(r+1)$-th term on $e_{r+1} = \{\hx_2 = 0\}$ of $\Omega_{k_{r+1}}$ is $\bar\theta^{e_{r+1}}_0$, in the same parameter starting from $\bfv$. Hence $M^{2,\bfv}$ is continuous across any edge $e_{r+1}$ adjacent to $\bfv$.
	On the edges $\{\hx_1 = 1\}$ and $\{\hx_2 = 1\}$ of $\Omega_{k_r}$, which do not contain $\bfv$, the $r$-th term
	vanishes. Hence $M^{2,\bfv}\in H^1_0(\Omega(\bfv))$, as for the vertex function \eqref{eq:nm_Lambda_v}. Each of the three products
	in the $r$-th term has a factor $\bar\theta^r_0$, orthogonal to $\VV^1_{k_r}$ (Lemma~\ref{lem:app_theta_bar}), hence $M^{2,\bfv}\perp V^2_\pw$.

	For the curl, we write the $r$-th term as
	\begin{equation*}
		\tcF^2_{k_r}\big(\bar\theta^r_0\otimes\bar\theta^r_0\big)
		- \tcF^2_{k_r}\big((\bar\theta^r_0 - \bar\theta^{e_r}_0)\otimes\bar\theta^r_0\big)
		- \tcF^2_{k_r}\big(\bar\theta^r_0\otimes(\bar\theta^r_0 - \bar\theta^{e_{r+1}}_0)\big).
	\end{equation*}
	The first term is $\Theta^{2,r}_\bfv$, built with the grid of $\Omega_{k_r}$. Since $\bar\theta^e_0 = \bar\theta^r_0$ when $k_r = k_-(e)$,
	the second, resp.\ third, term vanishes unless $k_r = k_+(e_r)$, resp.\ $k_r = k_+(e_{r+1})$, in which case it is $-\psi^{e_r}_\bfv$,
	resp.\ $-\psi^{e_{r+1}}_\bfv$, where
	\begin{equation*}
		\psi^e_\bfv \coloneqq \tcF^2_{k_+(e)}\big(\bar\theta^+_0\otimes(\bar\theta^+_0 - \bar\theta^e_0)\big)
	\end{equation*}
	is written in the frame (normal, tangential from $\bfv$) of $e$ on its fine patch, i.e.\ $(\hx_1,\hx_2)$ for $e_{r+1}$ and
	$(\hx_2,\hx_1)$ for $e_r$. At an inner vertex every edge $e_{r+1}$ is interior, with exactly one fine patch among $k_r$, $k_{r+1}$, so
	summing over $r$ gives
	\begin{equation*}
		M^{2,\bfv} = \sum_r\Theta^{2,r}_\bfv - \sum_r\psi^{e_{r+1}}_\bfv.
	\end{equation*}
	By \eqref{eq:app_bcurl_Theta2}, $\bcurl\Theta^{2,r}_\bfv = \bTheta^{1,r}_{2,\bfv} - \bTheta^{1,r}_{1,\bfv}$ on $\Omega_{k_r}$, hence
	\begin{equation*}
		\bcurl_\pw\sum_r\Theta^{2,r}_\bfv = -\sum_r\big(\bTheta^{1,r}_{1,\bfv} - \bTheta^{1,r+1}_{2,\bfv}\big)
		= -\sum_r\sfH_{e_{r+1}}[\sfT^0\Lambda^{0,\bullet}_\bfv]_{e_{r+1}},
	\end{equation*}
	where the last equality is \eqref{eq:normal_integration} with $m = 0$ on each side of $e_{r+1}$, $\Omega_{k_r}$ playing the role of
	$\Omega_+$, each side with its own grid.
	On the other hand, with $e = e_{r+1}$, \eqref{eq:nm_vertex_dipoles} and \eqref{eq:nm_dipoles} give
	\begin{equation*}
		\bm\Upsilon^{1,\bfv}_{r+1,0}
		= \epsilon^e_{k_r}\sfH_e[\sfT^0\Lambda^{0,\bullet}_{e,i^e_+(\bfv)}]_e + \epsilon^e_{k_r}\bcurl_\pw\psi^e_{i^e_+(\bfv)}
		= \sfH_e[\sfT^0\Lambda^{0,\bullet}_\bfv]_e + \bcurl_\pw\psi^e_\bfv.
	\end{equation*}
	For the first term we have applied $\sfH_e$ to the relation \eqref{eq:nm_corner_jump}, whose two
	brackets involve the same corner duals, the one-sided Poincar\'e operators being independent of the orientation of $e$
	(Section~\ref{sec:interface_fields}). For the second term we check that $\epsilon^e_{k_r}\psi^e_{i^e_+(\bfv)} = \psi^e_\bfv$:
	\begin{itemize}
		\item if $k_r = k_+(e)$, then $\epsilon^e_{k_r} = 1$, $i^e_\pm(\bfv) = 0$, the two frames coincide, and
		$\bar\zeta_0 = \bar\theta^+_0 - \bar\theta^-_0 = \bar\theta^+_0 - \bar\theta^e_0$ by \eqref{eq:nm_zeta_diff} and \eqref{eq:nm_theta_bar_ev};
		\item if $k_r = k_-(e)$, then $\epsilon^e_{k_r} = -1$, $i^e_+(\bfv) = n_+$, $i^e_-(\bfv) = n_e$, and the two frames have the same
		normal variable and the tangential parameters $t$ (edge-based) and $\tau = 1-t$ (from $\bfv$). On each grid, the symmetry
		$\theta_n(\hx) = \theta_0(1-\hx)$ and $\int_0^1\theta_0 = 1$ give
		$\bar\theta_n(1-\tau) = \int_0^\tau\theta_0 = 1 - \bar\theta_0(\tau)$, and at $t = 1-\tau$ we have $\bar\theta^e_0 = \bar\theta^-_0(\tau)$ by
		\eqref{eq:nm_theta_bar_ev}. With $\bar\zeta_{n_+} = \bar\theta^+_{n_+} - \bar\theta^-_{n_e}$ by \eqref{eq:nm_zeta_diff}, this gives
		$\bar\zeta_{n_+}(1-\tau) = -\big(\bar\theta^+_0(\tau) - \bar\theta^-_0(\tau)\big)$, i.e.\ $\psi^e_{n_+} = -\psi^e_\bfv$.
	\end{itemize}
	Since $M^{2,\bfv}\in H^1(\Omega(\bfv))$, its curl is the patchwise curl, and we obtain
	\begin{equation*}
		\bcurl M^{2,\bfv} = \bcurl_\pw\sum_r\Theta^{2,r}_\bfv - \sum_r\bcurl_\pw\psi^{e_{r+1}}_\bfv
		= -\sum_r\big(\sfH_{e_{r+1}}[\sfT^0\Lambda^{0,\bullet}_\bfv]_{e_{r+1}} + \bcurl_\pw\psi^{e_{r+1}}_\bfv\big)
		= -\sum_r\bm\Upsilon^{1,\bfv}_{r+1,0}.
	\end{equation*}

	\emph{(d).} By Lemma~\ref{lem:H_edge}(d) and \eqref{eq:patch_dual_bounds}, the one-sided potentials of $\sfH_e[\cdot]_e$ are supported in one
	layer of cells along $\supp\theta^+_j$, resp.\ $\supp\theta^-_m$ with $q^0_{mj}\ne0$ (or $\supp\Delta\bar\theta^\pm$ for level $1$), with norms
	$\le C$, resp.\ $\le Ch$; likewise $\psi^e_j = \sfH_{e,+}\bs Z_j$ is supported in one layer of cells of $\Omega_+$ along $\supp\bar\zeta_j$,
	and $\norm{\psi^e_j}\le Ch\norm{\bs Z_j}$. Here $\supp\zeta_j\cup\supp\bar\zeta_j\subset I_j$, the smallest interval containing the supports
	$s^-_m$ with $q^0_{mj}\ne0$: by \eqref{eq:nm_zeta}, $\zeta_j$ is supported in $s^+_j$ and these $s^-_m$, with $s^+_j\subset s^-_m$ for one of
	them by \eqref{eq:nm_bspline_supports}, and $\bar\zeta_j$ vanishes outside $I_j$ since $\bar\zeta_j(0) = \bar\zeta_j(1) = 0$ by
	\eqref{eq:nm_zeta_props}. Each of these $s^-_m$ meets $\supp\theta^+_j\subset s^+_j$, so that
	$\diam I_j\le\diam s^+_j + 2\max_m\diam s^-_m\le C\hat h_-$: $I_j$ consists of a bounded number of coarse cells. Moreover
	$\norm{\zeta_j}_{L^\infty}\le C\hat h_-^{-1}$ and $\norm{\bar\zeta_j}_{L^\infty}\le C$, by \eqref{eq:app_theta_bounds}, the bounded coefficients
	and $\hat h_+\sim\hat h_-$. The monopole has the factors
	$\bar\theta^r_0$ and $\bar\theta^e_0$, supported in the first cell of the grid of $\Omega_{k_r}$, resp.\ the first coarse cell of $e$, from
	$\bfv$. In logical norms, $\norm{\bar\theta^+_0\otimes\zeta_j} + \norm{\theta^+_0\otimes\bar\zeta_j}\le C$ and
	$\norm{\bar\theta\otimes\bar\theta}\le C\hat h$, by \eqref{eq:app_theta_bounds} and the above bounds on $\zeta_j$, $\bar\zeta_j$; with the
	bounded coefficients, a bounded number of which are nonzero (Section~\ref{sec:nm_setting}), and \eqref{eq:app_L2_pushforward}, this gives
	the bounds.
\end{proof}

Note that the orthogonality in (a) is to $V^1_\cc$ only: the first term of \eqref{eq:nm_curl_psi} pairs with a field of $V^1_+$ through
$\sprod{\bar\zeta_j}{\btau_e\cdot\bu|_e}$, which in general only vanishes when the tangential trace is coarse, as it is for conforming fields. 
This orthogonality is weaker than in the matching case (where the dipoles and monopoles were orthogonal 
to the entire patchwise spaces, see Lemma~\ref{lem:dipoles}) but it is enough to guarantee that the non-matching 
dipoles and monopoles belong to the target spaces \eqref{eq:O_spaces}.

\begin{remark}[conformization]\label{rem:nm_conformization}
	Definition \eqref{eq:nm_dipoles} says that the non-matching interface fields are the matching-type local potentials, modified by
	$(\bcurl_\pw\Psi, -\Psi)$ with the defect potential map $\Psi : [\sfT^0\Lambda^{0,\bullet}_{e,j}]_e\mapsto\psi^e_j$ extended linearly, and $\Psi$ applied to
	$-\Div[\sfT^1\bLambda^{1,\bullet}_{e,j}]_e$ in the second identity. For any such $\Psi$, the one-sided identities of Lemma~\ref{lem:H_edge}(c)
	are preserved, the operators acting on each patch: $-\Div(\sfH_e + \bcurl_\pw\Psi) = -\Div\sfH_e$ and
	$\bcurl_\pw(\sfH_e - \Psi(-\Div)) + (\sfH_e + \bcurl_\pw\Psi)(-\Div) = \bcurl_\pw\sfH_e + \sfH_e(-\Div)$.
	The role of $\Psi$ is only to restore the conformity, and the same mechanism, with the monopole in place of $\psi$, is at work at the cut
	in \eqref{eq:H0_cut}. Note that the vector edge dipole $\bm\Upsilon^{1,e}_j$ is not the local potential of the corrected scalar jump:
	by \eqref{eq:nm_curl_psi} and $\theta^+_j - \zeta_j = \sum_mq^0_{mj}\theta^-_m$,
	\begin{equation*}
		\bm\Upsilon^{1,e}_j = \sum_mq^0_{mj}\big(\tcF^1_+(\be_s\,\bar\theta^+_0\otimes\theta^-_m) - \tcF^1_-(\be_s\,\bar\theta^-_0\otimes\theta^-_m)\big)
		+ \tcF^1_+(\be_t\,\theta^+_0\otimes\bar\zeta_j),
	\end{equation*}
	the $q^0$-weighted sum of the local potentials of the \emph{coarse} jumps $\tcF^0_+(\theta^+_0\otimes\theta^-_m) - \tcF^0_-(\theta^-_0\otimes\theta^-_m)$,
	plus a one-sided field on the fine patch which is the antiderivative of the defect \emph{along} the interface.
\end{remark}

\subsection{Poincar\'e operators and main result}
\label{sec:nm_poincare}

The Poincar\'e operators are defined on the expansions of Lemma~\ref{lem:nm_jumps} as in \eqref{eq:H0_def}--\eqref{eq:H1_def}, with
the interface fields of Definition~\ref{def:nm_fields}. We recall that by Lemma~\ref{lem:nm_jumps}, every $v\in\tcJ^0$ and every $v\in\tcJ^1$ have the unique expansions
\eqref{eq:nm_jump_expansion_0} and \eqref{eq:nm_jump_expansion_1},
\begin{align*}
	v &= \sum_{e\in\cE_{\rm int}}\sum_{0<j<n_+}v^0_{e,j}\,[\sfT^0\Lambda^{0,\bullet}_{e,j}]_e
	+ \sum_{\bfv\in\cV}\sum_{r=0}^{K-2} v^0_{\bfv,r}\,[\sfT^0\Lambda^{0,\bullet}_\bfv]_{e_{r+1}}
	&& (v\in\tcJ^0),
	\\
	v &= \sum_{e\in\cE_{\rm int}}\sum_{1\le j\le n_+}v^1_{e,j}\,[\sfT^1\bLambda^{1,\bullet}_{e,j}]_e
	&& (v\in\tcJ^1),
\end{align*}
with $v^0_{e,j} = \sprod{v}{\Lambda^{0,+}_{e,j}}$, resp.\ $v^1_{e,j} = \sprod{v}{\bLambda^{1,+}_{e,j}}$, and $v^0_{\bfv,r} = \sum_{t=0}^{r}\rho^\bfv_t$, the
coefficients $\rho^\bfv_t$ being given in Lemma~\ref{lem:nm_jumps}(a). For such $v$, we set
\begin{align}
	\sfH^0 v &\coloneqq \sum_{e\in\cE_{\rm int}}\sum_{0<j<n_+} v^0_{e,j}\,\bm\Upsilon^{1,e}_j
	+ \sum_{\bfv\in\cV}\sum_{r=0}^{K-2} v^0_{\bfv,r}\,\bm\Upsilon^{1,\bfv}_{r+1,0},
	\label{eq:nm_H0_def}
	\\
	\sfH^1 v &\coloneqq \sum_{e\in\cE_{\rm int}}\sum_{1\le j\le n_+} v^1_{e,j}\,\Upsilon^{2,e}_j
	- \sum_{\bfv \text{ inner}}\mu_\bfv(v)\,M^{2,\bfv},
	\label{eq:nm_H1_def}
\end{align}
where, for an inner vertex $\bfv$ with cut $e_K = e_0$,
\begin{equation}\label{eq:nm_mu_v}
	\mu_\bfv(v) \coloneqq \begin{cases}
		-v^1_{e_K,1} & \text{if the parametrizations are aligned},
		\\
		-v^1_{e_K,n_+} & \text{otherwise},
	\end{cases}
\end{equation}
is minus the coefficient of $v$ on the tangential jump of the fine level-$1$ index of $e_K$ next to $\bfv$, the alignment referring to the edge-based parametrization of $e_K$ and the vertex-based one at $\bfv$ (Appendix~\ref{sec:app_frames}).
As in Section~\ref{sec:poincare}, $\mu_\bfv(v)$ is the coefficient of the cut corner jump $[\sfT^0\Lambda^{0,\bullet}_\bfv]_{e_K}$ in $-\Div v$
(see the proof of Lemma~\ref{lem:nm_homotopy}), and in the matching case \eqref{eq:nm_mu_v} reduces to \eqref{eq:mu_v}.

\begin{lemma}[homotopy identities and locality]\label{lem:nm_homotopy}
	The operators \eqref{eq:nm_H0_def}--\eqref{eq:nm_H1_def} satisfy Assumption~\ref{ass:homotopy}: they map $\tcJ^0$ and $\tcJ^1$ into $\tcO^1$ and $\tcO^2$, and we have
	\begin{equation}\label{eq:nm_homotopy_2d}
		-\Div\sfH^0 v = v \quad (v\in\tcJ^0),
		\qquad
		\bcurl\sfH^1 v + \sfH^0(-\Div v) = v \quad (v\in\tcJ^1).
	\end{equation}
	Moreover they satisfy (L3) of Assumption~\ref{ass:locality}:
	$\supp\sfH^{\ell-1}v$ is contained in a bounded neighbourhood of $\supp v$, together with a bounded number of cells at the vertices
	where $v$ has a corner component ($v^0_{\bfv,r}\ne0$ for some $r$ if $\ell = 1$, $\mu_\bfv(v)\ne0$ if $\ell = 2$), and, if $v$ is supported in a bounded neighbourhood of a cell,
	$\norm{\sfH^{\ell-1}v}_{L^2}\le Ch\norm{v}_{L^2}$ with $h$ the mesh size near $\supp v$.
\end{lemma}
\begin{proof}
	We follow the proof of Lemma~\ref{lem:homotopy}, with Lemma~\ref{lem:nm_jumps} in place of Lemma~\ref{lem:jumps},
	Lemma~\ref{lem:nm_fields} in place of Lemma~\ref{lem:dipoles}, and the fine indices $j$, $n_+$, $i^e_+(\bfv)$ in place of $m$, $n$, $i^e(\bfv)$.
	The range property follows from Lemma~\ref{lem:nm_fields}(a)--(c): the interface fields are conforming, and orthogonal to $V^1_\cc$,
	resp.\ $V^2_\pw\supset V^2_\cc$, hence they belong to $\tcO^1$, resp.\ $\tcO^2$.

	\emph{Homotopy relation, level $0$.} Let $v\in\tcJ^0$. By Lemma~\ref{lem:nm_fields}(a), $-\Div$ maps each term of $\sfH^0v$ in \eqref{eq:nm_H0_def} to the
	corresponding term in \eqref{eq:nm_jump_expansion_0}, hence $-\Div\sfH^0v = v$.

	\emph{Homotopy relation, level $1$.} Let $v\in\tcJ^1$ with the expansion \eqref{eq:nm_jump_expansion_1}. By \eqref{eq:nm_H1_def} and
	Lemma~\ref{lem:nm_fields}(b),(c), \eqref{eq:curl_H1} holds with the above change of indices, so that the second identity
	\eqref{eq:nm_homotopy_2d} amounts to \eqref{eq:H0_div_v}. With \eqref{eq:nm_div_tangential_jump} and \eqref{eq:nm_corner_jump} in place of
	\eqref{eq:div_tangential_jump} and \eqref{eq:corner_jump}, the computations \eqref{eq:div_v_J1}--\eqref{eq:div_v_expansion} hold with the
	same change of indices, $g^\bfv_r$ being given by the first form of \eqref{eq:g_v_r} (with $\epsilon^e_{k_r} = 1$ if and only if
	$i^e_+(\bfv) = 0$, see Section~\ref{sec:nm_jumps}). The second form of \eqref{eq:g_v_r} does not hold in general, since $\Omega_{k_r}$ may
	be the coarse patch of $e_{r+1}$, so that \eqref{eq:g_v_cut} is replaced by $g^\bfv_{K-1} = \mu_\bfv(v)$, which follows from the first form
	and \eqref{eq:nm_mu_v}; this is the only property of the coefficient $g^\bfv_{K-1}$ used in \eqref{eq:g_v_full_turn}.
	By uniqueness of the expansion (Lemma~\ref{lem:nm_jumps}), \eqref{eq:div_v_expansion} gives the coefficients of $-\Div v$ in \eqref{eq:nm_jump_expansion_0},
	and \eqref{eq:H0_div_v_proof} holds with \eqref{eq:nm_H0_def} and \eqref{eq:nm_vertex_dipoles} in place of \eqref{eq:H0_def}
	and \eqref{eq:vertex_dipole}, which ends the proof of \eqref{eq:nm_homotopy_2d}.

	\emph{Locality.} The support and norm bounds follow from Lemma~\ref{lem:nm_fields}(d) as in the proof of Lemma~\ref{lem:homotopy}:
	the coefficients $v^0_{e,j}$, $v^1_{e,j}$, $\mu_\bfv(v)$ and $\rho^\bfv_r$ (hence $v^0_{\bfv,r}$) are pairings of $v$ with a bounded number of broken functions,
	with the bounded coefficients $q$, and the interface fields have bounded overlap: by Lemma~\ref{lem:nm_fields}(d), each of them is
	supported in a bounded number of cells, and each cell meets the supports of a bounded number of them, by the bounded valence and
	the comparable resolutions $1\le n_+/n_e\le\kappa$ of Assumption~\ref{ass:nm_edges}.
\end{proof}

\begin{theorem}\label{thm:nonmatching}
	For any valence of the vertices and any pattern of patch resolutions satisfying Assumption~\ref{ass:nm_edges}, the bases of Section~\ref{sec:nm_initial_duals} and the dual functions \eqref{eq:corrected_duals} built from 
	the initial duals of Lemma~\ref{lem:nm_initial_duals} and the Poincar\'e operators \eqref{eq:nm_H0_def}--\eqref{eq:nm_H1_def} satisfy
	conditions (i)--(iv) of Theorem~\ref{thm:abstract_direct}, for any choice of the weights and of the first patches, with the dual sequence
	identities \eqref{eq:chain_transposed} and the bounds \eqref{eq:W_scaling}. Consequently, the operators \eqref{eq:direct_form} are
	projections onto $V^\ell_\cc$, commute with $\nabla$ and $\curl$, and are locally $L^2$ stable, 
	with constants depending only on the constants $\kappa$.
\end{theorem}
\begin{proof}
	As for Theorem~\ref{thm:matching}, we check the hypotheses of Theorem~\ref{thm:strategy}: the setting of Section~\ref{sec:setting}
	by Sections~\ref{sec:nm_setting} and \ref{sec:nm_initial_duals}; Assumption~\ref{ass:patch_duals} by Lemma~\ref{lem:patchwise_dual}, applied with the grid of
	each patch; Assumption~\ref{ass:initial_duals} and (L1), (L2) by Lemma~\ref{lem:nm_initial_duals}; Assumption~\ref{ass:homotopy} and (L3) by
	Lemma~\ref{lem:nm_homotopy}.
\end{proof}

\begin{remark}\label{rem:nm_new}
	The new objects, compared with Section~\ref{sec:matching}, are the dual coefficients $\tilde q$ in the initial duals
	and the defect potentials $\psi^e_j$, which carry the antiderivatives of the univariate defects $\zeta_j$, and enter the
	construction only through the edge dipoles \eqref{eq:nm_dipoles}. The vertex monopole
	\eqref{eq:nm_monopole} takes an inclusion--exclusion form which mirrors the vertex function of \cite{cps_bounded_2025}, and
	the vertex dipoles only involve the two patches of one edge. In particular, the restrictions of \cite{cps_bounded_2025}
	on the vertices (exactly four patches, two nested sequences with a common coarse edge, no chessboard pattern) are not needed:
	only the edge nestedness of Assumption~\ref{ass:nm_edges} is used. Nothing above uses that the degrees of the patches are equal:
	the construction only needs $\VV^0_{k_-}\subset\VV^0_{k_+}$, so it also covers degree elevation across interfaces.
\end{remark}

\paragraph{Summary and illustrations.}

\begin{figure}[htbp]
	\centering
	\includegraphics[width=\textwidth]{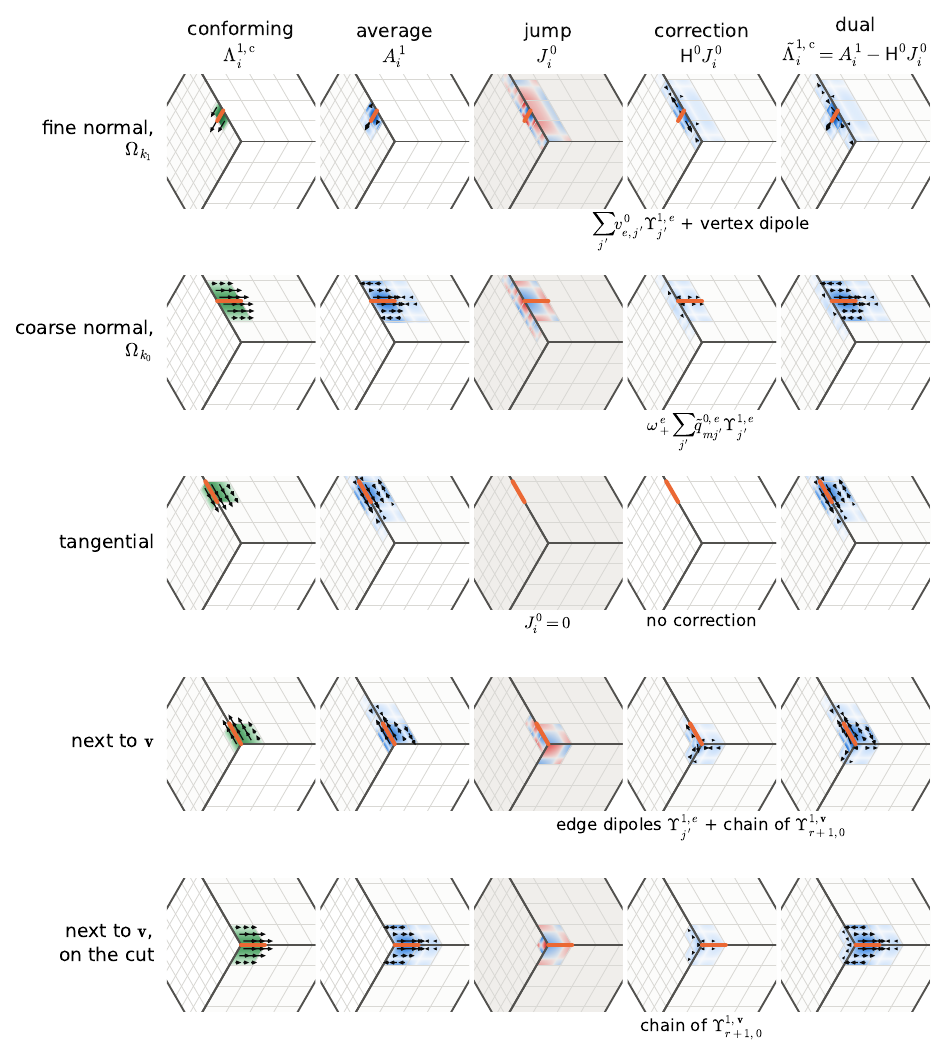}
	\caption{The construction for $V^1_\cc$ on the $3$-patch star with $\Omega_{k_1}$ refined once, uniform weights ($p = 1$, $n = 4$ coarse
	cells). Rows: a fine normal function of $\Omega_{k_1}$ at a fine node of $e_1$ which is not a coarse node, corrected by a combination
	of the vector edge dipoles $\bm\Upsilon^{1,e_1}_{j'}$ with $j'$ near $j$, dominated by $j' = j$, and a small vertex dipole
	$\bm\Upsilon^{1,\bfv}_{1,0}$; a coarse normal function of $\Omega_{k_0}$ at a
	coarse node of $e_1$, corrected by the $\tilde q^0$-weighted vector edge dipoles; a coarse edge function of $e_1$, whose
	initial dual has the $\tilde q^1$-weighted fine patch duals on $\Omega_{k_1}$ and needs no correction; the vertex-adjacent function of $e_1$,
	corrected by a chain of vertex dipoles and by the vector edge dipoles of the fine nodes next to $\bfv$; and the vertex-adjacent function of the matching
	cut $e_0$. Columns: $\Lambda^{1,\cc}_i$, the initial dual $A^1_i$, the jump derivative $J^0_i$, the correction $\sfH^0J^0_i$ and the dual
	function $\tilde\Lambda^{1,\cc}_i$.}
	\label{fig:nm_star_V1}
\end{figure}

\begin{figure}[htbp]
	\centering
	\includegraphics[width=\textwidth]{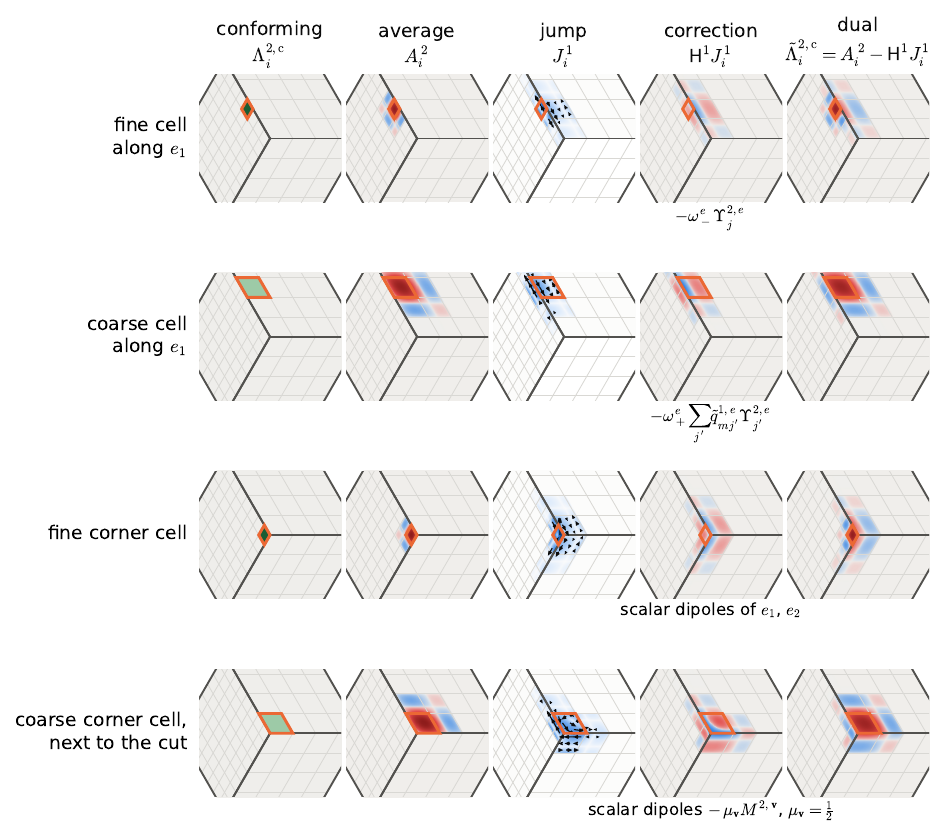}
	\caption{The construction for $V^2_\cc$ on the same configuration as Figure~\ref{fig:nm_star_V1}. Rows: a fine cell of $\Omega_{k_1}$
	along $e_1$, corrected by the scalar edge dipole $\Upsilon^{2,e_1}_j$ of this cell; a coarse cell of $\Omega_{k_0}$
	along $e_1$, corrected by the $\tilde q^1$-weighted ones; the fine corner cell of $\Omega_{k_1}$ at $\bfv$; and the coarse corner cell of
	$\Omega_{k_0}$ next to the cut, which carries the monopole $\frac12M^{2,\bfv}$. Columns as in Figure~\ref{fig:nm_star_V1}, with
	$J^1_i$ and $\sfH^1J^1_i$.}
	\label{fig:nm_star_V2}
\end{figure}

The summary of Section~\ref{sec:summary_diagrams} applies to the present construction, with the following changes. In the pipeline
\eqref{eq:pipeline_diagram}, a fine piece may belong to several conforming basis functions, with the refinement coefficients $q$ as
coefficients $c^\ell_{i\alpha}$, and the averages are replaced by the initial duals of Lemma~\ref{lem:nm_initial_duals}, whose fine-side
coefficients involve the dual coefficients $\tilde q$. The interface spaces are now spanned by the fields of Definition~\ref{def:nm_fields},
\begin{equation}\label{eq:nm_U_spaces}
\begin{aligned}
	\tcU^1 &\coloneqq \Span\{\bm\Upsilon^{1,e}_j : e \text{ interior},\ 0\le j\le n_+\},
	\\
	\tcU^2 &\coloneqq \Span\{\Upsilon^{2,e}_j : e \text{ interior},\ 1\le j\le n_+\} + \Span\{M^{2,\bfv} : \bfv \text{ inner}\},
\end{aligned}
\end{equation}
which are contained in $\tcO^1$ and $\tcO^2$ by Lemma~\ref{lem:nm_fields}, and contain the ranges of the Poincar\'e operators
\eqref{eq:nm_H0_def}--\eqref{eq:nm_H1_def}. Unlike in Section~\ref{sec:matching}, however, $\tcU^1$ is not orthogonal to $V^1_\pw$ in
general, but only to $V^1_\cc$.
This orthogonality is not used in the proof of Theorem~\ref{thm:nonmatching}, which only needs $\tcU^\ell\subset\tcO^\ell$; in
Section~\ref{sec:summary_diagrams} it is used to show that the sum $\tcA^\ell\oplus\tcJ^\ell\oplus\tcU^\ell$ is direct, which we have not
checked for $\ell = 1$ in the present case.
Figures~\ref{fig:nm_star_V1} and \ref{fig:nm_star_V2} illustrate the pipeline on the $3$-patch star, with $\Omega_{k_1}$ refined once, and
uniform weights.

\paragraph{Acknowledgments and use of AI tools.}
The authors would like to thank several colleagues, and in particular Ralf Hiptmair and Ronald Remmerswaal, for fruitful discussions.
AI assistants (Claude and Mistral models) have been used to help draft parts of the text, search the literature and check
computations. The authors have reviewed all the content and take full responsibility for it.

\bibliographystyle{abbrvnat}
\bibliography{refs}

\appendix

\section{Multipatch spaces and patch duals}
\label{sec:app_geometry}

This appendix summarizes the material of the companion article \cite{CPHS_preprint} that is used in Section~\ref{sec:matching}
and \ref{sec:nonmatching}. 
Results are stated without proofs unless they take a few lines; all the proofs are in \cite{CPHS_preprint}.

\subsection{Multipatch geometry}
\label{sec:app_multipatch}

The domain is a Lipschitz domain $\Omega = \Int\big(\bigcup_{k\in\cK}\overline{\Omega_k}\big)$ made of disjoint open
patches $\Omega_k = F_k(\hat\Omega)$, $\hat\Omega = \openint{0}{1}^2$, where the mappings $F_k$ are diffeomorphisms with
$C^1$ regularity up to the boundary and positive orientation, $\det DF_k > 0$. With $H_k$ the diameter of $\Omega_k$,
\begin{equation*}
	\norm{DF_k(\hbx)}\le\kappa H_k,
	\qquad
	\norm{DF_k(\hbx)^{-1}}\le\kappa H_k^{-1}
	\qquad\text{for all } \hbx\in\hat\Omega,\ k\in\cK,
\end{equation*}
so that $\det DF_k\sim H_k^2$ \cite[\eqref{kappa_12}]{CPHS_preprint}. Here and below $\kappa$ denotes the constants of \cite{CPHS_preprint}, which are independent of $n$, of the $H_k$ and of the number of patches; all constants $C$ of
Section~\ref{sec:matching} depend only on them. The patch sizes are locally quasi-uniform,
\begin{equation}\label{eq:app_quasi_uniform}
	H_k/H_{k'}\le\kappa \qquad\text{whenever } \partial\Omega_k\cap\partial\Omega_{k'}\ne\emptyset
\end{equation}
\cite[\eqref{eq:local_quasi_uniformity}]{CPHS_preprint}, and the decomposition is geometrically conforming: the intersection of two
closed patches is empty, a common vertex or a common edge, and two patches adjacent to an interior edge induce the same
parametrization of the edge, up to orientation.

We write $\cV$ for the set of patch vertices and $\cE$ for the set of edges. For a vertex $\bfv$,
$\cK(\bfv) \coloneqq \{k\in\cK : \bfv\in\partial\Omega_k\}$ is the set of adjacent patches, with the bounded valence
\begin{equation}\label{eq:app_valence}
	K(\bfv) \coloneqq |\cK(\bfv)|\le\kappa
\end{equation}
\cite[\eqref{eq:bounded_valence}]{CPHS_preprint}, and $\Omega(\bfv) \coloneqq \Int\big(\bigcup_{k\in\cK(\bfv)}\overline{\Omega_k}\big)$ is the
vertex domain. For an edge $e$, $\cK(e) \coloneqq \{k\in\cK : e\subset\partial\Omega_k\}$ consists of two patches
$k_-(e)$, $k_+(e)$ if $e$ is an interior edge and of a single patch $k_-(e)$ if $e\subset\partial\Omega$ ($k_+(e)$ then
does not exist), and $\Omega(e) \coloneqq \Int\big(\bigcup_{k\in\cK(e)}\overline{\Omega_k}\big)$ is the edge domain. We write
$\cE(\bfv)$ for the edges at $\bfv$ and $\cV(e)$ for the two vertices of $e$; $\bfv\in\cV(e)$ implies $\cK(e)\subset\cK(\bfv)$.
(See \cite[Sections~\ref{sec:broken_multi-patch_spaces} and \ref{sec:reparametrizations}]{CPHS_preprint}.)

\subsection{Univariate spaces and their duals}
\label{sec:app_univariate}

On the reference interval, $\VV^0\subset W^{1,\infty}(0,1)$ and $\VV^1\subset L^\infty(0,1)$ form an exact sequence
$\RR\to\VV^0\xrightarrow{d/d\hx}\VV^1\to0$, so that $\VV^0$ contains the constants and
$n \coloneqq \dim\VV^1 = \dim\VV^0 - 1$; we set $\hat h \coloneqq (n+1)^{-1}$. The basis $\{\lambda^0_i\}_{i=0}^n$ of $\VV^0$ satisfies
\cite[Assumption~\ref{ass:primal_basis}]{CPHS_preprint}:
\begin{itemize}
	\item endpoint interpolation, $\lambda^0_i(0) = \delta_{i0}$ and $\lambda^0_i(1) = \delta_{in}$;
	\item local supports $s_i \coloneqq \supp\lambda^0_i = [a_i,b_i]$ with $\kappa^{-1}\hat h\le\diam s_i\le\kappa\hat h$, each meeting
	at most $\kappa$ other supports; in particular $a_0 = 0$ and $b_n = 1$;
	\item symmetry, $\lambda^0_i(1-\hx) = \lambda^0_{n-i}(\hx)$;
	\item an inverse estimate $\norm{\vp'}_{L^2(s_i)}\le\kappa\hat h^{-1}\norm{\vp}_{L^2(s_i)}$ for $\vp\in\VV^0$;
	\item $\norm{\lambda^0_i}_{L^\infty}\le1$ and the partition of unity $\sum_{i=0}^n\lambda^0_i = 1$.
\end{itemize}
In addition to these assumptions of \cite{CPHS_preprint}, we assume that
\begin{itemize}
	\item the supports are ordered, $a_{i-1}\le a_i$ and $b_{i-1}\le b_i$ for $1\le i\le n$;
	\item the \emph{cells} of the logical mesh, the subintervals of $[0,1]$ between consecutive distinct breakpoints $\{a_i,b_i\}_{i=0}^n$, have length
	$\ge\kappa^{-1}\hat h$ (and $\le\kappa\hat h$, since each cell lies in a support);
	\item for simplicity, the end supports are single cells: no breakpoint $a_i$, $b_i$ lies in $\openint{0}{b_0}$, so that
	$s_0 = [0,b_0]$ is the first cell and, by symmetry, $s_n$ the last one.
\end{itemize}
These additional assumptions are used here because the cells are the unit of locality of Section~\ref{sec:setting}
(the Poincar\'e operators of Section~\ref{sec:matching} are supported on one layer of cells along the interfaces), and because
the supports of the $\lambda^1_j$ and of the antiderivatives $\bar\theta_0$ are described in terms of cells; the estimates of
\cite{CPHS_preprint} are expressed in terms of the supports $s_i$ only.
The case of interest is that of B-splines of degree $p\ge1$ on a symmetric open knot vector, with
$\VV^1$ the splines of degree $p-1$ and one order less of regularity; the cells are then the nonempty knot spans, the supports are ordered,
and $s_0$ is the first one, since the first $p+1$ knots are $0$; the lower bound on the cell lengths is a quasi-uniformity
condition on the knots.
The basis of $\VV^1$ is $\lambda^1_j \coloneqq -\frac{d}{d\hx}\sum_{i<j}\lambda^0_i$, $j = 1,\dots,n$, so that
\begin{equation}\label{eq:app_dlambda}
	(\lambda^0_i)' = \lambda^1_i - \lambda^1_{i+1}, \qquad 0\le i\le n,
	\qquad\text{with } \lambda^1_i \coloneqq 0 \text{ for } i\notin\{1,\dots,n\}.
\end{equation}
The dual functions $\{\theta_i\}_{i=0}^n\subset L^2(0,1)$ satisfy \cite[Assumption~\ref{ass:dual_basis}]{CPHS_preprint}
$\sprod{\theta_j}{\lambda^0_i} = \delta_{ij}$, $\supp\theta_i\subset s_i$, $\theta_i(1-\hx) = \theta_{n-i}(\hx)$, and
with their antiderivatives $\bar\theta_i(\hx) \coloneqq \int_{\hx}^1\theta_i$,
\begin{equation}\label{eq:app_theta_bounds}
	\norm{\theta_i}_{L^\infty}\le\kappa\hat h^{-1},
	\qquad
	\norm{\bar\theta_i}_{L^\infty}\le C,
	\qquad
	\supp\bar\theta_i\subset[0,b_i],
	\qquad
	\bar\theta_i' = -\theta_i,
	\qquad
	\bar\theta_i(0) = 1,\quad \bar\theta_i(1) = 0,
\end{equation}
where $\bar\theta_i(0) = \int_0^1\theta_i = \sprod{\theta_i}{\sum_j\lambda^0_j} = 1$ by the partition of unity
\cite[\eqref{eq:theta_boundedness}, \eqref{eq:theta_bar_boundedness}]{CPHS_preprint}.

\begin{lemma}\label{lem:app_theta_bar}
	For $0\le i\le n$ and $1\le j\le n$, $\sprod{\bar\theta_i}{\lambda^1_j} = \chi_{i\ge j}$. Consequently
	$\bar\theta_0\perp\VV^1$, and the differences $\Delta\bar\theta_m \coloneqq \bar\theta_m - \bar\theta_{m-1}$, $1\le m\le n$,
	are dual to the basis of $\VV^1$: $\sprod{\Delta\bar\theta_m}{\lambda^1_j} = \delta_{mj}$.
\end{lemma}
\begin{proof}
	See \cite[Lemma~\ref{lem:duality_theta_bar}]{CPHS_preprint}. Integrating by parts with $\lambda^1_j = -(\sum_{m<j}\lambda^0_m)'$,
	$\bar\theta_i(1) = 0$, $\bar\theta_i(0) = 1$ and $\bar\theta_i' = -\theta_i$,
	\begin{equation*}
		\sprod{\bar\theta_i}{\lambda^1_j}
		= \bar\theta_i(0)\sum_{m<j}\lambda^0_m(0) - \sum_{m<j}\sprod{\theta_i}{\lambda^0_m}
		= 1 - \chi_{i<j} = \chi_{i\ge j},
	\end{equation*}
	since $\lambda^0_m(0) = \delta_{m0}$ and $j\ge1$. The consequences follow from $\chi_{0\ge j} = 0$ and
	$\chi_{m\ge j} - \chi_{m-1\ge j} = \delta_{mj}$.
\end{proof}

\subsection{Tensor-product spaces and dual fields on the logical patch}
\label{sec:app_logical}

The logical spaces are $\hat V^0 \coloneqq \VV^0\otimes\VV^0$,
$\hat V^1 \coloneqq (\VV^1\otimes\VV^0)\times(\VV^0\otimes\VV^1)$ and $\hat V^2 \coloneqq \VV^1\otimes\VV^1$,
which form an exact sequence $\hat V^0\xrightarrow{\hat\nabla}\hat V^1\xrightarrow{\hcurl}\hat V^2$ with
$\hcurl\hat\bu = \hat\partial_1\hat u_2 - \hat\partial_2\hat u_1$. With the index sets
\begin{equation*}
	\bcI^0 \coloneqq \{0,\dots,n\}^2,
	\qquad
	\bcI^1 \coloneqq \{1\}\times\bcI^1_1\cup\{2\}\times\bcI^1_2,
	\quad
	\bcI^1_d \coloneqq \{\bi\in\bcI^0 : i_d\ge1\},
	\qquad
	\bcI^2 \coloneqq \{1,\dots,n\}^2,
\end{equation*}
their bases are
\begin{equation*}
	\hat\Lambda^0_\bi \coloneqq \lambda^0_{i_1}\otimes\lambda^0_{i_2},
	\qquad
	\hat\bLambda^1_{1,\bi} \coloneqq \be_1\,\lambda^1_{i_1}\otimes\lambda^0_{i_2},
	\quad
	\hat\bLambda^1_{2,\bi} \coloneqq \be_2\,\lambda^0_{i_1}\otimes\lambda^1_{i_2},
	\qquad
	\hat\Lambda^2_\bi \coloneqq \lambda^1_{i_1}\otimes\lambda^1_{i_2},
\end{equation*}
with $\supp\hat\Lambda^0_\bi = \hat S_\bi \coloneqq s_{i_1}\times s_{i_2}$ and $\norm{\hat\Lambda^0_\bi}_{L^2}\le C\hat h$. The
\emph{logical dual fields} are the tensor products of the univariate duals and antiderivatives,
\begin{equation*}
	\check\Theta^0_\bi \coloneqq \theta_{i_1}\otimes\theta_{i_2},
	\qquad
	\check\bTheta^1_{1,\bi} \coloneqq \be_1\,\bar\theta_{i_1}\otimes\theta_{i_2},
	\quad
	\check\bTheta^1_{2,\bi} \coloneqq \be_2\,\theta_{i_1}\otimes\bar\theta_{i_2},
	\qquad
	\check\Theta^2_\bi \coloneqq \bar\theta_{i_1}\otimes\bar\theta_{i_2},
\end{equation*}
all indexed by $\bi\in\bcI^0$ (and $d\in\{1,2\}$ for $\ell = 1$); note that there are more dual fields than basis functions
for $\ell = 1,2$. By \eqref{eq:app_theta_bounds} their supports are
\begin{equation}\label{eq:app_supports_Theta}
	\supp\check\Theta^0_\bi\subset s_{i_1}\times s_{i_2},
	\qquad
	\supp\check\bTheta^1_{1,\bi}\subset[0,b_{i_1}]\times s_{i_2},
	\quad
	\supp\check\bTheta^1_{2,\bi}\subset s_{i_1}\times[0,b_{i_2}],
	\qquad
	\supp\check\Theta^2_\bi\subset[0,b_{i_1}]\times[0,b_{i_2}],
\end{equation}
and $\norm{\check\Theta^0_\bi}_{L^2}\le C\hat h^{-1}$ \cite[\eqref{eq:support_scaling_Theta2_hat},
\eqref{eq:support_Theta1_hat}, \eqref{eq:support_scaling_Theta0_hat}]{CPHS_preprint}. The duality relations follow from the univariate
ones and Lemma~\ref{lem:app_theta_bar}:
\begin{equation*}
	\sprod{\check\Theta^0_\bi}{\hat\Lambda^0_\bj} = \delta_{\bi\bj},
	\qquad
	\sprod{\check\bTheta^1_{d,\bi}}{\hat\bLambda^1_{\tilde d,\bj}} = \delta_{d\tilde d}\,\chi_{i_d\ge j_d}\,\delta_{i_{d'}j_{d'}},
	\qquad
	\sprod{\check\Theta^2_\bi}{\hat\Lambda^2_\bj} = \chi_{i_1\ge j_1}\chi_{i_2\ge j_2},
\end{equation*}
with $d' = 3-d$; in particular $\check\bTheta^1_{1,(0,j)}$, $\check\bTheta^1_{2,(j,0)}\perp\hat V^1$ and
$\check\Theta^2_{(j,0)}$, $\check\Theta^2_{(0,j)}\perp\hat V^2$. The dual fields are conforming on the logical patch and form
a sequence: $\check\bTheta^1_{d,\bi}\in H(\hDiv;\hat\Omega)$ with
\begin{equation}\label{eq:app_div_Theta1_hat}
	-\hDiv\check\bTheta^1_{d,\bi} = \check\Theta^0_\bi
\end{equation}
and the logical fluxes
\begin{equation}\label{eq:app_flux_Theta1}
	\hat\bn\cdot\check\bTheta^1_{d,\bi} =
	\begin{cases}
		-\delta_{d1}\,\theta_{i_2}(\hx_2) & \text{on } \{\hx_1 = 0\},
		\\
		-\delta_{d2}\,\theta_{i_1}(\hx_1) & \text{on } \{\hx_2 = 0\},
		\\
		0 & \text{on } \{\hx_1 = 1\}\cup\{\hx_2 = 1\},
	\end{cases}
\end{equation}
and $\check\Theta^2_\bi\in H^1(\hat\Omega)$ with
\begin{equation}\label{eq:app_bcurl_Theta2_hat}
	\widehat\bcurl\,\check\Theta^2_\bi
	\coloneqq \hat\partial_2\check\Theta^2_\bi\,\be_1 - \hat\partial_1\check\Theta^2_\bi\,\be_2
	= \check\bTheta^1_{2,\bi} - \check\bTheta^1_{1,\bi}
\end{equation}
and the traces
\begin{equation}\label{eq:app_trace_Theta2}
	\check\Theta^2_\bi =
	\begin{cases}
		\bar\theta_{i_2}(\hx_2) & \text{on } \{\hx_1 = 0\},
		\\
		\bar\theta_{i_1}(\hx_1) & \text{on } \{\hx_2 = 0\},
		\\
		0 & \text{on } \{\hx_1 = 1\}\cup\{\hx_2 = 1\}
	\end{cases}
\end{equation}
\cite[\eqref{eq:flux_Theta1_hat} and \eqref{eq:gamma-k-bd}]{CPHS_preprint}; all these identities follow from
$\bar\theta_i' = -\theta_i$ and $\bar\theta_i(0) = 1$, $\bar\theta_i(1) = 0$. Finally the \emph{duality operators}
$\hat \sfT^\ell : \hat V^\ell\to\Span\{\check\Theta^\ell\}$ are defined on the bases by
\begin{equation*}
	\hat \sfT^0\hat\Lambda^0_\bi \coloneqq \check\Theta^0_\bi,
	\qquad
	\hat \sfT^1\hat\bLambda^1_{d,\bi} \coloneqq \check\bTheta^1_{d,\bi} - \check\bTheta^1_{d,\bi-\be_d},
	\qquad
	\hat \sfT^2\hat\Lambda^2_\bi \coloneqq \check\Theta^2_\bi - \check\Theta^2_{\bi-\be_1} - \check\Theta^2_{\bi-\be_2} + \check\Theta^2_{\bi-\be_1-\be_2},
\end{equation*}
and the duality relations above give $\sprod{\hat \sfT^\ell\hat\Lambda^\ell_\bi}{\hat\Lambda^\ell_\bj} = \delta_{\bi\bj}$:
$\hat \sfT^0$ is an isomorphism, while $\hat \sfT^1$, $\hat \sfT^2$ are injective but not onto, which is why \cite{CPHS_preprint} calls the
spans of the dual fields \emph{extended} dual spaces.

\subsection{Pushforwards, broken spaces and patch duals}
\label{sec:app_patch_duals}

\paragraph{Pushforwards.}
For a diffeomorphism $F : \hat U\to U$ with $J_F \coloneqq \det DF > 0$, the primal and dual pushforwards are
\begin{gather*}
	\cF^0_F\hat\phi \coloneqq \hat\phi\circ F^{-1},
	\quad
	\cF^1_F\hat\bu \coloneqq (DF^{-T}\hat\bu)\circ F^{-1},
	\quad
	\cF^2_F\hat f \coloneqq (J_F^{-1}\hat f)\circ F^{-1},
	\\
	\tcF^0_F \coloneqq \cF^2_F,
	\qquad
	\tcF^1_F\hat\bv \coloneqq (J_F^{-1}DF\,\hat\bv)\circ F^{-1},
	\qquad
	\tcF^2_F \coloneqq \cF^0_F.
\end{gather*}
They commute with the differential operators,
\begin{equation}\label{eq:app_comm_pushforward}
	\nabla\cF^0_F = \cF^1_F\hat\nabla,
	\quad
	\curl\cF^1_F = \cF^2_F\hcurl,
	\qquad
	\bcurl\tcF^2_F = \tcF^1_F\widehat\bcurl,
	\quad
	\Div\tcF^1_F = \tcF^0_F\hDiv,
\end{equation}
and preserve the pairings, $\sprod{\tcF^\ell_F\hat v}{\cF^\ell_F\hat u}_U = \sprod{\hat v}{\hat u}_{\hat U}$
(see \cite[\eqref{eq:comm_pushforward_dual01}]{CPHS_preprint} and the identities around it). For the patch mappings $F = F_k$, we write
$\cF^\ell_k$, $\tcF^\ell_k$, and for $\omega = F_k(\hat\omega)$,
\begin{equation}\label{eq:app_L2_pushforward}
	\norm{\cF^0_k\hat\phi}_{L^2(\omega)}\sim H_k\norm{\hat\phi}_{L^2(\hat\omega)},
	\qquad
	\norm{\cF^1_k\hat\bu}_{L^2(\omega)}\sim\norm{\hat\bu}_{L^2(\hat\omega)},
	\qquad
	\norm{\cF^2_k\hat f}_{L^2(\omega)}\sim H_k^{-1}\norm{\hat f}_{L^2(\hat\omega)}
\end{equation}
\cite[\eqref{L2_scale_pushforward}]{CPHS_preprint}; by $\tcF^0_k = \cF^2_k$ and $\tcF^2_k = \cF^0_k$ the dual pushforwards scale
with $H_k^{-1}$, $1$ and $H_k$. The local mesh size of $\Omega_k$ is $h_k \coloneqq H_k\hat h$.
\paragraph{Broken spaces.}
The patch spaces are $V^\ell_k \coloneqq \cF^\ell_k\hat V^\ell$, with the \emph{broken basis functions}
$\Lambda^{\ell,k}_\bi \coloneqq \cF^\ell_k\hat\Lambda^\ell_\bi$ extended by zero outside $\Omega_k$, and the \emph{broken spaces} are
$V^\ell_\pw \coloneqq \bigoplus_kV^\ell_k = \Span\{\Lambda^{\ell,k}_\bi\}_{k\in\cK,\bi\in\bcI^\ell}$.
The supports are $S^k_\bi \coloneqq F_k(\hat S_\bi) = \supp\Lambda^{0,k}_\bi$, and the \emph{cells} of
Section~\ref{sec:setting} are the images of the cells of the logical meshes. By \eqref{eq:app_L2_pushforward}, $\norm{\lambda^0_i}_{L^\infty}\le1$ and the
inverse estimate, which gives $\norm{\lambda^1_j}_{L^2}\le C\hat h^{-1/2}$,
\begin{equation*}
	\norm{\Lambda^{0,k}_\bi}_{L^2}\le Ch_k,
	\qquad
	\norm{\bLambda^{1,k}_{d,\bi}}_{L^2}\le C,
	\qquad
	\norm{\Lambda^{2,k}_\bi}_{L^2}\le Ch_k^{-1},
\end{equation*}
which is \eqref{eq:primal_scaling_2d} for the broken functions, and for the conforming ones since these are sums of a
bounded number of broken functions.

\paragraph{Patch duals.}
The physical dual fields are $\Theta^{\ell,k}_\bi \coloneqq \tcF^\ell_k\check\Theta^\ell_\bi$ (and
$\bTheta^{1,k}_{d,\bi} \coloneqq \tcF^1_k\check\bTheta^1_{d,\bi}$), $\bi\in\bcI^0$, extended by zero outside $\Omega_k$
\cite[Section~\ref{sec:extended_dual_spaces_physical}]{CPHS_preprint}. For $\ell = 0$ their span is the space $\tV^0_k = \sfT^0_kV^0_k$ of Lemma~\ref{lem:patch_duals}; for $\ell \in \{1,2\}$ it is
the \emph{extended dual space} $\tilde V^{\ell,\mathrm{ext}}_k$ of $V^\ell_k$, which strictly contains $\tV^\ell_k = \sfT^\ell_kV^\ell_k$. The duality and orthogonality
relations of Section~\ref{sec:app_logical} transfer by the pairing identity, and \eqref{eq:app_comm_pushforward} gives
\begin{equation}\label{eq:app_div_Theta1}
	\bTheta^{1,k}_{d,\bi}\in H(\Div;\Omega_k),
	\qquad
	-\Div\bTheta^{1,k}_{d,\bi} = \Theta^{0,k}_\bi \quad\text{in }\Omega_k,
\end{equation}
\begin{equation}\label{eq:app_bcurl_Theta2}
	\Theta^{2,k}_\bi\in H^1(\Omega_k),
	\qquad
	\bcurl\,\Theta^{2,k}_\bi = \bTheta^{1,k}_{2,\bi} - \bTheta^{1,k}_{1,\bi} \quad\text{in }\Omega_k
\end{equation}
\cite[\eqref{eq:DivTheta1} and \eqref{eq:bcurl-gamma-k}]{CPHS_preprint}, while the fluxes and traces on $\partial\Omega_k$ are
those of \eqref{eq:app_flux_Theta1} and \eqref{eq:app_trace_Theta2} in the logical variables. The duality operators
$\sfT^\ell_k \coloneqq \tcF^\ell_k\hat \sfT^\ell(\cF^\ell_k)^{-1} : V^\ell_k\to\Span\{\Theta^{\ell,k}_\bi\}$ satisfy
\begin{equation}\label{eq:app_duality_Tk}
	\sprod{\sfT^\ell_k\Lambda^{\ell,k}_\bi}{\Lambda^{\ell,k}_\bj} = \delta_{\bi\bj}
	\qquad\text{for all } \bi,\bj\in\bcI^\ell
\end{equation}
\cite[\eqref{eq:duality_Tk}]{CPHS_preprint}; their explicit form is \eqref{eq:patch_duals}.

\begin{lemma}\label{lem:app_Theta_bounds}
	Let $D\subset\Omega_k$ be the image under $F_k$ of a union of a uniformly bounded number of cells of the logical
	mesh (e.g.\ $D = S^k_\bi$ or the union of the supports meeting $S^k_\bi$). Then for all $\bi,\bj\in\bcI^0$,
	\begin{equation*}
		\norm{\Theta^{0,k}_\bj}_{L^2(\Omega_k)}\le Ch_k^{-1},
		\qquad
		\norm{\bTheta^{1,k}_{d,\bj}}_{L^2(D)}\le C,
		\qquad
		\norm{\Theta^{2,k}_\bj}_{L^2(D)}\le Ch_k .
	\end{equation*}
\end{lemma}
\begin{proof}
	See \cite[Lemmas~\ref{lem:Theta1-extension-estimates} and \ref{lem:w-patch-est}]{CPHS_preprint}.
	By \eqref{eq:app_theta_bounds},
	$\norm{\check\Theta^0_\bj}_{L^2}\le C\hat h^{-1}$, $\norm{\check\bTheta^1_{d,\bj}}_{L^\infty}\le C\hat h^{-1}$ and
	$\norm{\check\Theta^2_\bj}_{L^\infty}\le C$; since $|F_k^{-1}(D)|\le C\hat h^2$, the logical $L^2$ norms on $F_k^{-1}(D)$
	are bounded by $C\hat h^{-1}$, $C$ and $C\hat h$ respectively, and \eqref{eq:app_L2_pushforward} for the dual pushforwards
	gives the factors $H_k^{-1}$, $1$ and $H_k$.
\end{proof}

\paragraph{Broken differential operators.}
The directional gradients of a patch are $\nabla^k_d\phi \coloneqq \cF^1_k\big(\be_d\,\hat\partial_d(\cF^0_k)^{-1}\phi\big)$,
$d = 1,2$, extended by zero, with $\nabla^k = \nabla^k_1 + \nabla^k_2$ the gradient on $\Omega_k$, and the
\emph{patchwise} (broken) operators are $\nabla_\pw\phi \coloneqq \sum_k\nabla^k(\phi|_{\Omega_k})$ and
$\curl_\pw\bu \coloneqq \sum_k\curl^k(\bu|_{\Omega_k})$. They map $V^0_\pw\to V^1_\pw\to V^2_\pw$ and coincide with
$\nabla$ on $H^1(\Omega)$ and with $\curl$ on $H(\curl;\Omega)$. Likewise, for a scalar field $\phi$ with $\phi|_{\Omega_k}\in H^1(\Omega_k)$
for every $k$, the patchwise vector curl is $\bcurl_\pw\phi \coloneqq \sum_k\bcurl(\phi|_{\Omega_k})$, each term extended by zero;
it coincides with $\bcurl$ on $H^1(\Omega)$. The companion article \cite{CPHS_preprint} also uses the mixed second derivative
$D^{2,k} \coloneqq \cF^2_k\,\hat\partial_1\hat\partial_2\,(\cF^0_k)^{-1} : V^0_k\to V^2_k$. On the broken bases, by
\eqref{eq:app_dlambda} and with the convention that a basis function with an index outside its index set is zero,
\begin{equation}\label{eq:app_nabla_kd}
	\nabla^k_d\Lambda^{0,k}_\bi = \bLambda^{1,k}_{d,\bi} - \bLambda^{1,k}_{d,\bi+\be_d},
	\qquad \bi\in\bcI^0,\ d = 1,2
\end{equation}
\cite[\eqref{eq:nabla_kd_Lambda}]{CPHS_preprint},
\begin{equation}\label{eq:app_curl_kd}
	\curl\bLambda^{1,k}_{1,\bj} = \Lambda^{2,k}_{\bj+\be_2} - \Lambda^{2,k}_\bj,
	\qquad
	\curl\bLambda^{1,k}_{2,\bj} = \Lambda^{2,k}_\bj - \Lambda^{2,k}_{\bj+\be_1},
\end{equation}
and
\begin{equation}\label{eq:app_D2k}
	D^{2,k}\Lambda^{0,k}_\bi = \Lambda^{2,k}_\bi - \Lambda^{2,k}_{\bi+\be_1} - \Lambda^{2,k}_{\bi+\be_2} + \Lambda^{2,k}_{\bi+\be_1+\be_2}.
\end{equation}

\subsection{Edge- and vertex-based parametrizations, and the patchwise projections}
\label{sec:app_frames}

Let $R : (\hx_1,\hx_2)\mapsto(1-\hx_2,\hx_1)$ be the rotation of the unit square by $90$ degrees counterclockwise.
Reparametrizing a patch by $F_k\circ R^m$, $m\in\{0,1,2,3\}$, does not change the spaces,
$\cF^\ell_{F_k\circ R}\hat V^\ell = V^\ell_k$: by the symmetry of the $\lambda^0_i$, the rotation maps the
broken basis functions onto each other, up to a sign for $\ell = 1$ (see \cite[Proposition~\ref{prop:invariance_spaces}]{CPHS_preprint} and its proof in \cite[Section~\ref{sec:invariance}]{CPHS_preprint}). This allows the following local
frames \cite[Section~\ref{sec:reparametrizations}]{CPHS_preprint}.

\begin{figure}[ht]
	\begin{center}
		\makebox[0.56\textwidth][l]{\resizebox{\textwidth}{!}{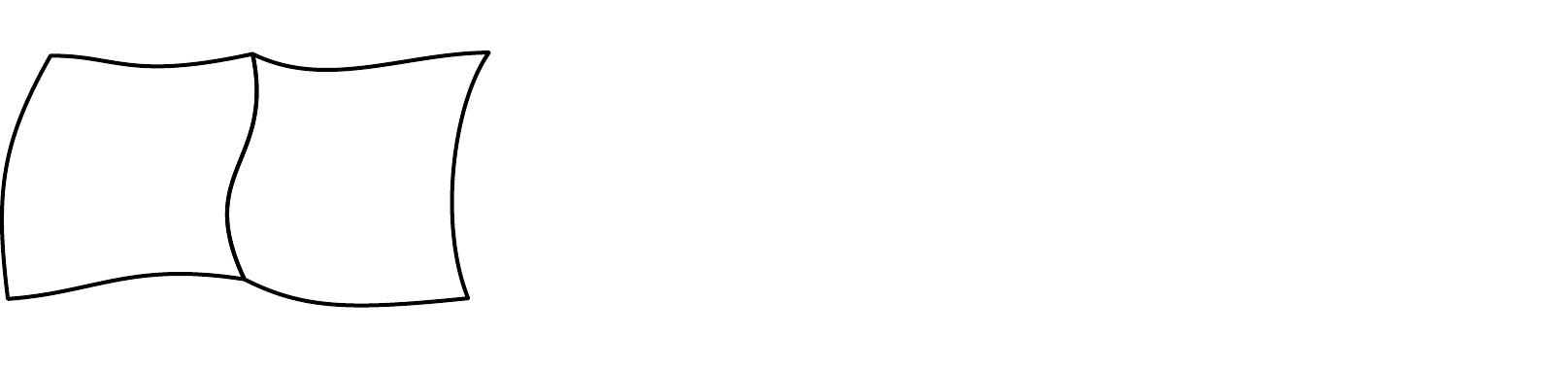}}
	\end{center}
	\caption{Edge-based parametrization of an edge domain $\Omega(e)$, for an interior edge (left) and a boundary edge
	(right). (Figure from \cite{CPHS_preprint}.)}
	\label{fig:app_omega_e}
\end{figure}

\paragraph{Edge-based parametrization.}
For an interior edge $e$, the patches $\Omega_\pm \coloneqq \Omega_{k_\pm(e)}$ are parametrized so that $e$ is the edge
$\{\hx_2 = 0\}$ of $\Omega_-$ and the edge $\{\hx_1 = 0\}$ of $\Omega_+$, with the same parametrization $t\in[0,1]$ of
$e$ (Figure~\ref{fig:app_omega_e}); for a boundary edge, $e$ is the edge $\{\hx_2 = 0\}$ of $\Omega_-$. Objects of
$\Omega_{k_\pm}$ are written with the superscript $\pm$: $F_\pm$, $\Lambda^{0,\pm}_\bi$, etc. Which of the two patches is
$k_-(e)$ is a free choice.

\begin{figure}[ht]
	\begin{center}
		\resizebox{!}{0.32\textwidth}{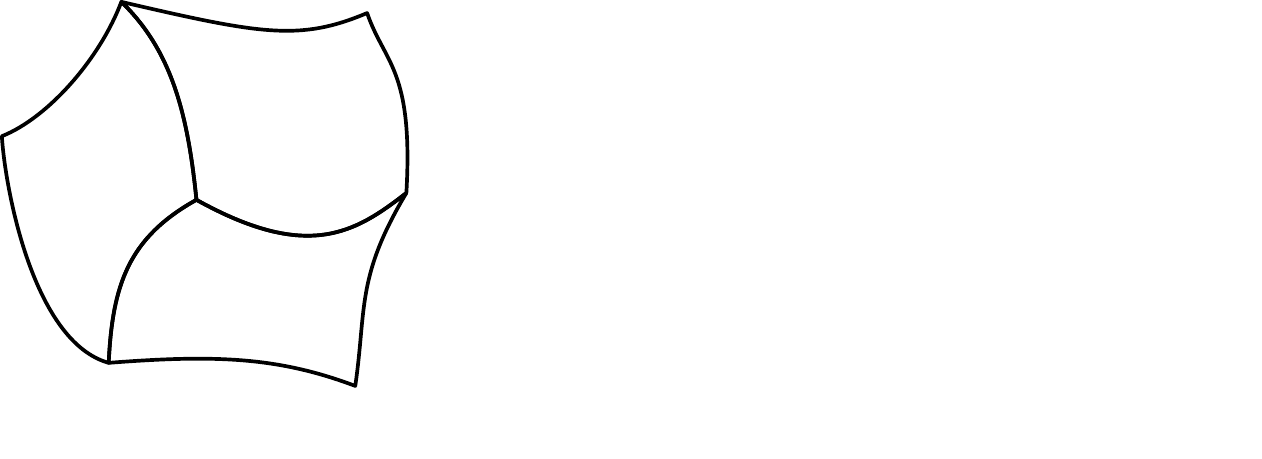}
	\end{center}
	\caption{Vertex-based parametrization of a vertex domain $\Omega(\bfv)$ with three patches, for an inner vertex (left)
	and a boundary vertex (right). (Figure from \cite{CPHS_preprint}.)}
	\label{fig:app_omega_v}
\end{figure}

\paragraph{Vertex-based parametrization.}
For a vertex $\bfv$, the patches of $\cK(\bfv)$ are numbered counterclockwise around $\bfv$, $k_r = k_r(\bfv)$,
$r\in\ZZ_K$ with $K = K(\bfv)$, and each is parametrized so that $\bfv = F_{k_r}(\bm 0)$ (Figure~\ref{fig:app_omega_v}).
The edge $\{\hx_1 = 0\}$ of $\Omega_{k_r}$ is then the edge $\{\hx_2 = 0\}$ of $\Omega_{k_{r+1}}$, which separates them.
The \emph{first patch} $k_0(\bfv)$ is arbitrary at an inner vertex; at a boundary vertex it is the first patch entered
when going around $\bfv$ counterclockwise from the outside of $\Omega$, so that the last patch $k_{K-1}$ is adjacent to the
other boundary edge. Objects of $\Omega_{k_r}$ in this parametrization are written with the local index $r$:
$\Omega_r$, $F_r$, $\Lambda^{0,r}_\bfv \coloneqq \Lambda^{0,k_r}_{\bm 0}$, $\Theta^{0,r}_\bfv \coloneqq \Theta^{0,k_r}_{\bm 0}$,
$\bTheta^{1,r}_{d,\bfv} \coloneqq \bTheta^{1,k_r}_{d,\bm 0}$, $\Theta^{2,r}_\bfv \coloneqq \Theta^{2,k_r}_{\bm 0}$
\cite[Section~\ref{sec:vertex_corr}]{CPHS_preprint}.

\paragraph{Alignment of the two parametrizations.}
For $\bfv\in\cV(e)$, the edge- and vertex-based parametrizations are \emph{aligned} if $\bfv$ is the starting point
$t = 0$ of $e$ in the edge-based parametrization, and \emph{unaligned} otherwise. The index of $\bfv$ among the level-$0$ indices
$0,\dots,n$ of $e$ is
\begin{equation*}
	i^e(\bfv) \coloneqq
	\begin{cases}
		0 & \text{if aligned},
		\\
		n & \text{if unaligned},
	\end{cases}
\end{equation*}
and the relative position of the first patch is encoded in
\begin{equation}\label{eq:app_sigma_ev}
	\sigma^{e,\bfv} \coloneqq
	\begin{cases}
		-1 & \text{if } k_0(\bfv) = k_-(e) \text{ and the parametrizations are aligned},
		\\
		+1 & \text{if } k_0(\bfv) = k_+(e) \text{ and the parametrizations are unaligned},
		\\
		0 & \text{otherwise, and on boundary edges.}
	\end{cases}
\end{equation}

\paragraph{Patchwise projections.}
The companion article \cite{CPHS_preprint} defines on each patch the projections \cite[\eqref{eq:Pi0k}, \eqref{eq:Pi1PW}, \eqref{eq:PiTwoPW}]{CPHS_preprint}
\begin{equation*}
	\Pi^0_k\phi \coloneqq \sum_{\bi\in\bcI^0}\sprod{\Theta^{0,k}_\bi}{\phi}\Lambda^{0,k}_\bi,
	\qquad
	\Pi^1_k\bu \coloneqq \sum_{d\in\{1,2\}}\nabla^k_d\Phi^k_d(\bu),
	\qquad
	\Pi^2_kf \coloneqq D^{2,k}\Psi^k(f),
\end{equation*}
with the antiderivative operators $\Phi^k_d(\bu) \coloneqq \sum_{\bi\in\bcI^0}\sprod{\bTheta^{1,k}_{d,\bi}}{\bu}\Lambda^{0,k}_\bi$
and $\Psi^k(f) \coloneqq \sum_{\bi\in\bcI^0}\sprod{\Theta^{2,k}_\bi}{f}\Lambda^{0,k}_\bi$, and the patchwise projections
$\Pi^\ell_\pw \coloneqq \sum_k\Pi^\ell_k$ onto $V^\ell_\pw$.

\begin{lemma}\label{lem:app_patch_projections}
	\begin{enumerate}[(a)]
		\item In the broken basis, $\Pi^\ell_ku = \sum_{\bi\in\bcI^\ell}\sprod{\sfT^\ell_k\Lambda^{\ell,k}_\bi}{u}\,\Lambda^{\ell,k}_\bi$
		for all $u\in L^2$; hence $\Pi^\ell_k$ is a projection onto $V^\ell_k$ by \eqref{eq:app_duality_Tk}.
		\item The projections $\Pi^\ell_k$ do not depend on the parametrization $F_k\circ R^m$ of the patch.
	\end{enumerate}
\end{lemma}
\begin{proof}
	(a) is the computation of the proof of \cite[Lemma~\ref{lem:projPiPw}]{CPHS_preprint}, which holds for any $u$: for
	$\ell = 1$, insert \eqref{eq:app_nabla_kd} into the definition and shift the index in the second sum,
	\begin{equation*}
		\sum_{\bi\in\bcI^0}\sprod{\bTheta^{1,k}_{d,\bi}}{\bu}\big(\bLambda^{1,k}_{d,\bi} - \bLambda^{1,k}_{d,\bi+\be_d}\big)
		= \sum_{\bi\in\bcI^1_d}\sprod{\bTheta^{1,k}_{d,\bi} - \bTheta^{1,k}_{d,\bi-\be_d}}{\bu}\,\bLambda^{1,k}_{d,\bi},
	\end{equation*}
	the terms with $i_d = 0$ and $i_d = n+1$ vanishing by the convention; the same with \eqref{eq:app_D2k} for $\ell = 2$.
	(b) is \cite[Proposition~\ref{prop:invarianceProjections}]{CPHS_preprint}.
\end{proof}

\section{Conforming spaces}
\label{sec:app_conforming}

The conforming spaces are $V^\ell_\cc \coloneqq V^\ell_\pw\cap V^\ell$ with $V^0 = H^1(\Omega)$, $V^1 = H(\curl;\Omega)$ and
$V^2 = L^2(\Omega)$, so that $V^2_\cc = V^2_\pw$; they form the sequence $V^0_\cc\xrightarrow{\nabla}V^1_\cc\xrightarrow{\curl}V^2_\cc$,
a subcomplex of the broken one since the patchwise derivatives coincide with the standard ones on conforming functions
\cite[Section~\ref{sec:conformity_constraints}]{CPHS_preprint}. Since the patch functions are continuous, conformity reduces to
interface conditions: in the edge-based parametrization of an interior edge $e$, $\phi\in V^0_\pw$ is in $H^1(\Omega(e))$
if and only if $\hat\phi^+(0,t) = \hat\phi^-(t,0)$ for $t\in[0,1]$, and $\bu\in V^1_\pw$ is in $H(\curl;\Omega(e))$ if and only if
the tangential traces agree, $\hat u^+_2(0,t) = \hat u^-_1(t,0)$, where $\hat\phi^\pm$, $\hat\bu^\pm$ are the pullbacks to the
logical patches.

\begin{lemma}\label{lem:app_Hcurl_coeffs}
	Let $e$ be an interior edge, in the edge-based parametrization, and let $\bu\in V^1_\cc$ have the coefficients
	$u^k_{d,\bi}$ in the broken basis of $\Omega(e)$. Then $u^+_{2,(0,i)} = u^-_{1,(i,0)}$ for $1\le i\le n$.
\end{lemma}
\begin{proof}
	See \cite[Lemma~\ref{lem:conformity_Hcurl_coeffs}]{CPHS_preprint}. On $\{\hx_1 = 0\}$ the tangential trace of $\hat\bLambda^1_{2,(0,i)}$
	is $\lambda^0_0(0)\lambda^1_i(t) = \lambda^1_i(t)$, and the other broken functions of $\Omega_+$ have vanishing tangential
	trace there, by $\lambda^0_j(0) = 0$ for $j\ge1$ and since the $\be_1$ fields are normal to this edge. Likewise on
	$\Omega_-$, so that the interface condition reads $\sum_iu^+_{2,(0,i)}\lambda^1_i = \sum_iu^-_{1,(i,0)}\lambda^1_i$, and
	the $\lambda^1_i$ are a basis of $\VV^1$.
\end{proof}

\paragraph{Basis of $V^0_\cc$.}
For an edge $e$ and $k\in\cK(e)$, the broken functions of $\Omega_k$ attached to the level-$0$ indices of $e$ are, in the edge-based
parametrization,
\begin{equation}\label{eq:app_Lambda_ke}
	\Lambda^{0,k}_{e,i} \coloneqq \Lambda^{0,k}_{\bi^k(e,i)},
	\qquad
	\bi^-(e,i) \coloneqq (i,0),
	\quad
	\bi^+(e,i) \coloneqq (0,i),
	\qquad 0\le i\le n
\end{equation}
\cite[\eqref{eq:Lambda_ke}]{CPHS_preprint}, and the \emph{edge functions} are
$\Lambda^{0,e}_i \coloneqq \Lambda^{0,+}_{e,i} + \Lambda^{0,-}_{e,i}$ ($\Lambda^{0,e}_i \coloneqq \Lambda^{0,-}_{e,i}$ for a boundary
edge): both terms have the trace $\lambda^0_i(t)$ on $e$, so $\Lambda^{0,e}_i\in H^1(\Omega(e))$, and for $0<i<n$ it vanishes on
$\partial\Omega(e)$ and is continuous on $\Omega$; for these indices we write $\Lambda^{0,\cc}_{e,i} \coloneqq \Lambda^{0,e}_i$, whereas for
$i\in\{0,n\}$ the function $\Lambda^{0,e}_i$ is not conforming in general. For a vertex $\bfv$ and $k\in\cK(\bfv)$, $\Lambda^{0,k}_\bfv$ denotes the
unique broken basis function of $\Omega_k$ with $\Lambda^{0,k}_\bfv(\bfv) = 1$, i.e.\ $\Lambda^{0,r}_\bfv = \Lambda^{0,k_r}_{\bm0}$ in the
vertex-based parametrization, and the \emph{vertex function} is
$\Lambda^{0,\cc}_\bfv \coloneqq \sum_{k\in\cK(\bfv)}\Lambda^{0,k}_\bfv = \sum_{r\in\ZZ_K}\Lambda^{0,r}_\bfv$
(denoted $\Lambda^{0,\bfv}$ in \cite{CPHS_preprint}), which is continuous on
$\Omega$ since consecutive terms have the trace $\lambda^0_0$ on their common edge and all vanish on $\partial\Omega(\bfv)$.
The edge function of $e$ which does not vanish at $\bfv\in\cV(e)$ is $\Lambda^{0,e}_\bfv \coloneqq \Lambda^{0,e}_{i^e(\bfv)}$.
With $\Lambda^{0,\cc}_{k,\bi} \coloneqq \Lambda^{0,k}_\bi$ for the patch-interior functions, the family
\begin{equation}\label{eq:app_cont_basis}
	\{\Lambda^{0,\cc}_{k,\bi} : k\in\cK,\ \bi\in\bcI^0_0\}
	\cup\{\Lambda^{0,\cc}_{e,i} : e\in\cE,\ 0<i<n\}
	\cup\{\Lambda^{0,\cc}_\bfv : \bfv\in\cV\},
	\qquad
	\bcI^0_0 \coloneqq \{1,\dots,n-1\}^2,
\end{equation}
is a basis of $V^0_\cc$ (see \cite[\eqref{cont-basis}]{CPHS_preprint} and the lemma there).

\paragraph{Discrete projections on $V^0_\pw$.}
The companion article \cite{CPHS_preprint} splits the identity of $V^0_\pw$ and builds a conforming projection with the following operators, defined
on the broken basis and extended linearly (see \cite[\eqref{eq:splitting_P}]{CPHS_preprint} and the definitions around it):
$I^k_0$ keeps the patch-interior functions $\Lambda^{0,k}_\bi$, $\bi\in\bcI^0_0$; $I^e$ keeps the functions
$\Lambda^{0,k}_{e,j}$, $k\in\cK(e)$; $I^\bfv$ keeps the functions $\Lambda^{0,k}_\bfv$, $k\in\cK(\bfv)$; $I^e_\bfv$ keeps the
functions $\Lambda^{0,k}_\bfv$, $k\in\cK(e)$, if $\bfv\in\cV(e)$; each of them maps every other basis function to zero. Their
conforming counterparts are
\begin{equation*}
	P^e : \Lambda^{0,-}_{e,j}\mapsto\Lambda^{0,e}_j,
	\qquad
	P^\bfv : \Lambda^{0,k_*(\bfv)}_\bfv\mapsto\Lambda^{0,\cc}_\bfv,
	\qquad
	P^e_\bfv : \Lambda^{0,k_-(e)}_\bfv\mapsto\Lambda^{0,e}_\bfv \quad (\bfv\in\cV(e)),
\end{equation*}
all other basis functions being mapped to zero, where $k_*(\bfv)\in\cK(\bfv)$ is an arbitrary but fixed patch at each
vertex; $I^e_\bfv = P^e_\bfv = 0$ if $\bfv\notin\cV(e)$. Then
\begin{equation}\label{eq:app_P}
	P \coloneqq \sum_{k\in\cK}I^k_0 + \sum_{e\in\cE}\Big(P^e - \sum_{\bfv\in\cV}P^e_\bfv\Big) + \sum_{\bfv\in\cV}P^\bfv
	= I + \sum_{e\in\cE}(P^e - I^e) + \sum_{\bfv\in\cV}(P^\bfv - I^\bfv) + \sum_{e\in\cE,\bfv\in\cV}(I^e_\bfv - P^e_\bfv)
\end{equation}
is a projection of $V^0_\pw$ onto $V^0_\cc$, which reads the coefficients of the interface functions on the patches $k_-(e)$ and
$k_*(\bfv)$. In particular, for an interior edge,
\begin{equation}\label{eq:app_Pe_Ie}
	(P^e - I^e)\Lambda^{0,-}_{e,m} = \Lambda^{0,+}_{e,m},
	\qquad
	(P^e - I^e)\Lambda^{0,+}_{e,m} = -\Lambda^{0,+}_{e,m}
\end{equation}
\cite[\eqref{eq:Pe-Ie}]{CPHS_preprint}.

\section{The commuting projections of the companion article}
\label{sec:app_main_projections}

The projections of \cite{CPHS_preprint} are the patchwise projections of Section~\ref{sec:app_frames} corrected at the
interfaces \cite[Section~\ref{sec:ConstructionCommutingProjections}]{CPHS_preprint}. Here we summarize their definition.

\paragraph{Edge operators.}
For an interior edge $e$, in the edge-based parametrization, \cite{CPHS_preprint} uses the directional broken gradients
\begin{equation*}
	\nabla^e_\perp\phi \coloneqq \nabla^+_1(\phi|_{\Omega_+}) + \nabla^-_2(\phi|_{\Omega_-}),
	\qquad
	\nabla^e_\parallel\phi \coloneqq \nabla^+_2(\phi|_{\Omega_+}) + \nabla^-_1(\phi|_{\Omega_-}),
	\qquad
	\nabla^e_\perp + \nabla^e_\parallel = \nabla_\pw \ \text{on } \Omega(e),
\end{equation*}
and the second-order operator $D^{2,e} \coloneqq D^{2,-}$ on $\Omega_-$, $\coloneqq -D^{2,+}$ on $\Omega_+$
\cite[\eqref{eq:nabla_ed} and Section~\ref{sec:multipatch_differential_operators}]{CPHS_preprint}. The dual fields of the two patches attached to the level-$0$ indices of
$e$ are written
\begin{equation}\label{eq:app_Theta_perp}
	\bTheta^{1,-}_{\parallel,i} \coloneqq \bTheta^{1,-}_{1,(i,0)},
	\quad
	\bTheta^{1,+}_{\parallel,i} \coloneqq \bTheta^{1,+}_{2,(0,i)},
	\qquad
	\bTheta^{1,-}_{\perp,i} \coloneqq \bTheta^{1,-}_{2,(i,0)},
	\quad
	\bTheta^{1,+}_{\perp,i} \coloneqq \bTheta^{1,+}_{1,(0,i)},
	\qquad 0\le i\le n,
\end{equation}
\cite[\eqref{eq:bv-edge-perp}]{CPHS_preprint}: the $\parallel$ fields are tangential to $e$ and the $\perp$ fields normal to it.
The edge antiderivative operators are built from the fields
\begin{equation*}
	\bGamma^{e,k}_{\parallel,i} \coloneqq \bTheta^{1,k}_{\parallel,i},
	\qquad
	\bGamma^{e,-}_{\perp,i} \coloneqq
	\begin{cases}
		\bTheta^{1,-}_{\perp,i} - \tcF^1_-(\be_2\,\theta_i\otimes1) & \text{on }\Omega_-,
		\\
		0 & \text{on }\Omega_+,
	\end{cases}
	\qquad
	\bGamma^{e,+}_{\perp,i} \coloneqq
	\begin{cases}
		-\tcF^1_-(\be_2\,\theta_i\otimes1) & \text{on }\Omega_-,
		\\
		\bTheta^{1,+}_{\perp,i} & \text{on }\Omega_+,
	\end{cases}
\end{equation*}
which satisfy $\bGamma^{e,k}_{d,i}\in H(\Div;\Omega(e))$ and $-\Div\bGamma^{e,k}_{d,i} = \Theta^{0,k}_{\bi^k(e,i)}$, and
$\bGamma^{e,+}_{\perp,i} - \bGamma^{e,-}_{\perp,i} = \bTheta^{1,+}_{\perp,i} - \bTheta^{1,-}_{\perp,i}$ (the vector edge dipole
\eqref{eq:dipoles_explicit}), and from the scalar fields $\Xi^{e,-}_i \coloneqq \Theta^{2,-}_{(i,0)}$,
$\Xi^{e,+}_i \coloneqq -\Theta^{2,+}_{(0,i)}$:
\begin{equation*}
	\Phi^e_d(\bu) \coloneqq \sum_{k\in\cK(e)}\sum_{j=0}^n\sprod{\bGamma^{e,k}_{d,j}}{\bu}\,\Lambda^{0,k}_{e,j}
	\quad (d\in\{\parallel,\perp\}),
	\qquad
	\Psi^e(f) \coloneqq \sum_{k\in\cK(e)}\sum_{j=0}^n\sprod{\Xi^{e,k}_j}{f}\,\Lambda^{0,k}_{e,j}.
\end{equation*}

\paragraph{Vertex operators.}
For a vertex $\bfv$, in the vertex-based parametrization, \cite{CPHS_preprint} chooses a partition of unity
$\beta^r = \beta^r(\bfv)\ge0$, $r\in\ZZ_K$, $\sum_r\beta^r = 1$, and defines the following fields.
\begin{definition}\label{def:app_Gamma_v}
	For $r\in\ZZ_K$,
	\begin{equation*}
		\bGamma^\bfv_r \coloneqq \sum_{s\in\ZZ_K}\alpha^{r,s}_1\,\bTheta^{1,s}_{1,\bfv} + \alpha^{r,s}_2\,\bTheta^{1,s}_{2,\bfv},
		\qquad
		\alpha^{r,s}_1 \coloneqq \chi_{r\le s} - \sum_{t\le s}\beta^t,
		\quad
		\alpha^{r,s}_2 \coloneqq -\alpha^{r,s-1}_1,
	\end{equation*}
	where $s,t$ run over $\{0,\dots,K-1\}$ in the sums and $\alpha^{r,-1}_1 \coloneqq \alpha^{r,K-1}_1 = 0$;
	and $\Phi^\bfv(\bu) \coloneqq \sum_{r\in\ZZ_K}\sprod{\bGamma^\bfv_r}{\bu}\,\Lambda^{0,r}_\bfv$.
\end{definition}
\noindent (See \cite[Definition~\ref{def:gamma_vertex}]{CPHS_preprint}, where the coefficients are given by an equivalent recursion.)
The coefficients satisfy $|\alpha^{r,s}_d|\le1$. The companion article \cite{CPHS_preprint} also sets, for an interior edge $e$ with $\bfv\in\cV(e)$,
\begin{equation}\label{eq:app_Xi_ev}
	\Xi^{e,\bfv,+} \coloneqq \sigma^{e,\bfv}\sum_{s\in\ZZ_K}\Theta^{2,s}_\bfv,
	\qquad
	\Psi^{e,\bfv}(f) \coloneqq \sprod{\Xi^{e,\bfv,+}}{f}\,\Lambda^{0,+}_\bfv,
	\qquad
	\Phi^{e,\bfv}_\parallel \coloneqq \Phi^\bfv,
	\quad
	\Phi^{e,\bfv}_\perp \coloneqq \Phi^e_\perp,
\end{equation}
with $\sigma^{e,\bfv}$ from \eqref{eq:app_sigma_ev}, so that $\Xi^{e,\bfv,+} = 0$ at boundary vertices
\cite[Definition~\ref{def:Psi-edge-vertex}]{CPHS_preprint}.

\begin{lemma}\label{lem:app_gamma_v_diff}
	Let $\bfv$ be a vertex, in the vertex-based parametrization.
	\begin{enumerate}[(a)]
		\item For $r\in\ZZ_K$,
		$\bGamma^\bfv_{r+1} - \bGamma^\bfv_r
		= \bTheta^{1,r+1}_{2,\bfv} - \bTheta^{1,r}_{1,\bfv} + \delta_{r+1,0}\sum_{s\in\ZZ_K}\big(\bTheta^{1,s}_{1,\bfv} - \bTheta^{1,s}_{2,\bfv}\big)$;
		in particular the differences do not depend on the partition of unity $\beta$.
		\item For an interior edge $e$ with $\bfv\in\cV(e)$, with $r_\pm(e)$ the local indices of $k_\pm(e)$,
		\begin{equation*}
			\bGamma^\bfv_{r_+(e)} - \bGamma^\bfv_{r_-(e)}
			= \bGamma^{e,k_+(e)}_{\perp,i^e(\bfv)} - \bGamma^{e,k_-(e)}_{\perp,i^e(\bfv)}
			+ \sigma^{e,\bfv}\sum_{s\in\ZZ_K}\big(\bTheta^{1,s}_{1,\bfv} - \bTheta^{1,s}_{2,\bfv}\big).
		\end{equation*}
	\end{enumerate}
\end{lemma}
\begin{proof}
	(a) From the formula for $\alpha^{r,s}_1$, $\alpha^{r+1,s}_1 - \alpha^{r,s}_1 = \chi_{r+1\le s} - \chi_{r\le s} = -\delta_{rs}$
	for $r+1\ne0$, and $\alpha^{0,s}_1 - \alpha^{K-1,s}_1 = 1 - \delta_{s,K-1}$; both cases read
	$\alpha^{r+1,s}_1 - \alpha^{r,s}_1 = \delta_{r+1,0} - \delta_{r+1,s+1}$, and $\alpha^{r+1,s}_2 - \alpha^{r,s}_2 = -\delta_{r+1,0} + \delta_{r+1,s}$.
	Summing over $s$ gives the claim. (b) is \cite[Lemma~\ref{lem:gamma-v-diff}]{CPHS_preprint}, whose proof expresses the
	fields $\bTheta^{1,s}_{d,\bfv}$ of the two patches of $e$ in the edge-based parametrization.
\end{proof}

\paragraph{The projections.}
With the discrete projections of Section~\ref{sec:app_conforming}, the operators of \cite{CPHS_preprint} are
\begin{equation}\label{eq:app_Pi0_main}
	\Pi^0 \coloneqq P\,\Pi^0_\pw,
\end{equation}
\begin{equation}\label{eq:app_Pi1_main}
	\Pi^1 \coloneqq \Pi^1_\pw + \sum_{e\in\cE}\tilde\Pi^1_e + \sum_{e\in\cE,\,\bfv\in\cV(e)}\tilde\Pi^1_{e,\bfv} + \sum_{\bfv\in\cV}\tilde\Pi^1_\bfv,
	\qquad
	\left\{
	\begin{aligned}
		\tilde\Pi^1_e\bu &\coloneqq \sum_{d\in\{\parallel,\perp\}}\nabla^e_d\,(P^e - I^e)\,\Phi^e_d(\bu),
		\\
		\tilde\Pi^1_{e,\bfv}\bu &\coloneqq -\sum_{d\in\{\parallel,\perp\}}\nabla^e_d\,(P^e_\bfv - I^e_\bfv)\,\Phi^{e,\bfv}_d(\bu),
		\\
		\tilde\Pi^1_\bfv\bu &\coloneqq \nabla_\pw\,(P^\bfv - I^\bfv)\,\Phi^\bfv(\bu),
	\end{aligned}
	\right.
\end{equation}
\begin{equation}\label{eq:app_Pi2_main}
	\Pi^2 \coloneqq \Pi^2_\pw + \sum_{e\in\cE}\tilde\Pi^2_e + \sum_{\bfv\in\cV,\,e\in\cE(\bfv)}\tilde\Pi^2_{e,\bfv},
	\qquad
	\left\{
	\begin{aligned}
		\tilde\Pi^2_ef &\coloneqq D^{2,e}\,(P^e - I^e)\,\Psi^e(f),
		\\
		\tilde\Pi^2_{e,\bfv}f &\coloneqq -D^{2,e}\,(P^e_\bfv - I^e_\bfv)\,\Psi^{e,\bfv}(f),
	\end{aligned}
	\right.
\end{equation}
\cite[\eqref{Pi0_intro}, \eqref{Pi1_intro}, \eqref{Pi2_intro}]{CPHS_preprint}, the edge terms being zero on boundary edges. Their free choices are the patches $k_-(e)$,
$k_*(\bfv)$ and $k_0(\bfv)$, and the partitions of unity $\beta(\bfv)$. 
The companion article \cite{CPHS_preprint} proves that these operators are projections onto $V^\ell_\cc$ which commute with
$\nabla$ and $\curl$ and are locally $L^2$ stable, with constants depending only on the constants $\kappa$
\cite[Theorem~\ref{thm:main}]{CPHS_preprint}. The stability proof \cite[Section~\ref{subsec:loc_stab_est}]{CPHS_preprint} bounds each term separately;
since the antiderivative fields $\bTheta^{1,k}_{d,\bi}$ and $\Theta^{2,k}_\bi$ extend from the interface $\hx_d = 0$ to
$\supp\Lambda^{0,k}_\bi$ by \eqref{eq:app_supports_Theta}, the pairings $\sprod{\bTheta^{1,k}_{d,\bi}}{\bu}$ are split into a part
near $\supp\Lambda^{0,k}_\bi$ and a remainder, and the remainders cancel in the sums over $\bi$ by the partition of
unity, which gives $\nabla^k_d\sum_{i_d}\Lambda^{0,k}_\bi = 0$.

\end{document}